\documentclass[reqno]{amsart}
\pdfoutput=1\relax\pdfpagewidth=8.26in\pdfpageheight=11.69in\pdfcompresslevel=9
\usepackage{amsmath,mathbbol,lineno}
\usepackage{hyperref}
\usepackage{amsfonts}
\usepackage{amssymb}
\usepackage{amscd}
\usepackage{latexsym}
\usepackage{graphics}
\usepackage{subfig}
\usepackage{float}
\usepackage[all,knot,poly,arc,web]{xy}
\usepackage{mathrsfs}
\usepackage{xcolor}
\usepackage{ifthen}
\usepackage{epsfig}
\usepackage{tikz}
\usepackage{enumitem}
\usepackage{needspace}
\allowdisplaybreaks
\usepackage{todonotes}
\usepackage{dsfont}

\newtheorem{theorem}{Theorem}
\newtheorem{Hypotheses (H)}{Hypotheses (H)}
\newtheorem{definition}{Definition}
\newtheorem{proposition}{Proposition}
\newtheorem{corollary}{Corollary}
\newtheorem{lemma}{Lemma}
\newtheorem{remark}{Remark}
\newtheorem{example}{Example}

\def\neweq#1{\begin{equation}\label{#1}}
\def\endeq{\end{equation}}

\def\phi{\varphi}
\def\Eka{\mathbf{E}_1(k)}
\def\Ekb{\mathbf{E}_2(k)}
\def\Ekc{\mathbf{E}_3(k)}
\def\Eki{\mathbf{E}_i(k)}
\def\Fka{\mathbf{F}_1(k)}
\def\Fkb{\mathbf{F}_2(k)}
\def\Fkc{\mathbf{F}_3(k)}
\def\Fkj{\mathbf{F}_j(k)}
\def\RR{{\mathbb R} }

\date{}
\def\EE{\mathbb{E}}
\def\RR{{\mathbb R} }

\def\pp{\overrightarrow{p}(\cdot) }
\def\qq{\overrightarrow{q}(\cdot) }

\def\fun(#1,#2,#3){\mathcal{E}_{_{#1}}(#2, #3)}
\def\sob(#1,#2){W^{1,#1}(#2)}
\def\forma(#1){\fun({\pp,\qq},\cdot,\cdot)}

\def\hu{\hat{u}}
\def\hk{\hat{u}^{\ast}_k}

\def\Oks{\Omega^{\ast}_k(\rho)}
\def\Gks{\Gamma^{\ast}_k(\rho)}
\def\Ohs{\Omega^{\ast}_h(\rho)}
\def\Ghs{\Gamma^{\ast}_h(\rho)}

\def\l2{L^2(\Omega)}

\def\funn(#1,#2,#3,#4,#5){\langle J_{#1} #2, #3 \rangle_{_{#4,#5}}}
\def\nn(#1,#2){\|#1\|_{_{#2}}}

\newcounter{appendix}
\AtBeginDocument{{\noindent\small
{\em {\color{blue} Preprint, 2026}}}
\vspace{4mm}}

\newcommand{\energyspace}{H^1(\Omega)}

\begin{document}

\title[Regularity of local-to-nonlocal diffusion problems]{Boundary regularity for local-to-nonlocal diffusion problems}

\author[E. Guerrero-Ruiz,\,\,\,K. Silva-P\'erez,\,\,\,A. V\' elez-Santiago]{Eugenio Guerrero-Ruiz,\,\,\,Kevin Silva-P\'erez,\,\,\,Alejandro V\' elez-Santiago}

\address{Eugenio Guerrero-Ruiz\hfill\break
Department of Mathematics\\
University of Puerto Rico at R\'io Piedras\\
San Juan, PR \,00925}
\email{eugenio.guerrero@upr.edu}

\address{Kevin Silva-P\'erez\hfill\break
Department of Mathematics\\
University of Puerto Rico at R\'io Piedras\\
San Juan, PR \,00925}
\email{kevin.silva1@upr.edu}

\address{Alejandro V\'elez-Santiago\hfill\break
Department of Mathematics\\
University of Puerto Rico at R\'io Piedras\\
San Juan, PR \,00925}
\email{alejandro.velez2@upr.edu,\,\,\,dr.velez.santiago@gmail.com}


\numberwithin{equation}{section}

\begin{abstract}
Given a bounded locally uniform domain $\Omega\subseteq\mathbb{R}^N$ ($N\geq2$) whose boundary $\Gamma=\partial\Omega$ is a $d$-set with respect to an Ahlfors-regular measure, we develop fine global regularity results for weak solutions of generalized inhomogeneous stationary and time-dependent diffusion problems involving the local-to-nonlocal operator $\mathcal{L}_{_{\Omega}}:=-\Delta+(-\Delta)^s_{_{\Omega}}$ in $\Omega$ and general boundary conditions
$$\frac{\partial u}{\partial\nu}+B_{N,s}\mathcal{N}^{2-2s}u+(-\Delta)^{\tau}_{_{\Gamma}}u+\beta u=F_{_{\Gamma}}\indent\indent\textrm{over}\,\,\,\Gamma:=\partial\Omega,$$
where $F_{_{\Gamma}}$ denotes the prescribed boundary data,
which may include both local and fractional contributions.
Here $\Delta$ denotes the classical Laplacian in $\Omega$, $(-\Delta)^s_{_{\Omega}}$ denotes the regional fractional Laplacian in $\Omega$, for $s\in(0,1)$, $\frac{\partial (\cdot)}{\partial\nu}$ represents a generalized notion of a normal derivative for non-smooth regions, $B_{N,s}\mathcal{N}^{2-2s}(\cdot)$ denotes the fractional normal derivative, and $(-\Delta)^{\tau}_{_{\Gamma}}$ denotes a boundary-type fractional Laplacian on $\Gamma$, for a suitable $\tau\in(0,1)$. We establish global H\"older regularity for weak solutions
of the stationary problem, a Feller $C_0$-semigroup on
$C(\overline{\Omega})$, compact for each positive time,
and a continuous realization of the inhomogeneous
parabolic problem on $C(\overline{\Omega})$, including
fractional interior and boundary data.
The associated semigroups on $L^1(\Omega)$ and
$C(\overline{\Omega})$ are analytic of angle $\pi/2$
throughout the admissible range
$0<\tau\leq(d-N+2)/2$, including the critical trace order.
Under suitable assumptions on the data, we also obtain
uniform-in-time boundedness and asymptotic convergence.
The geometric framework encompasses a class of
non-Lipschitz domains, including domains with fractal
boundaries. The principal methodological contributions consist of
a coupled interior--boundary oscillation argument adapted
to fractional interactions of different dimensional scales,
an abstract semigroup comparison principle, and a localized
sectorial resolvent approach that accommodates the critical
boundary interactions. These methods enable us to establish
$L^1$-analyticity without requiring classical Gaussian
kernel estimates for the mixed operator.
They may be of independent interest beyond the class
of diffusion problems considered here.
\end{abstract}
\maketitle

\section{Introduction and statements of main results}\label{sec1}

\subsection{Introduction}\label{subsec1.1}

The aim of this paper is to investigate the solvability over $C(\overline{\Omega})$ of an inhomogeneous diffusion problem involving the superposition of operators of different orders mixing classical and fractional scenarios in space. A problem of this nature was considered by Biagi, Dipierro, Valdinoci, Vecchi \cite{Biagi-Diperro-Valdinoci-Vecchi-2022}, who studied a mixed-type elliptic problem involving the operator $$\mathcal{L}:=-\Delta+(-\Delta)^s,\indent\indent\indent\text{for some}\,\,s\in(0,1),$$ 
where $(-\Delta)^s$ denotes the classical fractional Laplacian in $\mathbb{R}^N$, subject to zero exterior Dirichlet conditions. In our situation, we deal with an interior mixed operator of the form $$\mathcal{L}_{_{\Omega}}:=-\Delta+(-\Delta)^s_{_{\Omega}},\indent\indent\indent\text{for some}\,\,s\in(0,1),$$ 
where $(-\Delta)^s_{_{\Omega}}$ denotes the regional fractional Laplacian. This means that in our case, we do not have exterior conditions, but instead our problem is given with boundary conditions. We consider Neumann and Robin type
conditions that also include fractional boundary diffusion through a boundary fractional Laplacian
$$(-\Delta)_{_\Gamma}^{\tau}u:=C_{d,\tau} \,\textrm{P.V.} \int_{\Gamma}\frac{u(x)-u(y)}{|x-y|^{d+2\tau}} \, \mathrm{d}\mu_{y},\indent\indent\indent\textrm{for}\,\,\tau\in(0,1),$$
where $C_{d,\tau}$ is a normalizing constant (see next subsection), and, as customary, ``P.V.'' stands for Cauchy's principal value (see \cite[formulas (3.1) and (3.2)]{DINEZ-PAL-VAL12}).

As recalled in \cite{Biagi-Diperro-Valdinoci-Vecchi-2022}, local-to-nonlocal operators arise naturally from the superposition of two stochastic processes endowed with different scales (namely, a classical random walk and a L\'evy flight; see \cite{Diperro-Proietti-Valdinoci-2022,Diperro-Valdinoci-2021}). In fact, from a probabilistic point of view, the conservative Neumann-type realization of the operator $\mathcal{L}_{_{\Omega}}:=-\Delta + (-\Delta)^s_{_{\Omega}}$ can be interpreted as the negative of the infinitesimal generator of a Markov process $X^{0} = (X^{0}_{t})_{t\geq 0}$, with c\`adl\`ag paths and state space $\overline{\Omega}$. In the interior of $\Omega$, its dynamics superposes a continuous component of Brownian type, associated with the operator $\Delta$, and a discontinuous component of censored $2s$-stable type, associated with $(-\Delta)^s_{_{\Omega}}$ (e.g. \cite{APPL04, BOG-BUR-CHE03}). Formally, the compensator of the random jump measure of the latter component has the structure
\begin{equation*}C_{N,s}\left|X^{0}_{r^{-}}-y\right|^{-N-2s}\chi_{\Omega}(y)\,\mathrm{d}y\,\mathrm{d}r,\end{equation*}
so that only transitions between points of $\Omega$ are allowed: every jump that would take the particle outside the domain is suppressed. This censoring explains, in probabilistic terms, why the regional fractional Laplacian requires no prescription of the values of $u$ on $\Omega^{c}$. The process has continuous Brownian and discontinuous jump components with infinite activity, in the sense that, almost surely, every time interval of positive length contains infinitely many jumps, of which only finitely many exceed any fixed size $\varepsilon > 0$ on bounded time intervals. This description is summarized by the corresponding martingale problem: for
every $f\in C^{\infty}_{c}(\Omega)$, the process $f(X^{0}_{t})-\int_{0}^{t}\left(\Delta f-(-\Delta)^{s}_{_{\Omega}}f\right)(X^{0}_{r})\,\mathrm{d}r$ is a martingale until the boundary  component of the dynamics becomes active. Let $W$ be a Brownian motion on $\RR^{N}$ with generator $\Delta$, and let $R=(R_{t})_{t\geq0}$ be an $s$-stable subordinator independent of $W$; the subordinator with unit drift $T_{t}:=t+R_{t}$ then satisfies
\begin{equation*}    \EE\left[e^{-\lambda T_{t}}\right] = e^{-t\,\phi(\lambda)},\qquad\phi(\lambda):=\lambda + \lambda^{s}.\end{equation*}
Here $\phi$ is a Bernstein function, and, by Phillips' subordination theorem, the process $(W_{T_t})_{t\geq0}$ is a L\'evy process with infinitesimal generator
\begin{equation*}    -\phi(-\Delta) := \Delta - (-\Delta)^{s},\end{equation*}
equal in law to the sum of a Brownian motion and an independent rotationally symmetric $2s$-stable process (see \cite{APPL04, Chen-Kim-Song-2011}). The above whole-space subordination construction does not directly yield the regional operator considered here, since it does not suppress jumps from $\Omega$ to $\Omega^c$. The operator $(-\Delta)^s_{_{\Omega}}$ is the regional, or censored, fractional Laplacian: its jump kernel is restricted to $\Omega\times\Omega$, so jumps from $\Omega$ into $\Omega^c$ are suppressed rather than killed. Thus, the interior nonlocal component is better understood through a censored stable-like mechanism, whose jumps remain inside the domain (e.g. \cite{BOG-BUR-CHE03,GUAN06}). This is different from the exterior Dirichlet fractional Laplacian, where the underlying stable process is killed once it exits the domain. For more applications of operators of different orders to potential and probability theory, we refer to \cite{Chen-Kim-Song-2011,Chen-Kim-Song-Vondracek-2010,Chen-Kim-Song-Vondracek-2012}, and to \cite{Chen-Kim-Kumagai-Wang-2022,Murugan-2024} for the conservative Neumann-type realization of reflected diffusions with jumps on non-smooth domains; see also \cite{Mimica-2016} for heat kernel estimates of subordinate Brownian motions, and \cite{FUK} for the general correspondence between Dirichlet forms and symmetric Markov processes.

Important applications of problems modeled by mixed operators include, among others, biological population models in an ecological niche (see \cite{Diperro-Valdinoci-2021}), and heat transport in magnetized plasmas (see \cite{Blazevski-Castillo-2013}). Other applications include materials science and finance (cf. \cite{Deng-Wang-Wang-Wu-2026}). Also, mathematical studies involving mixed-type operators include, among many others, the study of viscosity solutions (see \cite{Barles-Chasseigne-Ciomaga-Imbert-2014,Barles-Chasseigne-Ciomaga-Imbert-2012,Barles-Imbert-2008,Biswas-Jakobsen-Karlsen-2010-Switching,Ciomaga-2012,Jakobsen-Karlsen-2006,Jakobsen-Karlsen-2005}), the Aubry--Mather theory for sums of different fractional Laplacians (see \cite{de-la-Llave-Valdinoci-2009}), regularization effects of Cahn--Hilliard equations (see \cite{Caffarelli-Valdinoci-2013}), numerical analysis (see \cite{Biswas-Jakobsen-Karlsen-2010-DQ,Borthagaray-Ciarlet-2026}), symmetry results for mixed range phase transitions and other applications (see \cite{Cabre-Serra-2016,Deng-Wang-Wang-Wu-2026}), porous medium equations (see \cite{del-Teso-Endal-Jakobsen-2017}), decay estimates for parabolic equations (see \cite{Dipierro-Valdinoci-Vespri-2019}), Liouville theorems for systems of equations driven by sums of fractional Laplacians (see \cite{Alibaud-delTeso-Endal-Jakobsen-2020,Jleli-Samet-2017}), fractional damping effects (see \cite{DellOro-Pata-2021}), and Bernstein-type regularity results (see \cite{Cabre-Dipierro-Valdinoci-Bernstein}).

On the other hand, in the present paper, the boundary conditions introduce an additional Wentzell-type interaction. In the classical local case, the Laplace--Beltrami operator $\Delta_{_{\Gamma}}$ is interpreted as diffusion along the boundary. In the present fractional setting, the operator $(-\Delta)^{\tau}_{_{\Gamma}}$ should instead be viewed as a nonlocal tangential mechanism on $\Gamma$, since it couples boundary values through the singular kernel
\begin{equation*}|x-y|^{-d-2\tau}\mathrm{d}\mu_y,\qquad x,y\in\Gamma.\end{equation*}
Equivalently, it represents a fractional surface diffusion whose pathwise interpretation is a nonlocal tangential jump mechanism, rather than a continuous Brownian diffusion along the boundary. 
This interpretation is consistent with the fractional
Wentzell--Robin framework of Gal and Warma
\cite{GAL-WAR16b}, in which the regional fractional
Laplacian, its associated fractional normal derivative,
and the fractional Laplace--Beltrami operator on
$\Gamma$ form a coupled operator on
$L^2(\Omega)\times L^2(\Gamma)$.
The corresponding probabilistic interpretation
involves Brownian and censored stable-like motions
in the interior and nonlocal tangential motion
on $\Gamma$, with the exchange between the two
regions described by the classical and fractional
normal derivatives.

Boundary value problems with nonlocal conditions
of fractional type have been studied in
\cite{CREO-LAN21-1,CREO-LAN-NAZ20-1,GAL-WAR16a,
GAL-WAR16b,G-M-S-AVS24,LAN-AVS-23-1,
LAN-VELEZ-VER18-1,LAN-VELEZ-VER15-1,
MES-AVS25,VELEZ2013-2,VELEZ2013-1,
VELEZ10.1,AVS-WAR}.

\subsection{Main results}\label{subsec1.2}

We now present the main boundary value problems under consideration, and the main results of the paper. We begin with the following set of assumptions.

\begin{enumerate}[label=\textnormal{(A1)},ref=\textnormal{A1}]
	\item\label{A1}
		\begin{enumerate}
			\item[\textnormal{(a)}]
				$\Omega\subseteq\mathbb{R\!}^N$ is a bounded (connected) locally uniform domain ($N\geq2$) whose boundary $\Gamma:=\partial\Omega$ is a $d$-set  with respect to a  measure $\mu$ supported on $\Gamma$, for $N-1\leq d<N$;
			\item[\textnormal{(b)}]
				$s,\,\tilde{s},\,\tau,\,\tilde{\tau}\in(0,1)$ with $\min\{s,\tilde{s}\}>(N-d)/2$, and $\max\{\tau,\tilde{\tau}\}\leq 1-(N-d)/2$;
			\item[\textnormal{(c)}]
				$\alpha\in L^{r_1}(\Omega)^+:=L^{r_1}(\Omega)\cap\{w\geq0\,\,\textrm{a.e.}\}$ for $r_1>N/2$,
and $\beta\in L^{r_2}(\Gamma)^+:=L^{r_2}(\Gamma)\cap\{w\geq0\,\,\mu\textrm{-a.e.}\}$ for $r_2>\frac{d}{d-N+2}$, with \,$\max\left\{\textrm{ess}\displaystyle\inf_{x\in\Omega}[\alpha(x)],\,\textrm{ess}\displaystyle\inf_{x\in\Gamma}[\beta(x)]\right\}\geq\eta_0$ for some constant $\eta_0>0$.
		\end{enumerate}
\end{enumerate}
Then, we first consider the realization of the following elliptic boundary value problem
\begin{equation}\label{P01}
\left\{
\begin{aligned}
-\Delta u + (-\Delta)^s_{_{\Omega}} u + \alpha u
&=
f_0-\sum_{i=1}^N \partial_{x_i} f_i+(-\Delta)^{\tilde{s}}_{_{\Omega}}\tilde{f}
&& \text{in }\Omega,\\[0.4em]
\frac{\partial u}{\partial \nu} + B_{N,s}\mathcal{N}^{2-2s}u+(-\Delta)^{\tau}_{_{\Gamma}}u+\beta u
&=
g+\sum_{i=1}^N f_i\nu_i+B_{N,{\tilde{s}}}\mathcal{N}^{2-2\tilde{s}}\tilde{f}+(-\Delta)^{\tilde{\tau}}_{_{\Gamma}}\tilde{g}
&& \text{on }\Gamma,
\end{aligned}
\right.
\end{equation}
where
\begin{align*}    (-\Delta)_{_\Omega}^{s}u:=C_{N,s}\,\textrm{P.V.}\int_{\Omega}\frac{u(x)-u(y)}{|x-y|^{N+2s}} \, \mathrm{d}y\end{align*}
denotes the regional fractional Laplacian in $\Omega$, and
\begin{align*}    (-\Delta)_{_\Gamma}^{\tau}u:=C_{d,\tau} \,\textrm{P.V.} \int_{\Gamma}\frac{u(x)-u(y)}{|x-y|^{d+2\tau}} \, \mathrm{d}\mu_{y}\end{align*}
denotes a fractional Laplace--Beltrami operator acting on $\Gamma$, $\frac{\partial u}{\partial\nu}$ stands for the normal derivative of $u$ in the generalized sense (for non-smooth domains; see \cite[Definition 4.1]{VELEZ2013-1}), and $B_{N,s}\mathcal{N}^{2-2s}$ denotes the formal fractional normal
flux on $\Gamma$ (when it is defined). The constants $C_{N,s}$, \,$C_{d,\tau}$, and $B_{N,s}$ are given by: 
\begin{equation*}C_{N,s}:=\frac{s2^{2s}G\left(\frac{N+2s}{2}\right)}{\pi^{N/2}G(1-s)},\indent\indent\indent
C_{d,\tau}:=\frac{\tau2^{2\tau}G\left(\frac{d+2\tau}{2}\right)}{\pi^{d/2}G(1-\tau)},\end{equation*}
and 
\begin{equation*}B_{N,s}:=\frac{\pi^{\frac{N-1}{2}}G\left(s+\frac{1}{2}\right)C_{N,s}}{2s(2s-1)G\left(s+\frac{N}{2}\right)}\displaystyle\int^{\infty}_0\frac{|t-1|^{1-2s}-\max\{1,t\}^{1-2s}}{t^{2(1-s)}}\, \mathrm{d}t,\indent\indent 1/2<s<1,\end{equation*}
where $G(\cdot)$ denotes the classical gamma function (see \cite{WAR15-2}).

The last constant is used only in the range $1/2<s<1$ in which
that formula is defined. Assumption \eqref{A1}(b) does not imply
$s>1/2$ (nor $\tilde s>1/2$). In particular, when $d>N-1$,
values of $s$ in $((N-d)/2,1/2]$ are admissible. In this range,
and on general irregular boundaries even for $s>1/2$, the boundary
expressions in \eqref{P01} are understood through the variational
formulation below, not as an assertion of existence of a pointwise
fractional normal derivative. The same convention applies to the
order $\tilde s$ in the data and throughout the stationary and
time-dependent models. No value of $B_{N,s}$ at $s\leq1/2$ is required
in the variational formulation. 

\begin{definition}\label{WSEP}
By a {\bf weak solution of problem \eqref{P01}} we refer to a function $u\in H^1(\Omega)$ such that
\begin{equation}\label{D01}
\mathcal{E}_{\mu}(u,v)=\displaystyle\int_{\Omega}f_0v\,\mathrm{d}x+\displaystyle\sum^N_{i=1}\displaystyle\int_{\Omega}f_i\partial_{x_i}v\,\mathrm{d}x+{\mathcal{E}}^{(\tilde{s})}_{_{\Omega}}(\tilde{f},v)+\displaystyle\int_{\Gamma}gv\,\mathrm{d}\mu+{\mathcal{E}}^{(\tilde{\tau})}_{_{\Gamma}}(\tilde{g},v),
\end{equation}
for all $v\in H^1(\Omega)$, where
\begin{equation}\label{D02}
\mathcal{E}_{\mu}(u,v)=\displaystyle\int_{\Omega}\nabla u\cdot\nabla v\,\mathrm{d}x+\displaystyle\int_{\Omega}\alpha uv\,\mathrm{d}x+\mathcal{E}^{(s)}_{_{\Omega}}(u,v)+\displaystyle\int_{\Gamma}\beta uv\,\mathrm{d}\mu+\mathcal{E}^{(\tau)}_{_{\Gamma}}(u,v),
\end{equation}
and
\begin{align}\label{D03}
\mathcal{E}^{(s)}_{_{\Omega}}(u,v)&:=\frac{C_{N,s}}{2}\displaystyle\int_{\Omega}\displaystyle\int_{\Omega} \frac{(u(x)-u(y))(v(x)-v(y))}{|x-y|^{N+2s}}  \, \mathrm{d}x \, \mathrm{d}y\\
\mathcal{E}^{(\tau)}_{_{\Gamma}}(u,v)&:=\frac{C_{d,\tau}}{2}\displaystyle\int_{\Gamma}\displaystyle\int_{\Gamma} \frac{(u(x)-u(y))(v(x)-v(y))}{|x-y|^{d+ 2\tau}}  \, \mathrm{d}\mu_x \, \mathrm{d}\mu_y.
\end{align}
\end{definition}

\begin{remark}
The factors $1/2$ in the definitions of
$\mathcal{E}_{_\Omega}^{(s)}(\cdot,\cdot)$ and
$\mathcal{E}_{_\Gamma}^{(\tau)}(\cdot,\cdot)$ are the symmetrization
factors associated with the pointwise normalizations. For $D=\Omega$ or
$D=\Gamma$, we write $m=N$ or $m=d$, respectively, and $\bar{\mathfrak{m}}=\mathrm dx$
or $\bar{\mathfrak{m}}=\mu$. For $\sigma=s$ or $\sigma=\tau$, we define the truncated
operator
\[
L_{D,\epsilon}^{\sigma}u(x)
=C_{m,\sigma}\int_{D\cap\{|x-y|>\epsilon\}}
\frac{u(x)-u(y)}{|x-y|^{m+2\sigma}}\,\mathrm d\bar{\mathfrak{m}}_y.
\]
For $u,v\in W^{\sigma,2}(D)$, Fubini's theorem and interchange of
$x,y$ give
\[
\int_D L_{D,\epsilon}^{\sigma}u\,v\,\mathrm d\bar{\mathfrak{m}}
=\frac{C_{m,\sigma}}2\iint_{D^2\cap\{|x-y|>\epsilon\}}
\frac{(u(x)-u(y))(v(x)-v(y))}{|x-y|^{m+2\sigma}}
\,\mathrm d\bar{\mathfrak{m}}_x\,\mathrm d\bar{\mathfrak{m}}_y.
\]
The integrand on the right is absolutely integrable over $D^2$ by
Cauchy--Schwarz in the fractional energy seminorms. Dominated convergence therefore gives the corresponding fractional form $\mathcal{E}_{_\Omega}^{(s)}(\cdot,\cdot)$ or
$\mathcal{E}_{_\Gamma}^{(\tau)}(\cdot,\cdot)$ as $\epsilon\downarrow 0$,
according as $D=\Omega$ or $D=\Gamma$, respectively. If the principal value exists and the
truncated integrals converge in a topology allowing pairing with
$v$ (for instance in $L^2(D)$), this limit equals the integral of
the pointwise operator against $v$. Without such convergence the
form itself is the definition of the weak fractional action; no
pointwise identity is asserted. Boundary traces of interior functions are understood implicitly whenever such functions occur in integrals over $\Gamma$.
\end{remark}

We impose the following assumptions on the data in \eqref{P01}:

\begin{enumerate}[label=\textnormal{(A2)},ref=\textnormal{A2}]
	\item\label{A2}
		\begin{enumerate}
        \item[\textnormal{(a)}]
                If $N>2$, we set
                \[
                2_N^{\ast}:=\frac{2N}{N-2},
                \qquad
                2_d^{\ast}:=\frac{2d}{N-2},
                \qquad
                (2_N^{\ast})',\,(2_d^{\ast})'\,\,\,\textrm{the corresponding conjugate exponents,}
                \]
                and assume
                \[
                f_0\in L^{(2_N^{\ast})'}(\Omega),
                \qquad
                f_i\in L^2(\Omega)\ \ (i=1,\ldots,N),
                \qquad
                g\in L^{(2_d^{\ast})'}(\Gamma).
                \]
                If $N=2$, assume
                \[
                f_0\in L^{r_0^{\ast}}(\Omega),
                \qquad
                f_i\in L^2(\Omega)\ \ (i=1,\ldots,N),
                \qquad
                g\in L^{s_0^{\ast}}(\Gamma)
                \]
                for some $r_0^{\ast},s_0^{\ast}\in(1,\infty)$.
			\item[\textnormal{(b)}]
				$\tilde{f}\in H^{\tilde{s}}(\Omega)$ and $\tilde{g}\in H^{\tilde{\tau}}(\Gamma)$.
			\item[\textnormal{(c)}]
                $f_0\in L^{p_0}(\Omega)$ with $p_0>N/2$,
                $f_i\in L^{p_i}(\Omega)$ with $p_i>N$ for $i=1,\ldots,N$,
                and $g\in L^q(\Gamma)$ with $q>\frac{d}{d-N+2}$;
			\item[\textnormal{(d)}]
				$\tilde{f}\in W^{\tilde{s}+\epsilon_{\tilde{s}},\tilde{p}}(\Omega)$ for $\tilde{p}>N$ and $\tilde{g}\in W^{\tilde{\tau}+\epsilon_{\tilde{\tau}},\tilde{q}}(\Gamma)$ for $\tilde{q}>\frac{2d}{d-N+2}$, where $\epsilon_{\tilde{s}},\,\epsilon_{\tilde{\tau}}\in(0,1)$ are positive constants satisfying $\tilde{s}+\epsilon_{\tilde{s}}<1$ and $\tilde{\tau}+\epsilon_{\tilde{\tau}}<1$.
		\end{enumerate}
\end{enumerate}

Then, we state our first main result.

\begin{theorem}\label{Holder-continuity}
Under the conditions \eqref{A1} and \eqref{A2}(a,b), the following hold.
\begin{enumerate}
\item[(a)] Problem \eqref{P01} is uniquely solvable.
\item[(b)] If in addition \eqref{A2}(c,d) hold and if $u\in H^1(\Omega)$ is the corresponding weak solution of problem \eqref{P01}, then there exists a constant $\delta\in(0,1)$ (independent of $u$) such that $u\in C^{0,\delta}(\overline{\Omega})$, that is, $u$ is H\"older continuous over $\overline{\Omega}$, and there exists a constant $C>0$ (independent of $u$) such that
\begin{equation}\label{Holder-norm}
\|u\|_{_{C^{0,\delta}(\overline{\Omega})}}\,\leq\,C\left(\displaystyle\sum^N_{i=0}\|f_i\|_{_{p_i,\Omega}}+\left[\mathfrak{N}^{\tilde{s}+\epsilon_{\tilde{s}},\tilde{p}}_{_{\Omega}}(\tilde{f})\right]^{1/\tilde p}+\|g\|_{_{q,\Gamma}}+\left[\mathfrak{N}^{\tilde{\tau}+\epsilon_{\tilde{\tau}},\tilde{q}}_{_{\Gamma}}(\tilde{g})\right]^{1/\tilde q}\right).
\end{equation}
\item[(c)] Under the assumptions of part (b), if the inequality 
$$\displaystyle\int_{\Omega}f_0v\,\mathrm{d}x+\displaystyle\sum^N_{i=1}\displaystyle\int_{\Omega}f_i\partial_{x_i}v\,\mathrm{d}x+\mathcal{E}^{(\tilde{s})}_{_{\Omega}}(\tilde{f},v)+\displaystyle\int_{\Gamma}gv\,\mathrm{d}\mu+\mathcal{E}^{(\tilde{\tau})}_{_{\Gamma}}(\tilde{g},v)\,\geq\,0$$ holds for any $v\in H^1(\Omega)^+:=H^1(\Omega)\cap\{v\geq0\,\,\textrm{a.e.}\}$, then the weak solution $u\in H^1(\Omega)$ of problem \eqref{P01} satisfies $u(x)\geq0$ for every $x\in\overline{\Omega}$.
\end{enumerate}
\end{theorem}

The above theorem establishes the unique solvability of problem \eqref{P01} (Theorem \ref{Holder-continuity}(a)), global regularity theory for weak solutions of problem \eqref{P01} under the stated assumptions (Theorem \ref{Holder-continuity}(b)), and maximum principles for solutions to problem \eqref{P01} (Theorem \ref{Holder-continuity}(c)).

Our next task concerns the realization of the corresponding inhomogeneous parabolic problem of local-to-nonlocal nature, formally given by
\begin{equation}\label{P02}
\left\{
\begin{aligned}
		u_{t}-\Delta u+(-\Delta)^s_{_{\Omega}}u+\alpha u& = f(x,t)+(-\Delta)^{\tilde{s}}_{_{\Omega}}\tilde{f}(x,t)\quad && \text{in }\,\,\Omega\times(0,T),\\
		\frac{\partial u}{\partial\nu}+B_{N,s}\mathcal{N}^{2-2s}u+(-\Delta)^{\tau}_{_{\Gamma}}u+\beta u& = B_{N,\tilde{s}}\mathcal{N}^{2-2\tilde{s}}\tilde{f}(x,t)+g(x,t)+(-\Delta)^{\tilde{\tau}}_{_{\Gamma}}\tilde{g}(x,t)   &&\text{on }\,\,\Gamma\times(0,T),\\
        u(x,0)& = u_0  &&\text{in}\,\,\Omega,
	\end{aligned}
\right.
\end{equation}
for a given initial function $u_0\in L^2(\Omega)$. We first use the semigroup theory to study the homogeneous version of problem \eqref{P02}, namely, the solvability of problem \eqref{P02} for $f=\tilde{f}=g=\tilde{g}=0$. The state space of the homogeneous diffusion is $L^2(\Omega)$,
with Lebesgue measure. The boundary contributions belong to the form
and impose a variational boundary condition; they do not introduce a
separate boundary mass or a boundary time derivative. Thus this
realization is not a dynamic boundary problem on
$L^2(\Omega)\times L^2(\Gamma)$.
Given $A_{\mu}$ the unique operator associated with the bilinear form related to the variational formulation of the elliptic problem (as in Definition \ref{WSEP}), denote by $\{e^{-tA_{\mu}}\}_{t\geq 0}$ the corresponding $C_0$-semigroup of operators generated by $-A_{\mu}$ in $L^2(\Omega)$. Our second main result, which serves as a bridge between the elliptic problem and the desired inhomogeneous diffusion equation, reads as follows.

\begin{theorem}\label{feller-semi}
Under all the assumptions in \eqref{A1}, the part of the
operator $-A_\mu$ in $C(\overline{\Omega})$ generates
a positive analytic contraction $C_0$-semigroup
$\{e^{-tA_\mu^c}\}_{t\geq0}$ of angle $\pi/2$ over
$C(\overline{\Omega})$, which is compact for each
positive time. In particular, for each $u_0\in C(\overline{\Omega})$ and $t\geq0$, the function $u(t):=e^{-tA^c_{\mu}}u_0\in C(\overline{\Omega})$ is the unique mild solution of the abstract Cauchy problem
$$\left\{
     \begin{array}{ll}
       u_t+A^c_{\mu}u=0, \indent\text{for}\,\,t\in(0,\infty);\\
       u(0)=u_0,\indent\textrm{in}\,\,\Omega,
     \end{array}
   \right.$$
   which is a strong solution whenever $t>0$.
\end{theorem}

There are several key ingredients used in order to reach the conclusion of Theorem \ref{feller-semi}. First, standard Gaussian kernel estimates are not available for this mixed operator which complicates the $L^1$-analyticity of the heat $C_0$-semigroup associated with the homogeneous version of \eqref{P02}, so a new approach is needed. The elliptic regularity result then implies that $\{e^{-tA_{\mu}}\}_{t\geq0}$ enjoys the {\it Feller property} in the sense that it maps $L^{\infty}(\Omega)$ into $C(\overline{\Omega})$ for each $t>0$ (in fact, we obtain a stronger conclusion). Secondly, we show that the part of the operator $A_{\mu}$ in $C(\overline{\Omega})$ is densely defined. This is a standard step employed in order to obtain a $C_0$-semigroup over $C(\overline{\Omega})$, as in \cite{FUK-TOM96,NITTKA,WAR06}. However, one frequently needs to deal with an approximation of the conormal components of a smooth function which, in the case of irregular boundaries, may not exist in the classical way, and may belong to a larger space. An alternative way to bypass these restrictions was introduced in \cite{Silva-Perez-Velez-Santiago-2024}. In the present paper, we also deal with nonlocal-type operators, so an alternative method needs to be developed to address local and nonlocal maps. To do so, we will extend the procedure established in \cite{Silva-Perez-Velez-Santiago-2024} in order to cope with nonlocal fractional-type operators.

Finally, via the operator approach as proposed by Lions (e.g. \cite{DautrayLions92}), we turn to the full inhomogeneous boundary value problem (\ref{P02}). 

\begin{definition} \label{defweaksol}
Let $T>0$ be a fixed real number. We say that a function $u \in C([0,T];L^{2}(\Omega)) \cap L^{2}(0,T;H^{1}(\Omega))$ is a \textbf{weak solution of the parabolic equation}  (\ref{P02}) on $[0,T]$ for some $T > 0$ if $u_{0}=u(0)$ and
     \begin{eqnarray}
          &-&\int_{0}^{T}\int_{\Omega}u(\xi) \, \psi _{t}(\xi) \, \mathrm{d}x \, \mathrm{d}\xi + \int_{0}^{T}\mathcal{E}_{\mu}(u(\xi),\psi(\xi)) \, \mathrm{d}\xi \nonumber\\ &=&  \int_{\Omega} u_{0} \, \psi(0) \, \mathrm{d}x + \int_{0}^{T}\int_{\Omega}f(x,\xi) \, \psi(\xi) \, \mathrm{d}x \, \mathrm{d}\xi + \int_{0}^{T} \int_{\Gamma} g(x, \xi) \, \psi(\xi) \, \mathrm{d}\mu \, \mathrm{d}\xi \nonumber \\ &+&\displaystyle\int^T_0\left(\mathcal{E}^{(\tilde{s})}_{_{\Omega}}(\tilde{f}(\xi),\psi(\xi))+\mathcal{E}^{(\tilde{\tau})}_{_{\Gamma}}(\tilde{g}(\xi),\psi(\xi))\right)\,\mathrm{d}\xi,
          \label{formweaksol}
        \end{eqnarray}
for all $\psi \in H^{1}(0,T;H^1( \Omega ))$ that satisfy $\psi(T)=0$.
We say that a function $u:[0,\infty) \longrightarrow L^{2}(\Omega)$ is a \textbf{weak solution of problem (\ref{P02}) on} $[0,\infty)$, if for every $T > 0$ its restriction to $[0,T]$ is a weak solution on $[0,T]$.
\end{definition}

We now adopt the following assumptions.

\begin{enumerate}[label=\textnormal{(A3)},ref=\textnormal{A3}]
	\item\label{A3}
		\begin{enumerate}
			\item[\textnormal{(a)}]
				$f\in L^{2}(0,T;L^2(\Omega))$ and $g\in L^{2}(0,T;L^{2}(\Gamma))$;
            \item[\textnormal{(b)}] $\tilde{f}\in L^2
(0,T;H^{\tilde{s}}(\Omega))$ and $\tilde{g}\in L^2(0,T;H^{\tilde{\tau}}(\Gamma))$;
			\item[\textnormal{(c)}]
				$f\in L^{\kappa_p}(0,T;L^p(\Omega))$ and $g\in L^{\kappa_q}(0,T;L^{q}(\Gamma))$, for
$$\displaystyle\frac{1}{\kappa_p}+\displaystyle\frac{N}{2p}<1\,\,\,\,\,\,\,\,\,\,\,\,\,\,\,\,\textrm{and}
\,\,\,\,\,\,\,\,\,\,\,\,\,\,\,\,\displaystyle\frac{1}{\kappa_q}+\displaystyle\frac{d}{2 q(d-N+2)}<\displaystyle\frac{1}{2};$$
			\item[\textnormal{(d)}]
				$\tilde{f}\in L^{\kappa_{\tilde{p}}}
(0,T;W^{\tilde{s}+\epsilon_{\tilde{s}},\tilde{p}}(\Omega))$ and $\tilde{g}\in L^{\kappa_{\tilde{q}}}
(0,T;W^{\tilde{\tau}+\epsilon_{\tilde{\tau}},\tilde{q}}(\Gamma))$, for
$$\displaystyle\frac{1}{\kappa_{\tilde{p}}}+\displaystyle\frac{N}{2\tilde{p}}<\frac{1}{2},\,\,\,\,\,\,\,\,\,\,\,\,\,\,\,\,\textrm{and}\,\,\,\,\,\,\,\,
\,\,\,\,\,\,\,\,\displaystyle\frac{2}{\kappa_{\tilde{q}}}+\displaystyle\frac{d}{\tilde{q}}<\displaystyle\frac{d-N+2}{2},$$ where $\epsilon_{\tilde{s}},\,\epsilon_{\tilde{\tau}}\in(0,1)$ can be chosen as in Assumption \eqref{A2}(d).
		\end{enumerate}
\end{enumerate}
Throughout Assumption \eqref{A3}(c,d), we assume that
$p,\,q,\,\tilde{p},\,\tilde{q},\,
\kappa_{p},\,\kappa_{q},\,\kappa_{\tilde{p}},\,
\kappa_{\tilde{q}}\in(1,\infty)$.

We now state our main regularity result concerning the realization of the inhomogeneous problem \eqref{P02}.

\begin{theorem}\label{Main-T2}
Given $T>0$ arbitrarily fixed, let $u_0\in L^2(\Omega)$, and assume that \eqref{A1} and \eqref{A3}(a,b) are valid. The following hold.
\begin{enumerate}
\item[(a)] The mixed diffusion equation (\ref{P02}) admits a unique weak solution $u\in C([0,T];L^2(\Omega))\cap L^2((0,T);H^1(\Omega))$. Moreover, the notions of mild solution and weak solution coincide for problem \eqref{P02}.
\item[(b)] If, in addition, \eqref{A3}(c,d) hold and $u_0\in C(\overline{\Omega})$,
then $u\in C([0,T];C(\overline{\Omega}))$ with
\begin{equation}\label{Main-Eq2}
\begin{aligned}
\|u\|_{C([0,T];C(\overline{\Omega}))}
\leq C^{\ast}\Bigg(\|u_0\|_{C(\overline{\Omega})}
&+\|f\|_{L^{\kappa_p}(0,T;L^{p}(\Omega))}
+\|g\|_{L^{\kappa_q}(0,T;L^{q}(\Gamma))}\\
&+\left\{\int_{0}^{T}\left[\mathfrak{N}_{\Omega}^{\tilde{s}+\epsilon_{\tilde{s}},\tilde{p}}(\tilde{f}(t))\right]^{\frac{\kappa_{\tilde{p}}}{\tilde{p}}}\,\mathrm{d}t\right\}^{1/\kappa_{\tilde{p}}}+\left\{\int_{0}^{T}\left[\mathfrak{N}_{\Gamma}^{\tilde{\tau}+\epsilon_{\tilde{\tau}},\tilde{q}}(\tilde{g}(t))\right]^{\frac{\kappa_{\tilde{q}}}{\tilde{q}}}\,\mathrm{d}t\right\}^{1/\kappa_{\tilde{q}}}\Bigg),
\end{aligned}
\end{equation}
for some constant $C^{\ast}>0$ (independent of $u$).
\item[(c)] Suppose in addition to the conditions in part (b) that the
spatial and temporal exponents in \eqref{A3}(c,d) belong to $[2,\infty)$,
as in Theorem \ref{longtime-Linfty}. If $f\in L_m^{2}(L^2(\Omega))\cap L_m^{\kappa_p}(L^p(\Omega))$,\, $g\in L_m^{2}(L^2(\Gamma))\cap L_m^{\kappa_q}(L^q(\Gamma))$,\, $\tilde f\in L_m^{2}(H^{\tilde{s}}(\Omega))\cap L_m^{\kappa_{\tilde p}}(W^{\tilde{s}+\epsilon_{\tilde{s}},\tilde p}(\Omega))$, and $\tilde g\in L_m^{2}(H^{\tilde{\tau}}(\Gamma))\cap L_m^{\kappa_{\tilde q}}(W^{\tilde{\tau}+\epsilon_{\tilde{\tau}},\tilde q}(\Gamma))$ (for $L_m^{r}(X)$ denoting the space of uniform mean integrable functions defined in Definition \ref{uniform-mean-spaces}), then the weak solution $u$ is globally bounded in time, with $$\sup_{t\geq0}\|u(t)\|_{_{C(\overline{\Omega})}}<\infty.$$
Furthermore, assuming decay in the moving-mean sense in both the energy
and the stronger spatial norms, for each of the four data, namely, if
$f\in L_{m,0}^{2}(L^2(\Omega))\cap L_{m,0}^{\kappa_p}(L^p(\Omega))$,\, $g\in L_{m,0}^{2}(L^2(\Gamma))\cap L_{m,0}^{\kappa_q}(L^q(\Gamma))$,\, $\tilde f\in L_{m,0}^{2}(H^{\tilde{s}}(\Omega))\cap L_{m,0}^{\kappa_{\tilde p}}(W^{\tilde{s}+\epsilon_{\tilde{s}},\tilde p}(\Omega))$, and $\tilde g\in L_{m,0}^{2}(H^{\tilde{\tau}}(\Gamma))\cap L_{m,0}^{\kappa_{\tilde q}}(W^{\tilde{\tau}+\epsilon_{\tilde{\tau}},\tilde q}(\Gamma))$, then $u\in C_0([0,\infty);C(\overline{\Omega}))$, that is, $u$ is globally uniformly continuous in space and time, vanishing at infinity in time.
\end{enumerate}
\end{theorem}

Theorem \ref{Main-T2} establishes the unique solvability of the inhomogeneous diffusion problem \eqref{P02} (Theorem \ref{Main-T2}(a)), global regularity theory for weak solutions to the heat equation \eqref{P02} under the stated integrability and fractional regularity assumptions (Theorem \ref{Main-T2}(b)), and uniform convergence results in time (Theorem \ref{Main-T2}(c)).

\subsection{Main contributions and strategies of the proofs}\label{subsec1.3}

The main contribution of this work is the development of a unified
regularity theory for inhomogeneous elliptic and parabolic problems
involving simultaneous interior and boundary fractional interactions
on irregular domains. Beyond the generality of the model itself,
the analysis requires several methodological developments that are
not direct consequences of the existing local, purely fractional,
or mixed local--nonlocal theories. We highlight the following
contributions.

\begin{enumerate}

\item \textbf{Global regularity on non-smooth domains
with potentially fractal boundaries.}
The geometric setting considered in this work consists of
bounded locally uniform domains $\Omega$ whose boundaries
$\Gamma:=\partial\Omega$ are $d$-sets, with
$N-1\leq d<N$. This framework encompasses a class of
non-Lipschitz domains, including domains with fractal
boundaries. Although regularity results for local operators
on irregular domains have been established in
\cite{D-D-E-M-M24,LAN-AVS-23-1,MAYB-PAC26,
Silva-Perez-Velez-Santiago-2024,VELEZ2013-1,Wang-Yang-Yang-2025},
the simultaneous presence of interior and boundary fractional
interactions introduces additional difficulties that require
new analytical techniques.

In particular, the geometric framework allows us to consider
fractional orders $s,\tilde{s}\leq 1/2$ whenever
$d>N-1$, subject to assumption \eqref{A1}(b).
The variational approach developed here enables us to obtain
global elliptic and parabolic regularity without requiring
classical boundary smoothness or the existence of pointwise
normal derivatives.

\item \textbf{Global boundary regularity and coupled
interior--boundary oscillation estimates.}
The main difficulty in establishing the
\hyperlink{theorem.1}{global boundary regularity result}
arises from the simultaneous presence of two regional fractional
kernels acting on sets of different dimensions.
Motivated by the techniques developed in
\cite{ALCON-APAZA26,DIC-KUU-PAL16,GAR-KIN22},
we establish localized estimates that account for both the
interior and boundary fractional tails.
In particular, the condition
\[
    d-2\tau\,\geq\,N-2
\]
ensures that the boundary fractional interaction has no higher scaling order than the local Dirichlet energy. A coupled interior--boundary De Giorgi iteration, combined with
logarithmic estimates and a suitable localization procedure,
then yields an
\hyperlink{lemma.5}{oscillation estimate}
and, consequently, global H\"older continuity for weak solutions
with fractional inhomogeneous data. This extends the scope of
the regularity theories developed in
\cite{AUD-F-N-ROS-OTON23,Biagi-Diperro-Valdinoci-Vecchi-2022,
FALL22,NITTKA}
to the simultaneous interior and boundary interactions
considered here.

An additional motivation for the approach developed here arises from
the regularity theory established in
\cite{VELEZ2013-2,VELEZ2013-1,VELEZ10.1} for linear and quasi-linear elliptic equations
with nonlocal boundary conditions. Certain estimates involving
the nonlocal boundary terms in the proofs of these works require
correction. More precisely, the estimates of the nonlocal boundary terms in \cite[proof of Proposition 3.5]{VELEZ2013-2}, \cite[proof of Proposition 5.5]{VELEZ2013-1}, and \cite[proof of Proposition 3.2]{VELEZ10.1} have critical errors, leaving the Caccioppoli-type inequalities unresolved in their general nonlocal version (for the local version with either Neumann or Robin boundary conditions, Caccioppoli-type inequalities in \cite{VELEZ2013-2,VELEZ2013-1} can be deduced in the correct way). The localization procedure and the coupled oscillation argument introduced in the present work provide an alternative
rigorous approach to the corresponding regularity estimates in
the linear case $p=2$, within the framework considered here.
Moreover, our method accommodates the simultaneous presence
of fractional interior and boundary diffusion, as well as
fractional inhomogeneous data.

\item \textbf{An abstract semigroup comparison principle
and $L^1$-analyticity up to the critical trace order.}
A central methodological contribution of this work is the
\hyperlink{theorem.5}{abstract semigroup comparison principle}.
More precisely, we show that a quantitative comparison of
two positive contraction semigroups on $L^2(\Omega)$,
together with suitable smoothing properties and polynomial
decay estimates for their kernel tails, yields a quantitative
comparison of the corresponding semigroups on $L^1(\Omega)$.
This result provides a mechanism for transferring analyticity
between semigroups in situations where classical Gaussian
kernel estimates are unavailable.

By comparing the semigroup associated with $A_{\mu}$
with that generated by its local counterpart $A_{_L}$,
and using the perturbation theory developed in
\cite{KROL-2009}, we establish analyticity of angle $\pi/2$
on $L^1(\Omega)$ in the strictly subcritical case
$\tau<(d-N+2)/2$.

At the critical value $\tau=(d-N+2)/2$, the boundary
fractional energy has the same scaling order as the local
Dirichlet energy, and the preceding comparison argument
no longer yields the required smallness estimate.
To overcome this obstruction, we develop a localized
sectorial resolvent approach, motivated by
\cite{ABE-GIGA-HIEBER15}, which combines parameter-dependent
trace estimates with a coupled interior--boundary iteration.
In particular, the separation of the resolvent and
localization scales allows us to control the critical
boundary interactions. Consequently,
\hyperlink{theorem.6}{analyticity of angle $\pi/2$ on
$L^1(\Omega)$} is established throughout the admissible
range of $\tau$ in \eqref{A1}(b).

Together with an extension of the density argument
developed in \cite{Silva-Perez-Velez-Santiago-2024}
to fractional interior and boundary operators, these
results lead to the
\hyperlink{theorem.2}{analytic and compact Feller realization}.

Another important motivation for these approaches arises
from the Gaussian estimates employed in
\cite{LAN-AVS-23-1,VELEZ10.1,AVS-WAR}, which are not generally valid
in the presence of nonlocal boundary interactions.
The methods developed here provide alternative rigorous
mechanisms for establishing analyticity without relying
on Gaussian estimates for the full mixed operator.

\item \textbf{Solvability and continuous realization of inhomogeneous
parabolic problems with fractional data.}
Although general local-to-nonlocal parabolic problems over
irregular domains were investigated in \cite{LAN-AVS-23-1},
the a priori estimates for fractional inhomogeneous data
obtained therein are conditional upon the existence of weak
solutions (see \cite[Theorem~17(b)]{LAN-AVS-23-1}).
Indeed, as discussed in \cite[Remark~9]{LAN-AVS-23-1},
the product-operator approach, which builds upon the method
introduced by Nittka \cite{NITTKA2014}, faces substantial
difficulties when extended to fractional inhomogeneous data.

To overcome this obstruction, we develop an alternative
variational approach within the Lions--Magenes framework
\cite{DautrayLions92,Lions-Magenes-1972}, treating all the
inhomogeneous terms within a common dual space
$H^{-1}(\Omega)$. This allows us to establish existence and
uniqueness of weak solutions, as well as the equivalence
between weak and mild solutions. Furthermore, by combining
new time-dependent a priori estimates with a regularization
in time and an elliptic lifting procedure, we obtain the
continuous realization of the inhomogeneous diffusion problem
on $C(\overline{\Omega})$.

\item \textbf{Uniform-in-time regularity and asymptotic
behavior.}
The time-dependent estimates also allow us to investigate
the long-time behavior of weak solutions under uniformly
mean integrable assumptions on the local and fractional data.
By combining the dissipative energy estimates with the
regularity theory developed in Section \ref{sec5}, we obtain
uniform-in-time boundedness and upgrade $L^2$-convergence
to uniform convergence on $\overline{\Omega}$.
These results extend the asymptotic framework of
\cite{NITTKA2014} to the mixed local--nonlocal setting
considered here.

\end{enumerate}

The novelty of the present work thus lies not only in the class
of problems and domains under consideration, but also in the
development of analytical techniques that accommodate fractional
interactions acting simultaneously in the interior and on the
boundary. In particular, the coupled oscillation argument and
the abstract semigroup comparison principle may be of independent
interest beyond the specific model studied here.

\subsection{Organization of the paper}\label{subsec1.4}

The paper is organized as follows. Section \ref{sec2} collects the functional-analytic and geometric preliminaries required throughout the paper, including fractional Sobolev spaces, locally uniform domains, $d$-sets, trace results, and the principal embedding and interpolation inequalities used in the subsequent analysis.
In Section \ref{sec3}, we study the stationary local-to-nonlocal problem. We establish solvability and a priori estimates, derive an oscillation estimate, and use it to prove the global boundary regularity
result stated in Theorem \ref{Holder-continuity}. Section \ref{sec4} is devoted to the homogeneous Cauchy problem on $C(\overline{\Omega})$. We first study the analytic semigroup generated by
the operator $-A_{\mu}$ on $L^p(\Omega)$, and develop the corresponding
Feller resolvent theory. These arguments lead to the Feller semigroup result
of Theorem \ref{feller-semi}. In Section \ref{sec5}, we turn our attention to the inhomogeneous parabolic problem.
After proving existence and uniqueness of weak solutions, we derive
time-dependent a priori estimates which provide the quantitative regularity
needed for the asymptotic analysis. We then prove Theorem \ref{Main-T2}(a,b) and establish continuity of weak solutions for positive times. Section \ref{sec6} is concerned with the long-time behavior of solutions.
We establish the dissipative energy identity, introduce the spaces of
uniformly mean integrable data, derive exponentially weighted $L^2$-estimates,
and prove uniform-in-time boundedness and convergence toward the stationary
state. We then upgrade the $L^2$-convergence to uniform convergence on
$\overline{\Omega}$ under the stronger regularity assumptions on the data,
and finally discuss the conservative limiting regime. We end this section with the proof of Theorem \ref{Main-T2}(c).

\section{Preliminaries and intermediate results}\label{sec2}

In the following, we give a brief overview of the function spaces needed, and the key embedding results that build the general framework of the problem under consideration, with the required assumptions.

\subsection{Function spaces and basic definitions}\label{subsec2.1}

Let $\Omega\subseteq\mathbb{R}^N$ be a bounded domain, for $N\geq2$. We denote by $|\cdot|$ the $N$-dimensional Lebesgue measure in $\Omega$, and by $\mu(\cdot)$ the corresponding boundary measure restricted to $\Gamma:=\partial\Omega$. Also, for $\rho>0$ and $x_0\in\mathbb{R}^N$, given a set $E\subseteq\overline{\Omega}$, we write $E(x_0;\rho):=E\cap B(x_0;\rho)$, for $B(x_0;\rho)$ denoting the open ball centered at $x_0$ of radius $\rho$. In particular, we use $\Omega(x_0;\rho)$ and $\Gamma(x_0;\rho)$ for the corresponding intersections with $\Omega$ and $\Gamma$, respectively.

Given $p\in[1,\infty]$, we denote by $L^p(\Omega):=L^p(\Omega;\mathrm{d}x)$ and $L^p(\Gamma):=L^p(\Gamma;\mathrm{d}\mu)$ the classical $L^p$-spaces in $\Omega$ and $\Gamma$, respectively (and with respect to the corresponding measures), and their norms will be denoted by $\|\cdot\|_{_{p,\Omega}}$ and $\|\cdot\|_{_{p,\Gamma}}$, respectively. Also, for $\mathfrak{r},\,\mathfrak{s}\in [1,\infty)$ or $\mathfrak{r}=\mathfrak{s}=\infty$, we will sometimes refer to the Banach space $\mathbb{X\!}^{\,\mathfrak{r},\mathfrak{s}}(\Omega;\Gamma):=L^\mathfrak{r}(\Omega)\times L^\mathfrak{s}(\Gamma)$ endowed with norm
$$|\|(f,g)\||_{_{\mathbb{X\!}^{\,\mathfrak{r},\mathfrak{s}}(\Omega;\Gamma)}}:=\|f\|_{_{\mathfrak{r},\Omega}}+\|g\|_{_{\mathfrak{s},\Gamma}}\,,
\,\,\,\,\,\,\textrm{if}\,\,\,\mathfrak{r},\,\mathfrak{s}\in[1,\infty),\,\,\,\,\,\,\textrm{and}\,\,\,\,\,
|\|(f,g)\||_{_{\mathbb{X\!}^{\,\infty,\infty}(\Omega;\Gamma)}}:=
\max\left\{\|f\|_{_{\infty,\Omega}},\,\|g\|_{_{\infty,\Gamma}}\right\}.$$
If $\mathfrak{r}=\mathfrak{s}$, then we will write $\mathbb{X\!}^{\,\mathfrak{r}}(\Omega;\Gamma)=\mathbb{X\!}^{\,\mathfrak{r},\mathfrak{r}}(\Omega;\Gamma)$.

By $W^{1,p}(\Omega)$ we denote the well-known first-order $L^p$-based Sobolev spaces in $\Omega$, endowed with the norm
$$\|u\|_{_{W^{1,p}(\Omega)}}:=\|u\|_{_{p,\Omega}}+\left\|\nabla u\right\|_{_{p,\Omega}},$$
and we write $H^1(\Omega):=W^{1,2}(\Omega)$. Also, for $p,\,q \in [1,\infty)$ and $s,\,\tau \in (0,1)$, we define the fractional Sobolev spaces $W^{s,p}(\Omega)$ and $W^{\tau,q}(\Gamma)$ as follows:
\[
    W^{s,p}(\Omega)=\left\{ u \in L^{p}(\Omega)  \left|\right. \mathfrak{N}_{_\Omega}^{s,p}(u)<\infty \right\} 
\quad\text{and}\quad
   W^{\tau,q}(\Gamma)=\left\{ u \in L^{q}(\Gamma)  \left|\right.\mathfrak{N}_{_\Gamma}^{\tau,q}(u)<\infty \right\},
\]
where
\begin{equation*}    \mathfrak{N}_{_\Omega}^{s,p}(u):=\int_{\Omega}\int_{\Omega}\frac{|u(x)-u(y)|^{p}}{|x-y|^{N+ps}}\, \mathrm{d}x \, \mathrm{d}y
 \hspace{0.7cm}
\text{and}
\hspace{0.7cm}
  \mathfrak{N}_{_\Gamma}^{\tau,q}(u):=\int_{\Gamma}\int_{\Gamma}\frac{|u(x)-u(y)
    |^{q}}{|x-y|^{d+q\tau}}\, \mathrm{d}\mu_{x} \, \mathrm{d}\mu_{y}.\end{equation*}
These fractional Sobolev spaces are Banach spaces with respect to their respective norms
\begin{equation*}    \|u\|_{_{W^{s,p}(\Omega)}}^{p}=\|u\|_{_{p,\Omega}}^{p}+\mathfrak{N}_{_\Omega}^{s,p}(u) \hspace{0.3cm} \text{and} \hspace{0.3cm} \|u\|_{_{W^{\tau,q}(\Gamma)}}^{q}=\|u\|_{_{q,\Gamma}}^{q}+\mathfrak{N}_{_\Gamma}^{\tau,q}(u).\end{equation*}
In particular, when $p=q=2$ then we denote 
\begin{equation*}    H^{s}(\Omega):=W^{s,2}(\Omega) \qquad \text{and}  \qquad H^{\tau}(\Gamma):=W^{\tau,2}(\Gamma).\end{equation*}
Also, $W^{s,p}(\Omega)^{\ast}$  and $W^{\tau,q}(\Gamma)^{\ast}$ denote the  dual spaces of $W^{s,p}(\Omega)$  and $W^{\tau,q}(\Gamma)$. If $p=q=2$, we write $H^{-1}(\Omega):=H^1(\Omega)^{\ast}$ (not the dual of $H^1_0(\Omega)=\overline{C^{\infty}_c(\Omega)}^{^{H^1(\Omega)}}$), $H^{-s}(\Omega):=H^{s}(\Omega)^{\ast}$, and $H^{-\tau}(\Gamma):=H^{\tau}(\Gamma)^{\ast}$. For more properties of fractional Sobolev spaces and Besov-type spaces on $d$-sets, we refer to \cite{JO-WAL,LEONI} and the references therein.

\subsection{Locally uniform domains}\label{subsec2.2}

In the following, we introduce the class of domains under consideration in this paper. The next two definitions are taken from \cite{JON,JO-WAL,ROGERS06}.

\begin{definition}
Let $\Omega \subset \mathbb{R}^{N}$ be open. For $x \in \Omega$, let $d(x):=\inf\limits_{y \in \Omega^{c}}|x-y|$. We say that $\Omega$ is a \textbf{locally uniform domain} (also called an \textbf{$(\epsilon,\delta)$- domain}), if there exists $\epsilon,\,\delta>0$ such that, whenever $x,y \in \Omega$ with $|x-y|<\delta$, there exists a rectifiable arc $\gamma \subset \Omega$ joining $x$ to $y$ such that
\begin{equation*}    l(\gamma) \leq \frac{1}{\epsilon}|x-y| \hspace{0.3cm} \text{and} \hspace{0.3cm} d(z)\geq \frac{\epsilon|x-z||y-z|}{|x-y|} \hspace{0.3cm} \text{for every} \hspace{0.3cm} z \in \gamma.\end{equation*}
\end{definition}

\begin{definition}
    A closed nonempty set $\Gamma \subset \mathbb{R}^{N}$ is a \textbf{$d$-set} (for $0<d\leq N$) if there exists a Borel measure $\mu$ with supp $\mu = \Gamma$ and positive constants $c_{1},\,c_{2},\,R$ such that
\begin{equation*}    c_{1}r^{d}\leq \mu(B(x,r) \cap \Gamma)\leq c_{2}r^{d} \hspace{0.3cm} \textrm{for all}\,\,\, x \in \Gamma\,\,\,\text{and}\,\,\,r\in(0,R].\end{equation*}
The measure $\mu$ is called a $d$-\textbf{Ahlfors measure}.
\end{definition}

We now present a selection of non-smooth regions fulfilling assumption \eqref{A1}(a). Firstly, any bounded Lipschitz domain satisfies the condition (a) in \eqref{A1} for $d=N-1$ and $\mu=\sigma$ the surface measure supported in $\Gamma$. For non-Lipschitz domains, we present the following example.

\begin{example}\label{Ex1}
We divide this example into two cases:
	\begin{enumerate}
		\item[\textnormal{(a)}]
			The best-known example of a locally uniform domain with fractal boundary satisfying condition (a) of assumption \eqref{A1} is the classical Koch snowflake domain in $\mathbb{R}^{2}$ given in Figure \ref{KochSnowflake} below.
            In this case, $\mu(\cdot)=\mathcal{H}^d(\cdot)$ is the $d$-dimensional Hausdorff measure supported on $\Gamma$ for $d:=\log(4)/\log(3)$.
            \begin{figure}[H]
				\centering
					\IfFileExists{Koch_snowflake_domain.pdf}{\includegraphics[scale=1.25]{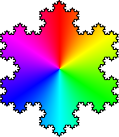}}{\fbox{\parbox{0.75\linewidth}{\centering Figure file \texttt{Koch\_snowflake\_domain.pdf} not included in this working copy.}}}
					\caption{The 2-dimensional Koch snowflake domain.}
					\label{KochSnowflake}
			\end{figure}
			\noindent Recently, Ferrer and V\'{e}lez-Santiago \cite{Ferrer-Velez-Santiago-2023} constructed a class of Koch-type domains $\{\Omega_m\}$ in $\mathbb{R}^{3}$ for a given $m>2$ being an integer not divisible by $3$. Such domains are called Koch-type crystals, see Figure \ref{fig:2}. Here  $\mu(\cdot)=\mathcal{H}^d(\cdot)$ for $d:=\log(m^2+2)/\log(m)$.
			\begin{figure}[H]
				\IfFileExists{koch4crystal.png}{\includegraphics[scale=0.20]{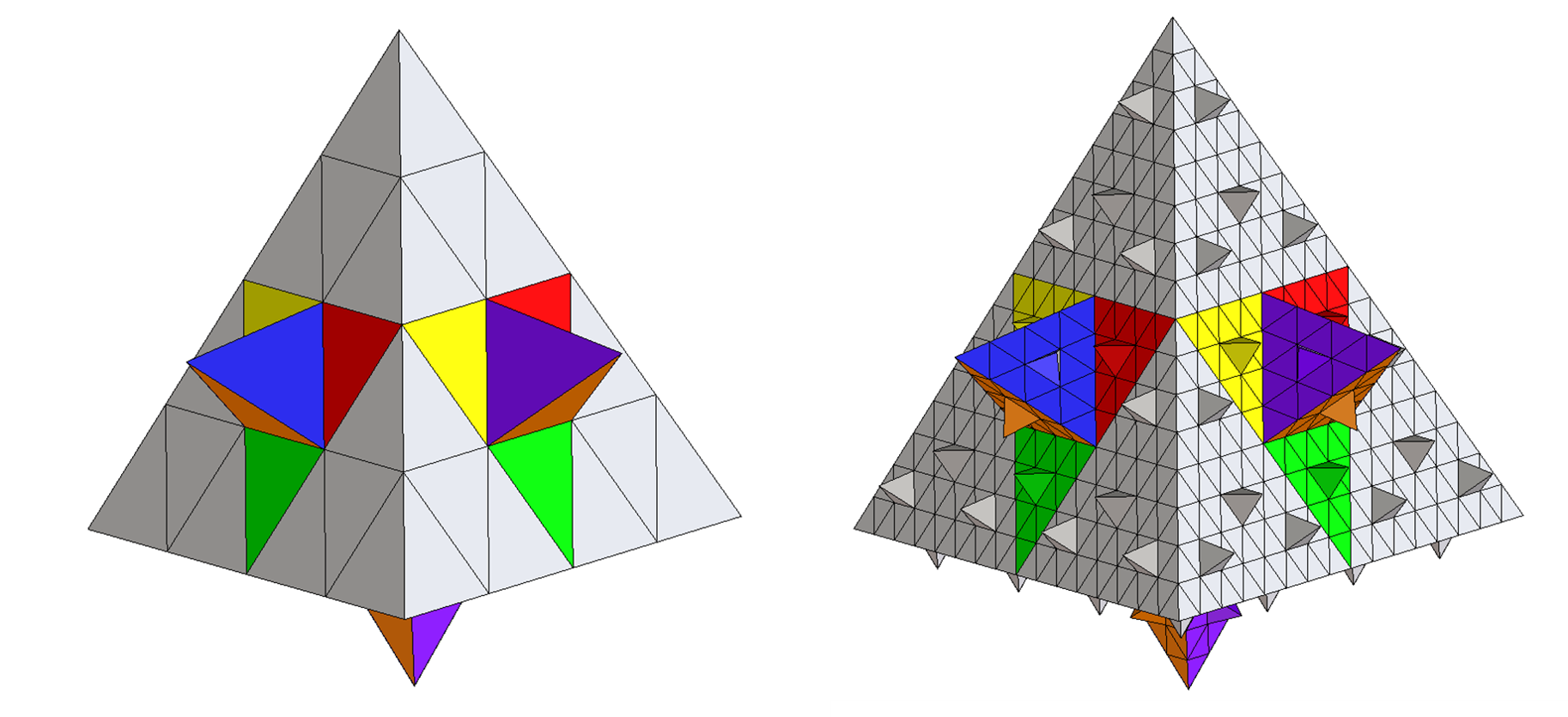}}{\fbox{\parbox{0.75\linewidth}{\centering Figure file \texttt{koch4crystal.png} not included in this working copy.}}}
				\caption{Koch 4-Crystal $\Omega_4$ (pre-Fractal structure: first and second iterations).}\label{fig:2}
			\end{figure}
            \noindent This family of domains also satisfies condition \eqref{A1}(a).
		\item[\textnormal{(b)}] We present particular examples of connected regions that are not locally uniform domains, where one could extend the results of the given paper (for a forthcoming project). We consider ramified domains over $\mathbb{R}^{2}$ introduced by Achdou, Sabot, and Tchou \cite{Achdou-Sabot-Tchou-2006} and Achdou and Tchou \cite{ACH08}, see Figure \ref{T-shaped-trees}.
        \begin{figure}[h!]
    \centering
    \includegraphics[scale=0.21]{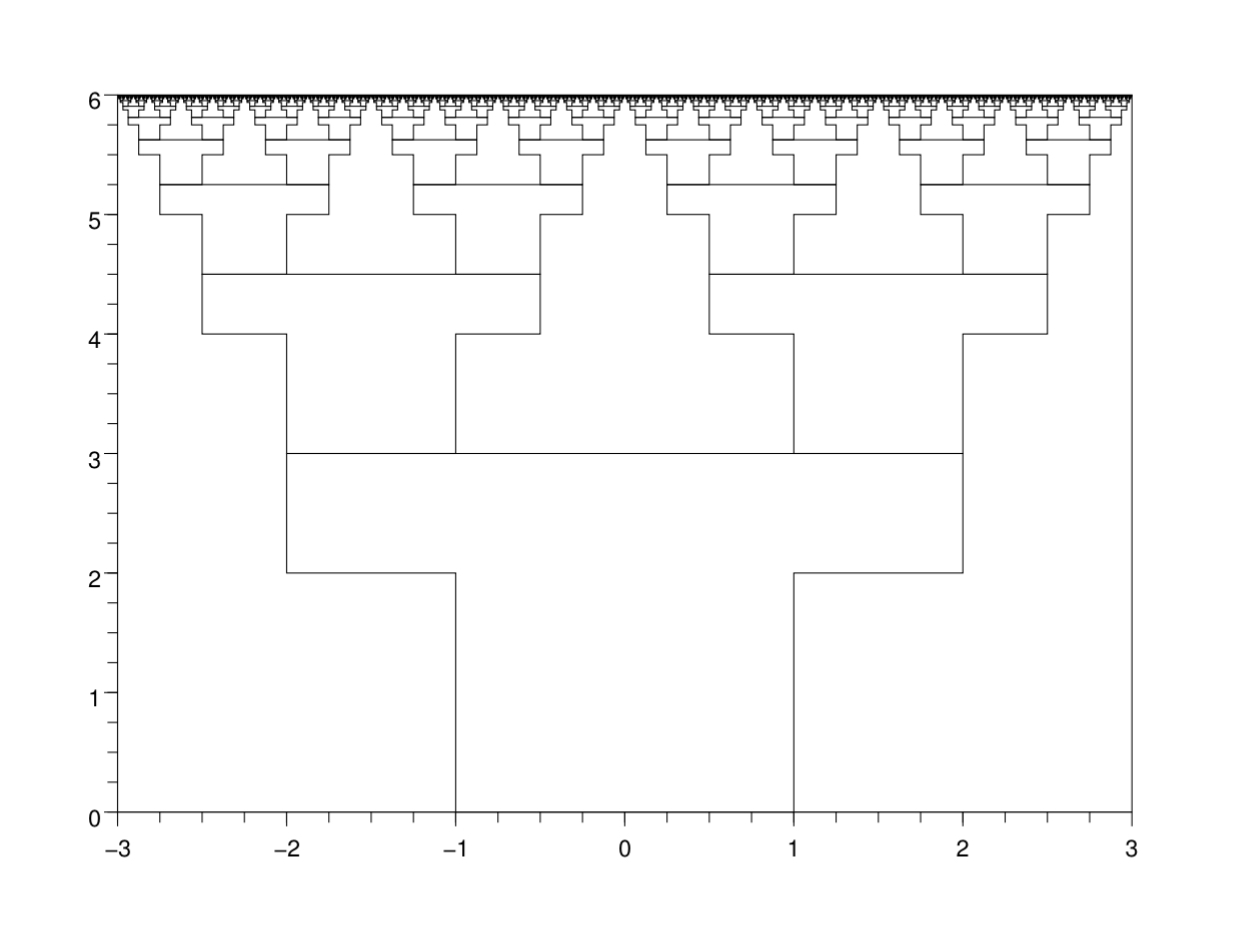}

    \includegraphics[scale=0.21]{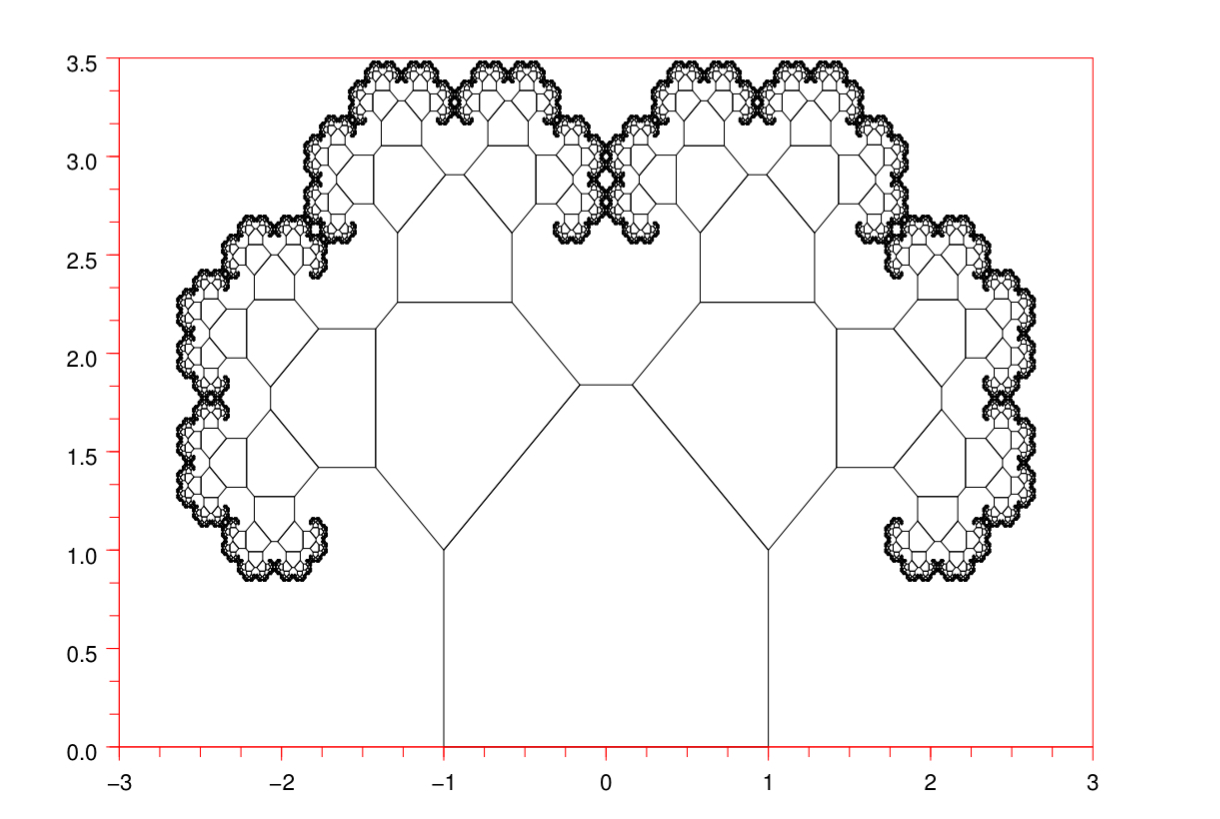}
					\caption{A T-shaped domain (see \cite{Achdou-Sabot-Tchou-2006}) on the left-hand side and a domain with ramified fractal boundary in the critical case $a=a^{\ast}\simeq 0.593465$ (see \cite{ACH08}) on the right-hand side.} \label{T-shaped-trees}
			\end{figure}
        In \cite{Achdou-Sabot-Tchou-2006,ACH08} it is shown that these ramified domains are not $W^{1,2}$-extension domains, and thus from Jones \cite[Theorem 3]{JON}, it follows that these sets are not locally uniform domains. However, these domains are $W^{1,p}$-extension domains for any $p\in(1,2)$, and since they are 2-sets with respect to the $2$-dimensional Lebesgue measure, in view of \cite{WAR15-1}, they are $W^{s,p}$-extension domains for all $p\geq1$, and consequently, the regional fractional Laplacian can be defined appropriately. Additionally, in \cite{ACH08}, a continuous linear trace map into a particular Besov space has been provided, which could motivate the addition of nonlocal boundary fractional operators over these domains.\\
        \indent The above fractal-like trees can be regarded as idealizations of the bronchial trees in the respiratory system (e.g.\,\cite{Achdou-Sabot-Tchou-2006,ACH08}), which provides an important reason to investigate boundary value problems over such regions. For a more complete understanding of this domain and its importance with respect to a suitable diffusion problem, we refer to the recent manuscript by Silva-P\'erez and V{\'e}lez-Santiago \cite{Silva-Perez-Velez-Santiago-2024}.
		\end{enumerate}
\end{example}

\subsection{Sobolev embeddings and inequalities}\label{subsec2.3}

We first recall some Sobolev and trace inequalities under assumption
\eqref{A1}(a); see \cite{DLL06,HAJLASZ-KOS-TUO08,MAYB-PAC26,VELEZ2013-1,Wang-Yang-Yang-2025,WAR15-1,ZIE89}
and the references therein. Firstly, we recall that under the given assumption, it is known that any function $u\in H^1(\Omega)$ has a well-defined trace $\textrm{Tr}(u)$ in $\Gamma$. For notational simplicity, throughout the rest of the paper, if $u\in H^1(\Omega)$, then we will write $\textrm{Tr}(u)=u|_{_{\Gamma}}=u$.

\begin{enumerate}
\item[$\bullet$]\,\,\,If $p\in[1,N)$, then there exists a continuous embedding
$W^{1,p}(\Omega)\hookrightarrow L^{\frac{Np}{N-p}}(\Omega)$ and a constant $c_1>0$ such that
\begin{equation}\label{2.03}
\|u\|_{_{\frac{Np}{N-p},\Omega}}\,\leq\,c_1\|u\|_{_{W^{1,p}(\Omega)}},
\indent\,\textrm{for every}\,\,\,u\in W^{1,p}(\Omega).
\end{equation}
Furthermore, for $p\in[1,N)$ and $q\in[1,Np(N-p)^{-1})$, the embedding $W^{1,p}(\Omega)\hookrightarrow L^{q}(\Omega)$ is compact, and
if $p\geq N$, then the embedding $W^{1,p}(\Omega)\hookrightarrow L^{q}(\Omega)$ is compact for all $q\in[1,\infty)$.
\item[$\bullet$]\,\,\,If $p\in(1,N)$ and $d\in(N-p,N)$, then there exists a continuous linear (trace) operator $W^{1,p}(\Omega)\hookrightarrow
L^{\frac{dp}{N-p}}(\Gamma)$ and a constant $c_2>0$ such that
\begin{equation}\label{2.04}
\|u\|_{_{\frac{dp}{N-p},\Gamma}}\,\leq\,c_2\|u\|_{_{W^{1,p}(\Omega)}},
\indent\,\textrm{for all}\,\,\,u\in W^{1,p}(\Omega).
\end{equation}
Moreover, for $p\in(1,N)$ and $q\in[1,dp(N-p)^{-1})$, the trace map $W^{1,p}(\Omega)\hookrightarrow L^{q}(\Gamma)$ is compact, and
if $p\geq N$, then the trace embedding $W^{1,p}(\Omega)\hookrightarrow L^{q}(\Gamma)$ is compact for all $q\in[1,\infty)$.
\item[$\bullet$]\,\,\,If $p>N$, then there exists a continuous embedding
$W^{1,p}(\Omega)\hookrightarrow C^{0,\delta}(\overline{\Omega})$ for some constant $\delta\in(0,1)$, and a constant $c_{_M}>0$ such that
\begin{equation}\label{Morrey}
\|u\|_{_{C^{0,\delta}(\overline{\Omega})}}\,\leq\,c_{_M}\|u\|_{_{W^{1,p}(\Omega)}},
\indent\,\textrm{for every}\,\,\,u\in W^{1,p}(\Omega).
\end{equation}
\item[$\bullet$]\,\,\,If $p\in(1,\infty)$, then there exists a linear mapping $W^{1,p}(\Omega)\hookrightarrow W^{s,p}(\Omega)$ and a constant $c_{3}>0$ such that
\begin{equation}\label{2.04b}
\|u\|_{_{W^{s,p}(\Omega)}}\,\leq\,c_{3}\|u\|_{_{W^{1,p}(\Omega)}},
\indent\,\textrm{for all}\,\,\,u\in W^{1,p}(\Omega).
\end{equation}
\item[$\bullet$]\,\,\,If $p\in(1,\infty)$, $d\in(N-p,N)\cap(0,N)$, and $\tau\in(0,1)$ is such that $\tau\leq1-(N-d)/p$, then there exists a linear mapping $W^{1,p}(\Omega)\hookrightarrow W^{\tau,p}(\Gamma)$ and a constant $c_{4}>0$ such that
\begin{equation}\label{2.05}
\|u\|_{_{W^{\tau,p}(\Gamma)}}\,\leq\,c_{4}\|u\|_{_{W^{1,p}(\Omega)}},
\indent\,\textrm{for all}\,\,\,u\in W^{1,p}(\Omega).
\end{equation}
\item[$\bullet$]\,\,\,If $p\in(1,\infty)$, then there exists a constant $c_5>0$ such that
\begin{equation}\label{2.06}
\|u\|_{_{W^{1,p}(\Omega)}}\,\leq\,c_5\|\nabla u\|_{_{p,\Omega}},
\end{equation}
for every $u\in W^{1,p}(\Omega)$ that integrates to zero over a measurable set $E\subseteq\Omega$ with $|E|>0$ (with $c_5$ allowed to depend on $E$).
\item[$\bullet$]\,\,\,For each $x_0\in\overline\Omega$, fix $p\in(1,\infty)$, and $\kappa\in(0,1]$. There exist constants $K\geq1$ (depending on $|\Omega|$ and $\mu(\Gamma)$) and $c_6>0$, both independent of $\rho$ and $x_0$, such that
\begin{equation}\label{2.07}
\|u\|_{_{p^{\ast}_{_N},\Omega(x_0;\rho)}}+\|u\|_{_{p^{\ast}_{_d},\Gamma(x_0;\rho)}}
\,\leq\,c_6\,\|\nabla u\|_{_{p,\Omega(x_0;K\rho)}},
\end{equation}
for all $0<\rho<\textrm{diam}(\Omega)$ and every $u\in W^{1,p}(\Omega)$ such that $u=0$ a.e. over a measurable set $E\subseteq\Omega(x_0;\rho)$ with $|E|\geq\kappa|\Omega(x_0;\rho)|$, where
\begin{equation}\label{pN-pd}
\begin{aligned}
p_N^*&=\begin{cases}Np/(N-p),&1<p<N,\\ r_N,&p\geq N,\end{cases}
& p_d^*&=\begin{cases}dp/(N-p),&1<p<N,\\ r_d,&p\geq N.\end{cases}
\end{aligned}
\end{equation}
For $p\geq N$, fix any $r_N,r_d\in(p,\infty)$. For $p=2$, \eqref{2.07} follows from
\cite{MAYB-PAC26,Wang-Yang-Yang-2025}, while the general case $p\in(1,\infty)$
follows by adapting the arguments in \cite{VELEZ2013-1}.
\end{enumerate}

\begin{remark}\label{R-embedding}
Under the conditions in \eqref{A1}(a,b), the following consequences are useful for the subsequent sections:
\begin{enumerate}
\item[(a)]\,\,\,From (\ref{2.04}) together with an argument in
\cite[Theorem 4.24]{BIE10.1}, it follows that the norm
$$|\|u\||^p_{_{\mathcal{W}^{1,p}(\Omega)}}:=\|\nabla u\|^p_{_{p,\Omega}}+\left\|u|_{_{\Gamma}}\right\|^p_{_{p,\Gamma}}$$
is an equivalent norm for $W^{1,p}(\Omega)$.
\item[(b)]\,\,\,Let $p\in(1,N)$. Then, in view of \cite[Lemma 4.3]{GES-MITR09} (see also \cite[Lemma 2.4.7]{NITTKA2010} and \cite[Theorem 2.3]{Winkert-Zacher-2016}),
given $\epsilon>0$, there exist constants $C_{\epsilon},\,C'_{\epsilon}>0$ such that
\begin{equation*}\|u\|_{_{\mathfrak{r},\Omega}}\,\leq\,\epsilon\|\nabla u\|_{_{p,\Omega}}+C_{\epsilon}\|u\|_{_{p,\Omega}}
\quad
\text{and}
\quad
\|u\|_{_{\mathfrak{s},\Gamma}}\,\leq\,\epsilon\|\nabla u\|_{_{p,\Omega}}+C'_{\epsilon}\|u\|_{_{p,\Omega}},\end{equation*}
for each $u\in W^{1,p}(\Omega)$, whenever $1\leq\mathfrak{r}<Np(N-p)^{-1}$ and $1\leq \mathfrak{s}<dp(N-p)^{-1}$.
\item[(c)]\,\,\,The global embedding inequalities above can be established for more general classes of domains (see for example \cite{Silva-Perez-Velez-Santiago-2024,VELEZ2013-1}).
\item[(d)]\,\, If $s\leq (N-d)/p<1$, then by \cite[Corollary 4.9]{WAR15-1}, we obtain that $W^{s,p}(\Omega)=W^{s,p}_0(\Omega):=\overline{C^{\infty}_c(\Omega)}^{\|\cdot\|_{_{W^{s,p}(\Omega)}}}$. This justifies the assumption over $s$ given by condition (b) in \eqref{A1}.
\item[(e)]\,\, We have that $L^2(\Omega)$ is
continuously and densely embedded into $H^{-s}(\Omega)$ and $L^2(\Gamma)$ s
continuously and densely embedded into $H^{-\tau}(\Gamma)$.
\end{enumerate}
\end{remark}

We end this subsection by stating the following inequality, which will be fundamental in the derivation of a priori estimates involving nonlocal-type terms.

\begin{proposition}\label{d-estimate}
(see \cite{DLL06})\,
Under the conditions as in \eqref{A1}(a,b),
let $D\subseteq\mathbb{R\!}^N$ be a bounded set, let $\mu$ be an upper $d$-Ahlfors measure on $D$ for $d\in[0,N)$, and let $\alpha>N-d$ be a fixed constant. Then there exists $R_0>0$ and $C'>0$ (depending on $\alpha,\,d,\,M$) such that for any $x\in D$ and $0<r\leq R_0/2$, 
\begin{equation*}\displaystyle\int_{B(x,r)}\frac{|x-y|^{\alpha}}{|B(x,|x-y|)|}\,\mathrm{d}\mu_y\,\leq\,C'r^{\alpha-N+d}\end{equation*}
(for $M$ given as in \cite[Lemma 8.3]{DLL06}). If $\mu(\cdot)=|\cdot|$, then the above conclusion holds for $d=N$.
\end{proposition}

\subsection{Analytical estimates and inequalities}\label{subsec2.4}

The following results of analytical nature will be important in the development of regularity results.

\begin{lemma}\label{lemma1}\,(see \cite{STAM68})\,
	Let $\varphi = \varphi(t)$ be a nonnegative, non-increasing function on a half line $\{t\geq k_0\geq 0\}$, such that there exist constants $c, \zeta>0$, {\it and} $\delta>1$ with
	$\varphi(h)\leq c\,(h-k)^{-\zeta}\varphi(k)^{\delta}$, for $h>k\geq k_0$. Then
	$\varphi(k_0+\varsigma)=0,$ where $\varsigma^{\zeta}
    =c\,\varphi(k_0)^{\delta-1}
    2^{\frac{\zeta\delta}{\delta-1}}$.
\end{lemma}

\begin{lemma}\label{lemma4}\,(see \cite{GIL-TRU})\,
Let $\Phi\,=\,\Phi(t)$ be a nondecreasing nonnegative function defined on \,$\{0<t\leq R\}$.
If there are constants $\eta,\,\varsigma\in(0,1)$  such that
$\Phi(\varsigma\rho)\,\leq\,\eta\,\Phi(\rho)+\psi(\rho)$ for all $\rho\in(0,R]$,
where $\psi(\cdot)$ is another nondecreasing nonnegative function over \,$\{0<t\leq R\}$,
then for every $\delta\in(0,1)$ and $\rho\in(0,R]$, we have
$$\Phi(\rho)\,\leq\,C\left[\left(\frac{\rho}{R}\right)^{\kappa_0}\Phi(R)+\psi(\rho^{\delta}R^{1-\delta})\right],$$
for some constants $C=C(\eta,\varsigma)>0$ and $\kappa_0=\kappa_0(\eta,\varsigma,\delta)=(1-\delta)\frac{\log(\eta)}{\log(\varsigma)}>0$.
\end{lemma}

For the estimates in Subsection~\ref{subsec3.2}, we need the following truncation inequality.

\begin{lemma}
\label{lem:trunc-cutoff-coercive}
Let $k\in\mathbb{R}$, let $a,b\in\mathbb{R}$, and let
$\gamma_1,\gamma_2\geq 0$. We set
$A:=(a-k)^+,B:=(b-k)^+$.
Then
\begin{equation}
\label{eq:trunc-cutoff-coercive}
(a-b)\bigl(\gamma_1^2A-\gamma_2^2B\bigr)
\geq
(\gamma_1A-\gamma_2B)^2
-
AB(\gamma_1-\gamma_2)^2.
\end{equation}
Consequently,
\begin{equation}
\label{eq:trunc-cutoff-coercive-symmetric}
(a-b)\bigl(\gamma_1^2A-\gamma_2^2B\bigr)
\geq
(\gamma_1A-\gamma_2B)^2
-
\frac12(A^2+B^2)(\gamma_1-\gamma_2)^2.
\end{equation}
In particular, after discarding the nonnegative coercive term,
\begin{equation}
\label{eq:trunc-cutoff-weak}
(a-b)\bigl(\gamma_1^2A-\gamma_2^2B\bigr)
\geq
-\frac12(A^2+B^2)(\gamma_1-\gamma_2)^2.
\end{equation}
\end{lemma}

\begin{proof}
We write $a-k=A-(k-a)^+$ and $b-k=B-(k-b)^+$. Since
$A(k-a)^+=B(k-b)^+=0$, we have
\begin{align*}
(a-b)(\gamma_1^2A-\gamma_2^2B)
&=(A-B)(\gamma_1^2A-\gamma_2^2B)
  +\gamma_1^2A(k-b)^++\gamma_2^2B(k-a)^+\\
&\geq (A-B)(\gamma_1^2A-\gamma_2^2B)\\
&=(\gamma_1 A-\gamma_2 B)^2-AB(\gamma_1-\gamma_2)^2.
\end{align*}
This proves \eqref{eq:trunc-cutoff-coercive}. The remaining two
inequalities follow from $2AB\leq A^2+B^2$.
\end{proof}

The next inequality will be used with the logarithmic test function in Lemma~\ref{oscillation}.

\begin{lemma}\label{lem:quadratic-logarithmic-algebra}
For every $A,B>0$ and $\eta,\xi\in[0,1]$,
\begin{equation}\label{eq:quadratic-logarithmic-algebra}
(A-B)\left(\frac{\eta^2}{A}-\frac{\xi^2}{B}\right)
\leq
-\frac12\min\{\eta,\xi\}^2
\left|\log\frac{A}{B}\right|^2
+3|\eta-\xi|^2.
\end{equation}
\end{lemma}

\begin{proof}
We assume $A\ge B$ and set $r=A/B\ge1$ and $d=\eta-\xi$. Then
\[
(A-B)\left(\frac{\eta^2}{A}-\frac{\xi^2}{B}\right)
=
-\xi^2\frac{(r-1)^2}{r}
+
2\xi d\frac{r-1}{r}
+
d^2\frac{r-1}{r}.
\]
Young's inequality and the fact that $1/r\leq1$ and $(r-1)/r\le1$ give
\[
(A-B)\left(\frac{\eta^2}{A}-\frac{\xi^2}{B}\right)
\le
-\frac12\xi^2\frac{(r-1)^2}{r}
+
3d^2.
\]
Since
\[
\frac{(r-1)^2}{r}
=
4\sinh^2\!\left(\frac12\log r\right)
\ge
|\log r|^2,
\]
and $\xi^2\ge\min\{\eta,\xi\}^2$, we obtain
\eqref{eq:quadratic-logarithmic-algebra}. If $B>A$, the same estimate
follows by interchanging $(A,\eta)$ and $(B,\xi)$, which leaves the
left-hand side unchanged and replaces $\log(A/B)$ by $\log(B/A)$.
\end{proof}

\section{The stationary case}\label{sec3}

In this section, we will develop the elliptic regularity theory for problem \eqref{P01}, under the conditions in \eqref{A1} and \eqref{A2}. Our main goal is to establish the first main result of this paper, namely, Theorem \ref{Holder-continuity}. 

\subsection{Solvability and a priori estimates}\label{subsec3.1}

Let $\mathcal{E}_{\mu}(\cdot,\cdot)$ be the bilinear form defined by \eqref{D02}. Since \eqref{A1} holds, proceeding as in \cite[Proposition 1 and Remark 4]{LAN-AVS-23-1}, we clearly see that $\mathcal{E}_{\mu}(\cdot,\cdot)$ is continuous, and it is coercive in the sense that
\begin{equation}\label{coercive-form}
\mathcal{E}_{\mu}(w,w)\,\geq\,c_0\|w\|^2_{_{H^1(\Omega)}},\indent\textrm{for some constant}\,\,\,c_0>0,\,\,\,\,\textrm{for all}\,\,\,w\in H^1(\Omega).
\end{equation}
Furthermore, under Assumption \eqref{A2}(a,b), using inequalities \eqref{2.03}--\eqref{2.05}, we obtain that the functional $\Psi:H^1(\Omega)\rightarrow\mathbb{R}$ defined by
\begin{equation}\label{data-functional}
\Psi(v):=\displaystyle\int_{\Omega}f_0v\,\mathrm{d}x+\displaystyle\sum^N_{i=1}\displaystyle\int_{\Omega}f_i\partial_{x_i}v\,\mathrm{d}x+\mathcal{E}^{(\tilde{s})}_{_{\Omega}}(\tilde{f},v)+\displaystyle\int_{\Gamma}gv\,\mathrm{d}\mu+\mathcal{E}^{(\tilde{\tau})}_{_{\Gamma}}(\tilde{g},v)
\end{equation}
is continuous. Therefore, from Lax--Milgram's lemma, we get the existence of a unique weak solution $u\in H^1(\Omega)$ of problem \eqref{P01}. This establishes part (a) of Theorem \ref{Holder-continuity}.

\begin{remark}\label{gen-LaxMilgram}
Using the general statement of Lax--Milgram's lemma, for each $F\in H^{-1}(\Omega)$, we infer the existence of a unique function $w\in H^1(\Omega)$ such that
$$\mathcal{E}_{\mu}(w,\varphi)=\langle F,\varphi\rangle_{-1},\indent\indent\textrm{for each}\,\,\varphi\in H^1(\Omega),$$
where $\langle\cdot,\cdot\rangle_{-1}$ denotes the duality pairing between $H^{-1}(\Omega)$ and $H^1(\Omega)$.
\end{remark}

Next, we turn our attention to a localized version of the above problem. For an open set $D$ such that $\Omega\cap D\neq\emptyset$, we define
\begin{equation}\label{eq:localized-test-space}
\mathcal V_c(\Omega;D):=\overline{\{\varphi u:\ u\in H^1(\Omega),\ \varphi\in W^{1,\infty}_0(D)\}}^{^{H^1(\Omega)}},
\end{equation}
where $\overline{V}^{^{H^1(\Omega)}}$ denotes the closure in $H^1(\Omega)$ of the space $V$.
We define the bilinear form $\mathcal{E}_{c}$ by
$$\mathcal{E}_{c}(\cdot,\cdot)=\mathcal{E}_{\mu}(\cdot,\cdot)\indent\,\textrm{with}\,\,\,\,D(\mathcal{E}_c):=\mathcal{V}_c(\Omega;D)\times \mathcal{V}_c(\Omega;D).$$
Clearly $\mathcal{V}_c(\Omega;D)$ is a closed subspace of $H^1(\Omega)$, and thus under the same conditions as in \eqref{A1} and \eqref{A2}, we see that
$\mathcal{E}_{c}$ is continuous and coercive. Furthermore, the functional
$\Psi_c:=\Psi|_{_{\mathcal{V}_c(\Omega;D)}}\in\mathcal{V}_c(\Omega;D)^{\ast}$, and the Lax--Milgram lemma gives a unique $\hat{u}\in\mathcal{V}_c(\Omega;D)$ fulfilling
\begin{equation}\label{c-Existence-Elliptic}
\mathcal{E}_{c}(\hat{u},\varphi)=\displaystyle\int_{\Omega\cap D}f_0\varphi\,\mathrm{d}x+\displaystyle\sum^N_{i=1}\displaystyle\int_{\Omega\cap D}f_i\partial_{x_i}\varphi\,\mathrm{d}x+\mathcal{E}^{(\tilde{s})}_{_{\Omega}}(\tilde{f},\varphi)+\displaystyle\int_{\Gamma\cap D}g\varphi\,\mathrm{d}\mu+\mathcal{E}^{(\tilde{\tau})}_{_{\Gamma}}(\tilde{g},\varphi)
,\,\,\,\,\,\,\,\,\,\textrm{for each}\,\,\varphi\in\mathcal{V}_c(\Omega;D).
\end{equation}

For $D=B(x_0;\rho)$ we write $\hat u=\hat u_{x_0,\rho}$ to emphasize that the correction is constructed separately at each center and radius. The restricted form retains the full regional integrations on $\Omega\times\Omega$ and $\Gamma\times\Gamma$; it is not the form obtained by restricting both kernel variables to $D$.

We now derive a priori estimates for solutions to problem \eqref{P01}, as well as equation \eqref{c-Existence-Elliptic}. If the nonlocal data operators in problem \eqref{P01} are more particular, a priori estimates were deduced in \cite[Theorem 2 and Theorem 17(a)]{LAN-AVS-23-1}. However, under the general assumptions in this paper, one needs further refined calculations, as we will see below. For this, given $k\geq0$ fixed and $u\in H^1(\Omega)$, we define the functions
\begin{equation}\label{k-function}
u_k:=(u-k)^+\in H^1(\Omega),\indent\indent\indent u^{\ast}_k:=(|u|-k)^+\,\operatorname{sgn}(u)\in H^1(\Omega),
\end{equation}
and for $x_0\in\overline{\Omega}$ and $\rho>0$ arbitrarily fixed, we define the corresponding level sets
\begin{equation}\label{eq:stationary-level-sets}
\begin{aligned}
\mathcal{D}_k&:=\mathcal{D}\cap\{u\geq k\},&
\mathcal{D}^{\ast}_k&:=\mathcal{D}\cap\{|u|\geq k\},\\
\mathcal{D}_k(\rho)&:=\mathcal{D}_k(x_0;\rho),&
\mathcal{D}^{\ast}_k(\rho)&:=\mathcal{D}^{\ast}_k(x_0;\rho),
\end{aligned}
\end{equation}
where $\mathcal{D}$ denotes either $\Omega$ or $\Gamma$.

\begin{theorem}\label{bounded}
    Suppose that the assumptions \eqref{A1} and \eqref{A2} hold.
    \begin{enumerate}
    \item[(a)] If $u \in H^1(\Omega)$ is a weak solution of problem \eqref{P01}, then there exists a constant $C_{1}^{*}>0$ such that 
    \begin{equation}\label{3.82aMRL-AVS}
       \max \left\{ \|u\|_{_{\infty,\Omega}} , \|u\|_{_{\infty,\Gamma}}\right\} \leq C_{1}^{*} \left(  \sum_{i=0}^{N}\|f_{i}\|_{_{p_{i},\Omega}} +\left[\mathfrak{N}^{\tilde{s}+\epsilon_{\tilde{s}},\tilde{p}}_{_{\Omega}}(\tilde{f})\right]^{1/\tilde p}+\|g\|_{_{q,\Gamma}}+\left[\mathfrak{N}^{\tilde{\tau}+\epsilon_{\tilde{\tau}},\tilde{q}}_{_{\Gamma}}(\tilde{g})\right]^{1/\tilde q}\right).  
    \end{equation}
    \item[(b)] If $\hat{u}\in\mathcal{V}_c(\Omega;D)$ solves equation \eqref{c-Existence-Elliptic} for $D=B(x_0;\rho)$ with $x_0\in\overline{\Omega}$ and $\rho>0$, then there exist positive constants $C_{2}^{*},\,\rho^{\ast},\,\theta$, independent of $x_0$, $\rho$ and the data, such that 
    \begin{equation}\label{localized-norm}
       \max \left\{ \|\hu\|_{_{\infty,\Omega(x_0;\rho)}} , \|\hu\|_{_{\infty,\Gamma(x_0;\rho)}}\right\} \leq C_{2}^{*}\,\rho^{\theta} \left(  \sum_{i=0}^{N}\|f_{i}\|_{_{p_{i},\Omega}} +\left[\mathfrak{N}^{\tilde{s}+\epsilon_{\tilde{s}},\tilde{p}}_{_{\Omega}}(\tilde{f})\right]^{1/\tilde p}+\|g\|_{_{q,\Gamma}}+\left[\mathfrak{N}^{\tilde{\tau}+\epsilon_{\tilde{\tau}},\tilde{q}}_{_{\Gamma}}(\tilde{g})\right]^{1/\tilde q}\right)
    \end{equation}
    for every $\rho\in(0,\rho^{\ast}]$.
    \end{enumerate}
\end{theorem}

\begin{proof}
We concentrate on part (b); part (a) follows from the same level-set argument with the global Sobolev and trace embeddings. The proof is inspired by \cite[proof of Theorem 5.1(b)]{VELEZ2013-1} (for $p=2$), but the fractional interior and boundary data require additional estimates, which we record explicitly. For readability, the displayed critical exponents below are written for $N>2$. When $N=2$, we choose finite Sobolev and trace exponents $P_{\Omega},P_{\Gamma}>2$ sufficiently large so that every level-set exponent appearing below is strictly larger than one; this is possible because the inequalities in \eqref{A2}(c,d) are strict. The same Stampacchia iteration then applies with $2_N^\ast,2_d^\ast$ replaced by $P_{\Omega},P_{\Gamma}$. Given $\hu\in\mathcal{V}_c(\Omega;D)$ a solution of equation \eqref{c-Existence-Elliptic} with $D=B(x_0;\rho)$, we test equality \eqref{c-Existence-Elliptic} with the function $\hk\in\mathcal{V}_c(\Omega;D)$ given by \eqref{k-function}. Recalling \eqref{A1}, a straightforward calculation shows that
\begin{equation}\label{T5-01}
\|\hk\|^2_{_{H^1(\Omega)}}\,\leq\,c\,\mathcal{E}_{\mu}(\hu,\hk)=c\left(\displaystyle\int_{\Oks}f_0\hk\,\mathrm{d}x+\displaystyle\sum^N_{i=1}\displaystyle\int_{\Oks}f_i\partial_{x_i}\hk\,\mathrm{d}x+\mathcal{E}^{(\tilde{s})}_{_{\Omega}}(\tilde{f},\hk)+\displaystyle\int_{\Gks}g\hk\,\mathrm{d}\mu+\mathcal{E}^{(\tilde{\tau})}_{_{\Gamma}}(\tilde{g},\hk)\right),
\end{equation}
for some constant $c>0$ (which may vary from line to line). With the level sets in \eqref{eq:stationary-level-sets} taken for $\hat u$, we have $\mathcal{D}^{\ast}_h(\rho)\subseteq\mathcal{D}^{\ast}_k(\rho)$ and $|\hat u^{\ast}_k|\geq h-k$ on $\mathcal{D}^{\ast}_h(\rho)$ whenever $h>k$. Applying \eqref{2.03} and \eqref{2.04}, we infer that
\begin{equation*}\|\hk\|_{_{H^1(\Omega)}}\,\geq\,c\left(\|\hk\|_{_{2^{\ast}_{_N},\Oks}}+\|\hk\|_{_{2^{\ast}_{_d},\Gks}}\right)\,\geq\,c\,(h-k)\left(|\Ohs|^{\frac{1}{2^{\ast}_{_N}}}+\mu(\Ghs)^{\frac{1}{2^{\ast}_{_d}}}\right).\end{equation*}
Using H\"older's inequality together with \eqref{2.03} and \eqref{2.04}, one clearly sees that
\begin{equation*}\displaystyle\int_{\Oks}f_0\hk\,\mathrm{d}x\,\leq\,c|\Oks|^{\frac{1}{(2^{\ast}_{_N})'}-\frac{1}{p_0}}\|f_0\|_{_{p_0,\Omega}}\|\hk\|_{_{H^1(\Omega)}},\indent\indent\displaystyle\int_{\Gks}g\hk\,\mathrm{d}\mu\,\leq\,c\,\mu(\Gks)^{\frac{1}{(2^{\ast}_{_d})'}-\frac{1}{q}}\|g\|_{_{q,\Gamma}}\|\hk\|_{_{H^1(\Omega)}},\end{equation*}
and
\begin{equation}\label{T5-04}
\displaystyle\sum^N_{i=1}\displaystyle\int_{\Oks}f_i\partial_{x_i}\hk\,\mathrm{d}x\,\leq\,c\left(\displaystyle\sum^N_{i=1}|\Oks|^{\frac{1}{2}-\frac{1}{p_i}}\|f_i\|_{_{p_i,\Omega}}\right)\|\hk\|_{_{H^1(\Omega)}}.
\end{equation}
We now deal with the nonlocal-type data terms. For this, for simplicity, we write $\Eka:=\Oks\times\Oks$, \, $\Ekb:=(\Omega\setminus\Oks)\times\Oks$, \, $\Ekc:=\Oks\times(\Omega\setminus\Oks)$, \, $\Fka:=\Gks\times\Gks$, \, $\Fkb:=(\Gamma\setminus\Gks)\times\Gks$, \, $\Fkc:=\Gks\times(\Gamma\setminus\Gks)$. Then, from H\"older's inequality with \eqref{2.04b} and \eqref{2.05}, we have that
\begin{equation}\label{T5-05}
\mathcal{E}^{(\tilde{s})}_{_{\Omega}}(\tilde{f},\hk)\,\leq\,c\displaystyle\sum^3_{i=1}\left(\displaystyle\iint_{\Eki}\frac{|\tilde{f}(x)-\tilde{f}(y)|^2}{|x-y|^{N+2\tilde{s}}}\,\mathrm{d}x \mathrm{d}y\right)^{1/2}\|\hk\|_{_{H^1(\Omega)}},
\end{equation}
and
\begin{equation}\label{T5-06}
\mathcal{E}^{(\tilde{\tau})}_{_{\Gamma}}(\tilde{g},\hk)\,\leq\,c\displaystyle\sum^3_{j=1}\left(\displaystyle\iint_{\Fkj}\frac{|\tilde{g}(x)-\tilde{g}(y)|^2}{|x-y|^{d+2\tilde{\tau}}}\,\mathrm{d}\mu_x \mathrm{d}\mu_y\right)^{1/2}\|\hk\|_{_{H^1(\Omega)}}.
\end{equation}
It remains to estimate more precisely the terms involving the double integrals in \eqref{T5-05} and \eqref{T5-06}. For simplicity, we estimate the hardest term, namely, the term whose integral is over $\Fkb$. In fact, using Fubini's theorem and recalling \eqref{A2}(c,d), we have that\\[2ex]
$\displaystyle\iint_{\Fkb}\frac{|\tilde{g}(x)-\tilde{g}(y)|^2}{|x-y|^{d+2\tilde{\tau}}}\,\mathrm{d}\mu_x \mathrm{d}\mu_y=\displaystyle\int_{\Gks} \displaystyle\int_{\Gamma\setminus\Gks}\displaystyle\frac{|\tilde{g}(x)-\tilde{g}(y)|^{2}}{|x-y|^{\frac{2d}{\tilde{q}}+2(\tilde{\tau}+\epsilon_{\tilde{\tau}})}}\left(\displaystyle\frac{1}{|x-y|^{\frac{d(\tilde{q}-2)}{\tilde{q}}-2\epsilon_{\tilde{\tau}}}}\right) \mathrm{d}\mu_y \, \mathrm{d}\mu_x$
     $$\leq\,\left[\mathfrak{N}_{_{\Gamma}}^{\tilde{\tau}+\epsilon_{\tilde{\tau}},\tilde{q}}(\tilde{g})\right]^{\frac{2}{\tilde{q}}}\left(\displaystyle\int_{\Gks} \displaystyle\int_{\Gamma}\displaystyle\frac{1}{|x-y|^{d-\frac{2\tilde{q}\epsilon_{\tilde{\tau}}}{\tilde{q}-2}}}\mathrm{d}\mu_y \, \mathrm{d}\mu_x\right)^{1-\frac{2}{\tilde{q}}}.$$
     At this point, we select $\rho^{\ast}:=R_0/2$ for $R_0>0$ as in Proposition \ref{d-estimate}. We have
     $$\displaystyle\int_{\Gks} \displaystyle\int_{\Gamma}\displaystyle\frac{1}{|x-y|^{d-\frac{2\tilde{q}\epsilon_{\tilde{\tau}}}{\tilde{q}-2}}}\mathrm{d}\mu_y \, \mathrm{d}\mu_x=\displaystyle\int_{\Gks} \displaystyle\int_{\Gamma\setminus B(x;\rho^{\ast})}\displaystyle\frac{1}{|x-y|^{d-\frac{2\tilde{q}\epsilon_{\tilde{\tau}}}{\tilde{q}-2}}}\mathrm{d}\mu_y \, \mathrm{d}\mu_x+\displaystyle\int_{\Gks} \displaystyle\int_{\Gamma(x;\rho^{\ast})}\displaystyle\frac{1}{|x-y|^{d-\frac{2\tilde{q}\epsilon_{\tilde{\tau}}}{\tilde{q}-2}}}\mathrm{d}\mu_y \, \mathrm{d}\mu_x.$$
     Now, clearly $$\displaystyle\int_{\Gks} \displaystyle\int_{\Gamma\setminus B(x;\rho^{\ast})}\displaystyle\frac{1}{|x-y|^{d-\frac{2\tilde{q}\epsilon_{\tilde{\tau}}}{\tilde{q}-2}}}\mathrm{d}\mu_y \, \mathrm{d}\mu_x\,\leq\,\max\{(\rho^{\ast})^{\frac{2\tilde{q}\epsilon_{\tilde{\tau}}}{\tilde{q}-2}-d},\operatorname{diam}(\Omega)^{\frac{2\tilde{q}\epsilon_{\tilde{\tau}}}{\tilde{q}-2}-d}\}\mu(\Gamma)\cdot\mu(\Gks).$$
     For the other term, we apply Proposition \ref{d-estimate} to infer that $$\displaystyle\int_{\Gks} \displaystyle\int_{\Gamma(x;\rho^{\ast})}\displaystyle\frac{1}{|x-y|^{d-\frac{2\tilde{q}\epsilon_{\tilde{\tau}}}{\tilde{q}-2}}}\mathrm{d}\mu_y \, \mathrm{d}\mu_x\,\leq\,\displaystyle\int_{\Gks} \displaystyle\int_{B(x;\rho^{\ast})}\displaystyle\frac{|x-y|^{N-d+\frac{2\tilde{q}\epsilon_{\tilde{\tau}}}{\tilde{q}-2}}}{|x-y|^{N}}\mathrm{d}\mu_y \, \mathrm{d}\mu_x\,\leq\,C'(\rho^{\ast})^{\frac{2\tilde{q}\epsilon_{\tilde{\tau}}}{\tilde{q}-2}}\mu(\Gks),$$
     for $C'>0$ the constant appearing in Proposition \ref{d-estimate}. Analogous estimates are obtained for the rest of the double integrals, so, summarizing, we obtain
\begin{equation}\label{T5-07}
\displaystyle\iint_{\Eki}\frac{|\tilde{f}(x)-\tilde{f}(y)|^2}{|x-y|^{N+2\tilde{s}}}\,\mathrm{d}x\,\mathrm{d}y\,\leq\,c\left[\mathfrak{N}_{_{\Omega}}^{\tilde{s}+\epsilon_{\tilde{s}},\tilde{p}}(\tilde{f})\right]^{\frac{2}{\tilde{p}}}|\Oks|^{1-\frac{2}{\tilde{p}}}
\end{equation}
and
\begin{equation}\label{T5-08}
\displaystyle\iint_{\Fkj}\frac{|\tilde{g}(x)-\tilde{g}(y)|^2}{|x-y|^{d+2\tilde{\tau}}}\,\mathrm{d}\mu_x\,\mathrm{d}\mu_y\,\leq\,c\left[\mathfrak{N}_{_{\Gamma}}^{\tilde{\tau}+\epsilon_{\tilde{\tau}},\tilde{q}}(\tilde{g})\right]^{\frac{2}{\tilde{q}}}\mu(\Gks)^{1-\frac{2}{\tilde{q}}},
\end{equation}
for any $i,\,j\in\{1,2,3\}$. Therefore, inserting \eqref{T5-07} and \eqref{T5-08} into \eqref{T5-05} and \eqref{T5-06}, it follows that
\begin{equation}\label{T5-09}
\mathcal{E}^{(\tilde{s})}_{_{\Omega}}(\tilde{f},\hk)+\mathcal{E}^{(\tilde{\tau})}_{_{\Gamma}}(\tilde{g},\hk)\,\leq\,c\left(\left[\mathfrak{N}_{_{\Omega}}^{\tilde{s}+\epsilon_{\tilde{s}},\tilde{p}}(\tilde{f})\right]^{\frac{1}{\tilde{p}}}|\Oks|^{\frac{1}{2}-\frac{1}{\tilde{p}}}+\left[\mathfrak{N}_{_{\Gamma}}^{\tilde{\tau}+\epsilon_{\tilde{\tau}},\tilde{q}}(\tilde{g})\right]^{\frac{1}{\tilde{q}}}\mu(\Gks)^{\frac{1}{2}-\frac{1}{\tilde{q}}}\right)\|\hk\|_{_{H^1(\Omega)}}.
\end{equation}
We put $$\mathfrak{C}^{\ast}_{\overline{\Omega}}:=\max\left\{\|f_0\|_{_{p_0,\Omega}},\|f_1\|_{_{p_1,\Omega}},\ldots,\|f_{_N}\|_{_{p_{_N},\Omega}},\|g\|_{_{q,\Gamma}},\left[\mathfrak{N}_{_{\Omega}}^{\tilde{s}+\epsilon_{\tilde{s}},\tilde{p}}(\tilde{f})\right]^{\frac{1}{\tilde{p}}},\left[\mathfrak{N}_{_{\Gamma}}^{\tilde{\tau}+\epsilon_{\tilde{\tau}},\tilde{q}}(\tilde{g})\right]^{\frac{1}{\tilde{q}}}\right\},$$ and define the function $\Phi:[0,\infty)\rightarrow[0,\infty)$ by $\Phi(t):=|\Omega^{\ast}_t(\rho)|^{\frac{1}{2^{\ast}_{_N}}}+\mu(\Gamma^{\ast}_t(\rho))^{\frac{1}{2^{\ast}_{_d}}}$.
We observe that $\Phi(\cdot)$ is a non-increasing function.
Setting $$\delta:=\min\left\{\frac{2^{\ast}_{_N}}{(2^{\ast}_{_N})'}-\frac{2^{\ast}_{_N}}{p_0},\,\frac{2^{\ast}_{_N}}{2}-\frac{2^{\ast}_{_N}}{p_1},\ldots,\frac{2^{\ast}_{_N}}{2}-\frac{2^{\ast}_{_N}}{p_{_N}},\,\frac{2^{\ast}_{_d}}{(2^{\ast}_{_d})'}-\frac{2^{\ast}_{_d}}{q},\,\frac{2^{\ast}_{_N}}{2}-\frac{2^{\ast}_{_N}}{\tilde{p}},\,\frac{2^{\ast}_{_d}}{2}-\frac{2^{\ast}_{_d}}{\tilde{q}}\right\}>1,$$ we use the fact that $\Phi(k)\leq c$, and combine the inequalities \eqref{T5-01}--\eqref{T5-04} and \eqref{T5-09} to arrive at
\begin{equation}\label{T5-10}
\Phi(h)\,\leq\,\frac{c\,\mathfrak{C}^{\ast}_{\overline{\Omega}}}{h-k}\,\Phi(k)^{\delta},\qquad h>k\geq0.
\end{equation}
From here, \eqref{T5-10} shows that the function $\Phi(\cdot)$ satisfies all the hypotheses of Lemma \ref{lemma1}. Thus, the application of Lemma \ref{lemma1} (for $k_0=0$) implies that
\begin{equation}\label{T5-11}
\Phi(\xi)=0\,\,\,\textrm{for}\,\,\,\xi:=c\,\mathfrak{C}^{\ast}_{\overline{\Omega}}\Phi(0)^{\delta-1}.
\end{equation}
Using the Euclidean volume bound and the upper $d$--Ahlfors estimate, we obtain
\begin{equation}\label{T5-12}
\Phi(0)\,\leq\,c\,\rho^{(N-2)/2}.
\end{equation}

Applying Lemma~\ref{lemma1} with $\zeta=1$ and absorbing
the resulting power of $2$ into the constant in
\eqref{T5-11}, we combine \eqref{T5-11} and
\eqref{T5-12} to obtain

\[
\xi\leq C\,\mathfrak C^{\ast}_{\overline\Omega}\,\rho^{\theta},
\qquad
\theta:=\frac{(\delta-1)(N-2)}{2}>0,
\]
which is exactly \eqref{localized-norm}. For $N=2$, the global Sobolev and trace embeddings into $L^{P_{\Omega}}(\Omega)$ and $L^{P_{\Gamma}}(\Gamma)$, with the finite exponents chosen at the beginning of the proof, give the same recurrence with some $\delta'>1$. The initial value is bounded by $C(\rho^{2/P_{\Omega}}+\rho^{d/P_{\Gamma}})\leq C\rho^{\min\{2/P_{\Omega},d/P_{\Gamma}\}}$ for $\rho\leq1$. Thus one can take $\theta'=(\delta'-1)\min\{2/P_{\Omega},d/P_{\Gamma}\}>0$. All the estimates are uniform in $x_0$ by the uniform upper volume and Ahlfors bounds. Shrinking $\rho^{\ast}$ to at most one does not affect the assertion.
This completes the proof.
\end{proof}

\subsection{Oscillation estimates}\label{subsec3.2}

We derive the oscillation estimate needed for
Theorem~\ref{Holder-continuity}. In addition to the local Dirichlet
integral, one has to estimate the two regional fractional forms, including
the interactions with the complement of the ball. Our arguments are
motivated by \cite{DIC-KUU-PAL16,GAR-KIN22,ALCON-APAZA26}; see also
\cite{FALL22,AUD-F-N-ROS-OTON23} for boundary regularity of regional
fractional operators.

We fix $x_0\in\overline{\Omega}$ and use the localized sets introduced in Subsection~\ref{subsec2.1}, as well as the trace convention of Subsection~\ref{subsec2.3}. If $\mu(\Gamma(x_0;t))=0$, boundary integrals and norms over $\Gamma(x_0;t)$ are zero; the essential supremum and infimum on that set are understood to be $-\infty$ and $+\infty$, respectively. 

We put $p_*:=1-1/r_1$ and $q_*:=1-1/r_2$. We fix $\kappa=1/2$ and choose
$p\in(\max\{1,N-d\},2)$ sufficiently close to $2$ that, with
$P=Np/(N-p)$ and $Q=dp/(N-p)$,
\[
p_*P/2>1,\qquad q_*Q/2>1.
\]
Such a choice follows from \eqref{A1}(c), since
$p_*>(N-2)/N$ and $q_*>(N-2)/d$. As $Q<P$, we also have $q_*P/2>1$.
Let $K\geq1$ be the fixed factor multiplying the radius in the
gradient ball in \eqref{2.07} for this choice of $p$ and $\kappa$.
We choose $0<\rho_{\mathrm{loc}}\leq\min\{1,\operatorname{diam}(\Omega)/2\}$ small enough that the upper $d$-Ahlfors bound holds at boundary centers for radii up to $4\rho_{\mathrm{loc}}$. We set
\begin{equation}\label{eq:admissible-radius}
\vartheta:=\frac{1}{4K}.
\end{equation}
For balls centered off $\Gamma$, the same upper bound follows, up to
a fixed factor, by taking a point of $\Gamma$ in the ball and doubling
its radius. We notice that $K(2\vartheta\rho)=\rho/2$, which will be useful
when applying \eqref{2.07} to the logarithmic truncation.

For a bounded $u\in H^1(\Omega)$, with bounded trace on $\Gamma$, we set
\begin{align*}M_\rho
&:=
\max\left\{
\operatorname*{ess\,sup}_{\Omega(x_0;\rho)}u,\,
\operatorname*{ess\,sup}_{\Gamma(x_0;\rho)}u|_{_{\Gamma}}
\right\},
\indent
m_\rho
:=
\min\left\{
\operatorname*{ess\,inf}_{\Omega(x_0;\rho)}u,\,
\operatorname*{ess\,inf}_{\Gamma(x_0;\rho)}u|_{_{\Gamma}}
\right\},
\indent
\omega_\rho:=\operatorname{Osc}(u;\rho):=M_\rho-m_\rho.\end{align*}
Also define
$
M_0:=\max\left\{
\|u\|_{_{\infty,\Omega}},
\|u|_{_{\Gamma}}\|_{_{\infty,\Gamma}}
\right\}
$
and the two-sided regional tails
\begin{align*}\mathcal T_s(u;\rho)
&:=
\rho^2
\max\left\{
\int_{\Omega\setminus B(x_0;\rho)}
\frac{(u(y)-M_\rho)^+}{|y-x_0|^{N+2s}}\,\mathrm{d}y,
\int_{\Omega\setminus B(x_0;\rho)}
\frac{(m_\rho-u(y))^+}{|y-x_0|^{N+2s}}\,\mathrm{d}y
\right\},
\\
\mathcal T_\tau^\Gamma(u;\rho)
&:=
\rho^{d-N+2}
\max\left\{
\int_{\Gamma\setminus B(x_0;\rho)}
\frac{(u(y)-M_\rho)^+}{|y-x_0|^{d+2\tau}}\,\mathrm{d}\mu_y,
\int_{\Gamma\setminus B(x_0;\rho)}
\frac{(m_\rho-u(y))^+}{|y-x_0|^{d+2\tau}}\,\mathrm{d}\mu_y
\right\}.\end{align*}
These tails are finite since $u$ and its trace are bounded and $|y-x_0|\geq\rho$ on the regions of integration.
Finally, we put
\begin{align}
\mathscr D_u(\rho)
:={}&
M_0\rho^{2-\frac N{r_1}}
\|\alpha\|_{_{r_1,\Omega(x_0;\rho)}}
+
M_0\rho^{d-N+2-\frac d{r_2}}
\|\beta\|_{_{r_2,\Gamma(x_0;\rho)}}+
\mathcal T_s(u;\rho)
+
\mathcal T_\tau^\Gamma(u;\rho).
\label{eq:osc-defect}
\end{align}

We now use a logarithmic test function, as in \cite{GAR-KIN22,DIC-KUU-PAL16}, to obtain the oscillation estimate.

\begin{lemma}
\label{oscillation}
Assume \eqref{A1} and let $N\geq2$. We fix $x_0\in\overline\Omega$ and take $0<\rho<\rho_{\mathrm{loc}}$, with $\rho_{\mathrm{loc}}$, $K$ and $\vartheta$ as in \eqref{eq:admissible-radius}.
Suppose that $u\in H^1(\Omega)$ is bounded
in $\Omega$ and has a bounded trace on $\Gamma$,
and that
\[
\mathcal{E}_{\mu}(u,\psi)=0
\qquad\text{for every }
\psi\in\mathcal V_c(\Omega;B(x_0;\rho)).
\]
Then there exist constants $q_0\in(0,1)$
and $C>0$, independent of $u$, $x_0$ and $\rho$, such that

\begin{equation}
\label{osc-ineq}
\operatorname{Osc}(u;\vartheta\rho)
\leq
q_0\operatorname{Osc}(u;\rho)
+
C\mathscr D_u(\rho),
\end{equation}
where $\mathscr D_u(\rho)$ is given by \eqref{eq:osc-defect}.
\end{lemma}

\begin{proof}
We use the exponents $P,Q$ fixed above. The constants below are independent of $u$, $x_0$, $\rho$, $h$, $\varepsilon$ and the iteration index.

We introduce
$\varepsilon_0\in(0,1)$ and $K_0\ge\varepsilon_0^{-1}$.  If
$\omega_\rho\le K_0\mathscr D_u(\rho)$, then for every $q_0\in(0,1)$,
\begin{equation}\label{eq:osc7-small-regime-conclusion}
\operatorname{Osc}(u;\vartheta\rho)
\le q_0\omega_\rho+(1-q_0)K_0\mathscr D_u(\rho).
\end{equation}
We henceforth assume
\begin{equation}\label{eq:osc-large-regime}
\mathscr D_u(\rho)<K_0^{-1}\omega_\rho\le\varepsilon_0\omega_\rho.
\end{equation}
Let $\ell_\rho=(M_\rho+m_\rho)/2$.  At least one of the
sets $\Omega(x_0;2\vartheta\rho)\cap\{u\ge\ell_\rho\}$,\,
$\Omega(x_0;2\vartheta\rho)\cap\{u\le\ell_\rho\}$, has measure at least
$|\Omega(x_0;2\vartheta\rho)|/2$.  According to this alternative, we set
$
v=u-m_\rho$
or
$
v=M_\rho-u
$.
Then $0\le v\le\omega_\rho$ on $\Omega(x_0;\rho)$ and $\Gamma(x_0;\rho)$, and
\begin{equation}\label{eq:osc-half-measure}
\left|\Omega(x_0;2\vartheta\rho)\cap\left\{v\ge\frac{\omega_\rho}{2}\right\}\right|
\ge\frac12|\Omega(x_0;2\vartheta\rho)|.
\end{equation}
The gradient term and the two fractional forms in \eqref{D02} annihilate constants. Since $u$ satisfies the homogeneous identity, the equation for $v$ has right-hand side $-m_\rho(\int_\Omega\alpha\psi\,\mathrm{d}x+\int_\Gamma\beta\psi\,\mathrm{d}\mu)$ in the first orientation and $M_\rho$ times the same sum in the second. Therefore, for every $\psi\in\mathcal V_c(\Omega;B(x_0;\rho))$,
\begin{equation}\label{eq:osc-v-equation}
|\mathcal{E}_{\mu}(v,\psi)|
\le M_0\left(
\int_{\Omega(x_0;\rho)}\alpha|\psi|\,\mathrm dx+
\int_{\Gamma(x_0;\rho)}\beta|\psi|\,\mathrm d\mu\right).
\end{equation}

For the logarithmic estimate, we fix
$\varepsilon\in(0,1/16)$ and set
$h:=\varepsilon\omega_\rho$.
We shall fix $\varepsilon$ below.

We choose $\phi\in W_0^{1,\infty}(B(x_0;3\rho/4))$
such that $0\leq\phi\leq1$, $\phi=1$ on
$B(x_0;\rho/2)$, and $|\nabla\phi|\leq C\rho^{-1}$.
We set
\[
\psi:=\frac{\phi^2}{v^++h},
\qquad v^+:=\max\{v,0\}.
\]
The map $t\mapsto(t^++h)^{-1}$ is bounded and Lipschitz. Therefore
$\psi$ is admissible in \eqref{eq:osc-v-equation} and its trace is
$\phi^2/((v|_{_{\Gamma}})^++h)$. On the support of $\phi$, one has
$v\geq0$ in $\Omega$ and $v|_{_{\Gamma}}\geq0$ on $\Gamma$.

On $\Omega(x_0;\rho)$, the chain rule gives
\[
\nabla\psi
=\frac{2\phi\nabla\phi}{v+h}
-\frac{\phi^2\nabla v}{(v+h)^2}.
\]
Young's inequality gives
\[
\int_\Omega\nabla v\cdot\nabla\psi\,\mathrm dx
\leq
-\frac12\int_\Omega\phi^2
|\nabla\log(v^++h)|^2\,\mathrm dx
+C\int_\Omega|\nabla\phi|^2\,\mathrm dx.
\]
Since $\phi=1$ on $\Omega(x_0;\rho/2)$ and
$\int_\Omega|\nabla\phi|^2\,\mathrm dx
\leq C\rho^{N-2}$, we obtain
\[
\int_{\Omega(x_0;\rho/2)}|\nabla\log(v+h)|^2\,\mathrm dx
\leq
-2\int_\Omega\nabla v\cdot\nabla\psi\,\mathrm dx
+C\rho^{N-2}.
\]

For the regional forms, we use
Lemma~\ref{lem:quadratic-logarithmic-algebra}
with $A=v(x)+h$, $B=v(y)+h$,
$\eta=\phi(x)$, and $\xi=\phi(y)$.
On $\Omega(x_0;\rho)\times \Omega(x_0;\rho)$, this gives
\[
-c\iint_{\Omega(x_0;\rho/2)\times \Omega(x_0;\rho/2)}
\frac{|\log(v(x)+h)-\log(v(y)+h)|^2}
{|x-y|^{N+2s}}\,\mathrm dx\,\mathrm dy,
\]
together with the cutoff term
\[
C\iint_{\Omega(x_0;\rho)\times \Omega(x_0;\rho)}
\frac{|\phi(x)-\phi(y)|^2}{|x-y|^{N+2s}}
\,\mathrm dx\,\mathrm dy
\leq C\rho^{N-2s}.
\]

For $x\in\operatorname{supp}\phi$ and $y\in\Omega\setminus \Omega(x_0;\rho)$,
we have $|x-y|\geq |y-x_0|/4$, and
\[
(v(x)-v(y))\frac{\phi(x)^2}{v(x)+h}
\leq \phi(x)^2\left(1+\frac{v^-(y)}{h}\right),
\]
where $v^-:=(-v)^+$. In the first orientation, $v^-(y)=(m_\rho-u(y))^+$, and in the
second, $v^-(y)=(u(y)-M_\rho)^+$. The separated exterior integral
of the first term is bounded by $C\rho^{N-2s}$, and the second by
$C\rho^{N-2}\mathcal T_s(u;\rho)/h$.
Using the definition of $\mathcal T_s(u;\rho)$,
we obtain
\[
\begin{aligned}
\mathcal{E}^{(s)}_{_{\Omega}}(v,\psi)
\leq{}&
-cC_{N,s}\iint_{\Omega(x_0;\rho/2)\times \Omega(x_0;\rho/2)}
\frac{|\log(v(x)+h)-\log(v(y)+h)|^2}
{|x-y|^{N+2s}}\,\mathrm dx\,\mathrm dy\\
&+C\rho^{N-2s}
+C\rho^{N-2}\frac{\mathcal T_s(u;\rho)}{h}.
\end{aligned}
\]

The boundary regional form is estimated similarly,
using the upper $d$--Ahlfors bound for $\mu$.
The cutoff term is bounded by $C\rho^{d-2\tau}$,
while the contribution from outside $\Gamma(x_0;\rho)$
is controlled by $\mathcal T_\tau^\Gamma(u;\rho)$.
Consequently,
\[
\begin{aligned}
\mathcal{E}^{(\tau)}_{_{\Gamma}}(v,\psi)
\leq{}&
-cC_{d,\tau}\iint_{\Gamma(x_0;\rho/2)\times \Gamma(x_0;\rho/2)}
\frac{|\log(v(x)+h)-\log(v(y)+h)|^2}
{|x-y|^{d+2\tau}}
\,\mathrm d\mu(x)\,\mathrm d\mu(y)\\
&+C\rho^{d-2\tau}
+C\rho^{N-2}
\frac{\mathcal T_\tau^\Gamma(u;\rho)}{h}.
\end{aligned}
\]

We set
\[
\begin{aligned}
\mathscr L_\rho(v,h):={}&
\int_{\Omega(x_0;\rho/2)}|\nabla\log(v+h)|^2\,\mathrm dx\\
&+\frac{C_{N,s}}{2}\iint_{\Omega(x_0;\rho/2)\times \Omega(x_0;\rho/2)}
\frac{|\log(v(x)+h)-\log(v(y)+h)|^2}
{|x-y|^{N+2s}}\,\mathrm dx\,\mathrm dy\\
&+\frac{C_{d,\tau}}{2}\iint_{\Gamma(x_0;\rho/2)\times \Gamma(x_0;\rho/2)}
\frac{|\log(v(x)+h)-\log(v(y)+h)|^2}
{|x-y|^{d+2\tau}}
\,\mathrm d\mu(x)\,\mathrm d\mu(y).
\end{aligned}
\]
H\"older's inequality and the definition of
$\mathscr D_u(\rho)$ give
\[
\frac{M_0}{h}
\left(
\int_{\Omega(x_0;\rho)}\alpha\,\mathrm dx
+\int_{\Gamma(x_0;\rho)}\beta\,\mathrm d\mu
\right)
\leq C\rho^{N-2}
\frac{\mathscr D_u(\rho)}{h}.
\]
The zeroth-order terms in $\mathcal{E}_{\mu}(v,\psi)$ are bounded in
absolute value by $\int_{\Omega(x_0;\rho)}\alpha\,\mathrm dx+\int_{\Gamma(x_0;\rho)}\beta\,\mathrm d\mu$,
since $0\leq v/(v+h)\leq1$ on the support. They are also bounded
by $C\rho^{N-2}\mathscr D_u(\rho)/h$, since $h\leq2M_0$.
Combining the estimates above and using $s<1$, $d-2\tau\geq N-2$, and $\rho\leq 1$,
we obtain
\[
\mathscr L_\rho(v,h)
\leq C\rho^{N-2}
\left(1+\frac{\mathscr D_u(\rho)}{h}\right),
\]
where $C>0$ is independent of $h$ and
$\varepsilon$.

In the large-oscillation case,
\eqref{eq:osc-large-regime} gives
$\mathscr D_u(\rho)/h\leq\varepsilon_0/\varepsilon$.
For $0<\varepsilon_0\leq\varepsilon$, this yields
\begin{equation}\label{eq:osc-log-energy}
\mathscr L_\rho(v,h)\leq C\rho^{N-2}.
\end{equation}

To estimate the lower level sets, we define
\[
\Theta:=\min\left\{
\left[\log\left(
\frac{\frac12\omega_\rho+h}{v^++h}
\right)\right]^+,L_\varepsilon\right\},
\qquad
L_\varepsilon:=
\log\left(\frac{\frac12+\varepsilon}{3\varepsilon}\right).
\]
Here $L_\varepsilon>0$.
The function defining $\Theta$ (including the positive-part operation on $v$) is globally Lipschitz and bounded. Thus $\Theta\in H^1(\Omega)$, and its trace is obtained by applying the same scalar function to $v|_{_{\Gamma}}$. No support restriction is imposed on $\Theta$.
On $\Omega(x_0;\rho/2)$, where $v\geq0$,
\[
|\nabla\Theta|
\leq|\nabla\log(v+h)|
\quad\text{a.e.},
\]
and \eqref{eq:osc-log-energy} gives
$\int_{\Omega(x_0;\rho/2)}|\nabla\Theta|^2\,\mathrm dx
\leq C\rho^{N-2}$.

The function $\Theta$ vanishes wherever
$v\geq\omega_\rho/2$. By
\eqref{eq:osc-half-measure}, the set
$H:=\Omega(x_0;2\vartheta\rho)\cap\{v\geq\omega_\rho/2\}$
satisfies $|H|\geq|\Omega(x_0;2\vartheta\rho)|/2$.
We apply \eqref{2.07} to $\Theta$ at $r=2\vartheta\rho$ with zero set $H$.
Since $Kr=\rho/2$, H\"older's inequality gives
\[
\|\nabla\Theta\|_{_{p,\Omega(x_0;Kr)}}
\leq C\rho^{N/p-N/2}\|\nabla\Theta\|_{_{2,\Omega(x_0;\rho/2)}}
\leq C\rho^{N/p-1}.
\]
As $N/p-1=N/P=d/Q$, it follows that
\[
\|\Theta\|_{_{P,\Omega(x_0;2\vartheta\rho)}}\leq C\rho^{N/P},
\qquad
\|\Theta|_{_{\Gamma}}\|_{_{Q,\Gamma(x_0;2\vartheta\rho)}}\leq C\rho^{d/Q}.
\]

At every point of $\Omega(x_0;2\vartheta\rho)$ at which $v\leq2h$, or of $\Gamma(x_0;2\vartheta\rho)$ at which $v|_{_{\Gamma}}\leq2h$, we have
$v+h\leq3\varepsilon\omega_\rho$, and hence
\[
\log\left(
\frac{\frac12\omega_\rho+h}{v+h}
\right)\geq L_\varepsilon.
\]
Therefore $\Theta=L_\varepsilon$ on the following sets:
\[
\widetilde A^\Omega(h):=\Omega(x_0;2\vartheta\rho)\cap\{v\leq2h\},
\qquad
\widetilde A^\Gamma(h):=\Gamma(x_0;2\vartheta\rho)\cap\{v|_{_{\Gamma}}\leq2h\}.
\]
It follows that
\[
L_\varepsilon^P|\widetilde A^\Omega(h)|\leq C\rho^N,
\qquad L_\varepsilon^Q\mu(\widetilde A^\Gamma(h))\leq C\rho^d.
\]

Setting
\[
\widetilde Z(h):=\frac{|\widetilde A^\Omega(h)|}{\rho^N}
+\frac{\mu(\widetilde A^\Gamma(h))}{\rho^d},
\]
we obtain
\[
\widetilde Z(h)\leq
C\left(L_\varepsilon^{-P}+L_\varepsilon^{-Q}\right)
=:G(\varepsilon)\longrightarrow0
\quad\text{as }\varepsilon\downarrow0.
\]

For $i\ge0$, we set
\[
r_i:=\vartheta\rho(1+2^{-i}),
\quad
\bar r_i:=\frac{r_i+r_{i+1}}{2},
\quad
\ell_i:=h(1+2^{-i}),
\quad
z_i:=(\ell_i-v)^+.
\]
Then $r_i-r_{i+1}=\vartheta\rho/2^{i+1}$,
$r_i-\bar r_i=\vartheta\rho/2^{i+2}$, and
$\ell_i-\ell_{i+1}=2^{-i-1}h$. We define
\[
A_i^\Omega(h):=\Omega(x_0;r_i)\cap\{v<\ell_i\},
\qquad
A_i^\Gamma(h):=\Gamma(x_0;r_i)\cap\{v|_{_{\Gamma}}<\ell_i\},
\]
with normalized measures
\[
a_i(h):=\frac{|A_i^\Omega(h)|}{\rho^N},
\qquad
b_i(h):=\frac{\mu(A_i^\Gamma(h))}{\rho^d}.
\]
These sets are nested since $r_i$ and $\ell_i$ decrease. Since $r_0=2\vartheta\rho$ and $\ell_0=2h$, we have $A_0^\Omega(h)\subseteq\widetilde A^\Omega(h)$ and $A_0^\Gamma(h)\subseteq\widetilde A^\Gamma(h)$.
We choose $\phi_i\in W_0^{1,\infty}(B(x_0;\bar r_i))$
such that $0\le\phi_i\le1$, $\phi_i=1$ on
$B(x_0;r_{i+1})$, and
$|\nabla\phi_i|\le C2^i(\vartheta\rho)^{-1}\le C_K2^i\rho^{-1}$.
We set $\psi_i:=-\phi_i^2z_i$. This test is admissible by the Lipschitz truncation and product identities above, with trace $-\phi_i^2(\ell_i-v|_{_{\Gamma}})^+$. Since
$\nabla z_i=-\nabla v\,\chi_{\{v<\ell_i\}}$,
Young's inequality gives
\[
\int_\Omega\nabla v\cdot\nabla\psi_i\,\mathrm dx
\ge\frac12\int_\Omega\phi_i^2|\nabla z_i|^2\,\mathrm dx
-C\int_\Omega z_i^2|\nabla\phi_i|^2\,\mathrm dx.
\]
As $0\le z_i\le2h$ on $\Omega(x_0;\rho)$ and
$\nabla\phi_i$ is supported in $\Omega(x_0;\bar r_i)$,
the last integral is bounded by
$CB^ih^2\rho^{N-2}a_i(h)$ for some fixed $B>1$.

We estimate the regional forms separately. By symmetry and
the support of $\psi_i$, the interior form reduces to
contributions in $\Omega(x_0;r_i)\times \Omega(x_0;r_i)$ and
$\Omega(x_0;\bar r_i)\times(\Omega\setminus \Omega(x_0;r_i))$,
with the symmetric contribution included.
On $\Omega(x_0;r_i)\times \Omega(x_0;r_i)$, Lemma~\ref{lem:trunc-cutoff-coercive},
applied to $-v$ at level $-\ell_i$, gives
\[
\begin{aligned}
&(v(x)-v(y))(\psi_i(x)-\psi_i(y))\ge
|\phi_i(x)z_i(x)-\phi_i(y)z_i(y)|^2
-z_i(x)z_i(y)|\phi_i(x)-\phi_i(y)|^2.
\end{aligned}
\]
Using
$|\phi_i(x)-\phi_i(y)|
\le C\min\{1,2^i|x-y|/\rho\}$
and $0\le z_i\le2h$ on $\Omega(x_0;\rho)$, we obtain
\[
\begin{aligned}
&\iint_{\Omega(x_0;r_i)\times \Omega(x_0;r_i)}
\frac{z_i(x)z_i(y)|\phi_i(x)-\phi_i(y)|^2}
{|x-y|^{N+2s}}\,\mathrm dx\,\mathrm dy
\le C2^{2si}h^2\rho^{N-2s}a_i(h)
\le CB^ih^2\rho^{N-2}a_i(h),
\end{aligned}
\]
where the last inequality follows from $s<1$ and
$\rho\le1$.

For the exterior contribution, we split
$\Omega\setminus \Omega(x_0;r_i)$ into
$\Omega(x_0;\rho)\setminus \Omega(x_0;r_i)$ and
$\Omega\setminus \Omega(x_0;\rho)$.
If $x\in\operatorname{supp}\phi_i$ and
$y\in \Omega(x_0;\rho)\setminus \Omega(x_0;r_i)$, then
$|x-y|\ge r_i-\bar r_i=:\delta_i=\vartheta\rho/2^{i+2}$.
Since $v\ge0$ on $\Omega(x_0;\rho)$ and
$v(x)<\ell_i\le2h$ whenever $z_i(x)>0$,
\[
\int_{|x-y|\ge\delta_i}|x-y|^{-N-2s}\,\mathrm dy
\le C\delta_i^{-2s}\le CB^i\rho^{-2s}.
\]
Thus this contribution is bounded by
$CB^ih^2\rho^{N-2}a_i(h)$.

For $y\in\Omega\setminus \Omega(x_0;\rho)$, the negative part of the exterior contribution is bounded by $\phi_i(x)^2 z_i(x)(v(x)+v^-(y))$, with $v^-$ as above. The term involving $v(x)$ satisfies the
preceding bound. Kernel comparison and the definition
of the interior tail give
\[
\begin{aligned}
&Ch|A_i^\Omega(h)|
\int_{\Omega\setminus B(x_0;\rho)}
\frac{v^-(y)}{|y-x_0|^{N+2s}}
\,\mathrm dy
\le Ch\rho^{N-2}\mathcal T_s(u;\rho)a_i(h).
\end{aligned}
\]
Consequently,
\[
\begin{aligned}
\mathcal{E}^{(s)}_{_{\Omega}}(v,\psi_i)
\ge{}&
cC_{N,s}\iint_{\Omega(x_0;r_i)\times \Omega(x_0;r_i)}
\frac{|\phi_i(x)z_i(x)-\phi_i(y)z_i(y)|^2}
{|x-y|^{N+2s}}\,\mathrm dx\,\mathrm dy
-CB^i\rho^{N-2}
\bigl(h^2+h\mathcal T_s(u;\rho)\bigr)a_i(h).
\end{aligned}
\]

On $\Gamma$, the same argument and the upper Ahlfors bound give

\[
\iint_{\Gamma(x_0;r_i)\times \Gamma(x_0;r_i)}
\frac{z_i(x)z_i(y)|\phi_i(x)-\phi_i(y)|^2}{|x-y|^{d+2\tau}}
\,\mathrm d\mu_x\,\mathrm d\mu_y
\leq CB^ih^2\rho^{d-2\tau}b_i(h)
\leq CB^ih^2\rho^{N-2}b_i(h),
\]
since $d-2\tau\geq N-2$ and $\rho\le1$.
For the contribution involving
$\Gamma(x_0;\rho)\setminus\Gamma(x_0;r_i)$, the separation
$|x-y|\ge\delta_i$, the upper Ahlfors bound,
and $\mu(\Gamma)<\infty$ give
\[
\int_{\Gamma\setminus\Gamma(x_0;r_i)}
|x-y|^{-d-2\tau}\,\mathrm d\mu_y
\le CB^i\rho^{-2\tau}.
\]
As in the interior estimate, the part containing $v(x)$ is also
bounded by $CB^ih^2\rho^{N-2}b_i(h)$.
For $y\in\Gamma\setminus\Gamma(x_0;\rho)$, kernel
comparison and the boundary tail yield

\[
\begin{aligned}
&Ch\mu(A_i^\Gamma(h))
\int_{\Gamma\setminus B(x_0;\rho)}
\frac{v^-(y)}{|y-x_0|^{d+2\tau}}\,\mathrm d\mu_y\\
&\qquad\leq Ch\rho^{N-2}\mathcal T_\tau^\Gamma(u;\rho)b_i(h),
\end{aligned}
\]

Hence,

\[
\mathcal{E}^{(\tau)}_{_{\Gamma}}(v,\psi_i)
\geq cC_{d,\tau}\iint_{\Gamma(x_0;r_i)\times \Gamma(x_0;r_i)}
\frac{|\phi_i(x)z_i(x)-\phi_i(y)z_i(y)|^2}{|x-y|^{d+2\tau}}
\,\mathrm d\mu_x\,\mathrm d\mu_y
-CB^i\rho^{N-2}\bigl(h^2+h\mathcal T_\tau^\Gamma(u;\rho)\bigr)b_i(h).
\]

In moving the zeroth-order terms of $\mathcal{E}_{\mu}(v,\psi_i)$
to the right-hand side of the estimate for the principal part, note that
$|v|\leq2M_0$ on the support of the test function. Together with
\eqref{eq:osc-v-equation}, their contribution is bounded by a constant
times the two integrals below. We recall $p_*:=1-1/r_1$ and $q_*:=1-1/r_2$ from the local configuration.
Since $z_i\le2h$, H\"older's inequality and
the definition of $\mathscr D_u(\rho)$ give

\[
M_0\int_{A_i^\Omega(h)}\alpha z_i\,\mathrm dx
\leq Ch\rho^{N-2}\mathscr D_u(\rho)a_i(h)^{p_*},
\qquad
M_0\int_{A_i^\Gamma(h)}\beta z_i\,\mathrm d\mu
\leq Ch\rho^{N-2}\mathscr D_u(\rho)b_i(h)^{q_*}.
\]

The exterior tail terms are bounded by
$CB^ih\rho^{N-2}\mathscr D_u(\rho)(a_i(h)+b_i(h))$.
In the present large-oscillation case,
$\mathscr D_u(\rho)\le\varepsilon_0\omega_\rho
=(\varepsilon_0/\varepsilon)h\le h$,
provided $\varepsilon_0\le\varepsilon$.

Combining these estimates and omitting the nonnegative
quadratic terms involving $\phi_i z_i$ in the two
regional energies, we obtain
\[
\int_\Omega\phi_i^2|\nabla z_i|^2\,\mathrm dx
\le CB^ih^2\rho^{N-2}
\bigl(a_i+b_i+a_i^{p_*}+b_i^{q_*}\bigr),
\]
where the dependence on $h$ is suppressed in the
last expression. Since
$|\nabla(\phi_i z_i)|^2
\le2\phi_i^2|\nabla z_i|^2+2z_i^2|\nabla\phi_i|^2$,
and $a_i,b_i\le1$ whenever $\widetilde Z(h)\le1$, the
linear terms are bounded by the fractional powers.
Thus
\begin{equation}\label{eq:osc7-iteration-energy-paper}
\int_\Omega|\nabla(\phi_i z_i)|^2\,\mathrm dx
\le CB^ih^2\rho^{N-2}
\bigl(a_i(h)^{p_*}+b_i(h)^{q_*}\bigr).
\end{equation}
Assumption~\eqref{A1}(c) gives
$p_*>(N-2)/N$ and $q_*>(N-2)/d$.

We now estimate the measures of the successive
level sets. The set
$H=\Omega(x_0;2\vartheta\rho)\cap\{v\ge\omega_\rho/2\}$
is contained in $\{\phi_i z_i=0\}$ for every $i$,
since $\ell_i\le2h<\omega_\rho/2$.
We apply \eqref{2.07} to $w_i:=\phi_i z_i$ at $2\vartheta\rho$ with the
same zero set $H$. Since $\nabla w_i$ is supported in $\Omega(x_0;\bar r_i)$,
H\"older's inequality gives
\[
\|\nabla w_i\|_{_{p,\Omega(x_0;\rho/2)}}
\leq C\rho^{N/p-N/2}\|\nabla w_i\|_{_{2,\Omega}}.
\]
On $A_{i+1}^\Omega(h)$ and its boundary counterpart, $\phi_i=1$ and
$z_i\geq 2^{-i-1}h$. Thus
\[
(2^{-i-1}h)^2|A_{i+1}^\Omega(h)|^{2/P}
\leq C\rho^{2N/P-(N-2)}\int_\Omega|\nabla w_i|^2\,\mathrm dx,
\]
\[
(2^{-i-1}h)^2\mu(A_{i+1}^\Gamma(h))^{2/Q}
\leq C\rho^{2d/Q-(N-2)}\int_\Omega|\nabla w_i|^2\,\mathrm dx.
\]
By \eqref{eq:osc7-iteration-energy-paper}, after dividing by the respective powers of $\rho$ and by $h^2$, we get
\[
a_{i+1}^{2/P},\; b_{i+1}^{2/Q}
\leq CB^i(a_i^{p_*}+b_i^{q_*}),
\]
where $B$ has been increased to absorb the factor $4^i$.
We set $\kappa_N:=P/2$ and $\kappa_d:=Q/2$. 
Raising these inequalities to the corresponding
powers and adjusting $C,B$, we obtain

\[
a_{i+1}\leq CB^i(a_i^{p_*\kappa_N}+b_i^{q_*\kappa_N}),
\qquad
b_{i+1}\leq CB^i(a_i^{p_*\kappa_d}+b_i^{q_*\kappa_d}).
\]

Since $p_*\kappa_N>1$, $q_*\kappa_d>1$ and $Q<P$, we have
$q_*\kappa_N>1$ and $(p_*\kappa_d)(q_*\kappa_N)>1$. We may therefore choose
$\lambda\in(1/(q_*\kappa_N),\min\{1,p_*\kappa_d\})$.
We set $Y_i(h):=a_i(h)^\lambda+b_i(h)$. Then
$a_i\leq Y_i^{1/\lambda}$ and $b_i\leq Y_i$, so
\[
a_{i+1}^\lambda\leq CB^i(Y_i^{p_*\kappa_N}+Y_i^{q_*\kappa_N\lambda})\indent\,\,\,\textrm{and}\indent\,\,\,
b_{i+1}\leq CB^i(Y_i^{p_*\kappa_d/\lambda}+Y_i^{q_*\kappa_d}).
\]

We define
\[
\delta_0:=\min\left\{
p_*\kappa_N-1,\,
q_*\kappa_N\lambda-1,\,
\frac{p_*\kappa_d}{\lambda}-1,\,
q_*\kappa_d-1
\right\}>0.
\]

For $Y_i(h)\leq1$, we obtain
$Y_{i+1}(h)\leq C_0B_0^iY_i(h)^{1+\delta_0}$.
By \cite[Lemma 4.1]{GAR-KIN22}, convergence follows if
\[
Y_0(h)\leq\nu_*:=\min\{1,C_0^{-1/\delta_0}B_0^{-1/\delta_0^2}\}.
\]

By these inclusions, the logarithmic estimate gives
\[
Y_0(h)\leq \widetilde Z(h)^\lambda+\widetilde Z(h)
\leq G(\varepsilon)^\lambda+G(\varepsilon),
\qquad G(\varepsilon)\to0
\quad\text{as }\varepsilon\downarrow0.
\]
We choose $\varepsilon_*\in(0,1/16)$ such that
$G(\varepsilon_*)^\lambda+G(\varepsilon_*)
\leq\min\{\nu_*,1\}$, and set
$h_*:=\varepsilon_*\omega_\rho$.
Then choose $0<\varepsilon_0\leq\varepsilon_*$ and define
$K_0:=\varepsilon_0^{-1}$ and $q_0:=1-\varepsilon_*$.
With these choices,
$a_i(h_*),b_i(h_*)\to0$ as $i\to\infty$.

Since $r_i>\vartheta\rho$ and $\ell_i>h_*$, we see that $\Omega(x_0;\vartheta\rho)\cap\{v<h_*\}\subset A_i^\Omega(h_*)$ and $\Gamma(x_0;\vartheta\rho)\cap\{v|_{_{\Gamma}}<h_*\}\subset A_i^\Gamma(h_*)$. As $a_i(h_*),b_i(h_*)\to0$, the definitions of
these quantities give
\[
|\Omega(x_0;\vartheta\rho)\cap\{v<h_*\}|=0,
\qquad
\mu(\Gamma(x_0;\vartheta\rho)\cap\{v|_{_{\Gamma}}<h_*\})=0.
\]
Hence $v\ge h_*=\varepsilon_*\omega_\rho$ almost
everywhere in $\Omega(x_0;\vartheta\rho)$ and $\mu$-almost
everywhere on $\Gamma(x_0;\vartheta\rho)$.

If $v=u-m_\rho$, then
$m_{\vartheta\rho}\ge m_\rho+\varepsilon_*\omega_\rho$
and $M_{\vartheta\rho}\le M_\rho$.
If $v=M_\rho-u$, then
$M_{\vartheta\rho}\le M_\rho-\varepsilon_*\omega_\rho$
and $m_{\vartheta\rho}\ge m_\rho$.
In either case,
\[
\operatorname{Osc}(u;\vartheta\rho)
\le (1-\varepsilon_*)\omega_\rho
=q_0\operatorname{Osc}(u;\rho).
\]
Combining this estimate with
\eqref{eq:osc7-small-regime-conclusion}
and choosing $C\ge(1-q_0)K_0$
proves \eqref{osc-ineq} for all $N\geq2$.
\end{proof}

\begin{proposition}
\label{prop:defect-control}
Assume \eqref{A1}--\eqref{A2}. Let $u\in H^1(\Omega)$ be the weak solution of \eqref{P01}. Let
$\hat u\in\mathcal V_c(\Omega;B(x_0;\rho))$ solve
\eqref{c-Existence-Elliptic} with the same data functional for $0<\rho<\rho_{\mathrm{loc}}$ and $\rho\leq\rho^{\ast}$, where $\rho^{\ast}$ is as in Theorem~\ref{bounded}(b). We put $\tilde u:=u-\hat u_{x_0,\rho}$, and let
\begin{equation*}\mathfrak D
:=
\sum_{i=0}^{N}\|f_i\|_{_{p_i,\Omega}}
+
\left[\mathfrak N_{_{\Omega}}^{\tilde s+\epsilon_{\tilde s},\tilde p}(\tilde f)\right]^{1/\tilde p}
+
\|g\|_{_{q,\Gamma}}
+
\left[\mathfrak N_{_{\Gamma}}^{\tilde\tau+\epsilon_{\tilde\tau},\tilde q}(\tilde g)\right]^{1/\tilde q}.\end{equation*}
We set
\[
R_*:=\frac12\min\{\rho_{\rm loc},\rho^*\},
\qquad
\zeta_0:=\min\left\{
2-2s,\,
2-\frac{N}{r_1},\,
d-N+2-\frac{d}{r_2}
\right\}>0,
\]
and $\sigma_0:=\min\{\theta,\zeta_0\}>0$,
where $\theta$ is as in Theorem \ref{bounded}(b).
Then there exists a constant $C>0$, independent of
$x_0$, $\rho$ and $u$, such that
\begin{equation}\label{eq:localized-tail}
\mathcal D_{\widetilde u}(\rho)
\leq C\left(
\rho^{\sigma_0}\mathfrak D+
\mathcal T^\Gamma_\tau(u;\rho)\right),
\end{equation}
for $0<\rho\leq R_*$. Consequently, with
$\vartheta=1/(4K)$ and the uniform constants of Lemma 5,
\begin{equation}\label{eq:osc-tail}
\operatorname{Osc}(u;\vartheta\rho)
\leq q_0\operatorname{Osc}(u;\rho)
+C\left(\rho^{\sigma_0}\mathfrak D+
\mathcal T^\Gamma_\tau(u;\rho)\right).
\end{equation}
Furthermore, there exist constants $\delta_H\in(0,1)$
and $C>0$, independent of $x_0$, $\rho$ and $u$, such that
\begin{equation}\label{eq:global-oscillation}
\operatorname{Osc}(u;\rho)
\leq C\mathfrak D\rho^{\delta_H},
\qquad
0<\rho\leq R_*,\quad x_0\in\overline{\Omega}.
\end{equation}
\end{proposition}

\begin{proof}
First, observe that $\tilde u$ is locally homogeneous in the precise
variational sense required by Lemma~\ref{oscillation}.  Indeed, for
every
$\varphi\in\mathcal V_c(\Omega;B(x_0;\rho))$, the weak formulation
for $u$ gives
\[
\mathcal{E}_{\mu}(u,\varphi)=\Psi(\varphi),
\]
whereas \eqref{c-Existence-Elliptic} gives
\[
\mathcal{E}_{\mu}(\hat u,\varphi)=\Psi(\varphi).
\]
Therefore
\begin{equation*}\mathcal{E}_{\mu}(\tilde u,\varphi)=0
\qquad
\text{for every }
\varphi\in\mathcal V_c(\Omega;B(x_0;\rho)).\end{equation*}
In particular, no multiplication of the fractional data
$\tilde f,\tilde g$ by characteristic functions is needed.

By Theorem~\ref{bounded}(a,b), and since
$\hat u\in\mathcal V_c(\Omega;B(x_0;\rho))$ is supported in the local ball, there exists a 
constant $C>0$ such that, with
\[
M_{\tilde u}:=\max\left\{
\|\tilde u\|_{_{\infty,\Omega}},
\|\tilde u|_{_{\Gamma}}\|_{_{\infty,\Gamma}}
\right\},
\]
we have
\begin{equation}\label{eq:tilde-global-bound}
M_{\tilde u}
\leq
C\mathfrak D.
\end{equation}
From \eqref{eq:tilde-global-bound} and the upper volume and Ahlfors estimates,
we obtain, as before,
\[
\mathcal T_s(\widetilde u;\rho)
\leq C\rho^{2-2s}\mathfrak D,
\qquad
\int_{\Gamma\setminus B(x_0;\rho)}
\frac{d\mu_y}{|y-x_0|^{d+2\tau}}
\leq C\rho^{-2\tau}.
\]

Since $\tilde u=u-\hat u_{x_0,\rho}$
and $\hat u_{x_0,\rho}=0$ outside $B(x_0;\rho)$,
also in the trace sense, the corresponding local
essential suprema and infima differ by at most $C\rho^\theta\mathfrak D$, by virtue of Theorem \ref{bounded}(b). Hence
\[
\begin{aligned}
\mathcal T^\Gamma_\tau(\widetilde u;\rho)
\,\leq\, \mathcal T^\Gamma_\tau(u;\rho)
+C\rho^{d-N+2-2\tau+\theta}\mathfrak D\,\leq\, \mathcal T^\Gamma_\tau(u;\rho)
+C\rho^\theta\mathfrak D,
\end{aligned}
\]
where we used $d-N+2-2\tau\geq0$ and $\rho\leq1$.

Moreover, the terms involving $\alpha$ and $\beta$
in $\mathcal D_{\widetilde u}(\rho)$ are bounded by
\[
C\left(\rho^{2-N/r_1}
+\rho^{d-N+2-d/r_2}\right)\mathfrak D.
\]
Thus, recalling \eqref{eq:osc-defect}, we obtain \eqref{eq:localized-tail}. Finally, applying Lemma \ref{oscillation} to $\tilde u$, and using
\[
\left|\operatorname{Osc}(\widetilde u;r)
-\operatorname{Osc}(u;r)\right|
\leq C\rho^\theta\mathfrak D,
\qquad r\in\{\rho,\vartheta\rho\},
\]
we arrive at \eqref{eq:osc-tail}.

If $d-N+2-2\tau>0$, then
\[
\mathcal T^\Gamma_\tau(u;\rho)
\leq C\rho^{d-N+2-2\tau}\mathfrak D,
\]
by Theorem \ref{bounded}(a). Hence
\eqref{eq:global-oscillation} follows from
\eqref{eq:osc-tail} and Lemma \ref{lemma4}.

It remains to consider the case $d-N+2-2\tau=0$.
We set
\[
\rho_j:=\vartheta^jR_*,
\qquad
\omega_j:=\operatorname{Osc}(u;\rho_j),
\qquad j\in\mathbb Z.
\]
By decomposing $\Gamma\setminus B(x_0;\rho_j)$
into the annuli determined by the radii $\rho_{j-k}$,
$k\geq0$, and using the upper Ahlfors estimate,
we obtain
\begin{equation}\label{eq:critical-tail-series}
\mathcal T^\Gamma_\tau(u;\rho_j)
\leq C\sum_{k=0}^{\infty}
\vartheta^{2\tau k}
(\omega_{j-k-1}-\omega_j).
\end{equation}
Indeed, both $(u-M_{\rho_j})_+$ and
$(m_{\rho_j}-u)_+$ on each corresponding annulus
are bounded by $\omega_{j-k-1}-\omega_j$.

We claim that, for suitable constants $C_0>0$
and $\delta_H\in(0,\min\{1,\sigma_0,2\tau\})$,
\begin{equation}\label{Claim1}
\omega_j\leq C_0\mathfrak D\vartheta^{j\delta_H},
\qquad j\geq0.
\end{equation}
By \eqref{3.82aMRL-AVS}, this inequality holds for all $j\leq0$
after choosing $C_0$ sufficiently large.

Suppose that the inequality \eqref{Claim1} holds up to an index $j$.
If
\[
\omega_j\leq C_0\mathfrak D
\vartheta^{(j+1)\delta_H},
\]
the desired conclusion follows from
$\omega_{j+1}\leq\omega_j$.
Otherwise, \eqref{eq:critical-tail-series} gives
\[
\mathcal T^\Gamma_\tau(u;\rho_j)
\leq CC_0\mathfrak D\vartheta^{j\delta_H}
\sum_{k=0}^{\infty}\vartheta^{2\tau k}
\left(\vartheta^{-(k+1)\delta_H}
-\vartheta^{\delta_H}\right).
\]
Since
\[
\sum_{k=0}^{\infty}\vartheta^{2\tau k}
\left(\vartheta^{-(k+1)\delta_H}
-\vartheta^{\delta_H}\right)
\stackrel{\delta_H\downarrow0}{\longrightarrow0},
\]
we may first choose $\delta_H$ sufficiently small, and then $C_0$ sufficiently large, so that
\[
q_0+
C\sum_{k=0}^{\infty}\vartheta^{2\tau k}
\left(\vartheta^{-(k+1)\delta_H}
-\vartheta^{\delta_H}\right)
+\frac{C R_*^{\sigma_0}}{C_0}
\leq\vartheta^{\delta_H}.
\]
Combining this inequality with
\eqref{eq:osc-tail}, we obtain
\[
\omega_{j+1}
\leq C_0\mathfrak D\vartheta^{(j+1)\delta_H}.
\]
From here, \eqref{Claim1} follows by induction.

Finally, by the monotonicity of the oscillation,
the estimate extends to every $0<\rho\leq R_*$,
yielding \eqref{eq:global-oscillation} and
completing the proof.
\end{proof}

\subsection{Proof of Theorem \ref{Holder-continuity}}\label{subsec3.3}
(a) The unique solvability of problem \eqref{P01} was established at the beginning of Subsection \ref{subsec3.1}.\\[2ex]
(b) Let $u\in H^1(\Omega)$ be the weak solution
of problem (1.1). By Proposition \ref{prop:defect-control}, there exist
constants $C>0$ and $\delta_H\in(0,1)$,
independent of $x_0$, $\rho$ and $u$, such that
\[
\operatorname{Osc}(u;\rho)
\leq C\mathfrak D\rho^{\delta_H},
\qquad
0<\rho\leq R_*,\quad x_0\in\overline{\Omega},
\]
The nested intervals $[m_\rho,M_\rho]$ have lengths tending to zero at every center, and therefore define a common representative $U(x_0)$. At almost every interior point it equals $u$ by Lebesgue differentiation; at $\mu$-almost every boundary point it equals $u|_{_{\Gamma}}$ by differentiation for the Ahlfors measure. If $0<|x-y|\leq R_*/2$, sufficiently small balls centered at either $x$ or $y$ are contained in $B(x;2|x-y|)$, so both representative values belong to the corresponding interval. Thus
\[
|U(x)-U(y)|\leq C\mathfrak D|x-y|^{\delta_H}.
\]
For $|x-y|>R_*/2$ the same inequality follows from \eqref{3.82aMRL-AVS}, after enlarging the constant. This proves $U\in C^{0,\delta}(\overline\Omega)$ and \eqref{Holder-norm} with $\delta:=\delta_H$, with the supremum norm also controlled by \eqref{3.82aMRL-AVS}.\\[2ex]
(c) By coercivity of the form $\mathcal{E}_{\mu}(\cdot,\cdot)$, in every dimension $N\geq2$ we have
\begin{equation}\label{i1}
\|u^-\|_{H^1(\Omega)}^2\leq c\,\mathcal{E}_{\mu}(u^-,u^-).
\end{equation}
We recall that $u^-=u^+-u$, and we also notice that the local parts of the expression $\mathcal{E}_{\mu}(u^+,u^-)$ vanish, while the nonlocal parts are nonpositive. More precisely,
\begin{equation}\label{i2}
\mathcal{E}_{\mu}(u^+,u^-)=\mathcal{E}^{(s)}_{_{\Omega}}(u^+,u^-)+\mathcal{E}^{(\tau)}_{_{\Gamma}}(u^+,u^-)\,\leq\,0.
\end{equation}
Therefore, using the fact that $\Psi(u^-)\geq0$ for $\Psi(\cdot)$ the linear continuous functional defined by \eqref{data-functional}, if $u\in H^1(\Omega)$ is a weak solution of problem \eqref{P01}, using \eqref{i2}, it holds that
\begin{equation}\label{i3}
\mathcal{E}_{\mu}(u^-,u^-)\,\leq\,-\mathcal{E}_{\mu}(u,u^-)=-\Psi(u^-)\,\leq\,0.
\end{equation}
Combining \eqref{i1} with \eqref{i3}, we infer that $u^-=0$ in $\Omega$ and $u^-|_{_{\Gamma}}=0$ over $\Gamma$. Since we are assuming the conditions in part (b) above, we have that $u\in C^{0,\delta}(\overline{\Omega})$, so we are led to the conclusion of part (c), completing the proof of the theorem.$\hfill\square$

\section{The Cauchy problem over \texorpdfstring{$C(\overline{\Omega})$}{C(Omega-bar)}}\label{sec4}

In this section we focus our attention on the solvability and global regularity theory of the homogeneous version of problem \eqref{P02}. Our main goal is to establish the second main result of the paper, namely, Theorem \ref{feller-semi}.

\subsection{Generation of holomorphic \texorpdfstring{$C_0$}{C0}-semigroups over \texorpdfstring{$L^p(\Omega)$}{Lp(Omega)}}\label{subsec4.1}

Let $A_{\mu}$ be the self-adjoint operator associated with the symmetric form $\mathcal{E}_{\mu}(\cdot,\cdot)$, and let $\{e^{-t A_{\mu}}\}_{t\geq0}$ be the $C_0$-semigroup on $L^2(\Omega)$ generated by $-A_{\mu}$. By the theory of forms, it follows that $\{e^{-tA_{\mu}}\}_{t\geq0}$ is analytic  and compact (\cite[Chapter XVII, Part A, Section 6]{DautrayLions92}).
Consequently, for each $u_0\in L^2(\Omega)$, the function
$u(t):=e^{-tA_{\mu}}u_0$ belongs to $C([0,\infty);L^2(\Omega))\cap
C^1((0,\infty);L^2(\Omega))$, with $u(t)\in D(A_{\mu})$ for $t>0$,
and solves the abstract Cauchy problem strongly for positive times
(and at $t=0$ in the strong sense if $u_0\in D(A_{\mu})$)
\begin{equation*}\left\{
     \begin{array}{ll}
       u_t=-A_{\mu}u\,\,\,\,\,\,\,\,\,\,\,\,\,\,\,\,\,\,\,\,\,\,\textrm{for}\,\,t\in(0,\infty);\\
       u(0)=u_0\,\,\,\,\,\,\,\,\,\,\,\,\,\,\,\,\,\,\,\,\,\,\textrm{in}\,\,\Omega.
     \end{array}
   \right.\end{equation*}
   If $u\in H^1(\Omega)$, then clearly $u\wedge 1:=\min\{1,u\}\in H^1(\Omega)$, and a routine calculation shows that $\mathcal{E}_{\mu}(u\wedge1,u\wedge1)\,\leq\,\mathcal{E}_{\mu}(u,u)$, and thus by the Beurling--Deny criterion (e.g. \cite[Theorem 1.3.3]{DAV}), we infer that $\{e^{-tA_{\mu}}\}_{t\geq0}$ is $L^{\infty}$-contractive.

    Furthermore, from Davies \cite[Theorem 1.4.1 and Theorem 1.4.2]{DAV}, one sees that $\{e^{-tA_{\mu}}\}_{t\geq0}$ extrapolates to a family of semigroups $\{e^{-tA_{p,\mu}}\}_{t\geq0}$ of contractions over $L^p(\Omega)$ for all $p\in[1,\infty]$, with the following properties:
   \begin{enumerate}
\item $\{e^{-tA_{p,\mu}}\}_{t\geq0}$ are strongly continuous whenever $p\in[1,\infty)$;
\item $\{e^{-tA_{p,\mu}}\}_{t\geq0}$ are holomorphic if $p\in(1,\infty)$;
\item $\{e^{-tA_{p,\mu}}\}_{t\geq0}$ are consistent in the sense that $e^{-tA_{p,\mu}}u=e^{-tA_{q,\mu}}u$ for each $u\in L^p(\Omega)\cap L^q(\Omega)$;
\item $\{e^{-tA_{p,\mu}}\}_{t\geq0}$ are self-adjoint in the sense that $\left(e^{-tA_{p,\mu}}\right)^{\ast}=e^{-tA_{p',\mu}}$ for every $p\in[1,\infty)$, for $p'$ the conjugate of $p$.
   \end{enumerate}

Since the form $\mathcal{E}_{\mu}(\cdot,\cdot)$ is coercive, recalling \eqref{2.03}, we see that
\begin{equation*}\|u\|^2_{_{2^{\ast}_{N},\Omega}}\,\leq\,c\,\mathcal{E}_{\mu}(u,u),\indent\indent\indent\textrm{for all}\,\,u\in H^1(\Omega),\end{equation*}
for some constant $c>0$ (which may vary from line to line), where we recall the definition of $2^{\ast}_N$ given in \eqref{pN-pd}. Since $\{e^{-tA_{\mu}}\}$ is $L^{\infty}$-contractive, if $N>2$, one gets from \cite[Theorem 6.4]{OUHA05} that
\begin{equation}\label{k02}
\left\|e^{-tA_{\mu}}\right\|_{_{\mathcal{L}\left(L^2(\Omega);L^{\infty}(\Omega)\right)}}\,\leq\,c\,t^{-\frac{N}{4}},\indent\indent\indent\textrm{for all}\,\,t\in(0,2].
\end{equation}
By duality (for the case $N>2)$, we immediately have
\begin{equation}\label{k03}
\left\|e^{-tA_{\mu}}\right\|_{_{\mathcal{L}\left(L^1(\Omega);L^{2}(\Omega)\right)}}\,\leq\,c\,t^{-\frac{N}{4}},\indent\indent\indent\textrm{for every}\,\,t\in(0,2],
\end{equation}
and thus a combination of \eqref{k02} and \eqref{k03} (with $N>2$) gives that
\begin{equation}\label{k04}
\left\|e^{-tA_{\mu}}\right\|_{_{\mathcal{L}\left(L^1(\Omega);L^{\infty}(\Omega)\right)}}\,\leq\,c\,t^{-\frac{N}{2}},\indent\indent\indent\textrm{for all}\,\,t\in(0,2].
\end{equation}
We recall that in this case, for $N>2$, inequality \eqref{k04} is equivalent to the following Nash inequality: 
\begin{equation*}\left\|u\right\|^{2+\frac{4}{N}}_{_{2,\Omega}}\,\leq\,c\,\mathcal{E}_{\mu}(u,u)\|u\|^{\frac{4}{N}}_{_{1,\Omega}},\indent\indent\indent\textrm{for all}\,\,u \in H^1(\Omega)\end{equation*}
(see \cite{COUL96}). For the case $N=2$, using the embedding $W^{1,1}(\Omega)\hookrightarrow L^2(\Omega)$, applied to $v=|u|^2$ gives
$$\|u\|^2_{_{4,\Omega}}
\,\leq\,c\left(\|u\|_{_{2,\Omega}}\|\nabla u\|_{_{2,\Omega}}+\|u\|^2_{_{2,\Omega}}\right)\,\leq\,c\|u\|_{_{2,\Omega}}\|u\|_{_{H^1(\Omega)}}.$$ By the well known interpolation argument, $\|u\|_{_{2,\Omega}}\leq\|u\|^{1/3}_{_{1,\Omega}}\|u\|^{2/3}_{_{4,\Omega}}$, so inserting this above and using \eqref{coercive-form}, we obtain the Nash inequality in the case $N=2$. Hence, by \cite{COUL96}, \eqref{k04} also holds for $N=2$. Then, by interpolation and contractivity, $\|e^{-tA_{\mu}}v\|^2_{_{2,\Omega}}\leq \|e^{-tA_{\mu}}v\|_{_{1,\Omega}}\|e^{-tA_{\mu}}v\|_{_{\infty,\Omega}}\leq c\,t^{-N/2}\|v\|^2_{_{1,\Omega}}$ for each $v\in L^2(\Omega)$, which gives \eqref{k03} for the case $N=2$, and \eqref{k02} follows for $N=2$ by duality. Furthermore, by the Dunford--Pettis theorem, one deduces that $\{e^{-tA_{\mu}}\}$ is given by a kernel $p_{\mu}(t,x,y)$ with
$$e^{-tA_{\mu}}w=\displaystyle\int_{\Omega}p_{\mu}(t,x,y)w(y)\,\mathrm{d}y\,\,\,\,\,\,\textrm{for a.e.}\,\,x\in\Omega,\,\,\,\textrm{and for}\,\,w\in L^2(\Omega),$$
fulfilling the inequality
\begin{equation*}p_{\mu}(t,x,y)\,\leq\,c\,t^{-\frac{N}{2}},\indent\indent\indent\textrm{for all}\,\,t\in(0,2].\end{equation*}
Now, if $\mathcal{E}_{_{N}}(\cdot,\cdot):=\mathcal{E}^{(s)}_{_{\Omega}}(\cdot,\cdot)+\mathcal{E}^{(\tau)}_{_{\Gamma}}(\cdot,\cdot)$ denotes the nonlocal part of the form $\mathcal{E}_{\mu}(\cdot,\cdot)$, $\mathcal{E}_{_{L}}(\cdot,\cdot):=\mathcal{E}_{\mu}(\cdot,\cdot)-\mathcal{E}_{_{N}}(\cdot,\cdot)$ denotes the corresponding local part of $\mathcal{E}_{\mu}(\cdot,\cdot)$, and $\mathcal{E}^{(0)}_{_X}(\cdot,\cdot):=\mathcal{E}_{_X}(\cdot,\cdot)-\Lambda_{\alpha,\beta}(\cdot,\cdot)$ for $X\in\{\mu,L\}$, where
$$\Lambda_{\alpha,\beta}(u,v):=\displaystyle\int_{\Omega}\alpha uv\,\mathrm{d}x+\displaystyle\int_{\Gamma}\beta uv\,\mathrm{d}\mu,$$
write $A_{_L}$, $A^{(0)}_{_X}$ the corresponding operators, $e^{-tA_{_L}}$, $e^{-tA^{(0)}_{_X}}$ the corresponding semigroups, and $p_{_L}(\cdot,\cdot,\cdot)$, $p^{(0)}_{_X}(\cdot,\cdot,\cdot)$ kernels. It is easy to see that the forms $\mathcal{E}_{_{L}}(\cdot,\cdot)$, $\mathcal{E}^{(0)}_{_X}(\cdot,\cdot)$ are closed, positive, symmetric, sub-Markovian, and densely defined on $L^2(\Omega)$. Obviously, the semigroups $e^{-tA_{_L}},\,e^{-tA^{(0)}_{_L}}$ satisfy all the conditions mentioned above for $e^{-tA_{\mu}}$. In fact, in the conservative case, the preceding Nash inequality
holds with $\mathcal{E}_{_X}^{(0)}(u,u)+\|u\|_{2,\Omega}^{2}$
in place of $\mathcal{E}_{\mu}(u,u)$, for $X\in\{\mu,L\}$.
Consequently, applying the same arguments to the shifted
operator $A_{X}^{(0)}+I$, we obtain the corresponding
estimates \eqref{k02}--\eqref{k04} for $e^{-tA_{X}^{(0)}}$,
since $t\in(0,2]$. Furthermore, following \cite[proof of Theorem 4.4.]{AR-ELST97}, we get that the kernels $p_{_L}(\cdot,\cdot,\cdot),\,p^{(0)}_{_L}(\cdot,\cdot,\cdot)$ fulfill Gaussian estimates in the sense that there exist constants $\varsigma_1,\,\varsigma_2>0$ such that
\begin{equation}\label{Gaussian}
p_{_L}(t,x,y)\,\leq\,c\,t^{-\frac{N}{2}}e^{-\frac{|x-y|^2}{4\varsigma_1 t}}\indent\textrm{and}\indent p^{(0)}_{_L}(t,x,y)\,\leq\,c\,t^{-\frac{N}{2}}e^{-\frac{|x-y|^2}{4\varsigma_2 t}},\indent\indent\indent\textrm{for all}\,\,t\in(0,2],
\end{equation}
and thus an application of \cite[Corollary 7.5]{OUHA05} implies that $\{e^{-tA_{_L}}\}_{t\geq0},\,\{e^{-tA^{(0)}_{_L}}\}_{t\geq0}$ can be extended to bounded holomorphic $C_0$-semigroups of angle $\pi/2$ over $L^p(\Omega)$ for any $p\in[1,\infty)$.\\
\indent On the other hand, the presence of a nonlocal fractional-type structure of the operator $\mathcal{L}_{_{\Omega}}:=-\Delta+(-\Delta)^s_{_{\Omega}}$ implies that the kernels $p_{\mu}(\cdot,\cdot,\cdot)$, $p^{(0)}_{\mu}(\cdot,\cdot,\cdot)$ cannot enjoy Gaussian estimates. In fact, if one takes $u,\,v\in C^{\infty}(\overline{\Omega})$ nonnegative functions with separated disjoint supports, then $\mathcal{E}_{\mu}(u,v)=\mathcal{E}^{(0)}_{\mu}(u,v)=\mathcal{E}_{_N}(u,v)<0$, which justifies the failure of Gaussian estimates in this case. In the case of pure fractional operators, recently, a sort of {\it nonlocal Gaussian estimates} have been obtained in \cite{G-M-S-AVS24}, which implies that the semigroup of the fractional Wentzell-type operator considered in \cite{G-M-S-AVS24} is analytic of angle $\pi/2$ over $L^1(\Omega)$ (e.g. \cite{G-M-S-AVS24}). However, as argued in \cite{BAR-GRIG-KUM09}, a local-to-nonlocal operator of type $\mathcal{L}_{_{\Omega}}:=-\Delta+(-\Delta)^s_{_{\Omega}}$ may not fulfill nonlocal Gaussian estimates.\\
\indent Our task now is to establish analyticity of the semigroup $\{e^{-tA_{1,\mu}}\}_{t\geq0}$ on $L^1(\Omega)$. To achieve this, following the discussion above, we need an alternative approach. We begin with the following result of general nature.

\begin{theorem}\label{conditions-L1}
Let $\{S(t)\}_{t\geq0},\,\{T(t)\}_{t\geq0}$ be positive consistent contraction $C_0$-semigroups on $L^2(\Omega)$ and $L^1(\Omega)$, and assume that the following conditions are met for $t\in(0,2]$.
\begin{enumerate}
    \item[(B1)] $T$ satisfies the inequalities \eqref{k02}--\eqref{k04};
    \item[(B2)] $\|S(t)-T(t)\|_{_{\mathcal{L}\left(L^2(\Omega);L^{2}(\Omega)\right)}}\,\leq\,ct^{\delta_1}$ for some $\delta_1>0$;
    \item[(B3)] $\mathrm{ess}\displaystyle\sup_{y\in\Omega}\displaystyle\int_{\Omega\setminus B(y;\rho\sqrt{t})}p_{_V}(t,x,y)\,\mathrm{d}x\,\leq\,c\rho^{-\delta_2}$ for some constant $\delta_2>0$, whenever $\rho\geq1$, where $p_{_V}(\cdot,\cdot,\cdot)$ denotes the kernel associated with the semigroup $V\in\{S,T\}$.
\end{enumerate}
Then,
\begin{equation}\label{L1-00}
\|S(t)-T(t)\|_{_{\mathcal{L}\left(L^1(\Omega);L^{1}(\Omega)\right)}}\,\leq\,ct^{\varepsilon}\indent\textrm{for all}\,\,t\in(0,1],\,\,\,\textrm{where}\,\,\varepsilon:=2\delta_1\delta_2(N+2\delta_2)^{-1}.
\end{equation}
\end{theorem}

\begin{proof}
    We fix $t\in(0,1]$, and let us take first $h\in L^1(\Omega)\cap L^2(\Omega)$ with $\textrm{supp}[h]\subseteq\Omega(y;\sqrt{t})$. Using H\"older's inequality together with the conditions (B1) and (B2), and choosing $\rho\geq4$, we infer that
    \begin{equation}\label{L1-01}
        \left\|\chi_{_{\Omega(y;\rho\sqrt{t})}}\mathfrak{L}(t)T(t)h\right\|_{_{1,\Omega}}\,\leq\,|\Omega(y;\rho\sqrt{t})|^{1/2}\|\mathfrak{L}(t)\|_{_{\mathcal{L}\left(L^2(\Omega);L^{2}(\Omega)\right)}}\|T(t)h\|_{_{2,\Omega}}\,\leq\,c\,\rho^{N/2}t^{\delta_1}\|h\|_{_{1,\Omega}},
    \end{equation}
    where $\mathfrak{L}(t):=S(t)-T(t)$.\\
    \indent We now verify the case outside $\Omega(y;\rho\sqrt{t})$. In fact, since, $\mathfrak{L}(t)T(t)=S(t)T(t)-T(2t)$, the positivity of the semigroups implies that
    $$|\mathfrak{L}(t)T(t)h|\,\leq\,S(t)T(t)|h|+T(2t)|h|.$$
    Since $|x-y'|\geq(\rho-1)\sqrt{t}$ whenever $y'\in\textrm{supp}[h]$ and $x\notin\Omega(y;\rho\sqrt{t})$, from (B3) it holds that
    \begin{equation}\label{L1-02}
\left\|\chi_{_{\Omega\setminus\Omega(y;\rho\sqrt{t})}}T(2t)|h|\right\|_{_{1,\Omega}}\,\leq\,c\,\rho^{-\delta_2}\|h\|_{_{1,\Omega}}.
    \end{equation}
    For the remaining term, we write $\mathfrak{h}:=T(t)|h|$. Then, by contractivity with (B3), one has
    \begin{equation}\label{L1-03}
\left\|\chi_{_{\Omega\setminus\Omega(y;\rho\sqrt{t})}}S(t)\mathfrak{h}\chi_{_{\Omega\setminus\Omega(y;\rho\sqrt{t}/2)}}\right\|_{_{1,\Omega}}\,\leq\,\left\|\mathfrak{h}\chi_{_{\Omega\setminus\Omega(y;\rho\sqrt{t}/2)}}\right\|_{_{1,\Omega}}\,\leq\,c\,\rho^{-\delta_2}\|h\|_{_{1,\Omega}}.
    \end{equation}
    For the case $\mathfrak{h}\chi_{_{\Omega(y;\rho\sqrt{t}/2)}}$, we observe that each initial point is at distance of at least $\rho\sqrt{t}/2$ from the exterior, and hence the tail of $S$ yields the same bound as in \eqref{L1-03}, and consequently,
    \begin{equation}\label{L1-04}
\left\|\chi_{_{\Omega\setminus\Omega(y;\rho\sqrt{t})}}\mathfrak{L}(t)T(t)h\right\|_{_{1,\Omega}}\,\leq\,c\,\rho^{-\delta_2}\|h\|_{_{1,\Omega}}.
    \end{equation}
    By density, one sees that \eqref{L1-01} and \eqref{L1-04} hold for all $h\in L^1(\Omega)$ with the indicated support restriction, so, by partitioning $\Omega$ into disjoint measurable sets of diameter at most $\sqrt{t}$, from \eqref{L1-01} and \eqref{L1-04} we conclude that
    \begin{equation}\label{L1-05}
\left\|\mathfrak{L}(t)T(t)\right\|_{_{\mathcal{L}\left(L^1(\Omega);L^{1}(\Omega)\right)}}\,\leq\,c(t^{\delta_1}\rho^{N/2}+\rho^{-\delta_2}).
    \end{equation}
    Choosing $\rho=4t^{^{-\frac{2\delta_1}{N+2\delta_2}}}\geq 4$ in \eqref{L1-05} (since $t\in(0,1]$), we infer that $\left\|\mathfrak{L}(t)T(t)\right\|_{_{\mathcal{L}\left(L^1(\Omega);L^{1}(\Omega)\right)}}\,\leq\,c\,t^{\varepsilon}$. To complete the proof, for each $\xi\in[0,\infty)$, we easily get the exact identity $$\mathfrak{L}(2\xi)=S(\xi)\mathfrak{L}(\xi)+\mathfrak{L}(\xi)T(\xi).$$
    Taking $t\in(0,1]$, $h\in L^1(\Omega)$, and recalling the $L^1$-contractivity of $S$, we use the above equality together with \eqref{L1-05} (under the specific choice of $\rho$), and we iterate over $\xi=t/2,\,t/4,\ldots, t/2^n$ to arrive at
    \begin{equation}\label{L1-06}
\left\|\mathfrak{L}(t)h\right\|_{_{1,\Omega}}\,\leq\,c\,t^{\varepsilon}\|h\|_{_{1,\Omega}}\displaystyle\sum^n_{i=1}2^{-\varepsilon i}+\left\|\mathfrak{L}(2^{-n}t)h\right\|_{_{1,\Omega}}\,\leq\,\frac{2^{\varepsilon}c}{2^{\varepsilon}-1}\,t^{\varepsilon}\|h\|_{_{1,\Omega}}+\left\|\mathfrak{L}(2^{-n}t)h\right\|_{_{1,\Omega}}.
    \end{equation}
    From the strong continuity of $\{S(t)\}_{t\geq0},\,\{T(t)\}_{t\geq0}$, we observe that $\left\|\mathfrak{L}(2^{-n}t)h\right\|_{_{1,\Omega}}\stackrel{n\rightarrow\infty}{\longrightarrow}0$, so passing to the limit and taking the supremum over the unit ball, we are led to \eqref{L1-00}, as desired.
\end{proof}

\indent We are now ready to establish the $L^1$-analyticity of $\{e^{-tA_{1,\mu}}\}_{t\geq0}$.

\begin{theorem}\label{L1-analyticity}
    Assume \eqref{A1}. Then the $C_0$-semigroup
$\{e^{-tA_{1,\mu}}\}_{t\geq0}$ is analytic
of angle $\pi/2$ over $L^1(\Omega)$.
\end{theorem}

\begin{proof}
    As mentioned previously, the $C_0$-semigroups $\{e^{-tA_{\mu}}\}_{t\geq0}$, $\{e^{-tA_{_L}}\}_{t\geq0}$ are contractive and consistent over $L^1(\Omega)$ and $L^2(\Omega)$, and fulfill the inequalities \eqref{k02}--\eqref{k04}. Therefore, condition (B1) of Theorem \ref{conditions-L1} holds for both semigroups. We recall that $\{e^{-tA_{_L}}\}_{t\geq0}$ is analytic of angle $\pi/2$ over $L^1(\Omega)$, so, by letting $S(t):=e^{-tA_{_L}}$ and $T(t):=e^{-tA_{\mu}}$ in Theorem \ref{conditions-L1}, if conditions (B2) and (B3) also hold, then the conclusion of the theorem follows. In fact, if (B2) and (B3) are proved, then \eqref{L1-00} holds, and since $(0,\infty)\subseteq\rho(-A_{1,\mu})\cap\rho(-A_{_{1,L}})$, an application of \cite[Corollary 3.2]{KROL-2009} gives our desired conclusion. Therefore, our task is to show that conditions (B2) and (B3) of Theorem \ref{conditions-L1} also hold.\\
    \indent To verify the validity of (B2) in Theorem \ref{conditions-L1} for our specific problem, we first assume that $\tau<(d-N+2)/2$. Given $A\in\{A_{\mu},A_{_L}\}$ and $\mathcal{E}\in\{\mathcal{E}_{\mu},\mathcal{E}_{_L}\}$, as in \cite[Chapter 1]{OUHA05}, one clearly has $D((I+A)^{1/2})=H^1(\Omega)$, with $\|(I+A)^{1/2}v\|^2_{_{2,\Omega}}=\mathcal{E}(v,v)+\|v\|^2_{_{2,\Omega}}$, which defines an equivalent norm for $H^1(\Omega)$. Thus, given $t\in(0,2]$, the spectral theorem gives that
    \begin{equation}\label{AL1-01}
\|(1+A)^{1/2}e^{-tA}\|_{_{\mathcal{L}\left(L^2(\Omega);L^{2}(\Omega)\right)}}\,\leq\,\displaystyle\sup_{\lambda\in[0,\infty)}\left[(1+\lambda)^{1/2}e^{-t\lambda}\right]\,\leq\,1+(2et)^{-1/2}\,\leq\,c\,t^{-1/2},
    \end{equation}
    where we have used the elementary inequality $(1+\lambda)^{1/2}\leq1+\sqrt{\lambda}$ for each $\lambda\in[0,\infty)$. But \eqref{AL1-01} implies that
    \begin{equation}\label{AL1-02}
\|e^{-tA}\|_{_{\mathcal{L}\left(L^2(\Omega);H^{1}(\Omega)\right)}}\,\leq\,c\,t^{-1/2}.
    \end{equation}
    Letting $\theta:=\max\{s,\tau+(N-d)/2\}<1$, selecting $\zeta\in(\theta,1)$, and writing $\delta:=1-\zeta$, we recall the following interpolation inequality $$\|v\|_{_{H^{\zeta}(\Omega)}}\leq c\|v\|^{1-\zeta}_{_{2,\Omega}}\|v\|^{\zeta}_{_{H^1(\Omega)}},$$ valid for each $v\in H^1(\Omega)$ due to the fact that $\Omega$ is a locally uniform domain (e.g. \cite{JON,JO-WAL}, and interpolation of both extension bounds). Using this together with the $L^2$-contractivity of the semigroup and \eqref{AL1-02} entails that
    \begin{equation}\label{AL1-03}
\|e^{-tA}w\|_{_{H^{\zeta}(\Omega)}}\,\leq\,c\,t^{-\zeta/2}\|w\|_{_{2,\Omega}}.
    \end{equation}

    We now formulate a weak form version of the classical Duhamel comparison argument (e.g. \cite{OUHA05}). For this, given $t\in(0,2]$ and $v,\,w\in L^2(\Omega)$, we define the function $F:[0,t]\rightarrow\mathbb{R}$ by: $$F(\xi):=\left\langle e^{-\xi A_{\mu}}v,\,e^{-(t-\xi)A_{_L}}w\right\rangle.$$ Since both semigroups are strongly continuous, by spectral differentiability, one sees that $F\in C[0,t]\cap C^1(0,t)$ with $e^{-\xi A_{\mu}}v\in D(A_{\mu})$ and $e^{-(t-\xi)A_{_L}}w\in D(A_{_L})$ whenever $\xi\in(0,t)$. Moreover,
    \begin{equation}\label{AL1-04}
F'(\xi)=-\mathcal{E}_{\mu}(e^{-\xi A_{\mu}}v,\,e^{-(t-\xi)A_{_L}}w)+\mathcal{E}_{_L}(e^{-\xi A_{\mu}}v,\,e^{-(t-\xi)A_{_L}}w)=-\mathcal{E}_{_N}(e^{-\xi A_{\mu}}v,\,e^{-(t-\xi)A_{_L}}w).
    \end{equation}
    On the other hand, the nonlocal form $\mathcal{E}_{_N}(\cdot,\cdot)$ is continuous on $H^{\zeta}(\Omega)$ (since $\zeta>s$, and the trace maps $H^{\zeta}(\Omega)$ into $H^{\zeta-(N-d)/2}(\Gamma)\subseteq H^{\tau}(\Gamma)$ because $\zeta>\tau+(N-d)/2$; see \cite{JO-WAL}), which, together with \eqref{AL1-03}, gives that
    \begin{equation}\label{AL1-05}
|F'(\xi)|\,\leq\,c\,\xi^{-\zeta/2}(t-\xi)^{-\zeta/2}\|v\|_{_{2,\Omega}}\|w\|_{_{2,\Omega}}.
    \end{equation}
    Recalling that $\zeta/2<1$, one sees that the right-hand side in \eqref{AL1-05} lies in $L^1(0,t)$. Now we integrate over $[a,t-a]$ for $a\in(0,t/2)$, let $a\rightarrow0^+$, we use the strong continuity of the semigroups over the corresponding endpoints, the self-adjointness of $\{e^{-tA_{_L}}\}_{t\geq0}$, and absolute integrability, to obtain that
    \begin{equation}\label{AL1-06}
\left\langle (e^{-tA_{\mu}}-e^{-tA_{_L}})v,w\right\rangle=-\displaystyle\int^t_0\mathcal{E}_{_N}(e^{-\xi A_{\mu}}v,\,e^{-(t-\xi)A_{_L}}w)\,\mathrm{d}\xi.
    \end{equation}
    Letting $\xi=tr$ for $r\in(0,1)$ and inserting \eqref{AL1-05} into \eqref{AL1-06}, we arrive at
    \begin{equation}\label{AL1-07}
\left|\left\langle (e^{-tA_{\mu}}-e^{-tA_{_L}})v,w\right\rangle\right|\,\leq\,c\|v\|_{_{2,\Omega}}\|w\|_{_{2,\Omega}}t^{1-\zeta}\displaystyle\int^1_0r^{-\zeta/2}(1-r)^{-\zeta/2}\,\mathrm{d}r=c\frac{G((1+\delta)/2)^2}{G(1+\delta)}\|v\|_{_{2,\Omega}}\|w\|_{_{2,\Omega}}t^{\delta},
    \end{equation}
    where we recall that $G(\cdot)$ denotes the classical gamma function. Taking the supremum over all $v,\,w\in L^2(\Omega)$ whose $L^2$-norm does not exceed $1$ shows that $\left\|e^{-tA_{\mu}}-e^{-tA_{_L}}\right\|_{_{\mathcal{L}\left(L^2(\Omega);L^{2}(\Omega)\right)}}\,\leq\,c\,t^{\delta}$, which implies that condition (B2) of Theorem \ref{conditions-L1} holds. An analogous procedure also shows that $\left\|e^{-tA^{(0)}_{\mu}}-e^{-tA^{(0)}_{_L}}\right\|_{_{\mathcal{L}\left(L^2(\Omega);L^{2}(\Omega)\right)}}\,\leq\,c\,t^{\delta}$.
    
We point out that the strict inequality $\tau<(d-N+2)/2$
is essential to the preceding comparison argument. In fact,
if $\tau=(d-N+2)/2$, then $\theta=1$, so that the choice
of $\zeta\in(\theta,1)$ is no longer possible. At this
critical value, $\mathcal E_{_N}(\cdot,\cdot)$ is still
continuous on $H^1(\Omega)$, and thus, by \eqref{AL1-02} and
\eqref{AL1-06}, one obtains
\[
\begin{aligned}
\left|\left\langle
(e^{-tA_\mu}-e^{-tA_L})v,w
\right\rangle\right|
\,\leq\, c\|v\|_{_{2,\Omega}}\|w\|_{_{2,\Omega}}
\int_0^t\xi^{-1/2}(t-\xi)^{-1/2}\,\mathrm{d}\xi
=c\pi\|v\|_{_{2,\Omega}}\|w\|_{_{2,\Omega}}.
\end{aligned}
\]
This estimate does not yield a positive power of $t$,
so that condition (B2) in Theorem \ref{conditions-L1} cannot be deduced
in this way. Moreover, at the critical value, the
boundary energy scales as $r^{d-2\tau}=r^{N-2}$,
which is precisely the scaling of the local Dirichlet
energy. Hence, the boundary term can no longer be
treated as a lower-order perturbation in the above
argument. To establish analyticity at the critical
value, we shall instead derive sectorial resolvent
estimates for $A_\mu$, which we do at the end of the proof.

    It remains to verify the fulfillment of (B3) in Theorem \ref{conditions-L1} for the given local-to-nonlocal problem. To achieve this, we will follow an approach motivated by the results in \cite{Barlow-Bass-Chen-Kassmann-2009,CHEN-KUM08}. In our case, we also need to deal with a boundary jump-type operator, so we follow a dyadic argument based on the Gaussian estimates (for the local kernels) and the condition (B2) proved above. To begin, integrating \eqref{Gaussian} on $|x-y|>\rho\sqrt{t}$ implies that
    $$\displaystyle\int_{\Omega\setminus\Omega(y;\rho\sqrt{t})}p_{_L}(t,x,y)\,\mathrm{d}x\,\leq\,c\displaystyle\int^{\infty}_{\rho}r^{N-1}e^{-c'r^2}\,\mathrm{d}r\,\leq\,c\,e^{-c''\rho^2},$$ for some constants $c',\,c''>0$ (which can vary from line to line), from where one deduces that condition (B3) in Theorem \ref{conditions-L1} holds for the kernel associated with the semigroup $\{e^{-tA_{_L}}\}_{t\geq0}$ (for every $\delta_2>0$) and $\delta_1=\delta$.\\
    \indent For the semigroup $\{e^{-tA_{\mu}}\}_{t\geq0}$, by the standard form criterion in \cite[Chapter 2]{OUHA05}, the following domination property holds:
    \begin{equation}\label{domination}
    0\,\leq\,e^{-tA_{\mu}}w\,\leq\,e^{-tA^{(0)}_{\mu}}w\indent\indent\textrm{whenever}\,\,w\in L^2(\Omega)^+.
    \end{equation}
    Therefore, it suffices to establish condition (B3) in Theorem \ref{conditions-L1} for the kernel associated with $\{e^{-tA^{(0)}_{\mu}}\}_{t\geq0}$. Writing $\mathfrak{K}_{_{\Omega}}:=\textrm{diam}(\Omega)$, observe that if $\rho\sqrt{t}>\mathfrak{K}_{_{\Omega}}$, then the tail vanishes and we are done. Otherwise, one has $t\leq\mathfrak{K}_{_{\Omega}}^2/\rho^2$. We fix $y\in\Omega$, take $0<r_0<\min\left\{\textrm{dist}(y;\Gamma),\,\rho\sqrt{t}/4\right\}$, and define the function $w_{r_0}:=|B(y;r_0)|^{-1}\chi_{_{B(y;r_0)}}$. Since condition (B1) in Theorem \ref{conditions-L1} holds for all the given semigroups, from the $L^2$-contractivity we infer that
    \begin{equation}\label{AL1-08}
\left\|e^{-tA^{(0)}_{\mu}}w_{r_0}\right\|_{_{2,\Omega}}\,\leq\,c\,\min\{r_0^{-N/2},t^{-N/4}\}.
    \end{equation}
    Now, we select $\vartheta:=2\delta/N\in(0,\min\{1,4\delta/N\})$, and choose $a\in(0,1/2)$ such that $\gamma:=\delta-(1/2-a)N/2>0$. We define
    $$t_j:=2^{-j}t,\,\,\,\,\,\, h:=\rho^{\vartheta}\sqrt{t}/4,\,\,\,\,\,\,\ell_j:=r_0+h2^{-aj},\,\,\,\,\,\, B_j:=\Omega(y;\ell_j),$$
    $$m_j:=\int_{\Omega\setminus B_j}e^{-t_jA^{(0)}_{\mu}}w_{r_0}\,\mathrm{d}x,\,\,\,\,\,\,\,\,w_j:=\chi_{_{B_{j+1}}}e^{-t_{j+1}A^{(0)}_{\mu}}w_{r_0}.$$
    First, we observe that both semigroups $\{e^{-tA^{(0)}_{\mu}}\}_{t\geq0}$, $\{e^{-tA^{(0)}_{_L}}\}_{t\geq0}$ are conservative. In fact, it is easy to see that $\mathcal{E}^{(0)}_{\mu}(1,v)=\mathcal{E}^{(0)}_{_L}(1,v)=0$, which imply that $e^{-tA^{(0)}_{\mu}}1=e^{-tA^{(0)}_{_L}}1=1$, and the self-adjointness of both semigroups gives the conservative property. From here, the semigroup identity and positive contractivity entail that\\[2ex]
    \indent $m_j\,\leq\,m_{j+1}+\|w_j\|_{_{1,\Omega}}-\int_{B_j}e^{-t_{j+1}A^{(0)}_{\mu}}w_{j}\,\mathrm{d}x$\\
    \begin{equation}\label{AL1-09}
        \leq\,m_{j+1}+\int_{\Omega\setminus B_j}e^{-t_{j+1}A^{(0)}_{_L}}w_{j}\,\mathrm{d}x+\left|\left\langle(e^{-t_{j+1}A^{(0)}_{\mu}}-e^{-t_{j+1}A^{(0)}_{_L}})w_j,\chi_{_{B_j}}\right\rangle\right|.
    \end{equation}

    Since $\|w_j\|_{_{1,\Omega}}\leq1$ and $\{e^{-tA^{(0)}_{_L}}\}_{t\geq0}$ is given by a kernel fulfilling Gaussian estimates, we obtain that
    $$\left|\int_{\Omega\setminus B_j}e^{-t_{j+1}A^{(0)}_{_L}}w_{j}\,\mathrm{d}x\right|\,\leq\,c\,\exp\left(-c'\rho^{2\vartheta}2^{j(1-2a)}\right).$$
    Also, since $|B_j|\leq c\,\ell^N_j$, recalling that $\left\|e^{-tA^{(0)}_{\mu}}-e^{-tA^{(0)}_{_L}}\right\|_{_{\mathcal{L}\left(L^2(\Omega);L^{2}(\Omega)\right)}}\,\leq\,c\,t^{\delta}$ and using \eqref{AL1-08}, we have\\[2ex]
    \indent$\left|\left\langle(e^{-t_{j+1}A^{(0)}_{\mu}}-e^{-t_{j+1}A^{(0)}_{_L}})w_j,\chi_{_{B_j}}\right\rangle\right|\,\leq\,c\,t^{\delta}_{j+1}\min\left\{r_0^{-N/2},t^{-N/4}_{j+1}\right\}(r_0+h2^{-aj})^{N/2}$\\
$$\indent\indent\indent\,\,\,\,\,\,\,\,\,\,\,\,\,\leq\,c\,t^{\delta}_{j+1}\left[1+\left(\frac{h2^{-aj}}{\sqrt{t_{j+1}}}\right)^{N/2}\right]\,\leq\,c\,t^{\delta}\left(2^{-j\delta}+2^{-\gamma j}\rho^{N\vartheta/2}\right).$$ In this last estimate, we used the fact that $\min\{r_0^{-N/2},t^{-N/4}_{j+1}\}=\max\{r_0,\sqrt{t_{j+1}}\}^{-N/2}$, so the factor involving $r_0$ is controlled uniformly. Since $\min\{1-2a,\delta,\gamma\}>0$, the series of the above error bounds converges, with
    $$\displaystyle\sum^{\infty}_{j=0}\exp\left(-c'\rho^{2\vartheta}2^{j(1-2a)}\right)\,\leq\,c\,e^{-c'\rho^{2\vartheta}}.$$
    As $r_0$ is fixed and $\textrm{supp}[w_{r_0}]\subseteq B_j$ for each $j\in\{0,1,\ldots\}$, from the strong continuity of $\{e^{-tA^{(0)}_{\mu}}\}_{t\geq0}$, we conclude that $m_j\stackrel{j\rightarrow\infty}{\longrightarrow}0$. Thus, summing and recalling that $\ell_0\leq\rho\sqrt{t}/2$ gives
    \begin{equation}\label{AL1-10}
        \displaystyle\int_{\Omega\setminus B(y;\rho\sqrt{t})}e^{-tA^{(0)}_{\mu}}w_{r_0}\,\mathrm{d}x\,\leq\,c\,e^{-c'\rho^{2\vartheta}}+c\,t^{\delta}(1+\rho^{N\vartheta/2})\,\leq\,c\,\rho^{-2\delta+N\vartheta/2}.
    \end{equation}
    Now, the map $y\mapsto p^{(0)}_{\mu}(t,\cdot,y)$, extended to zero outside $\Omega$, lies in $L^1(\Omega;L^1(\Omega))$ by positivity and contractivity. Thus, for a.e. $y\in\Omega$ and for each $t>0$ fixed, we have that
    \begin{equation}\label{AL1-11}
       \left\|e^{-tA^{(0)}_{\mu}}w_{r_0}-p^{(0)}_{\mu}(t,\cdot,y)\right\|_{_{1,\Omega}}\stackrel{r_0\rightarrow0^+}{\longrightarrow}0.
    \end{equation}
    From here, recalling the choice $\vartheta:=2\delta/N$, we combine \eqref{AL1-10} with \eqref{AL1-11}, pass to the limit (after multiplication by $\chi_{_{\Omega\setminus B(y;\rho\sqrt{t})}}$), and recall \eqref{domination}, and we obtain condition (B3) in Theorem \ref{conditions-L1} with $\delta_2=\delta$.

    Under \eqref{A1}, it remains to consider the case $\tau=(d-N+2)/2$.
    To address the critical case $\tau=(d-N+2)/2$,
we follow an approach motivated by the localization
technique employed in \cite[Section 3]{ABE-GIGA-HIEBER15}
for obtaining sectorial resolvent estimates, together
with the energy and iteration techniques developed in
\cite[Sections 3 and 4]{GAR-KIN22}.
In our setting, these arguments must be adapted to
account simultaneously for the interior and boundary
nonlocal terms, the latter having critical order with
respect to the trace regularity.
In what follows, we use the complexifications of the spaces and
forms under consideration. Our aim is to show that for each
$\varepsilon\in(0,\pi)$ there exists a constant $C_{\varepsilon}>0$
such that
\begin{equation}
\label{AL1-12}
\left\|(\lambda+A_{\mu})^{-1}f\right\|_{_{\infty,\Omega}}
\leq \frac{C_{\varepsilon}}{|\lambda|}\|f\|_{_{\infty,\Omega}},
\qquad \textrm{for each}\,\,\,f\in L^\infty(\Omega),
\end{equation}
whenever $\lambda\ne0$ and $|\arg\lambda|\leq\pi-\varepsilon$.

We first establish the following parameter-dependent version of
the Sobolev and trace inequalities \eqref{2.03} and \eqref{2.04}:
\begin{equation}
\label{AL1-13}
\|w\|^2_{_{2,\Gamma}}\,\leq\,
ch^{d-N+2}\left(\|\nabla w\|^2_{_{2,\Omega}}+
h^{-2}\|w\|^2_{_{2,\Omega}}\right),
\end{equation}
for all $w\in H^1(\Omega)$ and $h\in(0,1]$, and
\begin{equation}
\label{AL1-14}
h^{-2N/q}\|w\|^2_{_{q,\Omega}}+h^{-2d/q}\|w\|^2_{_{q,\Gamma}}
\,\leq\, ch^{2-N}
\left(\|\nabla w\|^2_{_{2,\Omega}}+h^{-2}\|w\|^2_{_{2,\Omega}}\right),
\end{equation}
where, for $N>2$, we select
$q\in(2,\min\{2N/(N-2),2d/(N-2)\})$ (recall that $d\geq N-1$),
and for $N=2$ we select any fixed finite $q>2$.

To verify these estimates, recall the extension property of
$\Omega$, as used in the derivation of \eqref{AL1-03}. Let $W$ denote
the extension of $w$ to $\mathbb{R}^N$ by a common bounded
extension operator on $L^2$ and $H^1$, and write $W_{B(x;h)}$
for the average of $W$ over $B(x;h)$. As in the remark following Definition \ref{WSEP}, given
$D\in\{\Omega,\Gamma\}$, write $m=N$ or $m=d$ and
$\bar{\mathfrak{m}}=\mathrm{d}x$ or $\bar{\mathfrak{m}}=\mu$, respectively.
By Jensen's inequality, Fubini's theorem and the upper growth
bound for $\bar{\mathfrak{m}}$ from \eqref{A1}(a), we obtain
\[
\|W_{B(\cdot;h)}\|_{_{2,D}}
\leq ch^{(m-N)/2}\|W\|_{_{2,\mathbb{R}^N}}.
\]
On the other hand, the Poincar\'e inequality yields
\[
|W_{B(x;h)}-W_{B(x;h/2)}|
\leq ch\left(h^{-N}\displaystyle\int_{B(x;h)}|\nabla W(y)|^2\,\mathrm{d}y\right)^{1/2}.
\]
Thus, the same argument, together with the corresponding
$L^\infty$ bounds obtained by the Cauchy--Schwarz inequality
and interpolation, gives
\[
\begin{aligned}
\|W_{B(\cdot;h)}\|_{_{q,D}}
\,\leq\, ch^{-N/2+m/q}\|W\|_{_{2,\mathbb{R}^N}}\indent\textrm{and}\indent
\|W_{B(\cdot;h)}-W_{B(\cdot;h/2)}\|_{_{q,D}}
\,\leq\, ch^{1-N/2+m/q}\|\nabla W\|_{_{2,\mathbb{R}^N}}.
\end{aligned}
\]
These estimates hold also for $q=2$. Since
$1-N/2+m/q>0$ for the above choices of $m$ and $q$,
we may sum the last estimate over the scales $2^{-j}h$,
$j\geq0$. Taking the limit of the averages, first for smooth
functions and then by density and continuity of the trace,
we get, from the extension bounds and $h\leq1$,
\[
\|w\|_{_{q,D}}\leq ch^{-N/2+m/q}
\left(\|w\|_{_{2,\Omega}}+h\|\nabla w\|_{_{2,\Omega}}\right).
\]
Taking $q=2$ and $D=\Gamma$ yields \eqref{AL1-13},
whereas applying this estimate with the indicated $q>2$ to
$D=\Omega$ and $D=\Gamma$ yields \eqref{AL1-14}.
Notice that at the critical value $d-N+2=2\tau$.

Given $f\in L^\infty(\Omega)$ and $\lambda$ as above, put
$u_{\lambda}:=(\lambda+A_{\mu})^{-1}f$, which is well-defined
on $L^2(\Omega)$ by the spectral theorem. Thus
$u_{\lambda}\in H^1(\Omega)$ satisfies
\begin{equation}
\label{AL1-15}
\lambda\displaystyle\int_{\Omega} u_{\lambda}\overline{v}\,\mathrm{d}x+
\mathcal{E}_{\mu}(u_{\lambda},v)
=\displaystyle\int_{\Omega} f\overline{v}\,\mathrm{d}x,\qquad \textrm{for all}\,\,\,v\in H^1(\Omega),
\end{equation}
where the forms in \eqref{D02} and \eqref{D03} are understood in their sesquilinear versions.
Write $r:=|\lambda|^{-1/2}$, and suppose initially that
$|\lambda|$ is sufficiently large. Given $x_{0}\in\overline{\Omega}$,
choose $R\geq r$ within a fixed small geometric scale, and a cutoff
function $\eta$ with $0\leq\eta\leq1$, $\eta=1$ on $B(x_{0};R)$,
$\textrm{supp}[\eta]\subset B(x_{0};2R)$ and
$|\nabla\eta|\leq cR^{-1}$. Taking $v=\eta^2u_{\lambda}$ in
\eqref{AL1-15}, we claim that
\begin{equation}
\label{AL1-16}
r^{-2}\|\eta u_{\lambda}\|^2_{_{2,\Omega}}+
\mathcal{E}_{\mu}(\eta u_{\lambda},\eta u_{\lambda})\,\leq\, C_{\varepsilon}
\left(r^2R^N\|f\|^2_{_{\infty,\Omega}}+H\right),
\end{equation}
where
\[
\begin{aligned}
H:=\displaystyle\int_{\Omega}|u_{\lambda}|^2|\nabla\eta|^2\,\mathrm{d}x+\displaystyle\int_{\Omega}\displaystyle\int_{\Omega}
\frac{|u_{\lambda}(x)|^2|\eta(x)-\eta(y)|^2}
{|x-y|^{N+2s}}\,\mathrm{d}x\,\mathrm{d}y+\displaystyle\int_{\Gamma}\displaystyle\int_{\Gamma}
\frac{|u_{\lambda}(x)|^2|\eta(x)-\eta(y)|^2}
{|x-y|^{d+2\tau}}\,\mathrm{d}\mu_x\,\mathrm{d}\mu_y.
\end{aligned}
\]
Indeed, for every $a>0$, by the product rule, Young's inequality
and symmetry of the nonlocal kernels, it holds that
\[
\begin{aligned}
|\mathcal{E}_{\mu}(u_{\lambda},\eta^2u_{\lambda})
-\mathcal{E}_{\mu}(\eta u_{\lambda},\eta u_{\lambda})|
\,\leq\, a\,\mathcal{E}_{\mu}(\eta u_{\lambda},\eta u_{\lambda})+c_aH,
\end{aligned}
\]
for some constant $c_a>0$. The potential terms involving $\alpha$ and $\beta$ cancel
exactly. To verify the estimate for the nonlocal terms, a routine calculation entails that\\[2ex]
$(u_{\lambda}(x)-u_{\lambda}(y))(\eta(x)^2\overline{u_{\lambda}(x)}-\eta(y)^2\overline{u_{\lambda}(y)})
-|\eta(x)u_{\lambda}(x)-\eta(y)u_{\lambda}(y)|^2$\\
$$=(\eta(x)-\eta(y))(\eta(y)u_{\lambda}(x)\overline{u_{\lambda}(y)}-\eta(x)u_{\lambda}(y)\overline{u_{\lambda}(x)}).$$
The absolute value of the right-hand side is bounded by
\[
c|\eta(x)-\eta(y)|(|u_{\lambda}(x)|+|u_{\lambda}(y)|)|\eta(x)u_{\lambda}(x)-\eta(y)u_{\lambda}(y)|
+c|\eta(x)-\eta(y)|^2(|u_{\lambda}(x)|^2+|u_{\lambda}(y)|^2).
\]
Young's inequality and symmetry then give the claimed estimates
for the two nonlocal terms. The normalization constants
$C_{N,s}$ and $C_{d,\tau}$ are absorbed into $c_{a}$.
Since $|a_{0}+\lambda b_{0}|\geq c_{\varepsilon}(a_{0}+|\lambda|b_{0})$
for $a_{0},b_{0}\geq0$, choosing $a>0$ sufficiently small and
absorbing the error term, as well as using
\[
\left|\displaystyle\int_{\Omega} f\eta^2\overline{u_{\lambda}}\,\mathrm{d}x\right|
\leq c R^{N/2}\|f\|_{_{\infty,\Omega}}\|\eta u_{\lambda}\|_{_{2,\Omega}}
\]
and Young's inequality, we obtain \eqref{AL1-16}.

We now choose $R=Kr$, for a constant $K\geq1$ to be determined
below, and set
\[
M_{R}:=\sup_{x_{0}\in\overline{\Omega}}
\displaystyle\int_{\Omega(x_{0};R)}
(r^{-2}|u_{\lambda}|^2+|\nabla u_{\lambda}|^2)\,\mathrm{d}x.
\]
Applying \eqref{AL1-13} with $h=r$ to the product of
$u_{\lambda}$ and a cutoff which equals one on $B(x_{0};R)$ and
is supported on $B(x_{0};2R)$, we infer that
\begin{equation}
\label{AL1-17}
\|u_{\lambda}\|^2_{_{2,\Gamma(x_{0};R)}}\leq cr^{d-N+2}M_{R}.
\end{equation}
Here we have used $r\leq R$ and a covering of $\Omega(x_{0};2R)$
by a uniformly bounded number of balls of radius $R$. The
gradient of the cutoff contributes at most
$cR^{-2}\|u_{\lambda}\|^2_{_{2,\Omega(x_{0};2R)}}\leq cM_{R}$.

Our next task is to estimate $H$. First,
\begin{equation}
\label{AL1-18}
\displaystyle\int_{\Omega}|u_{\lambda}|^2|\nabla\eta|^2\,\mathrm{d}x
\leq c R^{-2}r^2M_{R}=cK^{-2}M_{R}.
\end{equation}
For the nonlocal terms, let $(D,m,\sigma,\bar{\mathfrak{m}})$ be
$(\Omega,N,s,\mathrm{d}x)$ or $(\Gamma,d,\tau,\mu)$.
Since $|\eta(x)-\eta(y)|\leq c\min\{1,|x-y|/R\}$, the upper
growth bound for $\bar{\mathfrak{m}}$ and $\sigma\in(0,1)$ yield
\[
\displaystyle\int_{D}\frac{|\eta(x)-\eta(y)|^2}{|x-y|^{m+2\sigma}}\,
\mathrm{d}\bar{\mathfrak{m}}_{y}\leq c R^{-2\sigma}.
\]
We use this estimate for $x\in D\cap B(x_{0};4R)$.
For $x$ in the annulus $2^jR\leq |x-x_{0}|<2^{j+1}R$,
$j\geq2$, since $\eta(x)=0$ and $\textrm{supp}[\eta]
\subset B(x_{0};2R)$, we have the sharper estimate
\[
\displaystyle\int_{D}\frac{|\eta(x)-\eta(y)|^2}{|x-y|^{m+2\sigma}}\,
\mathrm{d}\bar{\mathfrak{m}}_{y}\leq c R^m(2^jR)^{-m-2\sigma}.
\]
The annulus intersected with $D$ is covered by at most
$c2^{jm}$ balls of radius $R$, centered in $D$ (or in
$\overline{\Omega}$ in the interior case). For $\Omega$, this
follows by Euclidean packing, and for $\Gamma$ by its upper
and lower $d$-Ahlfors bounds and a maximal separated subset.
Using the definition of $M_{R}$ for $D=\Omega$ and
\eqref{AL1-17} for $D=\Gamma$, we may sum the
resulting estimates since $\displaystyle\sum_{j\geq2}2^{-2\sigma j}<\infty$.
Thus, recalling that $s<1$ and $r\leq1$,
\begin{equation}
\label{AL1-19}
\displaystyle\int_{\Omega}\displaystyle\int_{\Omega}
\frac{|u_{\lambda}(x)|^2|\eta(x)-\eta(y)|^2}{|x-y|^{N+2s}}
\,\mathrm{d}x\,\mathrm{d}y\,\leq\, cR^{-2s}r^2M_{R}\,\leq\, cK^{-2s}M_{R}.
\end{equation}
Similarly, using the critical identity $d-N+2=2\tau$, we obtain
\begin{equation}
\label{AL1-20}
\displaystyle\int_{\Gamma}\displaystyle\int_{\Gamma}
\frac{|u_{\lambda}(x)|^2|\eta(x)-\eta(y)|^2}{|x-y|^{d+2\tau}}
\,\mathrm{d}\mu_x\,\mathrm{d}\mu_y\,\leq\, cR^{-2\tau}r^{d-N+2}M_{R}=cK^{-2\tau}M_{R}.
\end{equation}
Inserting \eqref{AL1-18}--\eqref{AL1-20}
into \eqref{AL1-16} and taking the supremum over
$x_{0}\in\overline{\Omega}$, we infer that
\[
M_{R}\leq C_{\varepsilon} r^2R^N\|f\|^2_{_{\infty,\Omega}}
+C_{\varepsilon}(K^{-2}+K^{-2s}+K^{-2\tau})M_{R}.
\]
Choosing $K\geq1$ large enough that
$C_{\varepsilon}(K^{-2}+K^{-2s}+K^{-2\tau})\leq1/2$, and
subsequently taking $|\lambda|$ sufficiently large that
$R=Kr$ is within the above geometric scale, we obtain
\[
M_{R}\leq C_{\varepsilon} r^2R^N\|f\|^2_{_{\infty,\Omega}}.
\]
Since $R=Kr$ with $K$ fixed, applying
\eqref{AL1-17} once more gives
\begin{equation}
\label{AL1-21}
\begin{aligned}
&r^{-N}\|u_{\lambda}\|^2_{_{2,\Omega(x_{0};r)}}+
r^{-d}\|u_{\lambda}\|^2_{_{2,\Gamma(x_{0};r)}}\\
&\qquad\leq C_{\varepsilon} r^4\|f\|^2_{_{\infty,\Omega}},
\qquad x_{0}\in\overline{\Omega}.
\end{aligned}
\end{equation}

We now show, by a localization and iteration procedure, that
\eqref{AL1-21} implies the desired $L^\infty$ estimate.
First note that $u_{\lambda}$ belongs to $L^\infty(\Omega)$ for
each fixed admissible $\lambda$. Indeed, writing
$G_{1}:=(I+A_{\mu})^{-1}$, the resolvent identity yields
\[
u_{\lambda}=\displaystyle\sum_{j=1}^n(1-\lambda)^{j-1}G_{1}^jf
+(1-\lambda)^nG_{1}^nu_{\lambda}.
\]
By \eqref{k02} (which also holds for $N=2$, as proved above)
and the Laplace integral representation for resolvent powers, $G_{1}^n$ is bounded from $L^2(\Omega)$ into
$L^\infty(\Omega)$ whenever $n>N/4$. Also, $G_{1}$ is bounded
on $L^\infty(\Omega)$ by contractivity of the real semigroup.
This proves the assertion.

For $u_{\lambda}\ne0$, consider any one of the four real functions
\[
v=\frac{\pm\textrm{Re}u_{\lambda}}{\|u_{\lambda}\|_{_{\infty,\Omega}}}
\quad\text{or}\quad
v=\frac{\pm\textrm{Im}u_{\lambda}}{\|u_{\lambda}\|_{_{\infty,\Omega}}}.
\]
Then $|v|\leq1$ in $\Omega$ and $\mu$-a.e. on $\Gamma$, by
compatibility of the trace with truncation. We may assume, without loss of generality, that
$r^2\|f\|_{_{\infty,\Omega}}\leq\|u_{\lambda}\|_{_{\infty,\Omega}}$.
Hence, from \eqref{AL1-15}, $v$ satisfies a real
variational equation with form $\mathcal{E}_{\mu}(\cdot,\cdot)$,
zero boundary right-hand side and an interior right-hand side
bounded in absolute value by $2r^{-2}$.

Fix $x_{0}\in\overline{\Omega}$. For $j\geq0$, put
\[
r_{j}=\frac r2+\frac r{2^{j+1}},\qquad
k_{j}=\frac14-\frac1{2^{j+3}},\qquad w_{j}=(v-k_{j})^+,
\]
and select cutoff functions $\eta_{j}$ such that $0\leq\eta_{j}\leq1$,
$\eta_{j}=1$ on $B(x_{0};r_{j+1})$,
$\textrm{supp}[\eta_{j}]\subset B(x_{0};r_{j})$, and
$|\nabla\eta_{j}|\leq c2^j/r$. In the real variational equation
for $v$, take $\eta_{j}^2w_{j}$ as test function. Since $k_{j}\geq0$,
the terms involving $\alpha$ and $\beta$ are nonnegative.
For the local gradient term the cutoff identity gives
\[
\displaystyle\int_{\Omega}\nabla v\cdot\nabla(\eta_{j}^2w_{j})\,\mathrm{d}x
=\|\nabla(\eta_jw_{j})\|^2_{_{2,\Omega}}-
\displaystyle\int_{\Omega} w_{j}^2|\nabla\eta_{j}|^2\,\mathrm{d}x.
\]
For the nonlocal terms we use the elementary inequality
\[
\begin{aligned}
&(v(x)-v(y))(\eta_{j}(x)^2w_{j}(x)-\eta_{j}(y)^2w_{j}(y))\geq|\eta_{j}(x)w_{j}(x)-\eta_{j}(y)w_{j}(y)|^2-w_{j}(x)w_{j}(y)|\eta_{j}(x)-\eta_{j}(y)|^2.
\end{aligned}
\]
Since $0\leq w_{j}\leq1$, symmetry and the support of $\eta_{j}$ give
\[
\begin{aligned}
\displaystyle\int_{D}\displaystyle\int_{D}
\frac{w_{j}(x)w_{j}(y)|\eta_{j}(x)-\eta_{j}(y)|^2}{|x-y|^{m+2\sigma}}
\,\mathrm{d}\bar{\mathfrak{m}}_{x}\,\mathrm{d}\bar{\mathfrak{m}}_{y}\,
\leq\, & 2\displaystyle\int_{D\cap B(x_{0};r_{j})}w_{j}(x)
\left(\displaystyle\int_{D}\frac{|\eta_{j}(x)-\eta_{j}(y)|^2}{|x-y|^{m+2\sigma}}
\,\mathrm{d}\bar{\mathfrak{m}}_{y}\right)\,\mathrm{d}\bar{\mathfrak{m}}_{x}\\
&\leq\, c(2^j/r)^{2\sigma}
\bar{\mathfrak{m}}(\{v>k_{j}\}\cap D\cap B(x_{0};r_{j})).
\end{aligned}
\]
The last step follows by splitting the inner integral at
distance $r2^{-j}$, using
$|\eta_{j}(x)-\eta_{j}(y)|\leq c\min\{1,2^j|x-y|/r\}$ and
the upper growth bound for $\bar{\mathfrak{m}}$. Thus, using
simple estimates for the local cutoff error and source term,
recalling $r\leq1$ and $s<1$, we obtain
\begin{equation}
\label{AL1-22}
\|\nabla(\eta_jw_{j})\|^2_{_{2,\Omega}}+
r^{-2}\|\eta_jw_{j}\|^2_{_{2,\Omega}}\,\leq\, c2^{2j}\Big(
r^{-2}|\{v>k_{j}\}\cap\Omega(x_{0};r_{j})|+r^{-2\tau}
\mu(\{v>k_{j}\}\cap\Gamma(x_{0};r_{j}))\Big).
\end{equation}
Here the additional term $r^{-2}\|\eta_jw_{j}\|^2_{_{2,\Omega}}$
is bounded by $r^{-2}$ times the interior level-set measure.

Next put
\[
Y_{j}:=r^{-N}|\{v>k_{j}\}\cap\Omega(x_{0};r_{j})|
+r^{-d}\mu(\{v>k_{j}\}\cap\Gamma(x_{0};r_{j})).
\]
Since $r^{2-N}r^{-2\tau}=r^{-d}$, applying
\eqref{AL1-14} with $h=r$ and $w=\eta_jw_{j}$ and
using \eqref{AL1-22}, we get
\[
r^{-2N/q}\|\eta_jw_{j}\|^2_{_{q,\Omega}}+
r^{-2d/q}\|\eta_jw_{j}\|^2_{_{q,\Gamma}}\leq c2^{2j}Y_{j}.
\]
Moreover, $w_{j}\geq k_{j+1}-k_{j}=2^{-j-4}$ on the subsequent
level sets, and $\eta_{j}=1$ on $B(x_{0};r_{j+1})$. We deduce
that $Y_{j+1}^{2/q}\leq c2^{4j}Y_{j}$, and consequently
\[
Y_{j+1}\leq cb^jY_{j}^{q/2},\qquad j\geq0,
\]
for some $b>1$. Since $q/2>1$, proceeding as
in the proof of Lemma \ref{oscillation}, an application
of \cite[Lemma 4.1]{GAR-KIN22} yields that $Y_{j}\to0$ if $Y_{0}$ is sufficiently small, with the threshold independent of $x_{0}$, $r$ and $v$.

On the other hand, Chebyshev's inequality and
\eqref{AL1-21} yield
\[
Y_{0}\leq C_{\varepsilon}
\left(\frac{r^2\|f\|_{_{\infty,\Omega}}}{\|u_{\lambda}\|_{_{\infty,\Omega}}}\right)^2.
\]
If this ratio were sufficiently small, the iteration would
imply that $v\leq1/4$ a.e. on $\Omega(x_{0};r/2)$. Since the
estimates are independent of $x_{0}$, a finite covering of
$\overline{\Omega}$ by such balls, and application to all four
choices of $v$, would yield
$\|u_{\lambda}\|_{_{\infty,\Omega}}\leq
(\sqrt{2}/4)\|u_{\lambda}\|_{_{\infty,\Omega}}$, a contradiction.
Therefore,
\[
\|u_{\lambda}\|_{_{\infty,\Omega}}
\leq C_{\varepsilon} r^2\|f\|_{_{\infty,\Omega}}
=\frac{C_{\varepsilon}}{|\lambda|}\|f\|_{_{\infty,\Omega}},
\]
which establishes \eqref{AL1-12} for sufficiently
large $|\lambda|$.

For the remaining bounded values of $|\lambda|$, note that,
by \eqref{coercive-form}, $A_{\mu}$ is bounded below by a strictly positive
constant on $L^2(\Omega)$. Hence, by the spectral theorem,
its resolvent is uniformly bounded on $L^2(\Omega)$ on
bounded subsets of the considered sector, including as
$\lambda\to0$. Using the above expansion in powers of $G_{1}$,
its smoothing properties, and the boundedness of $1-\lambda$
on bounded sets, we deduce a uniform $L^\infty$-resolvent
bound there. Increasing the constant $C_{\varepsilon}$,
if necessary, yields \eqref{AL1-12} on the
whole sector.

Finally, since the adjoint of $(\lambda+A_{\mu})^{-1}$ on
$L^2(\Omega)$ is $(\overline{\lambda}+A_{\mu})^{-1}$, by duality
the resolvent extends continuously to $L^1(\Omega)$ with
norm at most $C_{\varepsilon}/|\lambda|$. To identify this
extension with the resolvent of $A_{1,\mu}$, denote it by
$R_{\lambda}$ and fix $\lambda_{0}>0$. By density, the identity
\[
R_{\lambda}-R_{\lambda_{0}}
=(\lambda_{0}-\lambda)R_{\lambda_{0}}R_{\lambda}
=(\lambda_{0}-\lambda)R_{\lambda} R_{\lambda_{0}}
\]
holds on $L^1(\Omega)$. Since by consistency
$R_{\lambda_{0}}=(\lambda_{0}+A_{1,\mu})^{-1}$, these identities
give $(\lambda+A_{1,\mu})R_{\lambda}=I$ on $L^1(\Omega)$
and $R_{\lambda}(\lambda+A_{1,\mu})=I$ on $D(A_{1,\mu})$.
Consequently,
\[
\left\|(\lambda+A_{1,\mu})^{-1}\right\|_{_{\mathcal{L}\left(L^1(\Omega);L^{1}(\Omega)\right)}}
\leq\frac{C_{\varepsilon}}{|\lambda|},
\qquad \lambda\ne0,\quad|\arg\lambda|\leq\pi-\varepsilon.
\]
Since $\varepsilon\in(0,\pi)$ is arbitrary, by the characterization
of bounded holomorphic semigroups (see \cite[Chapter II, Theorem 4.6]{ENG-NAG00}), we deduce that $\{e^{-tA_{1,\mu}}\}_{t\geq0}$
is analytic of angle $\pi/2$ over $L^1(\Omega)$, also at the
critical value $\tau=(d-N+2)/2$. This completes the proof.
\end{proof}

\begin{remark}\label{analiticity-Lp}
    From Theorem \ref{L1-analyticity},
duality, and interpolation, one deduces that
$\{e^{-tA_{p,\mu}}\}_{t\geq0}$ is analytic
of angle $\pi/2$ for each $p\in[1,\infty]$
(and strongly continuous for $p<\infty$).
\end{remark}

\subsection{Feller resolvent and semigroup}\label{subsection4.2}

The aim of this subsection is to establish the strong Feller property for the $C_0$-semigroup generated by the operator $-A_{\mu}$, under the condition \eqref{A1}.

To begin, given $\lambda>0$, denote by $G_{\lambda}$ the resolvent associated with the operator $A_{\mu}$. Our first result is a direct consequence of Theorem \ref{Holder-continuity}.

\begin{theorem}\label{feller-res1}
Let $p>N/2$. Then, for each $\lambda>0$, one has $G_{\lambda}(L^p(\Omega))\subseteq C^{0,\delta}(\overline{\Omega})$
for some $\delta\in(0,1)$. In particular, $G_{\lambda}$ is a strong Feller resolvent in the sense that $G_{\lambda}(L^{\infty}(\Omega))\subseteq C(\overline{\Omega})$.
\end{theorem}

\begin{proof}
Given $f\in L^p(\Omega)$ for $p>N/2$, we put $u_{\lambda}:=G_{\lambda}(f)$. Then $u_{\lambda}$ is a weak solution of problem (\ref{P01}) with respect to the function $\alpha(x)+\lambda$, and for the data $f_0=f$, $f_i=g=\tilde{f}=\tilde{g}=0$ ($1\leq i\leq N$). Therefore, from Theorem \ref{Holder-continuity}, we see that $u_{\lambda}\in C^{0,\delta}(\overline{\Omega})$ for some constant $\delta\in(0,1)$. Hence $G_{\lambda}$ is a strong Feller resolvent.
\end{proof}

\begin{remark}\label{Kernel}
From Theorem \ref{feller-res1} together with the arguments in \cite[proof of Theorem 4.1]{NITTKA}, one clearly sees that the semigroup $\{e^{-tA_{\mu}}\}_{t\geq 0}$ has the Feller property (in the sense that it maps $L^{\infty}(\Omega)$ into $C(\overline{\Omega})$ for each $t>0$), and the corresponding integral kernel $p_{\mu}(\cdot,\cdot,\cdot)\in C^{0,\delta_0}([a,b]\times\overline{\Omega}\times\overline{\Omega})$ whenever $0<a\leq b<\infty$. To see this, by Theorem \ref{feller-res1}, \eqref{k02}, and the spectral
properties of $A_\mu$ on $L^2(\Omega)$, the factorization
\[
e^{-tA_\mu}
=G_1e^{-(t/2)A_\mu}(I+A_\mu)e^{-(t/2)A_\mu}
\]
gives
\[
\displaystyle\sup_{t\in[a,b]}
\|e^{-tA_\mu}\|_{\mathcal L
(L^2(\Omega);C^{0,\delta}(\overline{\Omega}))}
<\infty.
\]
The same estimate holds for the time derivative.
Consequently, by self-adjointness, writing
\[
p_\mu(t,x,y)
=\langle k_{t/2,x},k_{t/2,y}\rangle_{L^2(\Omega)},
\]
where $k_{t/2,x}$ represents evaluation at $x$ of
$e^{-(t/2)A_\mu}$, the desired joint H\"older
continuity follows.
\end{remark}

Next, denote by $A^c_{\mu}$ the part of the operator $A_{\mu}$ in $C(\overline{\Omega})$, in the sense that
$$D(A^c_{\mu}):=\{w\in D(A_{\mu})\cap C(\overline{\Omega})\mid A_{\mu}w\in C(\overline{\Omega})\},
\,\,\,\,\,\,\,\,\,\,\,\,A^c_{\mu}w=A_{\mu}w.$$ By Theorem \ref{feller-res1}, $A^c_{\mu}$ is well-defined. Moreover, we now establish a key density result which cannot be proven in the classical way as in \cite{NITTKA,WAR06}, since in our case one cannot give a concrete description of the notion of generalized derivative, and the natural function space of the generalized normal derivative may not be known. Furthermore, problem \eqref{P01} contains interior and boundary nonlocal operators, which also pose a challenge when dealing with approximation results. Recently, for local boundary value problems, in \cite{Silva-Perez-Velez-Santiago-2024}, a new method was incorporated which enables us to bypass the classical approximation methods, and instead consider another duality-type approach which allows the consideration of generalized normal-type derivatives on irregular domains. Motivated by this, we now extend further the method in order to capture at the same time the nonlocal terms.

\begin{theorem}\label{feller-density}
The part $A^c_{\mu}$ of the operator $A_{\mu}$ in $C(\overline{\Omega})$ is densely defined over $C(\overline{\Omega})$.
\end{theorem}

\begin{proof}
For simplicity, we assume that $N>2$; the case $N=2$ runs in a simpler manner (since in this case the linear maps $H^1(\Omega)\hookrightarrow L^{\mathfrak{r}}(\Omega)$ and $H^1(\Omega)\hookrightarrow L^{\mathfrak{s}}(\Gamma)$ are compact for all $\mathfrak{r},\,\mathfrak{s}\in(2,\infty)$). We first recall that from Theorem \ref{Holder-continuity}, one sees that any weak solution of problem \eqref{P01} depends continuously on the interior and boundary data.

Now, since $C^{\infty}(\overline{\Omega})$ is dense in $C(\overline{\Omega})$ (due to the Stone--Weierstrass theorem), it suffices to show that $C^{\infty}(\overline{\Omega})$ lies in the closure of $D(A^c_{\mu})$ in $C(\overline{\Omega})$. We take $v\in C^{\infty}(\overline{\Omega})$, and notice that $A_{\mu}v\in H^1(\Omega)^{\ast}$. Recalling that $\langle A_{\mu}v,w\rangle=\mathcal{E}_{\mu}(v,w)$, given $w\in H^1(\Omega)$, a first calculation shows that
\begin{equation}\label{density01}
|\langle A_{\mu}v,w\rangle|\,\leq\,C_{\alpha,\beta}(v)\left(\|w\|_{_{W^{1,1}(\Omega)}}+\|w\|_{_{r'_1,\Omega}}+\|w\|_{_{r'_2,\Gamma}}\right)+|\mathcal{E}^{(s)}_{_{\Omega}}(v,w)|+|\mathcal{E}^{(\tau)}_{_{\Gamma}}(v,w)|,
\end{equation}
	where
	\begin{align*}		C_{\alpha,\beta}(v)&:=\|\nabla v\|_{_{\infty,\Omega}}+\|\alpha\|_{_{r_1,\Omega}}\|v\|_{_{\infty,\Omega}}+\|\beta\|_{_{r_2,\Gamma}}\|v\|_{_{\infty,\Gamma}}.\end{align*}
Now, we recall that $r_1>N/2$ and $r_2>d(d+2-N)^{-1}$, which imply that $r'_1<\frac{N}{N-2}$ and $r'_2<\frac{d}{N-2}$. Moreover, since $\Omega$ is a locally uniform domain, it is an extension domain for all $p\in[1,\infty]$, and thus, applying \eqref{2.03} and \eqref{2.04} for $p=\zeta$, we infer that
\begin{equation}\label{density02}
\|w\|_{_{r'_1,\Omega}}+\|w\|_{_{r'_2,\Gamma}}\,\leq\,c\|w\|_{_{W^{1,\zeta}(\Omega)}},
\end{equation}
for some constant $c>0$ (which may vary from line to line), and for a constant $\zeta\in\left(1,\frac{N}{N-1}\right)$ sufficiently close to $\frac{N}{N-1}$. For the nonlocal terms, from H\"older's inequality together with \eqref{2.04b}, we observe that
\begin{align*}|\mathcal{E}^{(s)}_{_{\Omega}}(v,w)|\,&\leq\,c\displaystyle\int_{\Omega}\int_{\Omega}\left(\frac{|v(x)-v(y)|}{|x-y|^{N/\zeta'+s}}\right)\left(\frac{|w(x)-w(y)|}{|x-y|^{N/\zeta+s}}\right)\,\mathrm{d}x\,\mathrm{d}y
\,\\
&\leq\,c\|v\|_{_{W^{s,\zeta'}(\Omega)}}\|w\|_{_{W^{s,\zeta}(\Omega)}}\,\leq\,c\|v\|_{_{W^{s,\zeta'}(\Omega)}}\|w\|_{_{W^{1,\zeta}(\Omega)}}.\end{align*}
In the same way, recalling that
$\tau\leq(d-N+2)/2$ and $\zeta>1$, we have
\[
2\tau-1\leq1-(N-d)
<1-\frac{N-d}{\zeta}.
\]
Hence, we may select
\[
\max\{0,2\tau-1\}<\tau_0
<\min\left\{2\tau,1-\frac{N-d}{\zeta}\right\}.
\]
Using \eqref{2.05} and H\"older's inequality, we obtain
\begin{equation}\label{density04}
\begin{aligned}
|\mathcal E_{_\Gamma}^{(\tau)}(v,w)|
\,\leq\, c
\|v\|_{W^{2\tau-\tau_0,\zeta'}(\Gamma)}
\|w\|_{W^{\tau_0,\zeta}(\Gamma)}\,\leq\, c
\|v\|_{W^{2\tau-\tau_0,\zeta'}(\Gamma)}
\|w\|_{W^{1,\zeta}(\Omega)}.
\end{aligned}
\end{equation}
Therefore, inserting \eqref{density02}--\eqref{density04} into \eqref{density01}, we conclude that
\begin{equation*}|\langle A_{\mu}v,w\rangle|\,\leq\,C'_{\alpha,\beta}(v)\|w\|_{_{W^{1,\zeta}(\Omega)}},\end{equation*}
where $$C'_{\alpha,\beta}(v):=\|\nabla v\|_{_{\infty,\Omega}}+c\|\alpha\|_{_{r_1,\Omega}}\|v\|_{_{\infty,\Omega}}+c\|\beta\|_{_{r_2,\Gamma}}\|v\|_{_{\infty,\Gamma}}+c\|v\|_{_{W^{s,\zeta'}(\Omega)}}+c\|v\|_{_{W^{2\tau-\tau_0,\zeta'}(\Gamma)}}.$$
Thus, we have that the functional $\Psi_v(\cdot):=\langle A_{\mu}v,\cdot\rangle$ extends to a bounded linear functional on $W^{1,\zeta}(\Omega)$, so $A_{\mu}v\in W^{1,\zeta}(\Omega)^{\ast}$. From here, an application of \cite[Theorem 4.3.2]{ZIE89} implies the existence of functions $\hat{f}_i\in L^{\zeta'}(\Omega)$ ($0\leq i\leq N$), such that
$$\langle A_{\mu}v,w\rangle=\displaystyle\int_{\Omega}\hat{f}_0w\,\mathrm{d}x+\displaystyle\int_{\Omega}\displaystyle\sum^N_{i=1}\hat{f}_i\partial_{x_i}w\,\mathrm{d}x,\,\,\,\,\,\,\,\,\,\,\,\,\,\,\,\,\textrm{for each}\,\,\,w\in H^1(\Omega).$$ Hence $v$ solves (\ref{D01}) for $g=\tilde{f}=\tilde{g}=0$ and $f_i$ replaced by $\hat{f}_i$. Since $\zeta'>N$, from Theorem \ref{Holder-continuity}(b), we obtain that $v\in C^{0,\delta}(\overline{\Omega})$ for some $\delta\in(0,1)$. Now, for $i\in\{0,1,\ldots,N\}$, we choose sequences $\{\hat{f}_{n,i}\}_{_{n\in\mathbb{N\!}}}\subseteq C^{\infty}(\overline{\Omega})$ fulfilling $\hat{f}_{n,i}\stackrel{n\rightarrow\infty}{\longrightarrow}\hat{f}_{i}$ in $L^{\zeta'}(\Omega)$, and let $\{v_n\}_{_{n\in\mathbb{N\!}}}$ denote the corresponding sequence of weak solutions to problem (\ref{P01}) related to the data sequences $\{\hat{f}_{n,i}\}_{_{n\in\mathbb{N\!}}}$ ($g=\tilde{f}=\tilde{g}=0$). Since $C^{\infty}_c(\Omega)$ is dense in $L^{\zeta'}(\Omega)$, we may choose $\{\hat{f}_{n,i}\}_{_{n\in\mathbb{N\!}}}\subseteq C^{\infty}_c(\Omega)$ (compare \cite[proof of Proposition 5.4]{Nittka-2013}). Then, from integration by parts, it holds that
$$\mathcal{E}_{\mu}(v_n,\varphi)=\displaystyle\int_{\Omega}h_n\varphi\,\mathrm{d}x\indent\,\,\,\,\textrm{for}\,\,h_n:=\hat{f}_{n,0}-\displaystyle\sum^N_{i=1}\partial_{x_i}\hat{f}_{n,i}\in C(\overline{\Omega}).$$ Recalling the variational formulation of the operator $A_{\mu}$, we have $A_{\mu}v_n=h_n$, from where
Theorem \ref{Holder-continuity} shows that $\{v_{n}\}_{_{n\in\mathbb{N\!}}}\subseteq D(A^c_{\mu})$. By the continuity of the solution operator together with the linear dependence of the solution on the data, it follows that $v_{n}\stackrel{n\rightarrow\infty}{\longrightarrow}v$ in $C(\overline{\Omega})$. Thus, $v\in\overline{D(A^c_{\mu})}^{^{C(\overline{\Omega})}}$, proving that $C^{\infty}(\overline{\Omega})\subseteq\overline{D(A^c_{\mu})}^{^{C(\overline{\Omega})}}$, as desired.
\end{proof}

\subsection{Proof of Theorem \ref{feller-semi}}\label{subsec4.3}

By virtue of Theorem \ref{feller-res1} and Theorem \ref{feller-density}, we see that $-A^c_{\mu}$ generates a $C_0$-semigroup
$\{e^{-tA^c_{\mu}}\}_{t\geq0}$ over $C(\overline{\Omega})$ (since the resolvent $G_{\lambda}$ is positive and $\|\lambda G_{\lambda}\|_{_{\mathcal{L}(L^{\infty}(\Omega);L^{\infty}(\Omega))}}\leq1$ for each $\lambda>0$, so the Hille--Yosida theorem applies in $C(\overline{\Omega})$; cf. \cite{NITTKA,WAR06}). Furthermore, $e^{-tA^c_{\mu}}$
is a compact operator, since one can write
$$e^{-tA^c_{\mu}}=T_4\circ T_3\circ T_2\circ T_1,$$
where $T_1:=Id:C(\overline{\Omega})\rightarrow L^2(\Omega)$ is bounded, $T_2:=e^{-\frac{t}{3}A_{\mu}}:L^2(\Omega)\rightarrow L^2(\Omega)$ is compact,
$T_3:=e^{-\frac{t}{3}A_{\mu}}:L^2(\Omega)\rightarrow L^{\infty}(\Omega)$ is bounded (since the semigroup is ultracontractive), and
$T_4:=e^{-\frac{t}{3}A_{\mu}}:L^{\infty}(\Omega)\rightarrow C(\overline{\Omega})$ is bounded (since the semigroup has the Feller property). Now, by writing $e^{-tA_{\infty,\mu}}=(e^{-tA_{1,\mu}})^{\ast}$ the dual of the $C_0$-semigroup $\{e^{-tA_{1,\mu}}\}_{t\geq0}$ in $L^1(\Omega)$, by Theorem \ref{L1-analyticity} and duality, one has that $\{e^{-tA_{\infty,\mu}}\}_{t\geq0}$ is analytic of angle $\pi/2$ in $L^{\infty}(\Omega)$. Therefore, combining Theorem \ref{feller-res1}, Theorem \ref{feller-density}, Remark \ref{analiticity-Lp}, and \cite[Remark 3.7.13.]{AR-BA-HIE-NEU}, we conclude that $\{e^{-tA^c_{\mu}}\}_{t\geq0}$ is analytic of angle $\pi/2$ over $C(\overline{\Omega})$. To complete the proof, for each $t_0>0$, one can write
\[
e^{-tA_\mu}u_0
=e^{-(t_0/2)A_\mu}
e^{-(t-t_0/2)A_\mu}u_0,
\qquad t>t_0/2.
\]
Since $e^{-(t_0/2)A_\mu}$ is bounded from
$L^2(\Omega)$ into $C(\overline{\Omega})$,
the spectral differentiability of the semigroup
on $L^2(\Omega)$ implies its differentiability
in $C(\overline{\Omega})$ for positive times.
Therefore, the mild solution is a strong solution
for every $t>0$ (valid for $\tau\leq(d-N+2)/2$). The proof is complete. $\hfill\square$

\section{The inhomogeneous diffusion problem}\label{sec5}

We now turn our attention to the well-posedness and regularity theory of the inhomogeneous parabolic problem \eqref{P02}. For the moment, we assume the conditions \eqref{A1} and \eqref{A3}(a,b).

\subsection{Unique solvability}\label{subsec5.1}

Our aim here is to establish the existence of a unique weak solution of the inhomogeneous local-to-nonlocal problem \eqref{P02} (in the sense of Definition \ref{defweaksol}), under the assumptions \eqref{A1} and \eqref{A3}(a,b).

To begin, recalling the definition of the bilinear form $\mathcal{E}_{\mu}(\cdot,\cdot)$ given by \eqref{D02}, we already saw that the closed form $\mathcal{E}_{\mu}(\cdot,\cdot)$ is continuous and coercive, and thus, from Lax--Milgram's lemma, the map $\mathcal{A}_{\mu}:H^1(\Omega)\rightarrow H^{-1}(\Omega)$ given by: $\langle \mathcal{A}_{\mu}u,v\rangle:=\mathcal{E}_{\mu}(u,v)$, is an isomorphism, with $\|\mathcal{A}_{\mu}^{-1}F\|_{_{H^1(\Omega)}}\leq c\|F\|_{_{H^{-1}(\Omega)}}$, where we recall that $H^{-1}(\Omega):=H^1(\Omega)^{\ast}$ denotes the dual of $H^1(\Omega)$.

Next, we write $J:L^2(\Omega)\hookrightarrow H^{-1}(\Omega)$ as the canonical embedding. Clearly $|\langle Jh,v\rangle|\leq\|h\|_{_{2,\Omega}}\|v\|_{_{H^1(\Omega)}}$, showing that $J$ is continuous. As $H^1(\Omega)$ is dense in $L^2(\Omega)$, $J$ is injective with dense range in $H^{-1}(\Omega)$. Therefore, it follows that
$$H^1(\Omega)\hookrightarrow L^2(\Omega)\hookrightarrow H^{-1}(\Omega)$$ is a Gelfand triple. Thus, the symmetric self-adjoint operator $A_{\mu}$ associated with $\mathcal{E}_{\mu}(\cdot,\cdot)$ has domain $\{u\in H^1(\Omega)\,:\,\mathcal{A}_{\mu}u\in J(L^2(\Omega))\}$ and $JA_{\mu}u=\mathcal{A}_{\mu}u$.

We now establish the unique solvability of problem \eqref{P02}.

\begin{theorem}\label{existence-sol}
Assume the conditions \eqref{A1} and \eqref{A3}(a,b), and let $u_0\in L^2(\Omega)$. Then for each $T>0$, there exists a unique weak solution $u\in C([0,T];L^{2}(\Omega)) \cap L^{2}(0,T;H^{1}(\Omega))$ of problem \eqref{P02}.
\end{theorem}

\begin{proof}
For a.e. $t\in(0,T)$, we define the element $F(t)\in H^{-1}(\Omega)$ by
\begin{equation}\label{SIP00}
\langle F(t),v\rangle_{-1}:=\int_{\Omega}f(x,t)v  \, \mathrm{d}x + \int_{\Gamma} g(x,t)v \, \mathrm{d}\mu+\mathcal{E}^{(\tilde{s})}_{_{\Omega}}(\tilde{f}(x,t),v)+\mathcal{E}^{(\tilde{\tau})}_{_{\Gamma}}(\tilde{g}(x,t),v),
\end{equation}
where $\langle\cdot,\cdot\rangle_{-1}$ denotes the duality between $H^{-1}(\Omega)$ and $H^1(\Omega)$. From the assumption \eqref{A3}(a,b) together with \eqref{2.04b} and \eqref{2.05}, we infer that
\begin{equation}\label{SIP01}
\|F(t)\|_{_{H^{-1}(\Omega)}}\,\leq\,c\left(\|f(t)\|_{_{2,\Omega}}+\left[\mathfrak{N}^{\tilde{s},2}_{_{\Omega}}(\tilde{f}(t))\right]^{1/2}+\|g(t)\|_{_{2,\Gamma}}+\left[\mathfrak{N}^{\tilde{\tau},2}_{_{\Gamma}}(\tilde{g}(t))\right]^{1/2}\right).
\end{equation}
Each of the four maps in the right-hand side of the equality in \eqref{SIP00} is bounded and linear, and thus takes strongly measurable functions to strongly measurable functions. Thus, squaring and integrating in \eqref{SIP01}, from \eqref{A3}(a,b) we conclude that $F\in L^2(0,T;H^{-1}(\Omega))$. Therefore, combining this with all the above discussion on the form $\mathcal{E}_{\mu}(\cdot,\cdot)$, the operator $\mathcal{A}_{\mu}$, and the Gelfand triple $H^1(\Omega)\hookrightarrow L^2(\Omega)\hookrightarrow H^{-1}(\Omega)$, from Lions's theorem \cite[Chapter XVIII, Section 3, Theorems 1 and 2]{DautrayLions92}, there exists a unique solution $u\in W(0,T;H^1(\Omega),H^{-1}(\Omega))$ of the abstract problem
\begin{equation}\label{SIP02}
\left\{
     \begin{array}{ll}
       u_t(t)+\mathcal{A}_{\mu}u(t)=F(t) \indent\text{in}\,\,H^{-1}(\Omega),\,\,\,\textrm{a.e.}\,\,t\in(0,T);\\
       u(0)=u_0\indent\textrm{in}\,\,L^2(\Omega),
     \end{array}
   \right.
\end{equation}
   where $$W(0,T;H^1(\Omega),H^{-1}(\Omega)):=\left\{w\in L^2(0,T;H^1(\Omega))\,:\,w_t\in L^2(0,T;H^{-1}(\Omega))\right\}.$$
Furthermore, $W(0,T;H^1(\Omega),H^{-1}(\Omega))\hookrightarrow C([0,T];L^{2}(\Omega))$ continuously due to the Lions--Magenes embedding theorem \cite[Chapter III, Section 1, Theorem 1.2]{Lions-Magenes-1972} (see also \cite[Chapter XVIII, Section 1, Theorems 1 and 2]{DautrayLions92}). Therefore, $u\in C([0,T];L^2(\Omega))\cap L^2(0,T;H^1(\Omega))$. It remains to verify that the abstract setting above is equivalent to Definition \ref{defweaksol}. For this, given the solution $u$ of the abstract problem \eqref{SIP02}, we take $\psi\in H^1(0,T;H^1(\Omega))$ with $\psi(T)=0$, integrating the equation \eqref{SIP02} and using integration by parts, we arrive at
\begin{equation}\label{SIP03}
-\displaystyle\int^T_0\langle u,\psi'\rangle\,\mathrm{d}t+\displaystyle\int^T_0\mathcal{E}_{\mu}(u,\psi)\,\mathrm{d}t=\langle u_0,\psi(0)\rangle+\displaystyle\int^T_0\langle F,\psi\rangle_{-1}\,\mathrm{d}t.
\end{equation}
Combining \eqref{SIP03} with \eqref{SIP00} gives \eqref{formweaksol}. Conversely, if $u$ solves \eqref{formweaksol}, then, taking $\eta\in C^{\infty}_c(0,T)$, we test \eqref{formweaksol} with the function $\eta(t)v$, which yields the distributional equation $u_t=F-\mathcal{A}_{\mu}u$. Clearly $F-\mathcal{A}_{\mu}u\in L^2(0,T;H^{-1}(\Omega))$, from where \eqref{SIP03} follows by density. This completes the proof.
\end{proof}

Next, we give an estimate for weak solutions to problem \eqref{P02}, which will be valuable in the subsequent parts.

\begin{proposition}\label{sup}
    If $u\in C([0,T];L^2(\Omega))\cap L^2(0,T;H^1(\Omega))$ is a weak solution of problem \eqref{P02} on $[0,T]$, for some $T>0$, then
  \begin{align} \label{lemma2.9_Nittka}
            &\sup_{0\leq t \leq T} \int_{\Omega} |u(t)|^{2}\mathrm{d}x+\int_{0}^{T}\|\nabla u(t)\|^2_{_{2,\Omega}} \, \mathrm{d}t \nonumber \\
 &\leq c\left ( \int_{\Omega}|u_{0}|^{2}\mathrm{d}x+\int_{0}^{T}\int_{\Omega} |f(t)|^{2}\mathrm{d}x\, \mathrm{d}t +\int_{0}^{T}\int_{\Gamma}|g(t)|^{2}\, \mathrm{d}\mu \, \mathrm{d}t + \int_{0}^{T} \mathfrak{N}_{_{\Omega}}^{\tilde{s},2}(\tilde{f}(t)) \, \mathrm{d}t + \int_{0}^{T} \mathfrak{N}_{_{\Gamma}}^{\tilde{\tau},2}(\tilde{g}(t))  \, \mathrm{d}t,
 \right )
    \end{align}
    for a constant $c> 0$ that depends only on $T, \Omega, \Gamma$, and $c_0$ (for $c_0>0$ the coercivity constant of the form $\mathcal{E}_{\mu}(\cdot,\cdot)$).   
\end{proposition}

\begin{proof}
    As in the proof of Theorem \ref{existence-sol}, by the Lions--Magenes energy identity (see \cite{Lions-Magenes-1972}), we have
    \begin{equation}\label{sup01}
\frac{\mathrm{d}}{\mathrm{d}t}\|u(t)\|^2_{_{2,\Omega}}=2\langle u_t(t),u(t)\rangle_{-1},\indent\textrm{for a.e.}\,\,\,t\in(0,T).
\end{equation}
Using the fact that $u\in C([0,T];L^2(\Omega))\cap L^2(0,T;H^1(\Omega))$ solves \eqref{formweaksol}, testing the variational equation \eqref{SIP02} with $u(t)$ and using \eqref{sup01} imply that
\begin{equation}\label{sup02}
\frac{1}{2}\frac{\mathrm{d}}{\mathrm{d}t}\|u(t)\|^2_{_{2,\Omega}}+\mathcal{E}_{\mu}(u(t),u(t))=\langle F(t),u(t)\rangle_{-1},\indent\textrm{for a.e.}\,\,\,t\in(0,T),
\end{equation}
where we recall that $F$ was defined by \eqref{SIP00}. From the coercivity of $\mathcal{E}_{\mu}(\cdot,\cdot)$ together with Young's inequality, we infer that
\begin{equation}\label{sup03}
\frac{\mathrm{d}}{\mathrm{d}t}\|u(t)\|^2_{_{2,\Omega}}+c_0\|u(t)\|^2_{_{H^1(\Omega)}}\,\leq\,c^{-1}_0\|F(t)\|^2_{_{H^{-1}(\Omega)}},\indent\textrm{for a.e.}\,\,\,t\in(0,T).
\end{equation}
Recalling that \,$u_t=F-\mathcal{A}_{\mu}u$\, on $H^{-1}(\Omega)$, we integrate in \eqref{sup03} over $[0,T]$, and taking the supremum, we arrive at
\begin{equation}\label{sup04}
\displaystyle\sup_{t\in[0,T]}\|u(t)\|^2_{_{2,\Omega}}+\displaystyle\int^T_0\left(\|u(t)\|^2_{_{H^1(\Omega)}}+\|u_t(t)\|^2_{_{H^{-1}(\Omega)}}\right)\,\mathrm{d}t\,\leq\,c\left(\|u_0\|^2_{_{2,\Omega}}+\|F\|^2_{_{L^2(0,T;H^{-1}(\Omega))}}\right).
\end{equation}
Inserting \eqref{SIP01} into \eqref{sup04} gives \eqref{lemma2.9_Nittka}, as desired.
\end{proof}

\begin{corollary}\label{sup2}
    Under all the conditions in Proposition \ref{sup}, if in addition we assume that $\tilde{f}(t) \in H^{\tilde{s}}(\Omega) \cap W^{\tilde{s}+\epsilon_{\tilde{s}},\tilde{p}}(\Omega)$ and $\tilde{g}(t) \in H^{\tilde{\tau}}(\Gamma) \cap W^{\tilde{\tau}+\epsilon_{\tilde{\tau}},\tilde{q}}(\Gamma)$ for $\min\{\tilde{p},\tilde{q}\}>2$ for a.e. $t\in(0,T)$, and for any $\epsilon_{\tilde{s}},\,\epsilon_{\tilde{\tau}}>0$ such that $\tilde{s}+\epsilon_{\tilde{s}}<1$ and $\tilde{\tau}+\epsilon_{\tilde{\tau}}<1$, then a weak solution $u$ of problem \eqref{P02} satisfies
\begin{align} \label{lemma2.9_Nittka,b}
            &\sup_{0\leq t \leq T} \int_{\Omega} |u(t)|^{2}\mathrm{d}x+\int_{0}^{T}\|\nabla u(\xi)\|^2_{_{2,\Omega}} \, \mathrm{d}\xi \nonumber \\
 &\leq c\left ( \int_{\Omega}|u_{0}|^{2}\mathrm{d}x+\int_{0}^{T}\int_{\Omega} |f(\xi)|^{2}\mathrm{d}x\, \mathrm{d}\xi +\int_{0}^{T}\int_{\Gamma}|g(\xi)|^{2}\, \mathrm{d}\mu \, \mathrm{d}\xi\right.\nonumber \\
 &\indent\indent+\left.\int_{0}^{T}  \left [ \mathfrak{N}_{_{\Omega}}^{\tilde{s}+\epsilon_{\tilde{s}},\tilde{p}}(\tilde{f}(\xi) ) \right]^{\frac{2}{\tilde{p}}} \, \mathrm{d}\xi +  \int_{0}^{T} \left [ \mathfrak{N}_{_{\Gamma}}^{\tilde{\tau}+\epsilon_{\tilde{\tau}},\tilde{q}}(\tilde{g}(\xi) ) \right]^{\frac{2}{\tilde{q}}}  \, \mathrm{d}\xi
 \right ),
    \end{align}
for a constant $c> 0$ that depends only on $T, \Omega, \Gamma$ and the value of $c_{0}$ in the proof of Proposition \ref{sup}.
\end{corollary}

\begin{proof}
In the proof of Proposition \ref{sup}, one only needs to provide additional
estimates for the terms
\[
\mathfrak{N}_{_{\Omega}}^{\tilde{s},2}(\tilde{f}(\xi))
\qquad\text{and}\qquad
\mathfrak{N}_{_{\Gamma}}^{\tilde{\tau},2}(\tilde{g}(\xi)).
\]

For the second term, for a.e. $\xi\in(0,T)$, we have
\begin{align*}\mathfrak{N}_{_{\Gamma}}^{\tilde{\tau},2}(\tilde{g}(\xi))
&=
\int_{\Gamma}\int_{\Gamma}
\frac{|\tilde{g}(x,\xi)-\tilde{g}(y,\xi)|^{2}}
{|x-y|^{d+2\tilde{\tau}}}
\,\mathrm{d}\mu_x\,\mathrm{d}\mu_y
=
\int_{\Gamma}\int_{\Gamma}
\frac{|\tilde{g}(x,\xi)-\tilde{g}(y,\xi)|^{2}}
{|x-y|^{\frac{2d}{\tilde{q}}
      +2(\tilde{\tau}+\epsilon_{\tilde{\tau}})}}
\frac{1}
{|x-y|^{\frac{d(\tilde{q}-2)}{\tilde{q}}
      -2\epsilon_{\tilde{\tau}}}}
\,\mathrm{d}\mu_x\,\mathrm{d}\mu_y
\\
&\leq
\left[
\mathfrak{N}_{_{\Gamma}}^{
\tilde{\tau}+\epsilon_{\tilde{\tau}},\tilde{q}}
(\tilde{g}(\xi))
\right]^{\frac{2}{\tilde{q}}}
\left(
\int_{\Gamma}\int_{\Gamma}
\frac{1}
{|x-y|^{d-
\frac{2\tilde{q}\epsilon_{\tilde{\tau}}}
{\tilde{q}-2}}}
\,\mathrm{d}\mu_x\,\mathrm{d}\mu_y
\right)^{1-\frac{2}{\tilde{q}}}.\end{align*}
Next, we write $\rho:=R_0/2$, where $R_0>0$ is as in
Proposition \ref{d-estimate}, and set
$\Gamma_{\rho}:=\Gamma\cap B(y;\rho)$ for $y\in\Gamma$. Then
\begin{align*}\int_{\Gamma}\int_{\Gamma}
\frac{1}
{|x-y|^{d-
\frac{2\tilde{q}\epsilon_{\tilde{\tau}}}
{\tilde{q}-2}}}
\,\mathrm{d}\mu_x\,\mathrm{d}\mu_y=
\int_{\Gamma}\int_{\Gamma\setminus\Gamma_{\rho}}
\frac{1}
{|x-y|^{d-
\frac{2\tilde{q}\epsilon_{\tilde{\tau}}}
{\tilde{q}-2}}}
\,\mathrm{d}\mu_x\,\mathrm{d}\mu_y
+
\int_{\Gamma}\int_{\Gamma_{\rho}}
\frac{1}
{|x-y|^{d-
\frac{2\tilde{q}\epsilon_{\tilde{\tau}}}
{\tilde{q}-2}}}
\,\mathrm{d}\mu_x\,\mathrm{d}\mu_y .\end{align*}
Clearly,
\[
\int_{\Gamma}\int_{\Gamma\setminus\Gamma_{\rho}}
\frac{1}{|x-y|^{d-\frac{2\tilde{q}\epsilon_{\tilde{\tau}}}
{\tilde{q}-2}}}
\mathrm{d}\mu_{x}\,\mathrm{d}\mu_{y}
\leq
\max\left\{
\rho^{\frac{2\tilde{q}\epsilon_{\tilde{\tau}}}
{\tilde{q}-2}-d},
\operatorname{diam}(\Omega)^{
\frac{2\tilde{q}\epsilon_{\tilde{\tau}}}
{\tilde{q}-2}-d}
\right\}\mu(\Gamma)^{2}.
\]
For the other term, Proposition \ref{d-estimate} gives
\begin{align*}\int_{\Gamma}\int_{\Gamma_{\rho}}
\frac{1}
{|x-y|^{d-
\frac{2\tilde{q}\epsilon_{\tilde{\tau}}}
{\tilde{q}-2}}}
\,\mathrm{d}\mu_x\,\mathrm{d}\mu_y
\leq
\int_{\Gamma}\int_{B(y;\rho)}
\frac{|x-y|^{N-d+
\frac{2\tilde{q}\epsilon_{\tilde{\tau}}}
{\tilde{q}-2}}}
{|x-y|^{N}}
\,\mathrm{d}\mu_x\,\mathrm{d}\mu_y
\leq
C'\rho^{
\frac{2\tilde{q}\epsilon_{\tilde{\tau}}}
{\tilde{q}-2}}
\mu(\Gamma),\end{align*}
where $C'>0$ is the constant appearing in Proposition
\ref{d-estimate}. The same argument applied to the interior term yields
\[
\mathfrak{N}_{_{\Omega}}^{\tilde{s},2}(\tilde{f}(\xi))
\leq
C^{\ast}
\left[
\mathfrak{N}_{_{\Omega}}^{
\tilde{s}+\epsilon_{\tilde{s}},\tilde{p}}
(\tilde{f}(\xi))
\right]^{\frac{2}{\tilde{p}}}
\]
for some constant $C^{\ast}>0$. From here, one proceeds as in the proof of Proposition \ref{sup}, and \eqref{lemma2.9_Nittka,b} follows.
\end{proof}

\indent We can include a refined version of Corollary \ref{sup2}, which will be fundamental in the subsequent estimates.

\begin{corollary}\label{cor:refined-energy}
Assume that \eqref{A1} and \eqref{A3} hold, and let
$u\in C([0,T];L^2(\Omega))\cap L^2(0,T;H^1(\Omega))$
be a weak solution of problem \eqref{P02}. Then there exists a constant
$C_T>0$, independent of $u$ and the data, such that
\begin{equation}\label{eq:refined-energy}
\begin{aligned}
\sup_{0\leq t\leq T}\|u(t)\|_{_{2,\Omega}}^2
 +\int_0^T\|u(t)\|_{_{H^1(\Omega)}}^2\,\mathrm{d}t
\,\leq\,C_T\big(\|u_0\|_{_{2,\Omega}}^2+D_T^2\big),
\end{aligned}
\end{equation}
where
\[
\begin{aligned}
D_T^2:=\|f\|_{_{L^{\kappa_p}(0,T;L^p(\Omega))}}^2
 +\|g\|_{_{L^{\kappa_q}(0,T;L^q(\Gamma))}}^2+\left\{\int_0^T
 \left[\mathfrak N_{_{\Omega}}^{\tilde s+\epsilon_{\tilde s},\tilde p}
 (\tilde f(t))\right]^{\kappa_{\tilde p}/\tilde p}\,\mathrm{d}t
 \right\}^{\frac{2}{\kappa_{\tilde p}}}+\left\{\int_0^T
 \left[\mathfrak N_{_{\Gamma}}^{\tilde\tau+\epsilon_{\tilde\tau},\tilde q}
 (\tilde g(t))\right]^{\kappa_{\tilde q}/\tilde q}\,\mathrm{d}t
 \right\}^{\frac{2}{\kappa_{\tilde q}}}.
\end{aligned}
\]
\end{corollary}

\begin{proof}
We set
\[
M_T:=\left(
\sup_{0\leq t\leq T}\|u(t)\|_{_{2,\Omega}}^2
+\int_0^T\|u(t)\|_{_{H^1(\Omega)}}^2\,\mathrm{d}t
\right)^{1/2},
\]
which is finite by Theorem \ref{existence-sol}. Integrating \eqref{sup02} over $(0,r)$,
where $r\in[0,T]$, and using the coercivity of $\mathcal E_{_{\mu}}(\cdot,\cdot)$,
we obtain
\[
\frac12\|u(r)\|_{_{2,\Omega}}^2
+c_0\int_0^r\|u(t)\|_{_{H^1(\Omega)}}^2\,\mathrm{d}t
\leq\frac12\|u_0\|_{_{2,\Omega}}^2
+\int_0^r|\langle F(t),u(t)\rangle_{{-1}}|\,\mathrm{d}t.
\]
We estimate the terms of \eqref{SIP00}. If $p\geq2$, H\"older's inequality
gives
\[
\int_0^T\int_\Omega |fu|\,\mathrm{d}x\,\mathrm{d}t
\,\leq\, |\Omega|^{1/2-1/p}T^{1-1/\kappa_p}
\|f\|_{_{L^{\kappa_p}(0,T;L^p(\Omega))}}M_T.
\]
If $1<p<2$, then \eqref{A3}(c) implies $\kappa_p>2$ and $p>N/2$.
Consequently, $H^1(\Omega)\hookrightarrow L^{p'}(\Omega)$
by the Sobolev embeddings in Subsection 2.3, with $p'=p/(p-1)$.
Thus
\[
\begin{aligned}
\int_0^T\int_\Omega |fu|\,\mathrm{d}x\,\mathrm{d}t
\,\leq\, C\|f\|_{_{L^2(0,T;L^p(\Omega))}}
\|u\|_{_{L^2(0,T;H^1(\Omega))}}\,\leq\,CT^{1/2-1/\kappa_p}
\|f\|_{_{L^{\kappa_p}(0,T;L^p(\Omega))}}M_T.
\end{aligned}
\]
Similarly, \eqref{A3}(c) implies $\kappa_q>2$ and $q>d/(d-N+2)$,
so that the trace embedding into $L^{q'}(\Gamma)$ holds.
Therefore
\[
\int_0^T\int_\Gamma |gu|\,\mathrm{d}\mu\,\mathrm{d}t
\,\leq\, CT^{1/2-1/\kappa_q}
\|g\|_{_{L^{\kappa_q}(0,T;L^q(\Gamma))}}M_T.
\]
For $N=2$, the embeddings just used hold for every finite target
exponent.

For the nonlocal terms, note that \eqref{A3}(d) implies
$\min\{\tilde p,\tilde q\}>N$ and
$\kappa_{\tilde p},\kappa_{\tilde q}>2$.
Using \eqref{2.04b}, \eqref{2.05} and the fractional seminorm estimates from the
proof of Corollary \ref{sup2}, we obtain
\[
\begin{aligned}
&|\mathcal E_{_{\Omega}}^{(\tilde s)}(\tilde f(t),u(t))|
+|\mathcal E_{_{\Gamma}}^{(\tilde\tau)}(\tilde g(t),u(t))|\,\leq\, C\Big(
 [\mathfrak N_{_{\Omega}}^{\tilde s+\epsilon_{\tilde s},\tilde p}
 (\tilde f(t))]^{1/\tilde p}
 +[\mathfrak N_{_{\Gamma}}^{\tilde\tau+\epsilon_{\tilde\tau},\tilde q}
 (\tilde g(t))]^{1/\tilde q}\Big)
 \|u(t)\|_{_{H^1(\Omega)}}.
\end{aligned}
\]
H\"older's inequality in time bounds the integral of this expression
by $C_T D_T M_T$. Combining all four estimates, we have
$\int_0^r |\langle F(t),u(t)\rangle_{_{-1}}|\,\mathrm{d}t\leq C_T D_T M_T$.
Taking the supremum in $r$ for the first term of the integrated
energy inequality and setting $r=T$ for the integral term,
Young's inequality yields
\[
M_T^2\leq C\|u_0\|_{_{2,\Omega}}^2+C_TD_TM_T
\leq\tfrac12M_T^2+C_T'\big(\|u_0\|_{_{2,\Omega}}^2+D_T^2\big).
\]
Absorbing $\tfrac12 M_T^2$ gives \eqref{eq:refined-energy}, as desired.
\end{proof}

We now introduce the notion of mild solution of problem \eqref{P02}. However, since the data term $F(t)$ given by \eqref{SIP00} lies in $H^{-1}(\Omega)$ for a.e. $t\in(0,T)$, we cannot use the classical definition of mild solution. Instead, we need to define a generalized notion of mild solution in the dual sense. To do this, recalling the bilinear coercive form $\mathcal{E}_{\mu}(\cdot,\cdot)$, the operator $\mathcal{A}_{\mu}$ defined above, and the operator $A_{\mu}$ associated with the form $\mathcal{E}_{\mu}(\cdot,\cdot)$, consider the realization of the variational operator in $H^{-1}(\Omega)$ as the operator $A_{\mu^{\ast}}:H^{-1}(\Omega)\rightarrow H^{-1}(\Omega)$ with $D(A_{\mu^{\ast}})=H^1(\Omega)$, and $A_{\mu^{\ast}}u=\mathcal{A}_{\mu}u$. From the boundedness and coercivity of the form $\mathcal{E}_{\mu}(\cdot,\cdot)$, we see that $-A_{\mu^{\ast}}$ generates an analytic $C_0$-semigroup $\{e^{-tA_{\mu^{\ast}}}\}_{t\geq0}$ over $H^{-1}(\Omega)$, which is consistent with the semigroup $\{e^{-tA_{\mu}}\}_{t\geq0}$ in $L^2(\Omega)$ in the sense that $e^{-tA_{\mu^{\ast}}}h=e^{-tA_{\mu}}h$ for each $h\in L^2(\Omega)$ and $t\geq0$. Now, recall that $F\in L^2(0,T;H^{-1}(\Omega))$ need not to be $L^2$-valued. With this framework in place, we can give the following definition.

\begin{definition} \label{def-classical-mild}
    Let $T>0$ and let $u_0\in L^2(\Omega)$. We say that $u\in C([0,T];H^{-1}(\Omega))$ is a {\bf mild solution of problem \eqref{P02}}, if
    \begin{equation}\label{mild}
u(t)=e^{-tA_{\mu^{\ast}}}u_0+\displaystyle\int^t_0e^{-(t-\xi)A_{\mu^{\ast}}}F(\xi)\,\mathrm{d}\xi,\indent\textrm{for all}\,\,\,t\in [0,T],
    \end{equation}
    where $F(t)$ is given by \eqref{SIP00}. Also, we call $u\in C([0,\infty);H^{-1}(\Omega))$ a mild solution of problem \eqref{P02} in $[0,\infty)$, if $u$ is a mild solution on $[0,T]$ for every $T>0$.
\end{definition}

We end this subsection by showing that the notions of weak and mild solutions of problem \eqref{P02} coincide.

\begin{proposition}\label{C-W-M}
    Let $I=[0,T]$ with $T>0$ or $I=[0,\infty)$, and let $u_0\in L^2(\Omega)$. Then $u\in C(I;L^2(\Omega))\cap L^2_{\mathrm{loc}}(I;H^1(\Omega))$ is a weak solution of problem \eqref{P02} on $I$ if and only if $u\in C(I;H^{-1}(\Omega))$ is a mild solution of problem \eqref{P02} on I.
\end{proposition}

\begin{proof}
Assume first that $u\in C([0,T];L^2(\Omega))\cap L^2(0,T;H^1(\Omega))$ is a weak solution of problem \eqref{P02}. Then, following the proof of Theorem \ref{existence-sol}, we see that $u\in L^2(0,T;H^1(\Omega))\cap H^1(0,T;H^{-1}(\Omega))$ and $u\in C([0,T];L^2(\Omega))$. Moreover, $u_t(t)+A_{\mu^{\ast}}u(t)=F(t)$ in $H^{-1}(\Omega)$, for a.e. $t\in [0,T]$, which implies that $u$ is a strong solution of the Cauchy problem in $H^{-1}(\Omega)$. From here, Ball's Theorem \cite{Ball-1977} shows that \eqref{mild} holds, and thus $u\in C([0,T];H^{-1}(\Omega))$ is a mild solution of problem \eqref{P02}.

Conversely, suppose that $u\in C([0,T];H^{-1}(\Omega))$ is given by \eqref{mild}. If $v\in C([0,T];H^{-1}(\Omega))$ also satisfies \eqref{mild}, then the function $w:=u-v$ lies in $C([0,T];H^{-1}(\Omega))$ and satisfies $w=0$ in $C([0,T];H^{-1}(\Omega))$. Hence, $u=v$ in $C([0,T];H^{-1}(\Omega))$, so the mild solution $u$ is unique. Since problem \eqref{P02} admits a unique weak solution by virtue of Theorem \ref{existence-sol}, these observations imply that $u \in C([0,T];L^2(\Omega))\cap L^2(0,T;H^1(\Omega))$ is such weak solution, as asserted.

Finally, consider the case $I=[0,\infty)$, assuming that
\eqref{A3}(a,b) hold on every finite interval $[0,T]$. By
Definition \ref{defweaksol} and Definition \ref{def-classical-mild}, and applying the preceding arguments to the restriction of $u$ to $[0,T]$ for every $T>0$,
we conclude that
$u\in C([0,\infty);L^2(\Omega))\cap
L^2_{\mathrm{loc}}([0,\infty);H^1(\Omega))$
is a weak solution of problem \eqref{P02} if and only if
$u\in C([0,\infty);H^{-1}(\Omega))$ is a mild solution
of problem \eqref{P02}, as desired.
\end{proof}

\begin{remark}
When $\tilde{f}=\tilde{g}=0$ in \eqref{SIP00} (local inhomogeneous data), the conclusions of Theorem \ref{existence-sol}, Proposition \ref{sup}, and Proposition \ref{C-W-M}, can be obtained by following the approach in \cite[Section 4]{LAN-AVS-23-1} (which was built based on the procedure introduced by Nittka \cite{NITTKA2014}), by going through the operator $\mathbf{A}$ defined on the product space $L^2(\Omega)\times L^2(\Gamma)$, given as in \cite[Definition 6(d)]{LAN-AVS-23-1}. However, when either $\tilde{f}$ or $\tilde{g}$ is nonzero in
(5.1), the product-space identification employed in
\cite[Definition~6(a)]{LAN-AVS-23-1} does not directly provide
the required extension of the corresponding operator to
the appropriate fractional dual spaces, nor does it guarantee
the associated semigroup generation properties
(see \cite[Remark~9]{LAN-AVS-23-1}).
To circumvent these difficulties, we treat all the inhomogeneous
terms in \eqref{SIP00} as elements of the common dual space
$H^{-1}(\Omega)$ and work with the variational realization
$A_{\mu}^{\ast}$ introduced above.
\end{remark}

\subsection{Time-dependent a priori estimates}\label{subsec5.2}

We now concentrate on developing $L^{\infty}$-estimates for weak solutions of the parabolic problem \eqref{P02} under the stated assumptions. Here, we will assume all the conditions in \eqref{A1} and \eqref{A3}.

For convenience, we will deal with functions defined on negative times. In this framework, consider the function $u\in L^{\infty}(-T,0;L^{2}(\Omega)) \cap L^{2}(-T,0;H^{1}( \Omega ))$,  and given $\varsigma\in(0,T]$, we write:
\begin{align*}    \|u\|^{2}_{_{Q(\varsigma)}}:=\displaystyle\mathrm{ess}\sup_{-\varsigma \leq t \leq 0}\int_{\Omega}|u|^{2}\mathrm{d}x+\int_{-\varsigma}^{0}\|\nabla u(t)\|^2_{_{2,\Omega}}\, \mathrm{d}t.\end{align*}
Then, by virtue of \eqref{2.03} and \eqref{2.04}, proceeding as in \cite[Chapter II, Section 3]{LAD-SOL-URAL68}, given $\varsigma\in(0,T]$, we get that:
\begin{align}\label{4.9}
    \|u\|^2_{_{L^{\gamma_{1}}(-\varsigma,0;L^{s_{1}}(\Omega))}}+ \|u\|^2_{_{L^{\gamma_{2}}(-\varsigma,0;L^{s_{2}}(\Gamma))}}\leq c^{\ast}_{0}\|u\|^{2}_{_{Q(\varsigma)}},
\end{align}
for all $u\in L^{\infty}(-T,0;L^{2}(\Omega)) \cap L^{2}(-T,0;H^{1}( \Omega ))$ and for some constant $c^{\ast}_{0}>0$, where $\gamma_{1} \in [2,\infty)$, $s_{1} \in (2,2N/(N-2)]$, $\gamma_{2} \in [2, \infty )$ and $s_{2} \in (2,2d/(N-2)]$, are chosen such that
\begin{equation*}    \frac{1}{\gamma_{1}}+\frac{N}{2s_{1}}=\frac{N}{4} \hspace{0.3cm} \text{and} \hspace{0.3cm} \frac{1}{\gamma_{2}}+\frac{d}{2s_{2}}=\frac{N}{4}.\end{equation*}

Given $u\in L^{\infty}(-T,0;L^{2}(\Omega)) \cap L^{2}(-T,0;H^{1}( \Omega ))$ and $k\geq 0$ a fixed real number, we recall that
\begin{equation}\label{def_u_{k}}
    u_{k}(t):=(u(t)-k)^{+}.
\end{equation}
Clearly $u_{k} \in L^{\infty}(-T,0;L^{2}(\Omega)) \cap L^{2}(-T,0;H^{1}( \Omega ))$. Also, for a fixed function $u\in H^1(\Omega)$ with a well defined trace $u|_{_{\Gamma}}$, we set 
\begin{equation*}    E_{k}(t)=\{x \in \overline{\Omega} \hspace{0.2cm}|\hspace{0.2cm} u(t)\geq k \} \hspace{0.2cm} \text{and} \hspace{0.2cm} D_{k}(t):=D\cap E_{k}(t)\end{equation*}
for each $D \subseteq \mathbb{R}^{N}$ such that $D \cap \overline{\Omega} \neq \emptyset$. Finally, for a measurable function $w$ in $\Omega$ such that $w|_{_{\Gamma}}$ is well-defined, we will denote $\mathbf{w}:=(w,w|_{_{\Gamma}})$. We use the trace notation of Subsection~\ref{subsec2.3}.

Next, we first recall the following intermediate result which will provide a sufficient condition to obtain global boundedness of solutions.

\begin{lemma}\label{lemma-bounded}\,(see \cite{LAN-AVS-23-1})
Given $T>0$ fixed, let
$u\in L^{\infty}(-T,0;L^{2}(\Omega))\cap L^{2}(-T,0;\energyspace)$.
Given integers $K_{1},K_{2}\geq1$, let
$\gamma_{1,\xi},\gamma_{2,\zeta}\in[2,\infty)$,
$s_{1,\xi}\in(2,2N/(N-2)]$, and
$s_{2,\zeta}\in(2,2d/(N-2)]$, for
$\xi\in\{1,\ldots,K_{1}\}$ and $\zeta\in\{1,\ldots,K_{2}\}$, such that
\begin{equation}\label{4.10}
\frac{1}{\gamma_{1,\xi}}+\frac{N}{2s_{1,\xi}}=\frac{N}{4},
\qquad
\frac{1}{\gamma_{2,\zeta}}+\frac{d}{2s_{2,\zeta}}=\frac{N}{4}.
\end{equation}
Assume that there exist constants $\hat{k}_{0},\gamma_{0}>0$ and
$\theta_{1,\xi},\theta_{2,\zeta}>0$ such that, for every
$\varsigma\in(0,T]$, $\varepsilon\in(0,1/2)$, and $k\geq\hat{k}_{0}$,
\begin{align}\label{4.11}
\|u_k\|^{2}_{Q((1-\varepsilon)\varsigma)}
&\leq
\frac{\gamma_{0}}{\varepsilon\varsigma}
\int_{-\varsigma}^{0}\int_{\Omega}|u_k(t)|^{2}\,\mathrm{d}x\,\mathrm{d}t
\nonumber\\
&\quad+
\gamma_{0}k^{2}\sum_{\xi=1}^{K_{1}}
\left(\int_{-\varsigma}^{0}
|\Omega_k(t)|^{\frac{\gamma_{1,\xi}}{s_{1,\xi}}}\,\mathrm{d}t
\right)^{\frac{2(1+\theta_{1,\xi})}{\gamma_{1,\xi}}}
+
\gamma_{0}k^{2}\sum_{\zeta=1}^{K_{2}}
\left(\int_{-\varsigma}^{0}
\mu(\Gamma_k(t))^{\frac{\gamma_{2,\zeta}}{s_{2,\zeta}}}\,\mathrm{d}t
\right)^{\frac{2(1+\theta_{2,\zeta})}{\gamma_{2,\zeta}}}.
\end{align}

Then there exists a constant $C_{0}^{\star}>0$, independent of $u$ and
$\hat{k}_{0}$, such that
\begin{equation*}\operatorname*{ess\,sup}_{[-T/2,0]\times\overline{\Omega}}u
\leq
C_{0}^{\star}
\left(
\|u\|^{2}_{L^{2}(-T,0;L^{2}(\Omega))}
+\hat{k}_{0}^{2}
\right)^{1/2}.\end{equation*}
Moreover, if instead of \eqref{4.11} one has
\begin{align}
\|u_k\|^{2}_{Q(T)}
&\leq
\gamma_{0}\int_{-T}^{0}\int_{\Omega}|u_k(t)|^{2}\,\mathrm{d}x\,\mathrm{d}t
\nonumber\\
&\quad+
\gamma_{0}k^{2}\sum_{\xi=1}^{K_{1}}
\left(\int_{-T}^{0}
|\Omega_k(t)|^{\frac{\gamma_{1,\xi}}{s_{1,\xi}}}\,\mathrm{d}t
\right)^{\frac{2(1+\theta_{1,\xi})}{\gamma_{1,\xi}}}
+
\gamma_{0}k^{2}\sum_{\zeta=1}^{K_{2}}
\left(\int_{-T}^{0}
\mu(\Gamma_k(t))^{\frac{\gamma_{2,\zeta}}{s_{2,\zeta}}}\,\mathrm{d}t
\right)^{\frac{2(1+\theta_{2,\zeta})}{\gamma_{2,\zeta}}},
\label{4.13}
\end{align}
then
\[
\operatorname*{ess\,sup}_{[-T,0]\times\overline{\Omega}}u
\leq
C_{0}^{\star}
\left(
\|u\|^{2}_{L^{2}(-T,0;L^{2}(\Omega))}
+\hat{k}_{0}^{2}
\right)^{1/2}.
\]
\end{lemma}

We now establish a key result concerning the global regularity of weak solutions to problem \eqref{P02}. In time, we first derive local estimates, but under certain additional assumptions, we obtain global estimates in time. The proof is again motivated by the procedures in \cite{LAN-AVS-23-1,NITTKA2014}, but in our case, we have significant changes due to the non-locality of the operators, and the fact that data can also be of nonlocal nature. Therefore, we will provide sufficient details in the proof for the sake of completeness and clarity.

\begin{theorem}\label{estimates1}
     Given $T > 0$ fixed, assume that the conditions \eqref{A1} and \eqref{A3} hold.
Given $u_{0} \in L^{2}(\Omega)$,  let $u \in C([0,T];L^{2}(\Omega)) \cap L^{2}(0,T;\energyspace)$ be a weak solution of problem \eqref{P02}. Then there exists a constant $C>0$ such that
\begin{align}\label{4.30}
    | \|\mathbf{u} \| |^{2}_{_{L^{\infty}(T/2,T;\mathbb{X}^{\infty}(\Omega;\Gamma))}} \leq
    C&\Bigg(\|u\|^{2}_{_{L^{2}(0,T;L^{2}(\Omega))}}+\|f\|^{2}_{_{L^{\kappa_{p}}(0,T;L^{p}(\Omega))}}+\|g\|^{2}_{_{L^{\kappa_{q}}(0,T;L^{q}(\Gamma))}} \nonumber \\
    &+\left\{\int_{0}^{T}\left[ \mathfrak{N}_{_{\Omega}}^{\tilde{s}+\epsilon_{\tilde{s}},\tilde{p}}(\tilde{f}(t))\right]^{\frac{\kappa_{\tilde{p}}}{\tilde{p}}} \, \mathrm{d}t \right\}^{2/\kappa_{\tilde{p}}} + \left\{\int_{0}^{T}\left[ \mathfrak{N}_{_{\Gamma}}^{\tilde{\tau}+\epsilon_{\tilde{\tau}},\tilde{q}}(\tilde{g}(t))\right]^{\frac{\kappa_{\tilde{q}}}{\tilde{q}}} \, \mathrm{d}t \right\}^{2/\kappa_{\tilde{q}}} \Bigg).
\end{align}
If in addition $u_{0}=0$, then we get the global estimate
\begin{align}\label{4.31}
| \|\mathbf{u} \| |^{2}_{_{L^{\infty}(0,T;\mathbb{X}^{\infty}(\Omega;\Gamma))}} \,\leq\, &
C\Bigg(\|u\|^{2}_{_{L^{2}(0,T;L^{2}(\Omega))}}+\|f\|^{2}_{_{L^{\kappa_{p}}(0,T;L^{p}(\Omega))}}+\|g\|^{2}_{_{L^{\kappa_{q}}(0,T;L^{q}(\Gamma))}} \nonumber \\
    &+\left\{\int_{0}^{T}\left[ \mathfrak{N}_{_{\Omega}}^{\tilde{s}+\epsilon_{\tilde{s}},\tilde{p}}(\tilde{f}(t))\right]^{\frac{\kappa_{\tilde{p}}}{\tilde{p}}} \, \mathrm{d}t \right\}^{2/\kappa_{\tilde{p}}} + \left\{\int_{0}^{T}\left[ \mathfrak{N}_{_{\Gamma}}^{\tilde{\tau}+\epsilon_{\tilde{\tau}},\tilde{q}}(\tilde{g}(t))\right]^{\frac{\kappa_{\tilde{q}}}{\tilde{q}}} \, \mathrm{d}t \right\}^{2/\kappa_{\tilde{q}}} \Bigg).
\end{align}
\end{theorem}

\begin{proof}
The proof will follow the approach used in \cite[proof of Theorem 6]{LAN-AVS-23-1}. However, since we are considering nonlocal interior and data terms, important modifications need to be derived, so we will spell out the details when needed. 
    
To begin, consider first the case $N>2$; the simpler case $N=2$ is treated at the end of the proof. By hypothesis $u \in C([0,T];L^{2}(\Omega)) \cap L^{2}(0,T;\energyspace)$ is a weak solution of problem \eqref{P02}. For the moment, assume in addition that $T \leq T_{0}$ for some constant $T_{0} > 0$ (depending only on $N, d, \kappa_{p}, \kappa_{q}, \kappa_{\tilde{p}}, \kappa_{\tilde{q}}, p, q, \tilde{p}, \tilde{q}, |\Omega|, \mu(\Gamma)$). After a time translation, we may assume that problem \eqref{P02} can be solved over $[-T,0]$, with initial value $u_{0}=u(-T)$. Let $u_{k}(t)$ be the function given by \eqref{def_u_{k}}, fix $\varsigma \in (0,T]$, and select a function $\psi \in W^{1,\infty}(-\varsigma,0)$ such that $0 \leq \psi(t) \leq 1$ for all $t \in [-\varsigma,0]$. Assume in addition that either $\psi(-\varsigma)=0$ or $\varsigma=T$ and $u_{k}(-T)=0$. By the convex chain rule applied to
$v\mapsto\frac{1}{2}\|(v-k)^{+}\|_{2,\Omega}^{2}$,
we have
\[
\frac{1}{2}\frac{\mathrm{d}}{\mathrm{d}\xi}
\|u_{k}(\xi)\|_{_{2,\Omega}}^{2}
=
\left\langle
\frac{\mathrm{d}u(\xi)}{\mathrm{d}\xi},u_{k}(\xi)
\right\rangle_{-1},
\]
for a.e. $\xi\in(-T,0)$, where we recall that $\langle\cdot,\cdot\rangle_{-1}$ denotes the duality pairing between $H^{-1}(\Omega)$ and $H^1(\Omega)$. Then for each $t \in [-\varsigma,0]$, recalling that
$\psi(-\varsigma)u_{k}(-\varsigma)=0$, we obtain
\begin{align}\label{4.32}
\frac{\psi(t)^{2}}{2}\|u_{k}(t)\|_{_{2,\Omega}}^{2}
=\int_{-\varsigma}^{t}\psi(\xi)\psi'(\xi)
\|u_{k}(\xi)\|_{_{2,\Omega}}^{2}\mathrm{d}\xi
+\int_{-\varsigma}^{t}\psi^{2}(\xi)
\left\langle
\frac{\mathrm{d}u(\xi)}{\mathrm{d}\xi},u_{k}(\xi)
\right\rangle_{-1}\mathrm{d}\xi.
\end{align}
Moreover, testing the variational equation with
$u_{k}(\xi)$ for a.e. $\xi\in(-\varsigma,0)$ yields
\begin{align}\label{4.33}
\left\langle
\frac{\mathrm{d}u(\xi)}{\mathrm{d}\xi},u_{k}(\xi)
\right\rangle_{-1}
&= -\mathcal{E}_{\mu}(u(\xi),u_{k}(\xi))\nonumber\\
&+\int_{\Omega_{k}(\xi)}
f(x,\xi)u_{k}(\xi)\mathrm{d}x
+\int_{\Gamma_{k}(\xi)}
g(x,\xi)u_{k}(\xi)\mathrm{d}\mu+\mathcal{E}_{_\Omega}^{(\tilde{s})}
(\tilde{f}(\xi),u_{k}(\xi))
+\mathcal{E}_{_\Gamma}^{(\tilde{\tau})}
(\tilde{g}(\xi),u_{k}(\xi)),
\end{align}
where we recall the definition of the form $\mathcal{E}_{\mu}(\cdot,\cdot)$ in \eqref{D02}. Estimating the right-hand side in \eqref{4.33} and using the coercivity of the form \eqref{coercive-form}, we see that
\begin{align}\label{4.34a}
    \mathcal{E}_{\mu}(u(\xi),u_{k}(\xi)) & \geq \mathcal{E}_{\mu}(u_{k}(\xi),u_{k}(\xi))\geq c_0\|u_{k}\|^{2}_{_{\energyspace} },
\end{align}
where $c_0>0$ denotes the coercivity constant associated with the form $\mathcal{E}_{\mu}(\cdot,\cdot)$. By Young's inequality,
\begin{align}\label{4.39}
\int_{\Omega_{k}(\xi)}f(x,\xi)u_{k}(\xi)\mathrm{d}x&+\int_{\Gamma_{k}(\xi)}g(x,\xi)u_{k}(\xi)\, \mathrm{d}\mu \nonumber \\
\leq & \frac{1}{k}\int_{\Omega_{k}(\xi)}|f(x,\xi)|(|u_{k}(\xi)|^{2}+k^{2})\mathrm{d}x+\frac{1}{k}\int_{\Gamma_{k}(\xi)}|g(x,\xi)|(|u_{k}(\xi)|^{2}+k^{2})\, \mathrm{d}\mu.
\end{align}
We observe that 
\begin{align*}     \mathcal{E}^{(\tilde{s})}_{_{\Omega}}(\tilde{f}(x,\xi),u_{k}(\xi)) &=\frac{C_{N,\tilde{s}}}{2}\int_{\Omega}\int_{\Omega}\frac{(\tilde{f}(x,\xi)-\tilde{f}(y,\xi))(u_{k}(x,\xi)-u_{k}(y,\xi))}{|x-y|^{N+2\tilde{s}}}\mathrm{d}x \,\mathrm{d}y \nonumber \\ 
    ={}&\frac{C_{N,\tilde{s}}}{2}\left(\int_{\Omega_{k}(\xi)}\int_{\Omega_{k}(\xi)}\frac{(\tilde{f}(x,\xi)-\tilde{f}(y,\xi))(u_{k}(x,\xi)-u_{k}(y,\xi))}{|x-y|^{N+2\tilde{s}}}\mathrm{d}x \,\mathrm{d}y\right.\nonumber \\
    &+\int_{\Omega \backslash \Omega_{k}(\xi)}\int_{\Omega_k(\xi)}\frac{(\tilde{f}(x,\xi)-\tilde{f}(y,\xi))(u_{k}(x,\xi)-u_{k}(y,\xi))}{|x-y|^{ N+2\tilde{s}}}\mathrm{d}x \,\mathrm{d}y  \nonumber \\
    &\left.+\int_{\Omega_k(\xi)}\int_{\Omega \backslash \Omega_{k}(\xi)}\frac{(\tilde{f}(x,\xi)-\tilde{f}(y,\xi))(u_{k}(x,\xi)-u_{k}(y,\xi))}{|x-y|^{N+2\tilde{s} }}\mathrm{d}x \,\mathrm{d}y\right), \nonumber\end{align*}
 and thus, letting $\mathbf{U}(k)\in\left\{\Omega_k(\xi)\times\Omega_k(\xi),\,(\Omega\setminus\Omega_k(\xi))\times\Omega_k(\xi),\,\Omega_k(\xi)\times(\Omega\setminus\Omega_k(\xi))\right\}$, Young's inequality with a suitable $\epsilon \in (0,1)$ gives:\\[2ex]
 \indent$\displaystyle\iint_{\mathbf{U}(k)}\frac{(\tilde{f}(x,\xi)-\tilde{f}(y,\xi))(u_{k}(x,\xi)-u_{k}(y,\xi))}{|x-y|^{N+2\tilde{s} }}\mathrm{d}x \,\mathrm{d}y$\\
\begin{align}\label{4.39a}
    \leq  \frac{1}{\epsilon} \iint_{\mathbf{U}(k)}\frac{|\tilde{f}(x,\xi)-\tilde{f}(y,\xi)|^{2}}{|x-y|^{N+2\tilde{s} }} \, \mathrm{d}x \, \mathrm{d}y + \epsilon\iint_{\mathbf{U}(k)} \frac{|u_{k}(x,\xi)-u_{k}(y,\xi)|^{2}}{|x-y|^{N+2\tilde{s}}}\mathrm{d}x \,\mathrm{d}y,
\end{align}
and similarly,\\[2ex]
\indent$\iint_{\mathbf{F}(k)}\frac{(\tilde{g}(x,\xi)-\tilde{g}(y,\xi))(u_{k}(x,\xi)-u_{k}(y,\xi))}{|x-y|^{d+2\tilde{\tau}}}\, \mathrm{d}\mu_{x} \,\mathrm{d}\mu_{y}$\\
\begin{align}\label{4.39b}
&\leq  \frac{1}{\epsilon} \iint_{\mathbf{F}(k)}\frac{|\tilde{g}(x,\xi)-\tilde{g}(y,\xi)|^{2}}{|x-y|^{d+2\tilde{\tau} }} \, \mathrm{d}\mu_{x} \, \mathrm{d}\mu_{y} + \epsilon \iint_{\mathbf{F}(k)} \frac{|u_{k}(x,\xi)-u_{k}(y,\xi)|^{2}}{|x-y|^{d+2\tilde{\tau}}}\, \mathrm{d}\mu_{x} \,\mathrm{d}\mu_{y},
\end{align}
for $\mathbf{F}(k)\in\left\{\Gamma_k(\xi)\times\Gamma_k(\xi),\,(\Gamma\setminus\Gamma_k(\xi))\times\Gamma_k(\xi),\,\Gamma_k(\xi)\times(\Gamma\setminus\Gamma_k(\xi))\right\}$. Put $\mathbf{U}_1(k)=\Omega_k(\xi)\times\Omega_k(\xi)$, \,$\mathbf{U}_2(k)=(\Omega\setminus\Omega_k(\xi))\times\Omega_k(\xi)$, \,$\mathbf{U}_3(k)=\Omega_k(\xi)\times(\Omega\setminus\Omega_k(\xi))$, \,$\mathbf{F}_1(k)=\Gamma_k(\xi)\times\Gamma_k(\xi)$,\, $\mathbf{F}_2(k)=(\Gamma\setminus\Gamma_k(\xi))\times\Gamma_k(\xi)$, \,$\mathbf{F}_3(k)=\Gamma_k(\xi)\times(\Gamma\setminus\Gamma_k(\xi))$.
Choosing $\epsilon>0$ such that $0<\epsilon<\frac{c_0}{2}\min\left\{\frac{1}{c^2_3\,C_{N,\tilde{s}}},\frac{1}{c^2_4\,C_{d,\tilde{\tau}}}\right\}$, the terms involving $\mathfrak{N}_{_{\Omega}}^{\tilde{s},2}(u_k)$ and $\mathfrak{N}_{_{\Gamma}}^{\tilde{\tau},2}(u_k)$ are absorbed by the coercive contribution in \eqref{4.34a} (by recalling \eqref{2.04b} and \eqref{2.05}). Thus, we
substitute \eqref{4.34a}, \eqref{4.39}, \eqref{4.39a}, and \eqref{4.39b} into \eqref{4.33}, obtaining that
\begin{align} \label{4.41}
   \left\langle \frac{\mathrm{d}u(\xi)}{\mathrm{d}\xi},u_k(\xi)\right\rangle_{-1} 
 &\leq  -\frac{c_{0}}{2}\|\nabla u_k(\xi)\|^2_{_{2,\Omega}}+\frac{1}{k}\int_{\Omega_{k}(\xi)}|f(x,\xi)|(|u_{k}(\xi)|^{2}+k^{2})\mathrm{d}x+\frac{1}{k}\int_{\Gamma_{k}(\xi)}|g(x,\xi)|(|u_{k}(\xi)|^{2}+k^{2})\, \mathrm{d}\mu\nonumber \\ 
&+\frac{1}{\epsilon}\displaystyle\sum^3_{j=1}\left(\iint_{\mathbf{U}_j(k)}\frac{|\tilde{f}(x,\xi)-\tilde{f}(y,\xi)|^{2}}{|x-y|^{N+2\tilde{s}}}\, \mathrm{d}x \, \mathrm{d}y+\iint_{\mathbf{F}_j(k)} \frac{|\tilde{g}(x,\xi)-\tilde{g}(y,\xi)|^{2}}{|x-y|^{d+2\tilde{\tau}}}\, \mathrm{d}\mu_{x} \, \mathrm{d}\mu_{y}\right).
\end{align} 
From here, we insert \eqref{4.41} into \eqref{4.32} to get that
\begin{align}\label{4.42}
    &\min \left\{\frac{1}{2},\,c'_{0}  \right \} \|\psi u_{k}\|_{_{Q(\varsigma)}}^{2}\nonumber \\
&\leq c\,L_{\psi'}\int_{-\varsigma}^{0}\|u_{k}(t)\|_{_{2,\Omega_{k}(t)}}^{2} \,  \mathrm{d}t  \nonumber \\ 
    &+ \frac{c}{k}\int_{-\varsigma}^{0} \psi(t)^{2} \int_{\Omega_{k}(t)}|f(x,t)|(|u_{k}(t)|^{2}+k^{2}) \, \mathrm{d}x \, \mathrm{d}t
    +\frac{c}{k}\int_{-\varsigma}^{0} \psi^{2}(t)\int_{\Gamma_{k}(t)}|g(x,t)|(|u_{k}(t)|^{2}+k^{2}) \, \mathrm{d}\mu \, \mathrm{d}t \nonumber \\      
    & +\frac{c\,k^2}{\epsilon}\int_{-\varsigma}^{0}\psi(t)^{2} \left \{\displaystyle\sum^3_{j=1}\left(\iint_{\mathbf{U}_j(k)}\frac{|\tilde{f}(x,t)-\tilde{f}(y,t)|^{2}}{k^2|x-y|^{N+2\tilde{s}}}\, \mathrm{d}x \, \mathrm{d}y+\iint_{\mathbf{F}_j(k)} \frac{|\tilde{g}(x,t)-\tilde{g}(y,t)|^{2}}{k^2|x-y|^{d+2\tilde{\tau}}}\, \mathrm{d}\mu_{x} \, \mathrm{d}\mu_{y}\right)\right\}\mathrm{d}t,
\end{align}
for some constant $c'_0>0$ (depending on $c_0,\,c^{\ast}_0$), where $c>0$ denotes a constant that may vary from line to line, and may depend on the measure of the domain and the boundary, and where $L_{\psi'}:=\displaystyle\mathrm{ess}\sup_{-\varsigma \leq t \leq 0}|\psi'(t)|$.
We now seek to estimate the last terms in \eqref{4.42}. For this, we choose

\begin{align*}    &\theta_{1}=\frac{4\check{p}+2\check{\kappa}_{p}N-\check{p}\check{\kappa}_{p}N}{\check{p}\check{\kappa}_{p}N}>0,  \hspace{0.6cm}  \theta_{2}=\frac{4\check{q}+2\check{\kappa}_{q}d-\check{q}\check{\kappa}_{q}N}{\check{q}\check{\kappa}_{q}N}>0, \nonumber \\
    &\theta_{3}=\frac{4\Breve{\tilde{p}}+2\breve{\kappa}_{\tilde{p}}N-\Breve{\tilde{p}}\breve{\kappa}_{\tilde{p}}N}{\Breve{\tilde{p}}\breve{\kappa}_{\tilde{p}}N}>0, \hspace{0.6cm} \theta_{4}=\frac{4\Breve{\tilde{q}}+2\breve{\kappa}_{\tilde{q}}d-\Breve{\tilde{q}}\breve{\kappa}_{\tilde{q}}N}{\Breve{\tilde{q}}\breve{\kappa}_{\tilde{q}}N}>0,  \nonumber\end{align*}
where $\check{\nu}:=\frac{2\nu}{\nu-1}$ and  $\breve{\tilde{\nu}}:=\frac{2\tilde{\nu}}{\tilde{\nu}-2}$, for $\nu \in (1,\infty)$ and $\tilde{\nu} \in (2,\infty)$. Then, 
\begin{equation*}    \frac{1}{\check{\kappa}_{p}(1+\theta_{1})}+\frac{N}{2\check{p}(1+\theta_{1})}=\frac{1}{\check{\kappa}_{q}(1+\theta_{2})}+\frac{d}{2\check{q}(1+\theta_{2})}=\frac{N}{4}\end{equation*}
and
\begin{equation*}    \frac{1}{\breve{\kappa}_{\tilde{p}}(1+\theta_{3})}+\frac{N}{2\breve{\tilde{p}}(1+\theta_{3})}=\frac{1}{\breve{\kappa}_{\tilde{q}}(1+\theta_{4})}+\frac{d}{2\breve{\tilde{q}}(1+\theta_{4})}=\frac{N}{4}.\end{equation*}
We set
\begin{align*}    k_{0}^{2}:=\|f\|^{2}_{_{L^{\kappa_{p}}(-T,0;L^{p}(\Omega))}}+\|g\|^{2}_{_{L^{\kappa_{q}}(-T,0;L^{q}(\Gamma))}} + \left \{\int_{-T}^{0}\left[ \mathfrak{N}_{_{\Omega}}^{\tilde{s}+\epsilon_{\tilde{s}},\tilde{p}}(\tilde{f}(t))\right]^{\frac{\kappa_{\tilde{p}}}{\tilde{p}}} \, \mathrm{d}t \right\}^{\frac{2}{\kappa_{\tilde{p}}}} + \left\{\int_{-T}^{0}\left[ \mathfrak{N}_{_{\Gamma}}^{\tilde{\tau}+\epsilon_{\tilde{\tau}},\tilde{q}}(\tilde{g}(t))\right]^{\frac{\kappa_{\tilde{q}}}{\tilde{q}}} \, \mathrm{d}t \right\}^{\frac{2}{\kappa_{\tilde{q}}}}.\end{align*}
If $k_0=0$, then $F=0$ a.e.\ in $(-T,0)$ (for $F$ given as in \eqref{SIP00}), and hence
$u(t)=e^{-(t+T)A_\mu}u_0$. From the $L^2$-contractivity
of the semigroup, we infer that
\[
\left\|u\left(-\frac{3T}{4}\right)\right\|^2_{_{2,\Omega}}
\leq \frac{4}{T}\int_{-T}^{-3T/4}
\|u(t)\|^2_{_{2,\Omega}}\,\mathrm{d}t.
\]
Since $u(t)\in D(A_\mu)\subset H^1(\Omega)$ for $t>-T$
and the trace commutes with truncations, it holds that
$\|u(t)|_\Gamma\|_{_{\infty,\Gamma}}\leq
\|u(t)\|_{_{\infty,\Omega}}$ for $t\in(-T,0]$ whenever
$u(t)\in L^\infty(\Omega)$. Thus, by \eqref{k02}, the
semigroup property and $L^2$-contractivity, for
$t\in[-T/2,0]$ we have
\[
\begin{aligned}
|\|\mathbf u(t)\||^2_{_{X^\infty(\Omega;\Gamma)}}
=\|u(t)\|^2_{_{\infty,\Omega}}\,\leq\, c
\left\|u\left(-\frac{3T}{4}\right)\right\|^2_{_{2,\Omega}}
\leq C_T\|u\|^2_{_{L^2(-T,0;L^2(\Omega))}}.
\end{aligned}
\]
This yields \eqref{4.30} upon translating back to $[0,T]$.
Moreover, if $u_0=0$, then $u=0$, so \eqref{4.31} follows immediately.
Thus, we can assume that $k_0>0$, and take $k\geq k_0$. Applying H\"older's inequality, we conclude that
\begin{align*}&\displaystyle \frac{1}{k}\int_{-\varsigma}^{0}  \int_{\Omega_{k}(t)}|f(x,t)|\psi(t)^{2}|u_{k}(t)|^{2} \, \mathrm{d}x \,\mathrm{d}t
     \leq\, \frac{1}{k}\|f\|_{_{L^{\kappa_{p}}(-\varsigma,0;L^{p}(\Omega))}} \|\psi u_{k}\|^{2}_{_{L^{\check{\kappa}_{p}}(-\varsigma,0;L^{\check{p}}(\Omega))}}
     \leq \frac{k_{0}}{k} \|\psi u_{k}\|^{2}_{_{L^{\check{\kappa}_{p}}(-\varsigma,0;L^{\check{p}}(\Omega))}}  \nonumber \\
     &\leq \ \|\psi u_{k}\|^{2}_{_{L^{\check{\kappa}_{p}(1+\theta_{1})}(-\varsigma,0;L^{\check{p}(1+\theta_{1})}(\Omega))}} \left \{  \int_{-\varsigma}^{0} |\Omega_{k}(t)|^{\frac{\check{\kappa}_{p}}{\check{p}}} \,\mathrm{d}t \right \}^{\frac{2\theta_{1}}{\check{\kappa}_{p}(1+\theta_{1})}}.\end{align*}

Now, we observe that 
\begin{equation*}    \lim_{\varsigma \rightarrow 0^{+}} \left (  \left \{  \int_{-\varsigma}^{0} |\Omega_{k}(t)|^{\frac{\check{\kappa}_{p}}{\check{p}}} \,\mathrm{d}t \right \}^{\frac{2\theta_{1}}{\check{\kappa}_{p}(1+\theta_{1})}} \right )=0,\end{equation*}
so using this together with the selection of $\theta_{1}$ and \eqref{4.9} entails the existence of a constant $T_{1}=T_{1}(N, \kappa_{p},\theta_{1}, p , |\Omega|)>0$ such that 
\begin{equation*}    \frac{1}{k}\int_{-\varsigma}^{0}  \int_{\Omega_{k}(t)}|f(x,t)|\psi(t)^{2}|u_{k}(t)|^{2} \, \mathrm{d}x \,\mathrm{d}t \leq \frac{1}{8c} \min \left \{ \frac{1}{2}, c'_0\right \}\|\psi u_{k}\|^{2}_{_{Q(\varsigma)}},\end{equation*}
whenever $\varsigma < T_{1}$. Proceeding in the same way, we obtain the existence of positive constant $T_{2}=T_{2}(N,d,\kappa_{q}, \theta_{2},q,\mu \left ( \Gamma \right ) ) >0$ such that 
\begin{equation*}    \frac{1}{k}\int_{-\varsigma}^{0}  \int_{\Gamma_{k}(t)}|g(x,t)|\psi(t)^{2}|u_{k}(t)|^{2} \, \mathrm{d}\mu \,\mathrm{d}t \leq \frac{1}{8c} \min \left \{ \frac{1}{2}, c'_{0} \right \}\|\psi u_{k}\|^{2}_{_{Q(\varsigma)}},\end{equation*}
whenever $\varsigma < T_{2}$. To estimate the nonlocal data terms, for the following mixed-type term (with respect to the target spaces), recalling Fubini's theorem and the proof of Corollary \ref{sup2}, we have that 
\begin{align*}   &\int_{-\varsigma}^{0}\int_{\Omega_{k}(t)}\int_{\Omega\setminus\Omega_{k}(t)} \frac{|\tilde{f}(x,t)-\tilde{f}(y,t)|^{2}}{k^{2}|x-y|^{N+2\tilde{s}}}\, \mathrm{d}x \, \mathrm{d}y \,\mathrm{d}t=\int_{-\varsigma}^{0}\int_{\Omega\setminus\Omega_{k}(t)}\int_{\Omega_{k}(t)} \frac{|\tilde{f}(x,t)-\tilde{f}(y,t)|^{2}}{k^{2}|x-y|^{N+2\tilde{s}}}\, \mathrm{d}y \, \mathrm{d}x \,\mathrm{d}t \nonumber \\
   \leq & \ \frac{1}{k^{2}}\int_{-\varsigma}^{0} \left [\int_{\Omega}\int_{\Omega} \frac{|\tilde{f}(x,t)-\tilde{f}(y,t)|^{\tilde{p}}}{|x-y|^{N+(\tilde{s}+\epsilon_{\tilde{s}})\tilde{p}}}\, \mathrm{d}y \, \mathrm{d}x \right ]^{\frac{2}{\tilde{p}}}\left(\displaystyle\int_{\Omega_k(t)} \displaystyle\int_{\Omega}\displaystyle\frac{1}{|x-y|^{N-\frac{2\tilde{p}\epsilon_{\tilde{s}}}{\tilde{p}-2}}}\mathrm{d}y \, \mathrm{d}x\right)^{1-\frac{2}{\tilde{p}}}
  \,\mathrm{d}t \nonumber \\ 
  \leq& \ \frac{C^{\ast}}{k^{2}}\left \{ \int_{-\varsigma}^{0} \left [\mathfrak{N}_{_{\Omega}}^{\tilde{s}+\epsilon_{\tilde{s}},\tilde{p}}(\tilde{f}(t)) \right ]^{\frac{\kappa_{\tilde{p}}}{\tilde{p}}} \,\mathrm{d}t \right \} ^{\frac{2}{\kappa_{\tilde{p}}}}
  \left \{
  \int_{-\varsigma}^{0}|\Omega_{k}(t)|^{ \frac{\Breve{\kappa}_{\tilde{p}}}{\Breve{\tilde{p}}} }
  \,\mathrm{d}t \right \}^{\frac{2}{\Breve{\kappa}_{\tilde{p}}}} \leq  C^{\ast}
  \left \{
  \int_{-\varsigma}^{0}|\Omega_{k}(t)|^{ \frac{\Breve{\kappa}_{\tilde{p}}}{\Breve{\tilde{p}}} }
  \,\mathrm{d}t \right \}^{\frac{2}{\Breve{\kappa}_{\tilde{p}}}}. \nonumber\end{align*}
for $C^{\ast}>0$ the constant in the proof of Corollary \ref{sup2}. Similarly
\begin{align*}   \int_{-\varsigma}^{0}\int_{\Omega\setminus\Omega_{k}(t)}\int_{\Omega_{k}(t)} \frac{|\tilde{f}(x,t)-\tilde{f}(y,t)|^{2}}{k^{2}|x-y|^{N+2\tilde{s}}}\, \mathrm{d}x \, \mathrm{d}y \,\mathrm{d}t  \leq C^{\ast} 
  \left \{
  \int_{-\varsigma}^{0}|\Omega_{k}(t)|^{ \frac{\Breve{\kappa}_{\tilde{p}}}{\Breve{\tilde{p}}} }
  \, \mathrm{d}t \right \}^{\frac{2}{\Breve{\kappa}_{\tilde{p}}}} \nonumber\end{align*}
and
\begin{align*}   \int_{-\varsigma}^{0}\int_{\Omega_{k}(t)}\int_{\Omega_{k}(t)} \frac{|\tilde{f}(x,t)-\tilde{f}(y,t)|^{2}}{k^{2}|x-y|^{N+2\tilde{s}}}\, \mathrm{d}x \, \mathrm{d}y \,\mathrm{d}t  \leq C^{\ast} 
  \left \{
  \int_{-\varsigma}^{0}|\Omega_{k}(t)|^{ \frac{\Breve{\kappa}_{\tilde{p}}}{\Breve{\tilde{p}}} }
  \, \mathrm{d}t \right \}^{\frac{2}{\Breve{\kappa}_{\tilde{p}}}}. \nonumber\end{align*}
In the same way, we see that
\begin{align*}    &\int_{-\varsigma}^{0} \left \{  \int_{\Gamma_{k}(t)}\int_{\Gamma_{k}(t)} \frac{|\tilde{g}(x,t)-\tilde{g}(y,t)|^{2}}{k^{2}|x-y|^{d+2\tilde{\tau}}}\, \mathrm{d}\mu_{x} \, \mathrm{d}\mu_{y} +\int_{\Gamma_{k}(t)}\int_{\Gamma \backslash \Gamma_{k}(t)} \frac{|\tilde{g}(x,t)-\tilde{g}(y,t)|^{2}}{k^{2}|x-y|^{d+2\tilde{\tau}}}\, \mathrm{d}\mu_{x} \, \mathrm{d}\mu_{y}\right.\\
&+\left.\int_{\Gamma \backslash \Gamma_{k}(t)}\int_{\Gamma_{k}(t)} \frac{|\tilde{g}(x,t)-\tilde{g}(y,t)|^{2}}{k^{2}|x-y|^{d+2\tilde{\tau}}}\, \mathrm{d}\mu_{x} \, \mathrm{d}\mu_{y}   \right\}\,\mathrm{d}t \nonumber \leq  \ 3C^{\ast\ast}
  \left \{
  \int_{-\varsigma}^{0}\mu(\Gamma_{k}(t))^{ \frac{\Breve{\kappa}_{\tilde{q}}}{\Breve{\tilde{q}}} }
  \,\mathrm{d}t \right \}^{\frac{2}{\Breve{\kappa}_{\tilde{q}}}}, \nonumber\end{align*}
for some constant $C^{\ast\ast}>0$,
and thus, substituting all the estimates, and taking $\varsigma\in(0,T_0]$ for $T_0:=\min\{T_1,T_2\}$, we get that
\begin{align}\label{4.49}
    \frac{1}{2}\min \left \{ \frac{1}{2}, c'_{0} \right \} \|\psi u_{k}\|_{_{Q(\varsigma)}}^{2} 
    \leq & \  L_{\psi'}\int_{-\varsigma}^{0}\|u_{k}(t)\|_{_{2,\Omega_{k}(t)}}^{2} \,\mathrm{d}t  \nonumber \\ 
    &+ \frac{3c\,k^{2}}{\epsilon}C^{\ast} 
  \left \{
  \int_{-\varsigma}^{0}|\Omega_{k}(t)|^{ \frac{\Breve{\kappa}_{\tilde{p}}}{\Breve{\tilde{p}}} }
  \, \mathrm{d}t \right \}^{\frac{2}{\Breve{\kappa}_{\tilde{p}}}} + \frac{3c\,k^{2}}{\epsilon} C^{\ast\ast} 
  \left \{
  \int_{-\varsigma}^{0}\mu(\Gamma_{k}(t))^{ \frac{\Breve{\kappa}_{\tilde{q}}}{\Breve{\tilde{q}}} }
  \,\mathrm{d}t \right \}^{\frac{2}{\Breve{\kappa}_{\tilde{q}}}} \nonumber \\
    &+ c\,k^{2}\int_{-\varsigma}^{0}  \int_{\Omega_{k}(t)}\frac{1}{k}|f(x,t)| \, \mathrm{d}x \,\mathrm{d}t
    +c\,k^{2}\int_{-\varsigma}^{0} \int_{\Gamma_{k}(t)}\frac{1}{k}|g(x,t)| \, \mathrm{d}\mu \,\mathrm{d}t.
\end{align}
We now produce estimates for the last two terms in \eqref{4.49}. In fact, recalling that $k \geq k_{0}$ and applying H\"older's inequality, we see that
\begin{align*}     \int_{-\varsigma}^{0}\int_{\Omega_{k}(t)}\frac{1}{k}|f(x,t)| \, \mathrm{d}x \,\mathrm{d}t\,\leq\,\frac{1}{k}\|f\|_{_{L^{\kappa_{p}}(-\varsigma,0;L^{p}(\Omega))}} \left [ \int_{-\varsigma}^{0} |\Omega_{k}(t)|^{ \frac{\kappa_{p}(p-1)}{p(\kappa_{p}-1)} }\,\mathrm{d}t\right ]^{ \frac{\kappa_{p}-1}{\kappa_{p}}}     \leq  \left [ \int_{-\varsigma}^{0} |\Omega_{k}(t)|^{ \frac{\kappa_{p}(p-1)}{p(\kappa_{p}-1)} }\,\mathrm{d}t\right ]^{ \frac{\kappa_{p}-1}{\kappa_{p}}},\end{align*}
and proceeding in the same way, we find that 
\begin{equation*}    \int_{-\varsigma}^{0} \int_{\Gamma_{k}(t)}\frac{1}{k}|g(x,t)| \, \mathrm{d}\mu \, \mathrm{d}t \leq \ \left [ \int_{-\varsigma}^{0} \mu(\Gamma_{k}(t))^{ \frac{\kappa_{q}(q-1)}{q(\kappa_{q}-1)} }\,\mathrm{d}t\right ]^{ \frac{\kappa_{q}-1}{\kappa_{q}}} \end{equation*}
Replacing the estimates above and simplifying, we obtain that

\begin{align*}     \|\psi u_{k}\|_{_{Q(\varsigma)}}^{2} 
    \leq & \  c\, L_{\psi'}\int_{-\varsigma}^{0}\|u_{k}(t)\|_{_{2,\Omega_{k}(t)}}^{2} \,  \mathrm{d}t +c\,k^{2}\left [ \int_{-\varsigma}^{0} |\Omega_{k}(t)|^{ \frac{\kappa_{p}(p-1)}{p(\kappa_{p}-1)} }\,\mathrm{d}t\right ]^{ \frac{\kappa_{p}-1}{\kappa_{p}}} 
    +c\,k^{2}\left [ \int_{-\varsigma}^{0} \mu(\Gamma_{k}(t))^{ \frac{\kappa_{q}(q-1)}{q(\kappa_{q}-1)} }\,\mathrm{d}t\right ]^{ \frac{\kappa_{q}-1}{\kappa_{q}}}  \nonumber  \\
    &+ c\,k^{2}    
  \left \{
  \int_{-\varsigma}^{0}|\Omega_{k}(t)|^{ \frac{\Breve{\kappa}_{\tilde{p}}}{\Breve{\tilde{p}}} }
  \,\mathrm{d}t \right \}^{\frac{2}{\Breve{\kappa}_{\tilde{p}}}} + c\,k^{2}   
  \left \{
  \int_{-\varsigma}^{0}\mu(\Gamma_{k}(t))^{ \frac{\Breve{\kappa}_{\tilde{q}}}{\Breve{\tilde{q}}} }
  \,\mathrm{d}t \right \}^{\frac{2}{\Breve{\kappa}_{\tilde{q}}}}.\end{align*}

We then choose 
$$
\begin{array}{llllll}
\theta_{1,1}=\displaystyle\frac{4\check{p}+2\check{\kappa}_{p}N-\check{p}\check{\kappa}_{p}N}{\check{p}\check{\kappa}_{p}N},  &\hspace{0.6cm}& \gamma_{1,1}:=(1+\theta_{1,1})\check{\kappa}_{p}, & \hspace{0.6cm}&s_{1,1}:=(1+\theta_{1,1})\check{p}, \\ \\ 

\theta_{1,2}=\displaystyle\frac{4\Breve{\tilde{p}}+2\breve{\kappa}_{\tilde{p}}N-\Breve{\tilde{p}}\breve{\kappa}_{\tilde{p}}N}{\Breve{\tilde{p}}\breve{\kappa}_{\tilde{p}}N},&\hspace{0.6cm}& \gamma_{1,2}:=(1+\theta_{1,2})\breve{\kappa}_{\tilde{p}}, & \hspace{0.6cm}&s_{1,2}:=(1+\theta_{1,2})\Breve{\tilde{p}},\\ \\

\theta_{2,1}=\displaystyle\frac{4\check{q}+2\check{\kappa}_{q}d-\check{q}\check{\kappa}_{q}N}{\check{q}\check{\kappa}_{q}N},&\hspace{0.6cm}& \gamma_{2,1}:=(1+\theta_{2,1})\check{\kappa}_{q}, & \hspace{0.6cm}&s_{2,1}:=(1+\theta_{2,1})\check{q},
 \end{array} 
$$

$$
 \begin{array}{llllll}
\theta_{2,2}=\displaystyle\frac{4\Breve{\tilde{q}}+2\breve{\kappa}_{\tilde{q}}d-\Breve{\tilde{q}}\breve{\kappa}_{\tilde{q}}N}{\Breve{\tilde{q}}\breve{\kappa}_{\tilde{q}}N},&\hspace{0.6cm}& \gamma_{2,2}:=(1+\theta_{2,2})\breve{\kappa}_{\tilde{q}}, & \hspace{0.6cm}&s_{2,2}:=(1+\theta_{2,2})\Breve{\tilde{q}}. \\ \\ 
\end{array}
$$
A straightforward calculation shows that the parameters $\theta_{1,\xi},\, \theta_{2,\zeta},\, \gamma_{1,\xi},\, \gamma_{2,\zeta},\, s_{1,\xi},\, s_{2,\zeta}$ \,($\xi, \zeta \in \{1,2\}$) fulfill \eqref{4.10}. Thus, we arrive at
\begin{align}\label{4.54}
     \|\psi u_{k}\|_{_{Q(\varsigma)}}^{2} 
    &\leq  \  c\, L_{\psi'}\int_{-\varsigma}^{0}\|u_{k}(t)\|_{_{2,\Omega_{k}(t)}}^{2} \,  \mathrm{d}t+c\,k^{2} \sum_{\xi=1}^{2} \left [ \int_{-\varsigma}^{0} |\Omega_{k}(t)|^{ \frac{\gamma_{1,\xi}}{s_{1,\xi}} }\,\mathrm{d}t\right ]^{ \frac{2(1+\theta_{1,\xi})}{\gamma_{1,\xi}} }\nonumber\\
    &
    +c\,k^{2} \sum_{\zeta=1}^{2}  \left [ \int_{-\varsigma}^{0} \mu(\Gamma_{k}(t))^{ \frac{\gamma_{2,\zeta}}{s_{2,\zeta}} }\,\mathrm{d}t\right ]^{ \frac{2(1+\theta_{2,\zeta})}{\gamma_{2,\zeta}} }.
\end{align}
To conclude this step, given $\varepsilon \in (0, 1/2)$ fixed, we select
\begin{equation*}    \psi_{\varepsilon}(t):= \left \{  \begin{array}{cll}
       \frac{t+ \varsigma}{\varepsilon \varsigma},  & \quad& \text{if} \ t \in [-\varsigma,-(1-\varepsilon)\varsigma], \\ 
         1,& & \text{if} \ t \in [-(1-\varepsilon)\varsigma,0].
    \end{array}   \right.\end{equation*}
Clearly $\psi_{\varepsilon} \in W^{1,\infty}(-\varsigma,0)$ with $0\leq\psi_{\varepsilon} \leq 1$, $\psi_{\varepsilon} (-\varsigma)=0$, and $L_{\psi^{'}_{\varepsilon}}:=\displaystyle\mathrm{ess}\sup_{-\varsigma \leq t \leq 0}|\psi'_{\varepsilon}(t)|\leq (\varepsilon \varsigma)^{-1}$. Moreover, since $-\varsigma \leq -(1-\varepsilon)\varsigma \leq 0$ and $\psi_{\varepsilon}(t)=1$ for $ t \in [-(1-\varepsilon)\varsigma,0]$, it holds that
$$\|u_k\|^{2}_{_{Q({(1-\varepsilon)\varsigma})}} \leq \|\psi_{\varepsilon} u_k\|^{2}_{_{Q({\varsigma})}}. $$
Therefore, letting $\gamma_{0}:=c$ and replacing $\psi=\psi_{\varepsilon}$ in \eqref{4.54}, we obtain that
\begin{align}\label{4.55}
&\|u_k\|^{2}_{_{Q({(1-\varepsilon)\varsigma})}} \leq \|\psi_{\varepsilon} u_k\|^{2}_{_{Q(\varsigma)}} \nonumber\\ 
    &\leq \frac{\gamma_{0}}{\varepsilon \varsigma} \int_{-\varsigma}^{0}\|u_{k}(t)\|_{_{2,\Omega_{k}(t)}}^{2} \,\mathrm{d}t+\gamma_{0} k^{2}\sum_{\xi=1}^{2} \left [ \int_{-\varsigma}^{0} |\Omega_{k}(t)|^{ \frac{\gamma_{1,\xi}}{s_{1,\xi}} }\,\mathrm{d}t\right ]^{ \frac{2(1+\theta_{1,\xi})}{\gamma_{1,\xi}} }+\gamma_{0} k^{2}\sum_{\zeta=1}^{2}  \left [ \int_{-\varsigma}^{0} \mu(\Gamma_{k}(t))^{ \frac{\gamma_{2,\zeta}}{s_{2,\zeta}} }\,\mathrm{d}t\right ]^{ \frac{2(1+\theta_{2,\zeta})}{\gamma_{2,\zeta}} }.
\end{align}
Therefore, \eqref{4.55} shows that \eqref{4.11} and all conditions of Lemma \ref{lemma-bounded} are satisfied, and thus applying Lemma \ref{lemma-bounded} to both $u$ and $-u$ (the latter one being a weak solution of \eqref{P02} for $f,\,g,\,\tilde{f},\,\tilde{g}$ replaced by $-f,\,-g,\,-\tilde{f},\,-\tilde{g}$), we achieve \eqref{4.30} in the case $T \leq T_{0}$. For the general case, by covering $[T/2,T]$ by finitely many intervals of length at most $T_{0}/2$, and applying all the preceding estimates in each of the intervals, we obtain \eqref{4.30} when $N>2$.

Next, assume in addition that $u(-T)=u_0=0$. If $T\leq T_0$
as above, by choosing $\varsigma:=T$ and $\psi(t):=1$
for all $t\in[-T,0]$, equality \eqref{4.32} becomes
\[
\frac{1}{2}\int_{\Omega_k(t)}|u_k(t)|^2\,\mathrm{d}x
=
\int_{-T}^{t}
\left\langle
\frac{\mathrm{d}u(\xi)}{\mathrm{d}\xi},u_k(\xi)
\right\rangle_{-1}\,\mathrm{d}\xi.
\]
From here, the calculations follow in the same way as in the previous item, and in particular \eqref{4.42} is transformed into 
\begin{align*}    \min\left\{\frac{1}{2},c'_0\right\} & \|\psi u_{k}\|_{_{Q(T)}}^{2} \nonumber \\
    \leq &  \, \int_{-T}^{0} \|u_{k}(t)\|^{2}_{_{2,\Omega_{k}(t)}}\,\mathrm{d}t  \nonumber \\ 
    &+ \frac{1}{k}\int_{-T}^{0} \psi(t)^{2} \int_{\Omega_{k}(t)}|f(x,t)|(|u_{k}(t)|^{2}+k^{2}) \, \mathrm{d}x \,\mathrm{d}t
    +\frac{1}{k}\int_{-T}^{0} \psi^{2}(t)\int_{\Gamma_{k}(t)}|g(x,t)|(|u_{k}(t)|^{2}+k^{2}) \, \mathrm{d}\mu \,\mathrm{d}t \nonumber \\      
    & +\frac{1}{\epsilon}\int_{-T}^{0}\psi(t)^{2} \left \{  \int_{\Omega_{k}(t)}\int_{\Omega_{k}(t)} \frac{|\tilde{f}(x,t)-\tilde{f}(y,t)|^{2}}{|x-y|^{N+2\tilde{s}}}\, \mathrm{d}x \, \mathrm{d}y +\int_{\Omega_{k}(t)}\int_{\Omega \backslash \Omega_{k}(t)} \frac{|\tilde{f}(x,t)-\tilde{f}(y,t)|^{2}}{|x-y|^{N+2\tilde{s}}}\, \mathrm{d}x \, \mathrm{d}y \right.\nonumber \\ 
    &\left. +\int_{\Omega \backslash \Omega_{k}(t)}\int_{\Omega_{k}(t)} \frac{|\tilde{f}(x,t)-\tilde{f}(y,t)|^{2}}{|x-y|^{N+2\tilde{s}}}\, \mathrm{d}x \, \mathrm{d}y  \right\}\,\mathrm{d}t \nonumber \\  
    &+\frac{1}{\epsilon}\int_{-T}^{0}\psi(t)^{2} \left \{  \int_{\Gamma_{k}(t)}\int_{\Gamma_{k}(t)} \frac{|\tilde{g}(x,t)-\tilde{g}(y,t)|^{2}}{|x-y|^{d+2\tilde{\tau}}}\, \mathrm{d}\mu_{x} \, \mathrm{d}\mu_{y} +\int_{\Gamma_{k}(t)}\int_{\Gamma \backslash \Gamma_{k}(t)} \frac{|\tilde{g}(x,t)-\tilde{g}(y,t)|^{2}}{|x-y|^{d+2\tilde{\tau}}}\, \mathrm{d}\mu_{x} \, \mathrm{d}\mu_{y} \right. \nonumber \\ 
    &\left.+\int_{\Gamma \backslash \Gamma_{k}(t)}\int_{\Gamma_{k}(t)} \frac{|\tilde{g}(x,t)-\tilde{g}(y,t)|^{2}}{|x-y|^{d+2\tilde{\tau}}}\, \mathrm{d}\mu_{x} \, \mathrm{d}\mu_{y}   \right\}\,\mathrm{d}t.  \nonumber \end{align*}
Continuing analogously as in the previous case, we arrive at the inequality
\begin{equation}\label{4.58}
    \|u_k\|^{2}_{_{Q(T)}}\leq \gamma_{0} \int_{-T}^{0}\|u_{k}(t)\|_{_{2,\Omega_{k}(t)}}^{2} \,\mathrm{d}t+\gamma_{0} k^{2}\sum_{\xi=1}^{2} \left [ \int_{-T}^{0} |\Omega_{k}(t)|^{ \frac{\gamma_{1,\xi}}{s_{1,\xi}} }\,\mathrm{d}t\right ]^{ \frac{2(1+\theta_{1,\xi})}{\gamma_{1,\xi}} }  
     +\gamma_{0} k^{2}\sum_{\zeta=1}^{2}  \left [ \int_{-T}^{0} \mu(\Gamma_{k}(t))^{ \frac{\gamma_{2,\zeta}}{s_{2,\zeta}} }\,\mathrm{d}t\right ]^{ \frac{2(1+\theta_{2,\zeta})}{\gamma_{2,\zeta}} },
\end{equation}
where all the constants and parameters appearing in \eqref{4.58} are defined as in the previous step. Consequently, \eqref{4.13} is valid
for this case, and another application of 
Lemma \ref{lemma-bounded} gives \eqref{4.31}. This completes the proof of Theorem \ref{estimates1} for the weak solution $u \in C([0,T];L^{2}(\Omega)) \cap L^{2}(0,T;\energyspace)$ of \eqref{P02}, for $T \leq T_{0}$. Using in addition \eqref{4.30} to estimate  $|\|\mathbf{u}\||_{_{L^{\infty}(0,T; \mathbb{X}^{\infty}(\Omega;\Gamma))}}$ for finitely many intervals $I$ of length $T_{0}/2$ that cover $[T_{0},T]$, we are led to \eqref{4.31} when $N>2$.

To complete the proof, we briefly discuss the case $N=2$. Let $\gamma_i,s_i\in(2,\infty)$, $i=1,2$, satisfy
\[
\frac{1}{\gamma_1}+\frac{1}{s_1}=\frac12,
\qquad
\frac{1}{\gamma_2}+\frac{d}{2s_2}=\frac12.
\]
Putting $a_1:=1-2/s_1$ and $a_2:=1-d/s_2$, by the
Sobolev extension theorem (see \cite{JON}), interpolation and the fractional
Sobolev and trace embeddings (recall \eqref{2.04b} and \eqref{2.05}), we have
\[
\begin{aligned}
\|v\|_{_{s_1,\Omega}}
\,\leq \,c\|v\|_{_{2,\Omega}}^{1-a_1}
\|v\|_{_{H^1(\Omega)}}^{a_1}\indent\textrm{and}\indent
\|v\|_{_{s_2,\Gamma}}
\,\leq\, c\|v\|_{_{2,\Omega}}^{1-a_2}
\|v\|_{_{H^1(\Omega)}}^{a_2},
\end{aligned}
\]
for every $v\in H^1(\Omega)$. Since $a_i\gamma_i=2$,
integrating in time and recalling the definition of
$\|\cdot\|_{_{Q(\varsigma)}}$, we obtain \eqref{4.9}.
Moreover, the embeddings \eqref{2.04b} and \eqref{2.05} with $p=2$
remain valid for $N=2$, since $\tilde s<1$ and
$\tilde\tau\leq d/2$. Consequently, the iteration in Lemma \ref{lemma-bounded} applies without change, with $s_{1,\xi},s_{2,\zeta}\in(2,\infty)$
satisfying \eqref{4.10}, using \eqref{4.9} to estimate the level-set
terms and its interior case $\gamma_1=s_1=4$ to estimate
the corresponding $L^2$ term. Finally, by \eqref{A3}(c,d),
the parameters $\theta_{1,\xi}$ and $\theta_{2,\zeta}$
remain strictly positive and the corresponding pairs
of exponents satisfy \eqref{4.10}. Thus, proceeding as in
the case $N>2$, we obtain \eqref{4.30} and \eqref{4.31}, which completes the proof.
\end{proof}

We can now state and prove a central result of the paper concerning the $L^{\infty}$-regularity of weak solutions to problem \eqref{P02}.

\begin{theorem} \label{theorem8}\label{global-local-bounded}
    Given $T>0$ arbitrary fixed and $u_{0} \in L^{\infty}(\Omega)$, assume the conditions \eqref{A1} and \eqref{A3}, and let
    $u \in C([0,T];L^{2}(\Omega))\cap L^{2}(0,T;\energyspace)$ be a weak solution of problem \eqref{P02}. Then there exists a constant $C'>0$ such that
\begin{align}\label{4.60}
    | \|\textbf{u} \| |^{2}_{
    L^{\infty}(0,T;\mathbb{X}^{\infty}(\Omega;\Gamma))}
    &\leq C'
    \Bigg(
    \|u_{0}\|^{2}_{_{\infty,\Omega}}
    +\|f\|^{2}_{_{L^{\kappa_{p}}(0,T;L^{p}(\Omega))}}
    +\|g\|^{2}_{_{L^{\kappa_{q}}(0,T;L^{q}(\Gamma))}}
     \nonumber\\
    &
    +\left\{
    \int_{0}^{T}
    \left[
    \mathfrak{N}_{_{\Omega}}^{
    \tilde{s}+\epsilon_{\tilde{s}},\tilde{p}}
    (\tilde{f}(t))
    \right]^{\frac{\kappa_{\tilde{p}}}{\tilde{p}}}
    \,\mathrm{d}t
    \right\}^{2/\kappa_{\tilde{p}}}
    +\left\{
    \int_{0}^{T}
    \left[
    \mathfrak{N}_{_{\Gamma}}^{
    \tilde{\tau}+\epsilon_{\tilde{\tau}},\tilde{q}}
    (\tilde{g}(t))
    \right]^{\frac{\kappa_{\tilde{q}}}{\tilde{q}}}
    \,\mathrm{d}t
    \right\}^{2/\kappa_{\tilde{q}}}
    \Bigg).
\end{align}
\end{theorem}

\begin{proof}
If $u \in C([0,T];L^{2}(\Omega))
\cap L^{2}(0,T;\energyspace)$ solves \eqref{P02}, then by linearity one can write
\[
u(t)=e^{-tA_{\mu}}u_0+\tilde{u}(t),
\]
where $e^{-tA_{\mu}}u_0$ denotes the unique mild solution of the
homogeneous problem \eqref{P02} for
$f=g=0$ and $\tilde{f}=\tilde{g}=0$,
and $\tilde{u}(t)$ is a weak solution of problem \eqref{P02}
with $\tilde{u}(0)=0$. We notice that by Theorem \ref{existence-sol},
$e^{-tA_{\mu}}u_0$ is exactly the unique weak solution of the
homogeneous problem \eqref{P02}. Since $\{e^{-tA_{\mu}}\}$ is
$L^{\infty}$-contractive, we have
\[
\|e^{-tA_{\mu}}u_0\|_{_{\infty,\Omega}}
\leq
\|u_0\|_{_{\infty,\Omega}},
\]
which together with \eqref{4.31} entails that
\begin{align}\label{4.61}
    \|u\|^{2}_{_{L^{\infty}(0,T;L^{\infty}(\Omega))}}
    &=
    \|e^{-tA_{\mu}}u_0+\tilde{u}(t)\|^{2}_{
    L^{\infty}(0,T;L^{\infty}(\Omega))}
    \leq
    2\Bigg(
    \|u_0\|^{2}_{_{L^{\infty}(\Omega)}}\nonumber\\
    &\qquad+C\Bigg(
    \|\tilde{u}\|^{2}_{_{L^{2}(0,T;L^{2}(\Omega))}}
    +\|f\|^{2}_{_{L^{\kappa_{p}}(0,T;L^{p}(\Omega))}}
    +\|g\|^{2}_{_{L^{\kappa_{q}}(0,T;L^{q}(\Gamma))}}
    \nonumber\\
    &\qquad
    +
    \left\{
    \int_{0}^{T}
    \left[
    \mathfrak{N}_{_{\Omega}}^{
    \tilde{s}+\epsilon_{\tilde{s}},\tilde{p}}
    (\tilde{f}(t))
    \right]^{\frac{\kappa_{\tilde{p}}}{\tilde{p}}}
    \,\mathrm{d}t
    \right\}^{2/\kappa_{\tilde{p}}}
    +
    \left\{
    \int_{0}^{T}
    \left[
    \mathfrak{N}_{_{\Gamma}}^{
    \tilde{\tau}+\epsilon_{\tilde{\tau}},\tilde{q}}
    (\tilde{g}(t))
    \right]^{\frac{\kappa_{\tilde{q}}}{\tilde{q}}}
    \,\mathrm{d}t
    \right\}^{2/\kappa_{\tilde{q}}}
    \Bigg)
    \Bigg).
\end{align}
Furthermore, an application of Corollary \ref{cor:refined-energy} gives
\begin{align}\label{4.62f}
    \|\tilde{u}\|^{2}_{_{L^{2}(0,T;L^{2}(\Omega))}}
    &\leq C_T\,T
    \Bigg[
    \|f\|^{2}_{_{L^{\kappa_p}(0,T;L^p(\Omega))}}
    +\|g\|^{2}_{_{L^{\kappa_q}(0,T;L^{q}(\Gamma))}}
    \nonumber\\
    &
    +
    \left\{
    \int_{0}^{T}
    \left[
    \mathfrak{N}_{_{\Omega}}^{
    \tilde{s}+\epsilon_{\tilde{s}},\tilde{p}}
    (\tilde{f}(t))
    \right]^{\frac{\kappa_{\tilde{p}}}{\tilde{p}}}
    \,\mathrm{d}t
    \right\}^{\frac{2}{\kappa_{\tilde{p}}}}
    +
    \left\{
    \int_{0}^{T}
    \left[
    \mathfrak{N}_{_{\Gamma}}^{
    \tilde{\tau}+\epsilon_{\tilde{\tau}},\tilde{q}}
    (\tilde{g}(t))
    \right]^{\frac{\kappa_{\tilde{q}}}{\tilde{q}}}
    \,\mathrm{d}t
    \right\}^{\frac{2}{\kappa_{\tilde{q}}}}
    \Bigg],
\end{align}
for some constant $C_T>0$. Combining \eqref{4.62f} and \eqref{4.61}
yields the inequality
\begin{align}\label{4.62g}
    \|u \| ^{2}_{
    L^{\infty}(0,T;L^{\infty}(\Omega))}
    &\leq C_{2}^{*}
    \Bigg(
    \|u_{0}\|^{2}_{_{\infty,\Omega}}
    +\|f\|^{2}_{_{L^{\kappa_{p}}(0,T;L^{p}(\Omega))}}
    +\|g\|^{2}_{_{L^{\kappa_{q}}(0,T;L^{q}(\Gamma))}}
     \nonumber\\
    &
    +\left\{
    \int_{0}^{T}
    \left[
    \mathfrak{N}_{_{\Omega}}^{
    \tilde{s}+\epsilon_{\tilde{s}},\tilde{p}}
    (\tilde{f}(t))
    \right]^{\frac{\kappa_{\tilde{p}}}{\tilde{p}}}
    \,\mathrm{d}t
    \right\}^{2/\kappa_{\tilde{p}}}
    +\left\{
    \int_{0}^{T}
    \left[
    \mathfrak{N}_{_{\Gamma}}^{
    \tilde{\tau}+\epsilon_{\tilde{\tau}},\tilde{q}}
    (\tilde{g}(t))
    \right]^{\frac{\kappa_{\tilde{q}}}{\tilde{q}}}
    \,\mathrm{d}t
    \right\}^{2/\kappa_{\tilde{q}}}
    \Bigg).
\end{align}
Since $u(t)\in H^1(\Omega)$ for a.e. $t\in(0,T)$, from trace compatibility with truncation, we see that $\|u(t)\|_{_{\infty,\Gamma}}\leq\|u(t)\|_{_{\infty,\Omega}}$, and thus \eqref{4.60} follows directly from \eqref{4.62g} with the same constant.
\end{proof}

Finally, we show that on time intervals bounded away from zero, spatial boundedness can be obtained under a weaker assumption on the initial condition.
 
\begin{theorem}\label{local-global-bounded}
Given $0<T_1<T_2\leq T$ arbitrary fixed and $u_{0} \in L^{2}(\Omega)$, assume the conditions \eqref{A1} and \eqref{A3}, and let
    $u \in C([0,T];L^{2}(\Omega))\cap L^{2}(0,T;\energyspace)$ be a weak solution of problem \eqref{P02}. Then there exists a constant $C''>0$ such that
\begin{align}\label{4.63}
    | \|\mathbf{u} \| | ^{2}_{
    L^{\infty}(T_{1},T_{2};
    \mathbb{X}^{\infty}(\Omega;\Gamma))}
    \leq C''
    &\Bigg(
    \|u_{0}\|^{2}_{_{2,\Omega}}
    +\|f\|^{2}_{_{L^{\kappa_{p}}(0,T;L^{p}(\Omega))}}
    +\|g\|^{2}_{_{L^{\kappa_{q}}(0,T;L^{q}(\Gamma))}}
    \nonumber\\
    &+
    \left\{
    \int_{0}^{T}
    \left[
    \mathfrak{N}_{_{\Omega}}^{
    \tilde{s}+\epsilon_{\tilde{s}},\tilde{p}}
    (\tilde{f}(t))
    \right]^{\frac{\kappa_{\tilde{p}}}{\tilde{p}}}
    \,\mathrm{d}t
    \right\}^{2/\kappa_{\tilde{p}}}
    +
    \left\{
    \int_{0}^{T}
    \left[
    \mathfrak{N}_{_{\Gamma}}^{
    \tilde{\tau}+\epsilon_{\tilde{\tau}},\tilde{q}}
    (\tilde{g}(t))
    \right]^{\frac{\kappa_{\tilde{q}}}{\tilde{q}}}
    \,\mathrm{d}t
    \right\}^{2/\kappa_{\tilde{q}}}
    \Bigg).
\end{align}
\end{theorem}

\begin{proof}
If
$u \in C([0,T];L^{2}(\Omega))
\cap L^{2}(0,T;\energyspace)$
is a weak solution of \eqref{P02}, then by using the fact that
\[
[T_{1},T_{2}]
\subseteq
\bigcup\limits_{j=1}^{m}
[T_{j}^{*}/2,T_{j}^{*}],
\]
with
$T_{1}^{*} \leq T_{2}^{*} \leq \cdots \leq T_{m}^{*}$
(for some $m \in \mathbb{N}$),
$T_{1}^{*}=T_{1}$, and $T_{m}^{*}=T_{2}$,
one can use the full strength of Theorem \ref{estimates1} to obtain
\begin{align}\label{4.64}
    | \|\textbf{u} \| |^{2}_{
    L^{\infty}(T_{1},T_{2};
    \mathbb{X}^{\infty}(\Omega;\Gamma))}
    \leq C
    &\Bigg(
    \|u\|^{2}_{_{L^{2}(0,T;L^{2}(\Omega))}}
    +\|f\|^{2}_{_{L^{\kappa_{p}}(0,T;L^{p}(\Omega))}}
    +\|g\|^{2}_{_{L^{\kappa_{q}}(0,T;L^{q}(\Gamma))}}
    \nonumber\\
    &+
    \left\{
    \int_{0}^{T}
    \left[
    \mathfrak{N}_{_{\Omega}}^{
    \tilde{s}+\epsilon_{\tilde{s}},\tilde{p}}
    (\tilde{f}(t))
    \right]^{\frac{\kappa_{\tilde{p}}}{\tilde{p}}}
    \,\mathrm{d}t
    \right\}^{2/\kappa_{\tilde{p}}}
    +
    \left\{
    \int_{0}^{T}
    \left[
    \mathfrak{N}_{_{\Gamma}}^{
    \tilde{\tau}+\epsilon_{\tilde{\tau}},\tilde{q}}
    (\tilde{g}(t))
    \right]^{\frac{\kappa_{\tilde{q}}}{\tilde{q}}}
    \,\mathrm{d}t
    \right\}^{2/\kappa_{\tilde{q}}}
    \Bigg).
\end{align}
Moreover, an application of Corollary \ref{cor:refined-energy} gives
\begin{align}\label{4.65}
    \|u\|^{2}_{_{L^{2}(0,T;L^{2}(\Omega))}}
    &\leq
    \int_{0}^{T}
    \sup_{0\leq t\leq T}
    \|u\|^{2}_{_{2,\Omega}}
    \,\mathrm{d}t
    =
    T\sup_{0\leq t\leq T}
    \|u\|^{2}_{_{2,\Omega}}
    \nonumber\leq
    cT\Bigg(
    \|u_{0}\|^{2}_{_{2,\Omega}}
    +\|f\|^{2}_{_{L^{\kappa_{p}}(0,T;L^{p}(\Omega))}}
    +\|g\|^{2}_{_{L^{\kappa_{q}}(0,T;L^{q}(\Gamma))}}
    \nonumber\\
    &\qquad
    +
    \left\{
    \int_{0}^{T}
    \left[
    \mathfrak{N}_{_{\Omega}}^{
    \tilde{s}+\epsilon_{\tilde{s}},\tilde{p}}
    (\tilde{f}(t))
    \right]^{\frac{\kappa_{\tilde{p}}}{\tilde{p}}}
    \,\mathrm{d}t
    \right\}^{2/\kappa_{\tilde{p}}}
    +
    \left\{
    \int_{0}^{T}
    \left[
    \mathfrak{N}_{_{\Gamma}}^{
    \tilde{\tau}+\epsilon_{\tilde{\tau}},\tilde{q}}
    (\tilde{g}(t))
    \right]^{\frac{\kappa_{\tilde{q}}}{\tilde{q}}}
    \,\mathrm{d}t
    \right\}^{2/\kappa_{\tilde{q}}}
    \Bigg),
\end{align}
for some constant $c>0$. Combining \eqref{4.64} and \eqref{4.65}, we are led to
\eqref{4.63}, completing the proof.
\end{proof}

\subsection{Proof of Theorem \ref{Main-T2}(a) and (b)}\label{subsec5.3}

We now give a proof of the first two parts of Theorem \ref{Main-T2}, assuming \eqref{A1} and \eqref{A3}.\\[2ex]
\noindent (a) This has been established in Theorem \ref{existence-sol} and Proposition \ref{C-W-M}.\\[2ex]
(b) We keep all the notation and conditions as in Subsection \ref{subsec5.1}, and for convenience, we write\\[2ex]
\indent$\Upsilon_T(f,g,\tilde{f},\tilde{g})$
\begin{equation}\label{MR3-00}
:=\|f\|_{_{L^{\kappa_{p}}(0,T;L^{p}(\Omega))}}
    +\|g\|_{_{L^{\kappa_{q}}(0,T;L^{q}(\Gamma))}}+
     \left\{
    \int_{0}^{T}
    \left[
    \mathfrak{N}_{_{\Omega}}^{
    \tilde{s}+\epsilon_{\tilde{s}},\tilde{p}}
    (\tilde{f}(t))
    \right]^{\frac{\kappa_{\tilde{p}}}{\tilde{p}}}
    \,\mathrm{d}t
    \right\}^{1/\kappa_{\tilde{p}}}
    +\left\{
    \int_{0}^{T}
    \left[
    \mathfrak{N}_{_{\Gamma}}^{
    \tilde{\tau}+\epsilon_{\tilde{\tau}},\tilde{q}}
    (\tilde{g}(t))
    \right]^{\frac{\kappa_{\tilde{q}}}{\tilde{q}}}
    \,\mathrm{d}t
    \right\}^{1/\kappa_{\tilde{q}}}.
    \end{equation}
    From part (a) above and the proof of Theorem \ref{theorem8}, there exists a unique weak solution $u\in C([0,T];L^{2}(\Omega))\cap L^{2}(0,T;\energyspace)$ of the diffusion equation \eqref{P02}, which can be written as
    \begin{equation}\label{MR3-01}
u(t)=e^{-tA_{\mu}}u_0+\tilde{u}(t),\indent\textrm{for}\,\,\,\tilde{u}\,\,\,\textrm{solution of}\,\,\,\tilde{u}_t+\mathcal{A}_{\mu}\tilde{u}=F(t),\,\,\,\textrm{with}\,\,\,\tilde{u}(0)=0.
    \end{equation}
    Given $f,\,g,\,\tilde{f},\,\tilde{g}$ as in \eqref{A3}, to construct a suitable approximation of the data, let us write
    $$X_1:=L^2(\Omega),\indent\indent X_2:=L^2(\Gamma),\indent\indent X_3:=H^{\tilde{s}}(\Omega),\indent\indent X_4:=H^{\tilde{\tau}}(\Gamma),$$
    $$Y_1:=L^p(\Omega),\indent Y_2:=L^q(\Gamma),\indent Y_3:=W^{\tilde{s}+\epsilon_{\tilde{s}},\tilde{p}}(\Omega),\indent Y_4:=W^{\tilde{\tau}+\epsilon_{\tilde{\tau}},\tilde{q}}(\Gamma),$$
    $$h_1:=f,\indent\indent h_2:=g,\indent\indent h_3:=\tilde{f},\indent\indent h_4:=\tilde{g};\indent\indent \kappa_1:=\kappa_p,\indent\indent\kappa_2:=\kappa_q,\indent\indent\kappa_3:=\kappa_{\tilde{p}},\indent\indent\kappa_4:=\kappa_{\tilde{q}}.$$
    We choose a function $\eta\in C^{\infty}_c(\mathbb{R})$ with $\eta\geq0$ and $\|\eta\|_{_{1,\mathbb{R}}}=1$, and define $\eta_n(t):=n\eta(nt)$, for each $n\in\mathbb{N}$. Then, given $i\in\{1,2,3,4\}$, extend each $h_i$ by zero over $\mathbb{R}\setminus(0,T)$, and define
    $$h^{(i)}_n:=\eta_n\ast h_i,\indent\indent\textrm{for}\,\,\,i\in\{1,2,3,4\}.$$
Then, $\{h^{(i)}_n\}_{n\in\mathbb{N}}\subseteq C^{\infty}([0,T];X_i\cap Y_i)$ for each $i\in\{1,2,3,4\}$. Using density and recalling Minkowski's inequality, we infer that
\begin{equation}\label{MR3-02}
\|h^{(i)}_n-h_i\|_{_{L^2(\mathbb{R};X_i)}}\,\leq\,\displaystyle\int_{\mathbb{R}}\eta_n(\xi)\|h_i(\cdot -\xi)-h_i\|_{_{L^2(\mathbb{R};X_i)}}\,\mathrm{d}\xi\,\stackrel{n\rightarrow\infty}{\longrightarrow}\,0,
\end{equation}
and
\begin{equation}\label{MR3-03}
\|h^{(i)}_n-h_i\|_{_{L^{\kappa_i}(\mathbb{R};Y_i)}}\,\leq\,\displaystyle\int_{\mathbb{R}}\eta_n(\xi)\|h_i(\cdot -\xi)-h_i\|_{_{L^{\kappa_i}(\mathbb{R};Y_i)}}\,\mathrm{d}\xi\,\stackrel{n\rightarrow\infty}{\longrightarrow}\,0,
\end{equation}
for each $i\in\{1,2,3,4\}$. For each $t\in(0,T)$, we define the sequence $\{F_n\}_{n\in\mathbb{N}}\subseteq H^{-1}(\Omega)$ given by
$$\langle F_n(t),v\rangle_{-1}:=\int_{\Omega}f_n(x,t)v  \, \mathrm{d}x + \int_{\Gamma} g_n(x,t)v \, \mathrm{d}\mu+\mathcal{E}^{(\tilde{s})}_{_{\Omega}}(\tilde{f}_n(x,t),v)+\mathcal{E}^{(\tilde{\tau})}_{_{\Gamma}}(\tilde{g}_n(x,t),v),$$
where we recall that $f_n:=h^{(1)}_n$, $g_n:=h^{(2)}_n$, $\tilde{f}_n:=h^{(3)}_n$, and $\tilde{g}_n:=h^{(4)}_n$. Then, it follows that
$$\|F_n-F\|_{_{L^2(0,T;H^{-1}(\Omega))}}\,\leq\,c\displaystyle\sum^4_{i=1}\|h^{(i)}_n-h_i\|_{_{L^2(0,T;X_i)}}\,\stackrel{n\rightarrow\infty}{\longrightarrow}\,0,$$
and thus, in view of \eqref{MR3-00}, we arrive at
\begin{equation}\label{MR3-04}
\|F_n-F\|_{_{L^2(0,T;H^{-1}(\Omega))}}+\Upsilon_T(f_n-f,g_n-g,\tilde{f}_n-\tilde{f},\tilde{g}_n-\tilde{g})\,\stackrel{n\rightarrow\infty}{\longrightarrow}\,0.
\end{equation}

Next, for a fixed $n$ and $t\in(0,T)$, let $u_n(t)\in H^1(\Omega)$ be the unique solution of $\mathcal{A}_{\mu}u_n=F_n(t)$, that is, of problem \eqref{P01} with data $f_0=f_n(t)$, $f_i=0$ ($i\in\{1,\ldots,N\}$), $g=g_n(t)$, $\tilde{f}=\tilde{f}_n(t)$, and $\tilde{g}=\tilde{g}_n(t)$. The coercivity of the form $\mathcal{E}_{\mu}(\cdot,\cdot)$ entails that $u_n=\mathcal{A}_{\mu}^{-1}F_n\in C^1([0,T];H^1(\Omega))$. Since $h^{(i)}_n\in X_i\cap Y_i$ for each $i\in\{1,2,3,4\}$, the fulfillment of condition \eqref{A3}(c,d) implies that condition \eqref{A2}(c,d) is valid, and consequently, Theorem \ref{Holder-continuity}(b) gives that $u_n(t)\in C(\overline{\Omega})$ for each $n\in\mathbb{N}$, with
\begin{equation}\label{MR3-05}
\|u_n(t)\|_{_{C(\overline{\Omega})}}\,\leq\,c\left(\|f_n(t)\|_{_{p,\Omega}}+\left[\mathfrak{N}^{\tilde{s}+\epsilon_{\tilde{s}},\tilde{p}}_{_{\Omega}}(\tilde{f}_n(t))\right]^{1/\tilde p}+\|g_n(t)\|_{_{q,\Gamma}}+\left[\mathfrak{N}^{\tilde{\tau}+\epsilon_{\tilde{\tau}},\tilde{q}}_{_{\Gamma}}(\tilde{g}_n(t))\right]^{1/\tilde q}\right).
\end{equation}
Using the fact that $h^{(i)}_n\in C^{\infty}([0,T];X_i\cap Y_i)$ for each $i\in\{1,2,3,4\}$, it follows that $\partial_th^{(i)}_n(t)\in X_i\cap Y_i$ for each $t\in(0,T)$ and for all $n\in\mathbb{N}$, and thus, if $u'_n(t)$ solves \eqref{P01} for $h^{(i)}_n$ replaced by $\partial_th^{(i)}_n$, then $u'_n(t)\in C(\overline{\Omega})\cap H^1(\Omega)$ and \eqref{MR3-05} holds for $u'_n(t)$ with $h^{(i)}_n$ replaced by $\partial_th^{(i)}_n$. By linearity, the same estimate holds for differences
of solutions corresponding to two sets of data. Now, we write $\mathfrak{h}:=(h_1,h_2,h_3,h_4)$, and put $\mathfrak{X}:=\displaystyle\prod^4_{i=1}(X_i\cap Y_i)$, with norm given by $$\|\mathfrak{h}\|_{_{\mathfrak{X}}}:=\displaystyle\sum^4_{i=1}\|h_i\|_{_{X_i\cap Y_i}}.$$
We define the stationary solution map $S:\mathfrak{X}\rightarrow H^1(\Omega)$ by: $S(\mathfrak{h}):=\mathcal{A}^{-1}_{\mu}F$. Then, for $h^{(i)}_n$ defined as above, we put $\mathfrak{h}_n:=(h^{(1)}_n,h^{(2)}_n,h^{(3)}_n,h^{(4)}_n)$ and $\mathfrak{h}'_n:=(\partial_th^{(1)}_n,\partial_th^{(2)}_n,\partial_th^{(3)}_n,\partial_th^{(4)}_n)$. Then clearly $u_n(t)=S\mathfrak{h}_n(t)$ and $u'_n(t)=S\mathfrak{h}'_n(t)$, and we use the above arguments to obtain that
\begin{equation}\label{MR3-06}
\|S\mathfrak{h}_n(t)\|_{_{H^1(\Omega)}}+\|S\mathfrak{h}_n(t)\|_{_{C(\overline{\Omega})}}\,\leq\,c\|\mathfrak{h}_n(t)\|_{_{\mathfrak{X}}}\indent\textrm{and}\indent\|S\mathfrak{h}'_n(t)\|_{_{H^1(\Omega)}}+\|S\mathfrak{h}'_n(t)\|_{_{C(\overline{\Omega})}}\,\leq\,c\|\mathfrak{h}'_n(t)\|_{_{\mathfrak{X}}}.
\end{equation}
Then, from \eqref{MR3-06}, we get that for $\xi\in(-1,1)\setminus\{0\}$,\\[2ex]
$\left\|\displaystyle\frac{u_n(t+\xi)-u_n(t)}{\xi}-S\mathfrak{h}'_n(t)\right\|_{_{C(\overline{\Omega})\cap H^1(\Omega)}}$\\
$$\leq\frac{\|S(\mathfrak{h}_n(t+\xi)-\mathfrak{h}_n(t)-\xi\mathfrak{h}'_n(t))\|_{_{H^1(\Omega)}}}{|\xi|}+\frac{\|S(\mathfrak{h}_n(t+\xi)-\mathfrak{h}_n(t)-\xi\mathfrak{h}'_n(t))\|_{_{C(\overline{\Omega})}}}{|\xi|}$$
$$\indent\indent\indent\indent\indent\indent\indent\indent\indent\indent\indent\indent\leq c\left\|\displaystyle\frac{\mathfrak{h}_n(t+\xi)-\mathfrak{h}_n(t)}{\xi}-\mathfrak{h}'_n(t)\right\|_{_{\mathfrak{X}}}\stackrel{\xi\rightarrow0}{\longrightarrow}0,$$
which shows that $u_n\in C^1([0,T];C(\overline{\Omega})\cap H^1(\Omega))$ with $\partial_tu_n=S\mathfrak{h}'_n=u'_n$.

Now, recalling \eqref{MR3-01}, let $\tilde{u}_n$ solve \eqref{P02} with $F$ replaced by $F_n$, and with $\tilde{u}_n(0)=0$, so we set $v_n:=\tilde{u}_n-u_n$. Then
$$\partial_tv_n(t)+\mathcal{A}_{\mu}v_n(t)=F_n(t)-(\partial_tu_n(t)+\mathcal{A}_{\mu}u_n(t))=-\partial_tu_n(t)\,\,\,\textrm{in}\,\,\,H^{-1}(\Omega),\indent\textrm{with}\,\,\,v_n(0)=-u_n(0),\,\,\,\textrm{for each}\,\,\,n\in\mathbb{N}.$$
Since $\partial_tu_n\in C([0,T];L^2(\Omega))$, from Ball's theorem \cite{Ball-1977} (see also \cite[Chapter VI, Section 7]{ENG-NAG00}), we infer that
\begin{equation}\label{MR3-07}
\tilde{u}_n(t)=u_n(t)-e^{-tA_{\mu}}u_n(0)-\displaystyle\int^t_0e^{-(t-\xi)A_{\mu}}(\partial_tu_n(\xi))\,\mathrm{d}\xi.
\end{equation}
From Theorem \ref{feller-semi}, one sees that the term $I_n(t):=\int^t_0e^{-(t-\xi)A_{\mu}}(\partial_tu_n(\xi))\,\mathrm{d}\xi$ in \eqref{MR3-07} is well defined over $C(\overline{\Omega})$. Moreover, given $t\in(0,T)$, if $\zeta>0$ is such that $t+\zeta\leq T$, then from the semigroup property, $$I_n(t+\zeta)-I_n(t)=\left(e^{-\zeta A_{\mu}}-I\right)I_n(t)+\displaystyle\int^{t+\zeta}_te^{-(t+\zeta-\xi)A_{\mu}}(\partial_tu_n(\xi))\,\mathrm{d}\xi.$$
The strong continuity and contractivity of $\{e^{-tA_{\mu}}\}_{t\geq0}$ imply that $I_n(\cdot)$ is right continuous, while the fact that the latter term in the right-hand side of the above equality is bounded by $\zeta\displaystyle\sup_{\xi\in[0,T]}\|\partial_tu_n(\xi)\|_{_{C(\overline{\Omega})}}$ together with the Dominated Convergence Theorem gives left continuity for $I_n(\cdot)$. Furthermore, $\|I_n(t)\|_{_{C(\overline{\Omega})}}\leq t \displaystyle\sup_{\xi\in[0,T]}\|\partial_tu_n(\xi)\|_{_{C(\overline{\Omega})}}$, so by combining all this with \eqref{MR3-07}, we establish that $\tilde{u}_n\in C([0,T];C(\overline{\Omega}))$ with $\tilde{u}_n(0)=0$, for every $n\in\mathbb{N}$.

To complete the proof, we seek to pass to the limit in the appropriate way. For this, using Theorem \ref{global-local-bounded} and linearity, and recalling \eqref{MR3-04}, for $m,\,n\in\mathbb{N}$, we obtain that $$\|\tilde{u}_n-\tilde{u}_m\|_{_{C([0,T];C(\overline{\Omega}))}}=\|\tilde{u}_n-\tilde{u}_m\|_{_{L^{\infty}(0,T;L^{\infty}(\Omega))}}\,\leq\,c\,\Upsilon_T(f_n-f_m,g_n-g_m,\tilde{f}_n-\tilde{f}_m,\tilde{g}_n-\tilde{g}_m)\,\stackrel{n,\,m\rightarrow\infty}{\longrightarrow}\,0.$$ Therefore, $\{\tilde{u}_n\}_{_{n\in\mathbb{N}}}$ is a Cauchy sequence in $C([0,T];C(\overline{\Omega}))$, so $\tilde{u}_n\stackrel{n\rightarrow\infty}{\longrightarrow}\tilde{u}^{\ast}$ in $C([0,T];C(\overline{\Omega}))$.

Next, we write $w_n:=\tilde{u}_n-\tilde{u}$, and observe that $w_n$ solves the variational equality $\partial_tw_n+\mathcal{A}_{\mu}w_n=F_n-F$. By the Lions--Magenes identity \cite[Chapter III, Section 1, Theorem 1.2]{Lions-Magenes-1972} together with the coercivity of the form $\mathcal{E}_{\mu}(\cdot,\cdot)$ and Young's inequality, we arrive at
\begin{equation}\label{MR3-08}
\frac{1}{2}\displaystyle\frac{\mathrm{d}}{\mathrm{d}t}\|w_n\|^2_{_{2,\Omega}}+c_0\|w_n\|^2_{_{H^1(\Omega)}}\,\leq\,\|F_n-F\|_{_{H^{-1}(\Omega)}}\|w_n\|_{_{H^1(\Omega)}}\,\leq\,\frac{c_0}{2}\|w_n\|^2_{_{H^1(\Omega)}}+\frac{1}{2c_0}\|F_n-F\|^2_{_{H^{-1}(\Omega)}}.
\end{equation}
Since $w_n(0)=0$, integrating in \eqref{MR3-08} and using \eqref{MR3-04}, we get that
\begin{equation}\label{MR3-09}
\displaystyle\sup_{t\in[0,T]}\|w_n\|^2_{_{2,\Omega}}+c_0\displaystyle\int^T_0\|w_n\|^2_{_{H^1(\Omega)}}\,\mathrm{d}t\,\leq\,\frac{2}{c_0}\|F_n-F\|^2_{_{L^2(0,T;H^{-1}(\Omega))}}\,\stackrel{n\rightarrow\infty}{\longrightarrow}\,0.
\end{equation}
Since $\|\tilde{u}_n-\tilde{u}^{\ast}\|_{_{C([0,T];L^2(\Omega))}}\leq |\Omega|^{1/2}\|\tilde{u}_n-\tilde{u}^{\ast}\|_{_{C([0,T];C(\overline{\Omega}))}}$, we obtain that $\tilde{u}^{\ast}=\tilde{u}$ in $C([0,T];L^2(\Omega))$. This shows that the weak solution $\tilde{u}$ lies in $C([0,T];C(\overline{\Omega}))$ with $\tilde{u}(0)=0$. Finally, passing to the limit and recalling \eqref{MR3-04} gives that
\begin{equation}\label{MR3-10}
\|\tilde{u}\|_{_{C([0,T];C(\overline{\Omega}))}}=\displaystyle\lim_{n\rightarrow\infty}\|\tilde{u}_n\|_{_{C([0,T];C(\overline{\Omega}))}}\,\leq\,c\,\displaystyle\lim_{n\rightarrow\infty}\Upsilon_T(f_n,g_n,\tilde{f}_n,\tilde{g}_n)=c\,\Upsilon_T(f,g,\tilde{f},\tilde{g}).
\end{equation}
As $\{e^{-tA_{\mu}}\}_{t\geq0}$ is sub-Markovian, by virtue of Theorem \ref{feller-semi}, \eqref{MR3-01}, and \eqref{MR3-10}, we conclude that
$$u=e^{-tA_{\mu}}u_0+\tilde{u}\in C([0,T];C(\overline{\Omega}))\indent\indent\textrm{and}\indent\indent\|u\|_{_{C([0,T];C(\overline{\Omega}))}}\,\leq\,c\left(\|u_0\|_{_{C(\overline{\Omega})}}+\Upsilon_T(f,g,\tilde{f},\tilde{g})\right),$$ from where \eqref{Main-Eq2} follows, as desired. $\hfill\square$

Under the hypotheses of Theorem~\ref{Main-T2}(a) and the additional conditions \eqref{A3}(c,d), we claim that
\begin{equation}\label{positive-time-continuity}
u\in C((0,T];C(\overline\Omega))\qquad\text{for every }u_0\in L^2(\Omega)\text{ and every }T>0.
\end{equation}
Indeed, by linearity we write $u(t)=e^{-tA_\mu}u_0+\tilde u(t)$, where $\tilde u$ is the weak solution with zero initial value. Part (b), proved above, gives $\tilde u\in C([0,T];C(\overline\Omega))$. From the factorization in Subsection~\ref{subsec4.3}, $e^{-tA_\mu}$ maps $L^2(\Omega)$ into $C(\overline\Omega)$ for every $t>0$. Given $0<t_0\leq T$, we write
\[
e^{-tA_\mu}u_0=e^{-(t-t_0/2)A_\mu}\big(e^{-t_0A_\mu/2}u_0\big),
\qquad t_0/2\leq t\leq T.
\]
The strong continuity of the semigroup on $C(\overline\Omega)$ then gives continuity at $t_0$. This proves \eqref{positive-time-continuity}. In particular, for this representative the trace is defined by restriction at every positive time. On a compact positive-time interval, the essential supremum in time of the $\mathbb X^\infty(\Omega;\Gamma)$ norm agrees with its supremum, by continuity and the full support of the measures. $\hfill\square$\\

\section{Long-time behavior and convergence to equilibrium}\label{sec6}

In this section we study the asymptotic behavior, as $t\rightarrow\infty$, of weak solutions of the inhomogeneous local-to-nonlocal diffusion problem \eqref{P02}. The arguments are motivated by the convergence analysis developed in \cite[Section 4]{NITTKA2014}. There is, however, an important structural difference between the problem considered there and the present one. Under Assumption \eqref{A1}(c), the zeroth-order terms involving $\alpha$ and $\beta$ make the form $\mathcal{E}_{\mu}(\cdot,\cdot)$ coercive on the whole space $H^1(\Omega)$. Consequently, the homogeneous evolution associated with $A_{\mu}$ has no nontrivial constant equilibrium and, instead of working on a zero-mean subspace, one obtains a spectral gap directly from coercivity. This allows us to prove uniform-in-time estimates and convergence toward the unique stationary state associated with the limiting data.

Throughout this section, Assumption \eqref{A1} is in force. We consider data $f,\,
 g,\,\tilde{f},\,\tilde g$ fulfilling \eqref{A3}(a,b) on every finite time interval. By Definition \ref{defweaksol} and the uniqueness established in Theorem \ref{existence-sol}, the corresponding finite-time weak solutions are consistent and therefore determine a unique weak solution on $[0,\infty)$.

\subsection{A balance identity and the dissipative character of the problem}\label{subsec6.1}

We begin with the analogue of the conservation identity that initiates the convergence analysis in \cite[Section 4]{NITTKA2014}. In the present setting the identity is not conservative, precisely because of the terms involving $\alpha$ and $\beta$.

\begin{proposition}\label{balance-long-time}
Let $u$ be the weak solution of problem \eqref{P02} on $[0,\infty)$. Then, for every $t\geq0$,

\begin{align}\label{balance-identity}
\int_{\Omega}u(t)\,\mathrm{d}x-\int_{\Omega}u_0\,\mathrm{d}x
+\int_0^t\int_{\Omega}\alpha u(\xi)\,\mathrm{d}x\,\mathrm{d}\xi
+\int_0^t\int_{\Gamma}\beta u(\xi)\,\mathrm{d}\mu\,\mathrm{d}\xi=\int_0^t\int_{\Omega}f(x,\xi)\,\mathrm{d}x\,\mathrm{d}\xi
+\int_0^t\int_{\Gamma}g(x,\xi)\,\mathrm{d}\mu\,\mathrm{d}\xi.
\end{align}
In particular, the nonlocal data $\tilde f$ and $\tilde g$ do not contribute to the balance law.
\end{proposition}

\begin{proof}
We fix $T>t$ and choose in \eqref{formweaksol} test functions of the form
$
\psi(x,\xi)=\eta(\xi)
$,
where $\eta\in H^1(0,T)$ and $\eta(T)=0$. Since the spatial function $1$ belongs to $H^1(\Omega)$, we have
\[
\nabla 1=0,
\qquad
\mathcal{E}^{(s)}_{_{\Omega}}(v,1)=0,
\qquad
\mathcal{E}^{(\tau)}_{_{\Gamma}}(v,1)=0
\]
for every admissible $v$. Similarly,
\[
\mathcal{E}^{(\tilde s)}_{_{\Omega}}(\tilde f(\xi),1)=0,
\qquad
\mathcal{E}^{(\tilde\tau)}_{_{\Gamma}}(\tilde g(\xi),1)=0
\]
for almost every $\xi>0$. Hence \eqref{formweaksol} reduces to
\begin{align*}-\int_0^T\eta'(\xi)\left(\int_{\Omega}u(\xi)\,\mathrm{d}x\right)\mathrm{d}\xi
&+\int_0^T\eta(\xi)\left(\int_{\Omega}\alpha u(\xi)\,\mathrm{d}x
+\int_{\Gamma}\beta u(\xi)\,\mathrm{d}\mu\right)\mathrm{d}\xi\\
&=\eta(0)\int_{\Omega}u_0\,\mathrm{d}x
+\int_0^T\eta(\xi)\left(\int_{\Omega}f(\xi)\,\mathrm{d}x
+\int_{\Gamma}g(\xi)\,\mathrm{d}\mu\right)\mathrm{d}\xi.\end{align*}
Therefore, in the sense of distributions on $(0,T)$,
\begin{equation}\label{balance-distribution}
\frac{\mathrm{d}}{\mathrm{d}t}\int_{\Omega}u(t)\,\mathrm{d}x
+\int_{\Omega}\alpha u(t)\,\mathrm{d}x
+\int_{\Gamma}\beta u(t)\,\mathrm{d}\mu
=\int_{\Omega}f(t)\,\mathrm{d}x+\int_{\Gamma}g(t)\,\mathrm{d}\mu.
\end{equation}
The map $t\mapsto u(t)$ is continuous with values in $L^2(\Omega)$ and all the terms in \eqref{balance-distribution} other than the time derivative are locally integrable in time. Integration over $(0,t)$ gives \eqref{balance-identity}.
\end{proof}

\begin{remark}\label{balance-not-conservative}
Identity \eqref{balance-identity} explains why the long-time behavior of problem \eqref{P02} differs from the conservative Neumann situation. Even in the homogeneous case $f=g=\tilde f=\tilde g=0$, the quantity $\int_{\Omega}u(t)\,\mathrm{d}x$ is not conserved in general. Moreover,
\[
\mathcal{E}_{\mu}(1,1)
=\int_{\Omega}\alpha\,\mathrm{d}x+\int_{\Gamma}\beta\,\mathrm{d}\mu>0
\]
under \eqref{A1}(c), and hence constants do not belong to the kernel of the operator associated with $\mathcal{E}_{\mu}$. Thus, for vanishing external data, the natural equilibrium is $0$ rather than the average of $u_0$.
\end{remark}

\subsection{Uniformly mean-integrable functions}\label{subsec6.2}

Following the basic idea in \cite[Definition 4.5]{NITTKA2014}, we introduce spaces which measure the size of time-dependent data on moving intervals. This is the appropriate class for obtaining estimates which are uniform with respect to the final time.

\begin{definition}\label{uniform-mean-spaces}
Let $X$ be a Banach space, let $r\in[1,\infty)$, and fix $T_0>0$. For a strongly measurable function $h:(0,\infty)\to X$, define
\begin{equation*}R^{r,X}_{h,T_0}(t)
:=\left(\int_t^{t+T_0}\|h(\xi)\|_X^r\,\mathrm{d}\xi\right)^{1/r},
\qquad t\geq0.\end{equation*}
We set
\begin{equation*}L_m^r(X)
:=\left\{h\in L^r_{\mathrm{loc}}(0,\infty;X):
R^{r,X}_{h,T_0}\in L^{\infty}(0,\infty)\right\},\end{equation*}
and
\begin{equation*}L_{m,0}^r(X)
:=\left\{h\in L_m^r(X):
\lim_{t\to\infty}R^{r,X}_{h,T_0}(t)=0\right\}.\end{equation*}
We endow $L_m^r(X)$ with the norm
\begin{equation*}\|h\|_{_{L_m^r(X;T_0)}}
:=\sup_{t\geq0}R^{r,X}_{h,T_0}(t).\end{equation*}
When $T_0=1$, we simply write $\|h\|_{_{L_m^r(X)}}$.
\end{definition}

\begin{lemma}\label{moving-window-equivalence}
Let $X$ be a Banach space and $r\in[1,\infty)$. Then the spaces $L_m^r(X)$ and $L_{m,0}^r(X)$ are independent of the particular choice of $T_0>0$ in Definition \ref{uniform-mean-spaces}. More precisely, if $T_1,T_2>0$, then there is a constant $C=C(T_1,T_2,r)>0$ such that
\begin{equation}\label{moving-window-equivalence-eq}
\sup_{t\geq0}R^{r,X}_{h,T_2}(t)
\leq C\sup_{t\geq0}R^{r,X}_{h,T_1}(t).
\end{equation}
Moreover, if $R^{r,X}_{h,T_1}(t)\to0$ as $t\to\infty$, then also $R^{r,X}_{h,T_2}(t)\to0$.
\end{lemma}

\begin{proof}
We choose $m\in\mathbb{N}$ such that $T_2\leq mT_1$. Then
\[
[t,t+T_2]\subseteq\bigcup_{j=0}^{m-1}[t+jT_1,t+(j+1)T_1].
\]
Consequently,
\begin{align*}\left(R^{r,X}_{h,T_2}(t)\right)^r
\leq\sum_{j=0}^{m-1}\int_{t+jT_1}^{t+(j+1)T_1}\|h(\xi)\|_X^r\,\mathrm{d}\xi\leq m\left(\sup_{\zeta\geq0}R^{r,X}_{h,T_1}(\zeta)\right)^r,\end{align*}
which proves \eqref{moving-window-equivalence-eq}. The assertion concerning $L_{m,0}^r(X)$ follows from the same estimate, since all the finitely many quantities
$R^{r,X}_{h,T_1}(t+jT_1)$ tend to zero as $t\to\infty$.
\end{proof}

The following elementary convolution estimate is the key link between the energy inequality and the moving-window spaces.

\begin{lemma}\label{exponential-convolution-lemma}
Let $X$ be a Banach space, $r\in[1,\infty)$, $T_0>0$, and $\omega>0$.
\begin{enumerate}
\item[(a)] If $h\in L_m^r(X)$, then
\begin{equation}\label{convolution-uniform}
\sup_{t\geq0}\int_0^t e^{-\omega(t-\xi)}\|h(\xi)\|_X^r\,\mathrm{d}\xi
\leq\frac{1}{1-e^{-\omega T_0}}
\|h\|_{_{L_m^r(X;T_0)}}^r.
\end{equation}
\item[(b)] If $h\in L_{m,0}^r(X)$, then
\begin{equation}\label{convolution-decay}
\lim_{t\to\infty}
\int_0^t e^{-\omega(t-\xi)}\|h(\xi)\|_X^r\,\mathrm{d}\xi=0.
\end{equation}
\end{enumerate}
\end{lemma}

\begin{proof}
(a) Fix $t>0$ and divide $(0,t)$ into intervals of length at most $T_0$ measured backwards from $t$. More precisely, let
\[
I_k(t):=\big[\max\{0,t-(k+1)T_0\},\,t-kT_0\big]
\]
whenever the right endpoint is positive. For $\xi\in I_k(t)$ one has $t-\xi\geq kT_0$, and hence
\begin{align*}\int_0^t e^{-\omega(t-\xi)}\|h(\xi)\|_X^r\,\mathrm{d}\xi
\leq\sum_{k\geq0}e^{-\omega kT_0}
\int_{I_k(t)}\|h(\xi)\|_X^r\,\mathrm{d}\xi\leq\|h\|_{_{L_m^r(X;T_0)}}^r
\sum_{k\geq0}e^{-\omega kT_0},\end{align*}
which gives \eqref{convolution-uniform}.\\

\noindent(b) Assume now $h\in L_{m,0}^r(X)$ and let $\varepsilon>0$. We choose $t_{\varepsilon}>0$ such that $\displaystyle\sup_{\zeta\geq t_{\varepsilon}}R^{r,X}_{h,T_0}(\zeta)^r<\varepsilon$. For $t>t_{\varepsilon}+T_0$, we split the convolution into the portions corresponding to intervals $I_k(t)$ contained in $(t_{\varepsilon},t)$ and the remaining finitely many intervals contained in $(0,t_{\varepsilon}+T_0)$. The former contribution is bounded by $\varepsilon(1-e^{-\omega T_0})^{-1}$, whereas the latter converges to zero as $t\to\infty$, since the exponential factor tends uniformly to zero on every fixed bounded interval. Since $\varepsilon>0$ is arbitrary, \eqref{convolution-decay} follows.
\end{proof}

\subsection{An exponential \texorpdfstring{$L^2$}{L2}-estimate}\label{subsec6.3}

The next estimate is the main energy inequality of this section. It plays the role of the exponentially weighted estimate, as in \cite[Proposition 4.4]{NITTKA2014}. In our case, the coercivity assumption eliminates the need to subtract the spatial average.

For almost every $t>0$, we set
\begin{equation}\label{D2-data}
\mathfrak{D}_2(t)
:=\|f(t)\|_{_{2,\Omega}}^2
+\|g(t)\|_{_{2,\Gamma}}^2
+\|\tilde f(t)\|_{_{H^{\tilde s}(\Omega)}}^2
+\|\tilde g(t)\|_{_{H^{\tilde\tau}(\Gamma)}}^2.
\end{equation}

\begin{proposition}\label{exponential-L2-estimate}
Let $u_0\in L^2(\Omega)$ and let $u$ be the unique weak solution of problem \eqref{P02} on $[0,\infty)$. There exist constants $\omega>0$ and $C>0$, depending only on the constants in \eqref{A1}, the domain, and the continuity constants of the embeddings used in \eqref{2.04}--\eqref{2.05}, such that
\begin{equation}\label{exponential-energy-estimate}
\|u(t)\|_{_{2,\Omega}}^2
\leq e^{-2\omega t}\|u_0\|_{_{2,\Omega}}^2
+C\int_0^t e^{-2\omega(t-\xi)}\mathfrak{D}_2(\xi)\,\mathrm{d}\xi
\end{equation}
for every $t\geq0$.
\end{proposition}

\begin{proof}
Let $u$ be a weak solution of problem \eqref{P02}. Testing the evolution equation with $u(t)$ and using the weak formulation, we obtain for almost every $t>0$
\begin{align}\label{energy-identity-long}
\frac{1}{2}\frac{\mathrm{d}}{\mathrm{d}t}\|u(t)\|_{_{2,\Omega}}^2
+\mathcal{E}_{\mu}(u(t),u(t))
=\int_{\Omega}f(t)u(t)\,\mathrm{d}x
+\int_{\Gamma}g(t)u(t)\,\mathrm{d}\mu+\mathcal{E}^{(\tilde s)}_{_{\Omega}}(\tilde f(t),u(t))
+\mathcal{E}^{(\tilde\tau)}_{_{\Gamma}}(\tilde g(t),u(t)).
\end{align}
By the coercivity of the form $\mathcal{E}_{\mu}(\cdot,\cdot)$, there is a constant $c_0>0$ such that
\begin{equation}\label{coercivity-long}
\mathcal{E}_{\mu}(v,v)\geq c_0\|v\|_{_{H^1(\Omega)}}^2,
\qquad v\in H^1(\Omega).
\end{equation}
Furthermore, by Cauchy--Schwarz inequality, the trace estimate \eqref{2.04}, and the continuous embeddings of $H^1(\Omega)$ into $H^{\tilde s}(\Omega)$ and $H^{\tilde\tau}(\Gamma)$, there exists a constant $C_0>0$ such that
\begin{align}\label{forcing-functional-bound}
\left|\int_{\Omega}f(t)v\,\mathrm{d}x
+\int_{\Gamma}g(t)v\,\mathrm{d}\mu
+\mathcal{E}^{(\tilde s)}_{_{\Omega}}(\tilde f(t),v)
+\mathcal{E}^{(\tilde\tau)}_{_{\Gamma}}(\tilde g(t),v)\right|\leq C_0\mathfrak{D}_2(t)^{1/2}\|v\|_{_{H^1(\Omega)}},
\qquad\textrm{for each}\,\, v\in H^1(\Omega).
\end{align}
Using Young's inequality in \eqref{forcing-functional-bound}, with $v=u(t)$, and combining \eqref{energy-identity-long}--\eqref{forcing-functional-bound}, we infer that
\begin{equation*}\frac{\mathrm{d}}{\mathrm{d}t}\|u(t)\|_{_{2,\Omega}}^2
+c_0\|u(t)\|_{_{H^1(\Omega)}}^2
\leq C\mathfrak{D}_2(t).\end{equation*}
Here $C:=C_0^2/c_0$. Since $\|u\|_{_{H^1(\Omega)}}^2\geq\|u\|_{_{2,\Omega}}^2$, if we put $2\omega:=c_0$, then
\begin{equation*}\frac{\mathrm{d}}{\mathrm{d}t}\|u(t)\|_{_{2,\Omega}}^2
+2\omega\|u(t)\|_{_{2,\Omega}}^2
\leq C\mathfrak{D}_2(t).\end{equation*}
Multiplying by $e^{2\omega t}$ and integrating over $(0,t)$ gives \eqref{exponential-energy-estimate}, as desired.
\end{proof}

\begin{corollary}\label{homogeneous-exponential-stability}
For every $u_0\in L^2(\Omega)$,
\begin{equation*}\|e^{-tA_{\mu}}u_0\|_{_{2,\Omega}}
\leq e^{-\omega t}\|u_0\|_{_{2,\Omega}},
\qquad t\geq0,\end{equation*}
where $\omega>0$ is as in Proposition \ref{exponential-L2-estimate}. In particular, the homogeneous semigroup is exponentially stable on $L^2(\Omega)$.
\end{corollary}

\begin{proof}
We apply \eqref{exponential-energy-estimate} with $f=g=\tilde f=\tilde g=0$ and take square roots.
\end{proof}

\subsection{Uniform-in-time boundedness and \texorpdfstring{$L^2$}{L2}-convergence}\label{subsec6.4}

We can now formulate the first principal long-time result. It is the counterpart, in the present coercive local-to-nonlocal setting, of \cite[Theorem 4.7]{NITTKA2014}.

\begin{theorem}\label{longtime-L2}
Let $u_0\in L^2(\Omega)$ and let $u$ be the unique weak solution of problem \eqref{P02} on $[0,\infty)$. Assume that
\begin{equation*}\begin{aligned}
f&\in L_m^2(L^2(\Omega)),
&\qquad g&\in L_m^2(L^2(\Gamma)),\\
\tilde f&\in L_m^2(H^{\tilde s}(\Omega)),
&\qquad \tilde g&\in L_m^2(H^{\tilde\tau}(\Gamma)).
\end{aligned}\end{equation*}
Then
\begin{equation}\label{uniform-L2-bound}
\sup_{t\geq0}\|u(t)\|_{_{2,\Omega}}^2
\leq C\left(
\|u_0\|_{_{2,\Omega}}^2
+\|f\|_{_{L_m^2(L^2(\Omega))}}^2
+\|g\|_{_{L_m^2(L^2(\Gamma))}}^2
+\|\tilde f\|_{_{L_m^2(H^{\tilde s}(\Omega))}}^2
+\|\tilde g\|_{_{L_m^2(H^{\tilde\tau}(\Gamma))}}^2
\right)
\end{equation}
for some constant $C>0$ independent of $t$ and $u$. If in addition
\begin{equation}\label{Lm20-assumption}
\begin{aligned}
f&\in L_{m,0}^2(L^2(\Omega)),
&\qquad g&\in L_{m,0}^2(L^2(\Gamma)),\\
\tilde f&\in L_{m,0}^2(H^{\tilde s}(\Omega)),
&\qquad \tilde g&\in L_{m,0}^2(H^{\tilde\tau}(\Gamma)),
\end{aligned}
\end{equation}
then
\begin{equation}\label{L2-decay-zero}
\lim_{t\to\infty}\|u(t)\|_{_{2,\Omega}}=0.
\end{equation}
\end{theorem}

\begin{proof}
Let $\omega>0$ be the constant in Proposition \ref{exponential-L2-estimate}. Applying Lemma \ref{exponential-convolution-lemma}(a), with $r=2$ and $T_0=1$, to each of the four terms in \eqref{D2-data}, we obtain
\begin{align*}\sup_{t\geq0}\int_0^t e^{-2\omega(t-\xi)}\mathfrak{D}_2(\xi)\,\mathrm{d}\xi
\leq C_{\omega}\Big(&\|f\|_{_{L_m^2(L^2(\Omega))}}^2
+\|g\|_{_{L_m^2(L^2(\Gamma))}}^2+\|\tilde f\|_{_{L_m^2(H^{\tilde s}(\Omega))}}^2
+\|\tilde g\|_{_{L_m^2(H^{\tilde\tau}(\Gamma))}}^2\Big).\end{align*}
Combining this inequality with \eqref{exponential-energy-estimate} yields \eqref{uniform-L2-bound}. Assume now \eqref{Lm20-assumption}. By Lemma \ref{exponential-convolution-lemma}(b),
\[
\int_0^t e^{-2\omega(t-\xi)}\mathfrak{D}_2(\xi)\,\mathrm{d}\xi\longrightarrow0
\qquad\text{as }t\to\infty.
\]
The first term on the right-hand side of \eqref{exponential-energy-estimate} also tends to zero, and hence \eqref{L2-decay-zero} follows.
\end{proof}

\begin{remark}\label{finite-energy-implies-decay}
The decay conclusion in Theorem \ref{longtime-L2} holds, in particular, if
\[
f\in L^2(0,\infty;L^2(\Omega)),\quad
g\in L^2(0,\infty;L^2(\Gamma)),
\]
\[
\tilde f\in L^2(0,\infty;H^{\tilde s}(\Omega)),\quad
\tilde g\in L^2(0,\infty;H^{\tilde\tau}(\Gamma)),
\]
since every such function belongs to the corresponding $L_{m,0}^2$-space.
\end{remark}

\subsection{Stationary states and convergence to equilibrium}\label{subsec6.5}

The preceding theorem treats forcing terms which vanish asymptotically. We now allow the data to converge, in the moving-mean sense, to nonzero time-independent limits. The limiting profile is the unique stationary solution associated with those data.

Let
\begin{equation}\label{stationary-data}
f_{\infty}\in L^2(\Omega),\qquad
g_{\infty}\in L^2(\Gamma),\qquad
\tilde f_{\infty}\in H^{\tilde s}(\Omega),\qquad
\tilde g_{\infty}\in H^{\tilde\tau}(\Gamma).
\end{equation}
We consider the stationary local-to-nonlocal problem
\begin{equation}\label{Pinf}
\left\{
\begin{aligned}
-\Delta u_{\infty}+(-\Delta)^s_{_{\Omega}}u_{\infty}+\alpha u_{\infty}
&=f_{\infty}+(-\Delta)^{\tilde s}_{_{\Omega}}\tilde f_{\infty}
&&\text{in }\Omega,\\[0.4em]
\frac{\partial u_{\infty}}{\partial\nu}
+B_{N,s}\mathcal{N}^{2-2s}u_{\infty}
+(-\Delta)^{\tau}_{_{\Gamma}}u_{\infty}+\beta u_{\infty}
&=B_{N,\tilde s}\mathcal{N}^{2-2\tilde s}\tilde f_{\infty}
+g_{\infty}+(-\Delta)^{\tilde\tau}_{_{\Gamma}}\tilde g_{\infty}
&&\text{on }\Gamma.
\end{aligned}
\right.
\end{equation}

\begin{proposition}\label{stationary-limit-state}
For every quadruple of data satisfying \eqref{stationary-data}, problem \eqref{Pinf} admits a unique weak solution $u_{\infty}\in H^1(\Omega)$, characterized by
\begin{align}\label{stationary-variational}
\mathcal{E}_{\mu}(u_{\infty},v)
&=\int_{\Omega}f_{\infty}v\,\mathrm{d}x
+\mathcal{E}^{(\tilde s)}_{_{\Omega}}(\tilde f_{\infty},v)
+\int_{\Gamma}g_{\infty}v\,\mathrm{d}\mu
+\mathcal{E}^{(\tilde\tau)}_{_{\Gamma}}(\tilde g_{\infty},v)
\end{align}
for all $v\in H^1(\Omega)$. Moreover,
\begin{equation}\label{stationary-H1-bound}
\|u_{\infty}\|_{_{H^1(\Omega)}}
\leq C\left(
\|f_{\infty}\|_{_{2,\Omega}}
+\|g_{\infty}\|_{_{2,\Gamma}}
+\|\tilde f_{\infty}\|_{_{H^{\tilde s}(\Omega)}}
+\|\tilde g_{\infty}\|_{_{H^{\tilde\tau}(\Gamma)}}
\right).
\end{equation}
If the stationary data satisfy the stronger spatial assumptions required in \eqref{A2}(c,d) (with $f_i=0$ for $1\leq i\leq N$), then the conclusions of Theorem \ref{Holder-continuity}(b) apply to $u_{\infty}$.
\end{proposition}

\begin{proof}
The existence of a weak solution solving \eqref{stationary-variational} follows at once from Subsection \ref{subsec3.1}. Testing with $v=u_{\infty}$, using coercivity and the same estimates employed in \eqref{forcing-functional-bound}, gives \eqref{stationary-H1-bound}. The final assertion follows from Theorem \ref{Holder-continuity}.
\end{proof}

\begin{theorem}\label{convergence-stationary-L2}
Let $u$ be the weak solution of problem \eqref{P02} and let $u_{\infty}$ be the stationary state given by Proposition \ref{stationary-limit-state}. Assume
\begin{equation}\label{stationary-Lm-assumption}
\begin{aligned}
f-f_{\infty}&\in L_m^2(L^2(\Omega)),
&\qquad g-g_{\infty}&\in L_m^2(L^2(\Gamma)),\\
\tilde f-\tilde f_{\infty}&\in L_m^2(H^{\tilde s}(\Omega)),
&\qquad \tilde g-\tilde g_{\infty}&\in L_m^2(H^{\tilde\tau}(\Gamma)).
\end{aligned}
\end{equation}
Then
\begin{align}\label{stationary-uniform-L2}
\sup_{t\geq0}\|u(t)-u_{\infty}\|_{_{2,\Omega}}^2
\leq C\Big(&\|u_0-u_{\infty}\|_{_{2,\Omega}}^2
+\|f-f_{\infty}\|_{_{L_m^2(L^2(\Omega))}}^2
+\|g-g_{\infty}\|_{_{L_m^2(L^2(\Gamma))}}^2\nonumber\\
&+\|\tilde f-\tilde f_{\infty}\|_{_{L_m^2(H^{\tilde s}(\Omega))}}^2
+\|\tilde g-\tilde g_{\infty}\|_{_{L_m^2(H^{\tilde\tau}(\Gamma))}}^2\Big).
\end{align}
If, in addition, all four differences in \eqref{stationary-Lm-assumption} belong to the corresponding $L_{m,0}^2$-spaces, then
\begin{equation}\label{stationary-L2-convergence}
\lim_{t\to\infty}\|u(t)-u_{\infty}\|_{_{2,\Omega}}=0.
\end{equation}
\end{theorem}

\begin{proof}
We set
$
w(t):=u(t)-u_{\infty}
$.
Subtracting \eqref{stationary-variational} from the weak formulation of problem \eqref{P02}, we see that $w$ is the weak solution of the same evolution problem with initial condition
\[
w(0)=u_0-u_{\infty}
\quad
\text{and data}
\quad
f-f_{\infty},\qquad g-g_{\infty},\qquad
\tilde f-\tilde f_{\infty},\qquad
\tilde g-\tilde g_{\infty}.
\]
Hence \eqref{stationary-uniform-L2} follows directly from Theorem \ref{longtime-L2}. If all four differences belong to the corresponding $L_{m,0}^2$-spaces, applying the decay part of the same theorem to $w$ gives \eqref{stationary-L2-convergence}.
\end{proof}

\begin{corollary}\label{time-independent-forcing-convergence}
Assume that the data in problem \eqref{P02} are independent of time, namely
\[
f(t)=f_{\infty},\qquad g(t)=g_{\infty},\qquad
\tilde f(t)=\tilde f_{\infty},\qquad
\tilde g(t)=\tilde g_{\infty}
\]
for almost every $t>0$. Then
\begin{equation}\label{constant-forcing-exp-convergence}
\|u(t)-u_{\infty}\|_{_{2,\Omega}}
\leq e^{-\omega t}\|u_0-u_{\infty}\|_{_{2,\Omega}},
\qquad t\geq0.
\end{equation}
\end{corollary}

\begin{proof}
The function $w=u-u_{\infty}$ solves the homogeneous problem. Thus \eqref{constant-forcing-exp-convergence} follows from Corollary \ref{homogeneous-exponential-stability}.
\end{proof}

\begin{corollary}\label{exponentially-converging-data}
Let the assumptions of Theorem \ref{convergence-stationary-L2} hold. Suppose, in addition, that there exist constants $M,\gamma>0$ such that
\begin{align}\label{exp-data-decay}
&\|f(t)-f_{\infty}\|_{_{2,\Omega}}
+\|g(t)-g_{\infty}\|_{_{2,\Gamma}}
+\|\tilde f(t)-\tilde f_{\infty}\|_{_{H^{\tilde s}(\Omega)}}
+\|\tilde g(t)-\tilde g_{\infty}\|_{_{H^{\tilde\tau}(\Gamma)}}
\leq Me^{-\gamma t}
\end{align}
for almost every $t>0$. Then, for every
$
0<\sigma<\min\{\omega,\gamma\}
$,
there exists a constant $C_{\sigma}>0$ such that
\begin{equation}\label{exp-state-convergence}
\|u(t)-u_{\infty}\|_{_{2,\Omega}}
\leq C_{\sigma}e^{-\sigma t},
\qquad t\geq0.
\end{equation}
\end{corollary}

\begin{proof}
Applying \eqref{exponential-energy-estimate} to $w=u-u_{\infty}$ and using \eqref{exp-data-decay}, we obtain
\[
\|w(t)\|_{_{2,\Omega}}^2
\leq e^{-2\omega t}\|w(0)\|_{_{2,\Omega}}^2
+CM^2\int_0^t e^{-2\omega(t-\xi)}e^{-2\gamma\xi}\,\mathrm{d}\xi.
\]
The convolution on the right-hand side decays at every exponential rate strictly smaller than $2\min\{\omega,\gamma\}$. Taking square roots proves \eqref{exp-state-convergence}.
\end{proof}

\subsection{\texorpdfstring{$L^{\infty}$}{L-infinity}-boundedness and uniform convergence}\label{subsec6.6}

We now combine the $L^2$-convergence obtained above with the time-dependent a priori estimates developed in the preceding section. This step is the precise point where those estimates enter the asymptotic analysis. It parallels the passage from $L^2$-convergence to uniform convergence in \cite[Corollary 4.8]{NITTKA2014}.

We retain the notation $\mathbf{v}=(v,v|_{_{\Gamma}})$ introduced in Subsection~\ref{subsec5.2}, with the norm of $\mathbb X^\infty(\Omega;\Gamma)$ as in Subsection~\ref{subsec2.1}.

We use \eqref{positive-time-continuity}, established in Subsection \ref{subsec5.3}, to pass from essential bounds in time to pointwise bounds on positive-time intervals.

\begin{theorem}\label{longtime-Linfty}
Assume the hypotheses of Theorem \ref{longtime-L2}. Let
$$
\kappa_p,\kappa_q,\kappa_{\tilde p},\kappa_{\tilde q},
 p,q,\tilde p,\tilde q\in[2,\infty)
$$
satisfy the full strength of \eqref{A3}, and fix $\epsilon_{\tilde{s}},\epsilon_{\tilde{\tau}}>0$ as in Theorem \ref{estimates1}. Assume, in addition, that
\begin{equation}\label{strong-Lm-assumption}
\begin{aligned}
f&\in L_m^{\kappa_p}(L^p(\Omega)),
&\qquad g&\in L_m^{\kappa_q}(L^q(\Gamma)),\\
\tilde f&\in L_m^{\kappa_{\tilde p}}(W^{\tilde{s}+\epsilon_{\tilde{s}},\tilde p}(\Omega)),
&\qquad \tilde g&\in L_m^{\kappa_{\tilde q}}(W^{\tilde{\tau}+\epsilon_{\tilde{\tau}},\tilde q}(\Gamma)).
\end{aligned}
\end{equation}
Then, for every $t_0>0$,
\begin{equation}\label{eventual-Linfty-bound}
\sup_{t\geq t_0}
|\|\mathbf{u}(t)\||_{_{\mathbb{X}^{\infty}(\Omega;\Gamma)}}<\infty.
\end{equation}
If $u_0\in L^{\infty}(\Omega)$, then
\begin{equation}\label{global-bulk-Linfty-bound}
\sup_{t\geq0}\|u(t)\|_{_{\infty,\Omega}}<\infty.
\end{equation}
In this case,
\begin{equation}\label{global-full-Linfty-bound}
\sup_{t>0}
|\|\mathbf{u}(t)\||_{_{\mathbb{X}^{\infty}(\Omega;\Gamma)}}<\infty.
\end{equation}
If, in addition, $u_0$ has a trace $u_0|_{_{\Gamma}}\in L^{\infty}(\Gamma)$, then the supremum in \eqref{global-full-Linfty-bound} can be taken over $t\geq0$.
If the four data in \eqref{Lm20-assumption} belong to the corresponding $L_{m,0}^2$-spaces and, in addition, each of the four data in \eqref{strong-Lm-assumption} belongs to the corresponding $L_{m,0}^{\kappa}$-space, then
\begin{equation}\label{Linfty-decay-zero}
\lim_{t\to\infty}
|\|\mathbf{u}(t)\||_{_{\mathbb{X}^{\infty}(\Omega;\Gamma)}}=0.
\end{equation}
\end{theorem}

\begin{proof}
We first establish the eventual $L^{\infty}$-bound. For convenience, we fix
$T_{\ast}=2$; any fixed positive length would work equally well. For every
$t\geq2$, we define the time-translated function
\[
u^{(t)}(\xi):=u(t-2+\xi),
\qquad 0\leq\xi\leq2.
\]
Since the operator in \eqref{P02} is autonomous, $u^{(t)}$ is again a weak
solution of the same problem on $[0,2]$, with initial value $u(t-2)$ and
translated data
\[
f^{(t)}(\xi):=f(t-2+\xi),\qquad
g^{(t)}(\xi):=g(t-2+\xi),
\quad
\text{and}
\quad
\tilde f^{(t)}(\xi):=\tilde f(t-2+\xi),\qquad
\tilde g^{(t)}(\xi):=\tilde g(t-2+\xi).
\]
Applying Theorem \ref{estimates1}, and in particular estimate \eqref{4.30},
to $u^{(t)}$ on $[0,2]$, we obtain
\begin{align}\label{translated-Linfty-estimate}
\operatorname*{ess\,sup}_{t-1<\xi<t}
|\|\mathbf{u}(\xi)\||_{_{\mathbb{X}^{\infty}(\Omega;\Gamma)}}^2
\leq C\Bigg(&
\int_{t-2}^{t}\|u(\xi)\|_{_{2,\Omega}}^2\,\mathrm{d}\xi
+\|f\|_{_{L^{\kappa_p}(t-2,t;L^p(\Omega))}}^2
+\|g\|_{_{L^{\kappa_q}(t-2,t;L^q(\Gamma))}}^2
\nonumber\\
&+\|\tilde f\|_{_{L^{\kappa_{\tilde p}}
(t-2,t;W^{\tilde{s}+\epsilon_{\tilde{s}},\tilde p}(\Omega))}}^2
+\|\tilde g\|_{_{L^{\kappa_{\tilde q}}
(t-2,t;W^{\tilde{\tau}+\epsilon_{\tilde{\tau}},\tilde q}(\Gamma))}}^2
\Bigg),
\end{align}
where $C>0$ depends only on the parameters and on the fixed
window length $T_{\ast}=2$, and is therefore independent of the translation
parameter $t$. By \eqref{positive-time-continuity}, the essential supremum on $(t-1,t)$ equals the supremum on $[t-1,t]$. By Theorem \ref{longtime-L2},
$
\sup_{\xi\geq0}\|u(\xi)\|_{_{2,\Omega}}<\infty
$,
and hence
\[
\int_{t-2}^{t}\|u(\xi)\|_{_{2,\Omega}}^2\,\mathrm{d}\xi
\leq
2\sup_{\xi\geq0}\|u(\xi)\|_{_{2,\Omega}}^2,
\qquad t\geq2.
\]
Moreover, by \eqref{strong-Lm-assumption} and Lemma
\ref{moving-window-equivalence}, each of the remaining terms on the
right-hand side of \eqref{translated-Linfty-estimate} is uniformly bounded
with respect to $t$. Consequently,
\[
\sup_{t\geq1}
|\|\mathbf{u}(t)\||_{_{\mathbb{X}^{\infty}(\Omega;\Gamma)}}<\infty.
\]
Indeed, given any $t_1\geq1$, choosing $t=t_1+1$ in
\eqref{translated-Linfty-estimate} yields the desired bound at time $t_1$. It remains to control the solution away from $t=0$. For any fixed
$0<t_0<1$, Theorem \ref{local-global-bounded}, applied on $(t_0,1)$, together with \eqref{positive-time-continuity}, gives
\[
\sup_{t_0\leq t\leq1}
|\|\mathbf{u}(t)\||_{_{\mathbb{X}^{\infty}(\Omega;\Gamma)}}<\infty.
\]
Combining this estimate with the preceding one proves
\eqref{eventual-Linfty-bound}.

Suppose now that $u_0\in L^{\infty}(\Omega)$. Applying Theorem
\ref{global-local-bounded} on the fixed interval $[0,2]$ provides the
required essential bound near $t=0$. By \eqref{positive-time-continuity}, it holds at every positive time, and the bound at zero follows from the initial datum. Therefore
\eqref{global-bulk-Linfty-bound} follows. By \eqref{positive-time-continuity}, $u(t)$ is continuous on $\overline\Omega$ for every $t>0$, and so
\[
|\|\mathbf{u}(t)\||_{_{\mathbb{X}^{\infty}(\Omega;\Gamma)}}
=\|u(t)\|_{_{\infty,\Omega}}.
\]
This gives \eqref{global-full-Linfty-bound}. If $u_0$ also has a bounded trace on $\Gamma$, the bound extends to $t=0$.

Finally, assume the decay hypotheses. By Theorem \ref{longtime-L2},
\[
\|u(t)\|_{_{2,\Omega}}\longrightarrow0
\qquad\text{as }t\to\infty.
\]
Therefore,
\begin{align*}\int_{t-2}^{t}\|u(\xi)\|_{_{2,\Omega}}^2\,\mathrm{d}\xi
&\leq
2\sup_{t-2\leq\xi\leq t}\|u(\xi)\|_{_{2,\Omega}}^2
\longrightarrow0
\qquad\text{as }t\to\infty.\end{align*}
On the other hand, by Definition \ref{uniform-mean-spaces}, Lemma
\ref{moving-window-equivalence}, and the corresponding
$L_{m,0}^{\kappa}$ assumptions in \eqref{strong-Lm-assumption}, we have
\[
\|f\|_{_{L^{\kappa_p}(t-2,t;L^p(\Omega))}},
\quad
\|g\|_{_{L^{\kappa_q}(t-2,t;L^q(\Gamma))}}
\longrightarrow0,
\]
and similarly
\[
\|\tilde f\|_{_{L^{\kappa_{\tilde p}}
(t-2,t;W^{\tilde{s}+\epsilon_{\tilde{s}},\tilde p}(\Omega))}},
\quad
\|\tilde g\|_{_{L^{\kappa_{\tilde q}}
(t-2,t;W^{\tilde{\tau}+\epsilon_{\tilde{\tau}},\tilde q}(\Gamma))}}
\longrightarrow0.
\]
Hence every term on the right-hand side of
\eqref{translated-Linfty-estimate} converges to zero. It follows that
\[
\sup_{t-1\leq\xi\leq t}
|\|\mathbf{u}(\xi)\||_{_{\mathbb{X}^{\infty}(\Omega;\Gamma)}}
\longrightarrow0,
\]
and therefore
$
|\|\mathbf{u}(t)\||_{_{\mathbb{X}^{\infty}(\Omega;\Gamma)}}
\longrightarrow0$ as $t\to\infty$. This proves \eqref{Linfty-decay-zero}.
\end{proof}

\begin{theorem}\label{stationary-Linfty-convergence}
Let $u_{\infty}\in H^1(\Omega)$ be the stationary solution of \eqref{Pinf} given by Proposition~\ref{stationary-limit-state}.
Assume the hypotheses of Theorem
\ref{convergence-stationary-L2}, with the exponents and fractional increments satisfying the numerical restrictions in Assumption \eqref{A3}(c,d).
Furthermore, suppose that for suitable
$\epsilon_{\tilde{s}},\epsilon_{\tilde{\tau}}>0$,
\begin{equation}\label{stationary-strong-Lm0}
\begin{aligned}
f-f_{\infty}&\in L_{m,0}^{\kappa_p}(L^p(\Omega)),
&\quad g-g_{\infty}&\in L_{m,0}^{\kappa_q}(L^q(\Gamma)),\\
\tilde f-\tilde f_{\infty}&\in L_{m,0}^{\kappa_{\tilde p}}(W^{\tilde{s}+\epsilon_{\tilde{s}},\tilde p}(\Omega)),
&\quad \tilde g-\tilde g_{\infty}&\in L_{m,0}^{\kappa_{\tilde q}}(W^{\tilde{\tau}+\epsilon_{\tilde{\tau}},\tilde q}(\Gamma)),
\end{aligned}
\end{equation}
and that the four differences in \eqref{stationary-Lm-assumption} belong to their corresponding $L_{m,0}^2$-spaces. Then
\begin{equation}\label{stationary-Linfty-limit}
\lim_{t\to\infty}
|\|\mathbf{u}(t)-\mathbf{u}_{\infty}\||_{_{\mathbb{X}^{\infty}(\Omega;\Gamma)}}=0.
\end{equation}
\end{theorem}

\begin{proof}
As in the proof of Theorem \ref{convergence-stationary-L2}, we set $w=u-u_{\infty}$. Then $w$ solves problem \eqref{P02} with initial value $u_0-u_{\infty}\in L^2(\Omega)$ and the four difference data in \eqref{stationary-strong-Lm0}. By \eqref{positive-time-continuity} applied to $w$, the difference has a continuous representative on positive times, even if the equilibrium itself is only in $H^1(\Omega)$. We interpret its boundary component as the restriction of this representative (which agrees with the difference of Sobolev traces for almost every time). Theorem \ref{convergence-stationary-L2} yields
$
\|w(t)\|_{_{2,\Omega}}\longrightarrow0
$.
Applying estimate \eqref{translated-Linfty-estimate} to $w$ on the translated interval $[t-2,t]$, we obtain
\begin{align*}\operatorname*{ess\,sup}_{t-1<\xi<t}
|\|\mathbf{w}(\xi)\||_{_{\mathbb{X}^{\infty}(\Omega;\Gamma)}}^2
\leq & C\Bigg(\int_{t-2}^{t}\|w(\xi)\|_{_{2,\Omega}}^2\,\mathrm{d}\xi
+\|f-f_{\infty}\|_{_{L^{\kappa_p}(t-2,t;L^p(\Omega))}}^2
+\|g-g_{\infty}\|_{_{L^{\kappa_q}(t-2,t;L^q(\Gamma))}}^2\\
&+\|\tilde f-\tilde f_{\infty}\|_{_{L^{\kappa_{\tilde p}}(t-2,t;W^{\tilde{s}+\epsilon_{\tilde{s}},\tilde p}(\Omega))}}^2
+\|\tilde g-\tilde g_{\infty}\|_{_{L^{\kappa_{\tilde q}}(t-2,t;W^{\tilde{\tau}+\epsilon_{\tilde{\tau}},\tilde q}(\Gamma))}}^2\Bigg).\end{align*}
The integral term tends to zero by the $L^2$ convergence, and each of
the four source terms tends to zero by \eqref{stationary-strong-Lm0}
and Lemma \ref{moving-window-equivalence}. The energy decay hypotheses
alone are used for the $L^2$ convergence; the stronger vanishing-window
hypotheses are used for the uniform estimate. The continuity of $w$ at positive times allows us to replace the essential supremum by the supremum on $[t-1,t]$, giving \eqref{stationary-Linfty-limit}.
\end{proof}

\begin{corollary}\label{stationary-uniform-continuous-limit}
Under the assumptions of Theorem \ref{stationary-Linfty-convergence}, assume in addition that $u_{\infty}\in C(\overline\Omega)$, as occurs under the stronger spatial conditions of Proposition~\ref{stationary-limit-state}. Then $u(t)\in C(\overline\Omega)$ for every $t>0$ by \eqref{positive-time-continuity} applied to $u-u_{\infty}$, and we obtain
\begin{equation}\label{Cbar-convergence}
\lim_{t\to\infty}\|u(t)-u_{\infty}\|_{_{C(\overline{\Omega})}}=0.
\end{equation}
\end{corollary}

\begin{proof}
For continuous functions on the compact set $\overline{\Omega}$, the $L^{\infty}$-norm agrees with the uniform norm. Thus \eqref{Cbar-convergence} follows from \eqref{stationary-Linfty-limit}.
\end{proof}

\subsection{The conservative limiting regime}\label{subsec6.7}

We conclude with a remark clarifying the relation between the preceding
results and the convergence mechanism developed in
\cite[Section 4]{NITTKA2014}.

\begin{remark}\label{conservative-limit-remark}
Suppose, formally, that the zeroth-order coefficients are removed, that is,
$\alpha=\beta=0$. This regime falls outside Assumption \eqref{A1}(c), and
the coercivity estimate \eqref{coercivity-long} on the whole space
$H^1(\Omega)$ is no longer available. In this case, Proposition
\ref{balance-long-time} reduces to
\begin{equation}\label{conservative-balance-formal}
\int_{\Omega}u(t)\,\mathrm{d}x
=
\int_{\Omega}u_0\,\mathrm{d}x
+
\int_0^t
\left(
\int_{\Omega}f(\xi)\,\mathrm{d}x
+
\int_{\Gamma}g(\xi)\,\mathrm{d}\mu
\right)\mathrm{d}\xi.
\end{equation}
Consequently, if the compatibility condition
\begin{equation}\label{conservative-compatibility}
\int_{\Omega}f(t)\,\mathrm{d}x
+
\int_{\Gamma}g(t)\,\mathrm{d}\mu
=0
\qquad\text{for a.e. }t>0
\end{equation}
is satisfied, then the spatial mean of $u$ is conserved. We notice that the
nonlocal data $\tilde f$ and $\tilde g$ do not contribute to
\eqref{conservative-balance-formal}, since their corresponding fractional
forms vanish when tested against constant functions.

Under \eqref{conservative-compatibility}, one may decompose
\[
u(t)=u^\circ(t)+\overline{u}_0,
\qquad
\overline{u}_0
:=
\frac{1}{|\Omega|}
\int_{\Omega}u_0\,\mathrm{d}x,\quad\text{where}\quad\int_{\Omega}u^\circ(t)\,\mathrm{d}x=0
\qquad\text{for all }t\geq0.
\]

In this setting, the coercivity estimate \eqref{coercivity-long} would be replaced by the Poincar\'e estimate on the zero-mean subspace:
$\|v\|_{_{H^1(\Omega)}}\leq C\|\nabla v\|_{_{2,\Omega}}$ whenever $\int_\Omega v\,\mathrm{d}x=0$, by \eqref{2.06}. The arguments developed in Subsections
\ref{subsec6.2}--\ref{subsec6.6} could then be carried out for
$u^\circ$. In particular, under the corresponding asymptotic decay assumptions on
the forcing terms, such as the $L_{m,0}$-type conditions introduced above,
one would obtain
$u^\circ(t)\longrightarrow0$, and hence $u(t)\longrightarrow\overline{u}_0$ in $L^2(\Omega)$ and, under the stronger time-dependent assumptions, in
$L^{\infty}(\Omega)$. This is precisely the convergence mechanism that is
closest to \cite[Theorem 4.7 and Corollary 4.8]{NITTKA2014}.

The present paper, however, remains in the coercive regime
\eqref{A1}(c). In that case constants are no longer neutral modes, and the
natural asymptotic object is instead the unique stationary solution
$u_{\infty}$ of \eqref{Pinf}.
\end{remark}

\subsection{Proof of Theorem \ref{Main-T2}(c)}\label{subsec6.8}

We conclude by closing the proof of Theorem \ref{Main-T2}, assuming \eqref{A1} and \eqref{A3}.\\[2ex]
By Theorem \ref{Main-T2}(b), proved in Subsection \ref{subsec5.3}, $u\in C([0,T];C(\overline{\Omega}))$ for every finite $T>0$.
The four intersections in the first assertion of part (c) give precisely
the bounded energy-window assumptions of Theorem \ref{longtime-L2}
and the stronger moving-mean assumptions \eqref{strong-Lm-assumption}. Theorem \ref{longtime-Linfty}
therefore gives uniform boundedness for positive times bounded away from
zero. Continuity on $[0,1]$ controls the remaining interval, proving
$\sup_{t\geq0}\|u(t)\|_{C(\overline{\Omega})}<\infty$.

Under the second set of assumptions, \eqref{Lm20-assumption} holds and
Theorem \ref{longtime-L2} gives
$\|u(t)\|_{2,\Omega}\to0$ as $t\to\infty$. By Lemma
\ref{moving-window-equivalence}, the four stronger norms on the fixed
windows $(t-2,t)$ also tend to zero, since each datum belongs to its
corresponding $L_{m,0}^{\kappa}$ space. In particular,
\[
\begin{aligned}
&\int_{t-2}^{t}\|u(\xi)\|_{2,\Omega}^2\,\mathrm d\xi
+\|f\|_{L^{\kappa_p}(t-2,t;L^p(\Omega))}^2
+\|g\|_{L^{\kappa_q}(t-2,t;L^q(\Gamma))}^2\\
&\quad+\|\tilde f\|_{L^{\kappa_{\tilde p}}(t-2,t;W^{\tilde s+\epsilon_{\tilde s},\tilde p}(\Omega))}^2
+\|\tilde g\|_{L^{\kappa_{\tilde q}}(t-2,t;W^{\tilde\tau+\epsilon_{\tilde\tau},\tilde q}(\Gamma))}^2
\longrightarrow0.
\end{aligned}
\]
Estimate \eqref{translated-Linfty-estimate} now yields
\[
\lim_{t\to\infty}\|u(t)\|_{C(\overline\Omega)}=0.
\]
By \eqref{positive-time-continuity}, the essential temporal bounds hold at every positive time, as in the argument following \eqref{positive-time-continuity}; the spatial essential norm agrees with the uniform norm.
This proves $u\in C_0([0,\infty);C(\overline\Omega))$.
The $L_m^r$ hypotheses alone give bounded windows, not vanishing windows;
the latter are supplied by the four $L_{m,0}^{\kappa}$ assumptions.
Finally, continuity on compact time intervals and convergence uniformly
in space to zero at infinity imply uniform continuity on
$[0,\infty)\times\overline\Omega$. $\hfill\square$\\

\begin{remark}\label{final-remark}
The following variants of problem \eqref{P02} can be easily deduced.
\begin{enumerate}
\item[(a)] For $u_0\in L^2(\Omega)$, the positive-time continuity assertion
\eqref{positive-time-continuity} holds under \eqref{A1} and \eqref{A3}.
Under the corresponding moving-mean hypotheses, the boundedness
holds on $[t_0,\infty)$ for every $t_0>0$, and the asymptotic
decay conclusions remain valid.
\item[(b)] All the results of the paper are valid for the simpler model equation without fractional boundary diffusion, given by
\begin{equation*}\left\{
\begin{aligned}
		u_{t}-\Delta u+(-\Delta)^s_{_{\Omega}}u+\alpha u& = f(x,t)+(-\Delta)^{\tilde{s}}_{_{\Omega}}\tilde{f}(x,t)\quad && \text{in }\,\,\Omega\times(0,T),\\
		\frac{\partial u}{\partial\nu}+B_{N,s}\mathcal{N}^{2-2s}u+\beta u& = B_{N,\tilde{s}}\mathcal{N}^{2-2\tilde{s}}\tilde{f}(x,t)+g(x,t)+(-\Delta)^{\tilde{\tau}}_{_{\Gamma}}\tilde{g}(x,t)   &&\text{on }\,\,\Gamma\times(0,T),\\
        u(x,0)& = u_0  &&\text{in}\,\,\Omega.
	\end{aligned}
\right.\end{equation*}
\end{enumerate}
\end{remark}

\section*{Declarations}

\subsection*{Ethical approval}
Not applicable.

\subsection*{Conflict of interests}
The authors declare that they have no conflict of interest.

\subsection*{Availability of data and materials}
Data sharing is not applicable to this article as no new data were created or analyzed in this study.

\subsection*{Artificial intelligence}
The authors acknowledge the use of ChatGPT to explore proof strategies and suggest possible approaches and, together with Claude, to identify points requiring clarification or correction and to polish the language. However, all mathematical proofs were developed and verified by the authors. The authors independently checked the mathematical arguments and take full responsibility for the
manuscript.

\section*{Acknowledgements}

We would like to thank Dr. Yves Achdou and Dr. Nicoletta Tchou for their help in providing us with suitable images of ramified domains. We also thank Dr. Xavier Ros-Oton for the fruitful discussions related to the problem in this paper.

\section*{Funding}

The third author was supported by the University of Puerto Rico, R\'io Piedras Campus, {\it FIPI grant 2024-2026}, award number 20FIP1570025.

\end{document}